\documentclass[10pt,reqno]{amsart}
\usepackage[T1]{fontenc}
\usepackage[utf8]{inputenc}
\usepackage[sc]{mathpazo}
\usepackage{amsmath,amssymb,amsthm,mathrsfs,amsfonts}
\usepackage{esint}
\usepackage{cite}
\usepackage{tikz}
\usetikzlibrary{decorations.pathreplacing,patterns,arrows.meta,calc}
\usepackage{geometry}
\usepackage{enumitem}
\usepackage{xcolor}
\usepackage{appendix}
\definecolor{azulA}{RGB}{0,102,204}
\definecolor{azulB}{RGB}{153,204,255}

\usepackage[colorlinks=true, linkcolor=blue, citecolor=blue, urlcolor=blue]{hyperref}
\usepackage[capitalize,nameinlink]{cleveref}
\theoremstyle{plain}
\newtheorem{thm}[]{Theorem}
\newtheorem{prop}[thm]{Proposition}  
\newtheorem{lem}[thm]{Lemma}
\newtheorem{cor}[thm]{Corollary}
\theoremstyle{definition}
\newtheorem{defn}[thm]{Definition}
\newtheorem{rem}[]{Remark} 
\theoremstyle{remark}

\numberwithin{equation}{section}
\numberwithin{thm}{section}
\numberwithin{rem}{section}
\numberwithin{exa}{section}

\title[On the Intermediate Long Wave equation under  quasi-periodic initial data]{On the Intermediate Long Wave equation under  quasi-periodic initial data:  Well-posedness,  deep-water limit  and shallow-water limit}

\author[F. Linares]{Felipe Linares$^{*}$}
\thanks{$^{*}$Instituto de Matemática Pura e Aplicada (IMPA),
  Estrada Dona Castorina, 110,
  22460-320 Rio de Janeiro, RJ, Brazil.
  Email: \texttt{linares@impa.br}}

\author[D. Zhou]{Deqin Zhou$^{\dagger}$}
\thanks{$^{\dagger}$College of Mathematics and Statistics,
  Chongqing University, Chongqing 401331, China.
  Email: \texttt{deqinzhou1952@126.com}}


\begin{document}

\begin{abstract}This paper establishes the first  well-posedness theory for the intermediate long wave equation (ILW)  with spatially quasi-periodic initial data, without imposing any Diophantine condition on the frequency vector.  We prove three well-posedness results covering different regularity regimes: the ILW is globally well-posed in the isotropic quasi-periodic space $H_{qp}^s$ for $s>2$ with arbitrarily large data;  locally well-posed in $H_{qp}^s$ for $s>\frac{3}{2}$ under the small-data and large-depth assumptions;  and  locally well-posed in the anisotropic space $H_{qp}^{s_1,s_2}$ under the explicit conditions $s_2\in (\frac{1}{2},1]$ and $s_1>\frac{3s_2}{2s_2-1}$.  In all cases, the full regularity of the initial data is preserved.  The proofs introduce several novel techniques: a rigorous lifting argument connecting the 1D quasi-periodic problem to a  2D periodic problem on the torus; a refined compactness-energy method for constructing solutions that retain the initial regularity; an $U^p-V^p$ short-time Fourier restriction framework that yields the low-regularity well-posedness in the small-data and the large-depth regime; and, crucially, a scaling-covariance argument that extends local solutions to global ones in the isotropic setting. Building on these well-posedness results, we provide the first rigorous justification of the deep-water limit ($\delta \to \infty$, ILW $\rightarrow$ BO) and  shallow-water limit ($\delta \to 0$, ILW $\rightarrow$ KdV)  within the quasi-periodic framework. Our methods are robust and broadly applicable, providing a unified framework for treating some other nonlocal dispersive equations with  quasi-periodic data. This work resolves a long-standing problem in the literature: prior results in the quasi-periodic setting were either local in time for  the KdV  and Schr\"odinger equations \cite{SIAM2012Tsugawa,SIAM2015Oh,PLMS2025Schippa}, or restricted to  analytic data under Diophantine conditions for the KdV equation \cite{JAMS2016Damanik}.
\end{abstract}


\maketitle

\section{Introduction}
 \setcounter{equation}{0}
 Internal gravity waves in a stratified fluid of finite depth are ubiquitous in the ocean, 
and their weakly nonlinear dynamics are commonly described by the Intermediate Long Wave 
(ILW) equation
 \begin{equation}\label{ILW}\text{\textbf{ILW}}:\quad
\partial_t u+\mathcal{T}_\delta \partial_x^2 u+\frac{1}{\delta} \partial_x u+u \partial_x u=0, \quad\quad (x,t)\in \mathbb{R}\times \mathbb{R}^{+},
\end{equation}
where the depth ratio $\delta=\frac{h_1}{h_2}>0$ is a given parameter, \footnote{Here $h_1$ and $h_2$ denote the depth of the upper fluid layer and  the lower fluid layer, respectively. In early physics literature,
$\delta$ was also called the ``Kubota parameter'' or the ``Joseph
parameter'' after the pioneering works~\cite{Kubota1978,Joseph1977}. } $\mathcal{T}_{\delta}$ is the Tilbert transform (see Section \ref{sec2} for details),  and $u(x,t)$ is the real-valued function  representing the internal wave amplitude. In realistic oceanographic environments-such as the Strait of Gibraltar, the South 
China Sea,  the Bay of Biscay, the Baja California, the Bay of Bengal, and the Sulu-Sulawesi Seas-internal wave fields typically exhibit spectra 
involving two or more incommensurate spatial frequencies, arising from the complex 
interplay of tidal forcing, topographic scattering, and multi-scale energy transfer 
\cite{M2018Morozov,JGR1983Apel,JP2025Dang,DS1969Ziegenbein,JPC1990WR,Nature2015Alford,Science1997PTLS,DS1969Ziegenbein,RS2021Zhao,DS2002New,OLAR2023Huang}. 
Such wave fields involving two or more incommensurate spatial frequencies structures are also visible in satellite observations: satellite altimetry and synthetic aperture radar imagery have repeatedly captured sea-surface signatures of internal wave packets, with wave groups separated by 15--23 km, consisting of 2--20 individual bands at wavelengths on the order of  300 m \cite{JGR1983Apel}.  A representative example is the superposition 
of two internal wave modes with incommensurate wave numbers,
\[ u_0(x) = \cos x + \cos(\varphi x), \qquad \varphi = \frac{1+\sqrt{5}}{2},
\]
where \(\varphi\) is the golden ratio. This function is neither periodic nor decaying; \footnote{ There are tremendous quasi-periodic examples such as $\cos x + \cos (\sqrt{2}\,x)$ and  $\cos x + \sin (\sqrt{\pi}\,x)$. }
it is quasi-periodic with frequency vector \(\omega = (1,\varphi)\), and its frequency 
ratio is the ``most irrational'' number in the sense of Diophantine approximation. 
More generally, such a quasi-periodic initial datum can be written as
\[u_0(x) = \sum_{k\in\mathbb{Z}^{2}} \hat{u}_0(\omega\cdot k)\, e^{i\omega\cdot k x},
\qquad \omega = (\omega_1,\omega_2)\in\mathbb{R}^{2},\quad 
\frac{\omega_1}{\omega_2}\in\mathbb{R}\setminus\mathbb{Q},
\] where  the  coefficient $\hat{u}_0(\omega\cdot k)$ is extracted via the Bohr transformation \cite{M2018Bohr}
\[\hat{u}_0( \omega\cdot k)=\lim_{R\rightarrow +\infty}\frac{1}{2R}\int^{R}_{-R}u_0(x)e^{-i \omega \cdot k x}dx.\]
 This paper develops a well-posedness theory for the ILW equation 
\eqref{ILW} with such quasi-periodic initial data, and establishes the 
deep-water and shallow-water limits in this setting.

 \subsection{Mathematical motivations}
 
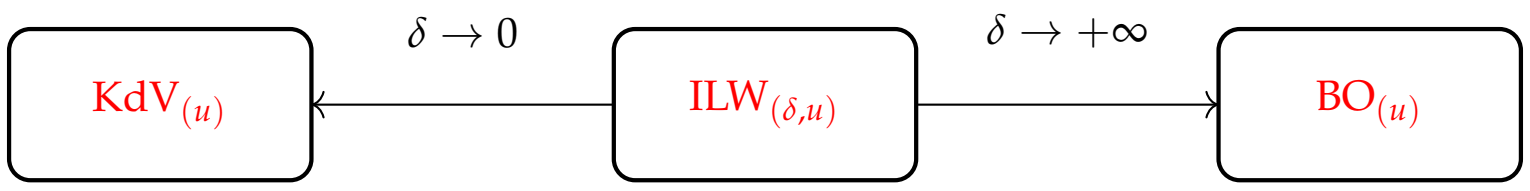
\begin{figure*}[h]
    	\begin{center}
    		\begin{tikzpicture}
    			\draw[rounded corners,  thick]  (-1,0.5) rectangle (1,-0.5);
            \node at (0,0) {\footnotesize \textcolor{red}{ ILW$_{(\delta,u)}$}};
            \draw[->] (1,0) -- (3,0);
            \draw (2,0.25) node[above]{\footnotesize $\delta\rightarrow +\infty$};
    \draw[rounded corners,  thick]  (3,0.5)rectangle (5,-0.5);
   \node at (4,0) {\footnotesize \textcolor{red}{ BO$_{(u)}$}};
 \draw[->] (-1,0) -- (-3,0);
  \draw (-2,0.25) node[above]{\footnotesize $\delta\rightarrow 0$};
    \draw[rounded corners, thick]  (-3,0.5)rectangle (-5,-0.5);    		
    \node at (-4,0) {\footnotesize \textcolor{red}{ KdV$_{(u)}$}};
    		\end{tikzpicture}
    	\end{center}
        \caption{Relationships among KdV, ILW, BO in $H^s(\mathbb{R})$ or $H^s(\mathbb{T})$}\label{Fig1}
    \end{figure*}

While the  physical relevance of quasi-periodic initial data is clear, the ILW equation itself occupies a uniquely rich position in the hierarchy of dispersive models: it serves as a continuous interpolant between two classical dispersive equations. 
When $\delta \rightarrow \infty$, the ILW operator $\mathcal{T}_{\delta}$ converges to the Hilbert operator $\mathcal{H}$, and the equation formally reduces to the Benjamin-Ono (BO) equation, which models deep-water internal waves \cite{PD1989Bona,Arxiv2023Pilod,Arxiv2025Laurens,M2015Linares,JEMS2026Oh}. Conversely, as $\delta \rightarrow 0$, the identity 
\[\operatorname{coth}(\delta k) = \frac{1}{\delta k}+O(\delta k)\] yields, after a suitable scaling, the Korteweg-de Vries (KdV) equation, the canonical model for shallow-water waves \cite{PD1989Bona,Arxiv2025Oh,Arxiv2026Oh,M2015Linares,JEMS2026Oh}. Thus, the ILW equation bridges two paradigmatic dispersive regimes, with $\delta$  governing the transition between them, as illustrated in Figure~\ref{Fig1}.  

This structural richness makes ILW an exceptional object of study: any well-posedness theory for ILW should ideally be stable under these limiting procedures, recovering the corresponding theories for BO and KdV as 
$\delta$ approaches its endpoints. This dual role provides a natural testing ground for the robustness of the spatial quasi-periodic theory developed in this work. \footnote{ For the time-quasi-periodic dispersive equations, we refer to \cite{ARMA2021Berti,MAMS2016Berti,AM1998Bourgain,Arxiv2025FMT,JFA2025Fuying,JST2022Gerard}.  For a counterexample for the existence of almost periodic solution for KdV, we recommend \cite{Duke2024Visan}.}

 However, to the best of our knowledge, while the ILW equation is by now well understood on both the real line  $\mathbb{R}$ and the circle 
$\mathbb{T}$ (see \cite{PD1989Bona,Arxiv2026Oh,Arxiv2025Oh,Arxiv2025Laurens,CPDE2025Saut,BMS2024Linares,Arxiv2024Linares,APDE2015Molinet,SIAM2021Saut} and references therein), the quasi-periodic setting remains entirely untouched. To date, not even a local well-posedness result is available for this problem. Moreover, the shallow-water limit $(\delta\rightarrow 0)$ and the deep-water limit $(\delta\rightarrow \infty)$ of the ILW equation—which formally reduce the model to the KdV and Benjamin–Ono equations, respectively-remain completely unexplored within this spatially quasi-periodic framework. This is not merely a technical gap: since quasi-periodic wave patterns are physically ubiquitous, a mathematically rigorous understanding of whether and how ILW dynamics converges to KdV or BO in the quasi-periodic setting is essential for the predictive validity of these models in realistic oceanographic contexts. This twofold absence of results, existence/uniqueness, and asymptotic limits, serves as the primary motivation of the present work. 

\subsection{Mathematical difficulties}

We emphasize that this is not an easy task. We encounter new difficulties that never appeared for ILW posed on the line $\mathbb{R}$ or on the circle $\mathbb{T}$.   First, the Gagliardo-Nirenberg type inequality  under  the quasi-periodic setting does not  hold. \footnote{See the counterexample on page 31-32 in \cite{Arxiv2024Aitzhan}.} More precisely,
for $s\in \mathbb{R}^{+}$, $\theta \in (0,1)$ and $\frac{1}{q}=\theta\left(\frac{1}{p}-\frac{s}{2}\right)+(1-\theta) \frac{1}{r}$ with $p,q,r\in [2,+\infty]$,
\begin{equation}\label{a1}
\|u\|_{\mathcal{L}^{q}} \lesssim\|u\|_{\mathcal{L}^{r}}^{1-\theta}\left\|D_{x}^{s} u\right\|_{\mathcal{L}^{p}}^{\theta} \quad \text{does not hold,}\footnote{Here, the function $u(x)$ is quasi-periodic and $\|u\|_{\mathcal{L}^{p}}^{p}=\lim _{R \rightarrow \infty} \frac{1}{2 R} \int_{-R}^{R}|u|^{p} \mathrm{~d} x$, $s\in \mathbb{R}^{+}$, and $D_{x}^{s}$ is the multiplier operator with the symbol $|\omega\cdot k|^s$.}
\end{equation}
which means that  the local solution to the ILW  in quasi-periodic setting cannot naturally imply the global solution even if it has total energy conservation laws after some restrictions on the basic frequency vector $\omega\in \mathbb{R}^2$;  

Second, the resonance function $\Xi_{ILW}(k, k_1, k_2)$ of the ILW  depends on the  depth parameter $\delta>0$  and  is considerably more complex  than  the resonance function $\Xi_{\mathrm{KdV}}(k, k_1, k_2)$ of the KdV equation, more precisely, for $k_1,k_2\in \mathbb{Z}^2$, $k=k_1+k_2$, 
\[\Xi_{ILW}(k, k_1, k_2)=(k\cdot \omega)^2 \operatorname{coth}(\delta k\cdot \omega)-(k_1\cdot \omega)^2 \operatorname{coth}(\delta k_1\cdot \omega)-(k_2\cdot \omega)^2 \operatorname{coth}(\delta k_2\cdot \omega),\]
whereas
\[ \Xi_{\mathrm{KdV}}(k, k_1, k_2)=3 (k\cdot \omega) (k_1\cdot \omega)(k_2\cdot \omega).\]
The structural distinction between $\Xi_{ILW}$ and $\Xi_{KdV}$ is not merely algebraic but reflects fundamentally different resonance mechanisms. For the KdV equation, the resonance function $\Xi_{KdV}$  is a cubic polynomial in the frequencies, which vanishes whenever any one of the three interacting modes has zero frequency, a consequence of the exact conservation laws and integrability of KdV.  In contrast, the ILW resonance function $\Xi_{ILW}$ involves the transcendental function $\coth(\delta\,\omega\cdot k)$, whose behavior changes dramatically across scales.  In particular, the resonance set $\{\Xi_{\mathrm{ILW}}=0\}$ is no longer a simple algebraic variety; it depends sensitively on the depth parameter $\delta$ and the Diophantine properties of the frequency vector $\omega$, posing significant challenges for the low-regularity well-posedness theory in the quasi-periodic setting.

Third, from the expression $u(x)=\sum_{k \in \mathbb{Z}^2} \hat{u}(\omega\cdot k) e^{ik \cdot \omega x}=\sum_{k \in \mathbb{Z}^2} \hat{U}(k) e^{i\omega \cdot k x}$ (see \eqref{quasi-def} for more details),  after introducing two directional derivatives in the $\omega=(\omega_1,\omega_2)\in \mathbb{R}^2$ direction and the perpendicular direction $\omega^{\bot}=(\omega_2,-\omega_1)\in \mathbb{R}^2$, i.e.,
$\partial_xu=\partial_{\omega}U=\omega \cdot \nabla_{\theta} U=\omega_1\frac{\partial U}{\partial \theta_1}+\omega_2\frac{\partial U}{\partial \theta_2}$ and $\partial_{\omega^{\bot}}u=\omega^{\bot} \cdot \nabla_{\theta} U=\omega_2\frac{\partial U}{\partial \theta_1}-\omega_1\frac{\partial U}{\partial \theta_2}$,  the ILW under the quasi-periodic setting is related with the  two dimensional ILW,
  \begin{equation}\label{ILW1}
\partial_tU+\widetilde{\mathcal{T}}_{\delta}\partial^2_{\omega}U+\frac{1}{\delta}\partial_{\omega}U+U\partial_{\omega}U=0,\quad\quad (\theta_1,\theta_2,t)\in \mathbb{R}^2/\mathbb{Z}^2 \times \mathbb{R}^{+}.
\end{equation} One cannot get any  dispersion information in the $\omega^{\bot}$ direction from \eqref{ILW1}, and  even if one can find a solution $U$ to \eqref{ILW1},  it is not obvious that there is a one to one correspondence between the solution  to the lifted  ILW \eqref{ILW1} and  the original ILW  \eqref{ILW} without any further restrictions on the basic frequency vector $\omega$.

\subsection{Prior works  }

Having outlined the principal mathematical obstacles inherent in the quasi-periodic framework, we now survey the existing literature most relevant to our work. The following review focuses on well-posedness results for dispersive equations with quasi-periodic data, with particular attention to the Schr\"odinger equation and  Benjamin-Ono equation.

Schippa \cite{PLMS2025Schippa} proved that the cubic Schr\"odinger equation
$$\textbf{Cubic Schr\"odinger:} \quad\quad i \partial_t u+\partial_x^2 u= \pm|u|^2 u$$
is locally well-posedness in  $H^{s}_{qp}$ with $s>\frac{1}{2}$ by  constructing Strichartz estimates under quasi-periodic setting.  But the idea in \cite{PLMS2025Schippa} cannot be used to deal with other dispersive equations with a quadratic derivative nonlinearity.  Very recently,   Schippa \cite{Arxiv2026Schippa} used the $U^p-V^p$ space (one may refer \cite{IMRN2007Koch-Tataru,CPAM2005Koch-Tataru,Poincare2009Koch} for the introducing of $U^p$ space and the original application of $U^p-V^p$ space for dispersive equations) to get the following local well-posedness results for 
\begin{equation}\label{2a1}\textbf{KdV}:  \quad\quad \partial_t u+\partial_x^3 u =u \partial_x u, \end{equation}
\begin{equation}\label{2a2}\textbf{BO}:  \quad\quad \partial_t u+\mathcal{H} \partial_x^2 u  =u \partial_x u, \end{equation}
 under quasi-periodic data, 

\textbf{Theorem.} \cite[Theorems 1.1 and 1.2]{Arxiv2026Schippa}
\begin{enumerate}
  \item The KdV equation is locally well-posed for  initial data in $H_{qp}^s$ with $s>\frac{3}{2}$. 
  \item The BO equation  is also locally well-posed for  initial data in $H_{qp}^s$ with $s>\frac{3}{2}$, but only under a small-data assumption.
\end{enumerate}

 These nice results  relax the index $s$ appeared in \cite{Arxiv2024Aitzhan} and \cite{Arxiv2025Papenburg} in some sense.   Aitzhan-Ambrose \cite{Arxiv2024Aitzhan} proved the local well-posedness of BO for any initial data  in  $ H^{s}_{qp}$ with $s>2$ and Papenburg \cite{Arxiv2025Papenburg}  proved the local-posedness of BO  in the anisotropic space \footnote{\label{fn:def4} For $ f(x)=\sum_{k\in \mathbb{Z}^2}\widehat{f}(\omega\cdot k)e^{i\omega\cdot k x}$,  $\|f\|_{H^{s_1,s_2}_{qp}}:=\|\langle\partial_x\rangle^{s_1} f\|_{L^2(\mathbb{T}^2)}+\|\langle\partial_y\rangle^{s_2} f\|_{L^2(\mathbb{T}^2)}$.  } $H^{s_1,s_2}_{qp}$ with $s_2\in (\frac{1}{2},1)$ and $s_1$ sufficiently large depending on $s_2$.  

In 2015, Oh \cite{SIAM2015Oh} proved the  local well-posedness of the Schr\"odinger equation 
$$i \partial_t u+\partial_x^2 u= |u|^p,\quad\quad p\in \mathbb{N}$$
for the initial data in the almost periodic space \footnote{ \label{fn:def2}For the quasi-periodic function $f(x)=\sum_{k\in \mathbb{Z}^2}\widehat{f}(\omega\cdot k)e^{i\omega\cdot k x}$, $\|f\|_{\mathcal{A}_{\omega}}=\|\widehat{f}(\omega\cdot k)\|_{\ell^1_{k}}$. } $\mathcal{A}_{\omega}$ and his method and result also hold for the quasi-periodic case.   We know that the quasi-periodic space $\mathcal{A}_{\omega}$  is naturally a Banach algebra and is larger than isotropic quasi-periodic  space $H^s_{qp}$ in the sense $H^s_{qp}\hookrightarrow \mathcal{A}_{\omega}$ for $s>1$.  However,  the space $\mathcal{A}_{\omega}$ is not closed under the nonlinearity $u\partial_xu$.  Indeed, while the algebraic estimate $\|u\partial_xu\|_{\mathcal{A}_{\omega}}\lesssim \|u\|_{\mathcal{A}_{\omega}}\|\partial_xu\|_{\mathcal{A}_{\omega}}$ holds,  it does not yield closure, since $\|\partial_x u\|_{\mathcal{A}_{\omega}}$
cannot be controlled solely by $\|u\|_{\mathcal{A}_{\omega}}$. 

We observe that all the well-posedness results  in  \cite{Arxiv2024Aitzhan,Arxiv2025Papenburg,PLMS2025Schippa,Arxiv2026Schippa} are local.  It is still not clear  whether the constructed local solution for KdV or BO under quasi-periodic data is global or not.  We also notice that  the $U^p-V^p$ method and techniques  will not contribute to the BO equation with large quasi-periodic initial data.

\subsection{Main Results}

Building upon the preceding subsections, we now present the main results of this paper. In contrast to the prior works surveyed above—which are largely confined to local-in-time statements, analytic or Diophantine restrictions, or regularity-loss phenomena—our theory establishes a unified well-posedness framework for the ILW equation with quasi-periodic initial data under minimal and generic assumptions on the frequency vector. Furthermore, our approach simultaneously yields the first rigorous treatment of the deep-water and shallow-water limits in this quasi-periodic setting, a question that has remained entirely open. These results are achieved through several novel analytical ingredients, including a rigorous lifting argument, a compactness-energy method that preserves full initial regularity, and a scaling covariance argument that extends local solutions to global ones in the isotropic case.  We now state these results precisely in the following theorems; a more detailed comparison with the existing literature is deferred to the remarks accompanying the theorems.

We begin with a global well-posedness result in the isotropic quasi-periodic space  $H^s_{qp}$, with no smallness assumption on the initial data and no smallness or largeness restriction on the depth parameter $\delta$.

\begin{thm}\label{th1}\textbf{(Global well-posedness in $H^s_{qp}$) }Let $\delta>0$,  $s>2$, $T\in \mathbb{R}^{+}$ and the 
 basic frequency vector $\omega\in \mathbb{R}^2$ satisfying $\frac{\omega_1}{\omega_2}\in \mathbb{R}\setminus \mathbb{Q}$. 
 The ILW equation \eqref{ILW} with the quasi-periodic initial data $u_0(x)=\sum_{k \in \mathbb{Z}^2} \hat{u}_0(\omega\cdot k) e^{i \omega \cdot k x}\in H^s_{qp}$ admits a unique solution  \begin{equation}\label{res1}u(x,t;u_0)\in C([0,T]; H^s_{qp}).\end{equation}
 
 Furthermore, the data-to-solution map is  continuous.  More precisely,  for any $\eta>0$, there exists $\tilde{\eta}$ depending on $\eta$ only, if the  initial data $g_0,f_0\in H^{s}_{qp}$ satisfying  $\|g_0-f_0\|_{H^s_{qp}}<\tilde{\eta}$ then $\|u(x, t ; g_0)-u(x, t ; f_0)\|_{ C([0,T]; H^s_{qp})}\lesssim \eta$ where $u(x, t ; g_0)$  denotes the unique solution to \eqref{ILW} with the initial data $g_0\in H^{s}_{qp}$. 
\end{thm}

 \begin{rem}\label{remark9} Theorem~\ref{th1} provides the first global well-posedness result for  nonlinear dispersive equations with low-regularity quasi-periodic initial data in the $H^s_{qp}$-scale, without any Diophantine condition on the frequency vector. 
To put this into perspective, all previous results in this setting were local in time:  
 \cite{SIAM2012Tsugawa,JMPA2024Damanik,Arxiv2026Schippa} for the KdV equation; 
\cite{PLMS2025Schippa,SIAM2015Oh,Arxiv2024Damanik1,Arxiv2024Damanik2,AM2025Xufei}  for the Schr\"odinger equation;  
 \cite{Arxiv2024Aitzhan,Arxiv2026Schippa,Arxiv2025Papenburg} for the BO  equation;  \cite{Arxiv2026Zhangheng} for the Boussinseq equation; and \cite{Arxiv2026Ifrim} for the gravity water wave equations.
The only global existence result prior to our work was that of Damanik-Goldstein \cite{JAMS2016Damanik} for KdV, but under the severe restrictions that the initial data be analytic and the Diophantine condition holds for the frequency vector. Theorem~\ref{th1} removes both restrictions simultaneously, establishing global well-posedness for any $\delta>0$, $s>2$,  and irrational frequency vector $\omega\in \mathbb{R}^2$.  
\end{rem}

\begin{rem}\label{remark1} Our proof strategy of Theorem \ref{th1} differs from that in Aitzhan and Ambrose \cite{Arxiv2024Aitzhan} where they directly regularize the original one dimensional Benjamin-Ono equation by  two kinds of frequency truncation operators,\footnote{ see pages 3 and 11 in \cite{Arxiv2024Aitzhan}.} \[\mathcal{F}\chi_n[u](k)=I_{|\omega\cdot k|<n}\mathcal{F}u(k)\quad \text{and }\quad  \mathcal{F}(P_nu)(\xi)=I_{|k|<n}\mathcal{F}u(k).\]  In this paper,  we lift the one dimensional ILW equation under quasi periodic setting  into two dimensional ILW equation, and we only use  the frequency truncation operator $P_n$.   We will explain it later in subsection \ref{proofs}. 
\end{rem}

\begin{rem}\label{rem:scaling-covariance}
A key ingredient in the proof of Theorem~\ref{th1} is the scaling covariance of the ILW equation. If $u$ solves the ILW equation with the depth parameter $\delta$ and the  frequency vector $\omega$, then for any $\lambda>0$,
$\widetilde{u}(x,t):=\lambda u(\lambda x,\lambda^2 t)$ solves the same equation with new parameter pair $(\widetilde{\delta},\widetilde{\omega})=(\delta/\lambda,\lambda\omega)$. The isotropic Sobolev norm scales as $\|\widetilde{u}(\cdot,0)\|_{H^s_{qp}(\lambda\omega)}
= \lambda \|u(\cdot,0)\|_{H^s_{qp}(\omega)}$. This homogeneity allows us to dilate the local time interval to cover any prescribed $T>0$ by choosing $\lambda$ sufficiently large, yielding global well-posedness. We emphasize that this mechanism relies crucially on the absence of smallness and depth-parameter restrictions, and on the isotropy of the norm (the $\omega$ and $\omega_{\perp}$ directions scale synchronously), which compresses the local time interval uniformly in both directions.
\end{rem}

Theorem \ref{th1} establishes global well-posedness for the ILW equation with arbitrarily large initial data in 
$H^s_{qp}$ for $s>2$, and any depth parameter $\delta>0$. Under a small-data assumption and a large-depth assumption, the regularity requirement can be relaxed to $s>\frac{3}{2}$ in the next result.

\begin{thm}\label{th11}\textbf{(Small data local well-posedness in $H^s_{qp}$) }Let $s>\frac{3}{2}$ and the 
 basic frequency vector $\omega\in \mathbb{R}^2$ satisfying $\frac{\omega_1}{\omega_2}\in \mathbb{R}\setminus \mathbb{Q}$. 
There exist  constants $\epsilon \in (0,1)$ and $\delta_0\in (1,+\infty) $,  and a time $T=T(\epsilon,\delta_0)\in (0,1]$ such that for any depth $\delta>\delta_0$ and every initial datum $u_0\in H^s_{qp}$ satisfying $\|u_0\|_{H^{s}_{qp}}\leq \epsilon$, the ILW equation \eqref{ILW} admits a unique local  solution  \[u(x,t;u_0)\in C([0,T]; H^s_{qp}).\]
  
 Furthermore, the data-to-solution map $ H^s_{qp}\rightarrow C([0,T]; H^s_{qp})$ is locally Lipschitz continuous.
\end{thm}

\begin{rem} \label{rem-th11}The scaling covariance discussed in Remark~\ref{rem:scaling-covariance} cannot be employed to extend the local solutions in Theorem~\ref{th11} to global ones.  Indeed, Theorem \ref{th11} provides a local solution on the fixed time interval $(0,1]$ under large depth parameter and small data. To preserve the large-depth condition $\widetilde{\delta}=\delta/\lambda>\delta_0$ and the small-data condition $\|\widetilde{u}_0\|_{H^s_{qp}(\lambda\omega)}=\lambda\|u_0\|_{H^s_{qp}(\omega)}\leq \epsilon$, one is forced to take $\lambda<1$. Under the scaling transformation, the scaled solution $\widetilde{u}$ exists on $\widetilde{t}\in(0,1]$. However, upon applying the inverse scaling to return to the original variables, we have $\widetilde{t}=t/\lambda^2\in(0,1]$, which yields $t\in(0,\lambda^2]$. Since we have already required $\lambda<1$, the lifespan of the original solution is actually shortened to $(0,\lambda^2]\subsetneq(0,1]$. 
\end{rem}

\begin{rem} \textbf{(Comparison of Seven Quasi-periodic Spaces)} 
To the best of our knowledge, there are altogether seven types of quasi-periodic solution spaces appearing in the literature on dispersive equations (see \cite{JAMS2016Damanik,SIAM2012Tsugawa,SIAM2015Oh,Arxiv2024Aitzhan,Arxiv2025Papenburg,PAMS2025Papenburg}):
\[
H_{qp}^s,\quad \mathcal{DG}_\omega^\kappa,\quad \mathcal{A}_\omega,\quad G^{\sigma,-\frac12},\quad Y_\omega^{\tilde\sigma},\quad X_\omega^{s_1,s_2},\quad H_\omega^{s_1,s_2}.
\]
It is clear that \(H_{qp}^s \hookrightarrow \mathcal{A}_\omega\) for \(s>1\). However, a total comparison of the remaining six spaces has not appeared elsewhere.\footnote{We note that the embedding \(H_{qp}^s \hookrightarrow \mathcal{A}_\omega\) follows immediately from $\|f\|_{\mathcal{A}_\omega} \le (\sum_{k\in\mathbb Z^2} \langle k\rangle^{-2s})^{1/2}\|f\|_{H_{qp}^s}$ for $s>1$, since $\sum_{k\in\mathbb Z^2} \langle k\rangle^{-2s}<\infty$.} In  \ref{App.A}, we will provide a detailed comparison of all the seven spaces based on the isotropic space \(H_{qp}^s\), including explicit counterexamples that delineate the relationships between these spaces. This comparison justifies our choice of \(H_{qp}^s\) and \(H_\omega^{s_1,s_2}\) as the natural settings for the well-posedness theory developed in this paper.
\end{rem}

Observing that the initial data in both Theorems \ref{th1} and \ref{th11} are isotropic,  we will present another well-posedness of the ILW equation in the anisotropic space $H^{s_1,s_2}_{qp}$ which is not contained in $H^{s}_{qp}$ if  $s> \min\{s_1,s_2\}$.

\begin{thm}\label{th2}\textbf{(Local well-posedness in $H^{s_1,s_2}_{qp}$) }Let the depth ratio $\delta>0$,  
the basic frequency vector $\omega=(\omega_1,\omega_2)\in \mathbb{R}^2$ with $\frac{\omega_1}{\omega_2}\in \mathbb{R}\setminus \mathbb{Q}$, and $(s_1,s_2)\in \mathbb{R}^2$ satisfy the restrictions,
\begin{equation}\label{cond4}  s_2\in (\frac{1}{2},1],\quad s_1>\frac{3s_2}{2s_2-1}. \end{equation}
Suppose that the quasi-periodic initial data $u_0(x)=\sum_{k \in \mathbb{Z}^2} \hat{u}_0(\omega\cdot k) e^{i\omega \cdot k x}\in H^{s_1,s_2}_{qp}$ and $\|u_0\|_{H^{s_1,s_2}_{qp}}\neq 0$.  There exists a local time depending on $\|u_0\|_{H^{s_1,s_2}_{qp}}$ only, more precisely, 
\begin{equation}\label{intro-8}T=\frac{1}{2C\|u_0\|_{H^{s_1,s_2}_{qp}}},\end{equation}where $C$ is an absolute constant independent of  the depth ratio $\delta>0$,
such that the  ILW equation \eqref{ILW} with the  initial data $u_0(x)\in H^{s_1,s_2}_{qp}$ admits a unique solution  \begin{equation}\label{res2}u(x,t; u_0)\in C([0,T]; H^{s_1,s_2}_{qp}).\end{equation}
 
 Furthermore, the data-to-solution map is  continuous.  More precisely,  for any $\eta>0$, there exists $\tilde{\eta}$ depending on $\eta$ only, if the  initial data $g_0,f_0\in H^{s_1,s_2}_{qp}$ satisfying  $\|g_0-f_0\|_{H^{s_1,s_2}_{qp}}<\tilde{\eta}$ then 
  $\|u(x, t ; g_0)-u(x, t ; f_0)\|_{ C([0,T]; H^{s_1,s_2}_{qp})}\lesssim \eta$. 
\end{thm}

\begin{rem} \label{remark10}The scaling  $\widetilde{u}(x,t)=\lambda u(\lambda x,\lambda^2 t)$
plays a key role in the global well-posedness proof in the isotropic space
$H^s_{qp}$, since $\|\widetilde{u}\|_{H^s_{qp}(\lambda\omega)}=\lambda\|u\|_{H^s_{qp}(\omega)}$
holds for any $s\in \mathbb{R}$ and $\lambda\in \mathbb{R}^{+}$. To see this, by the scaling definition we have
\[
\widetilde{u}(x,t)
=\lambda\sum_{k\in\mathbb Z^2}\widehat u(\omega\cdot k,t)e^{i((\lambda\omega)\cdot k)x}
=\sum_{k\in\mathbb Z^2}\lambda\widehat u(\omega\cdot k,t)e^{i((\lambda\omega)\cdot k)x},
\]
so that $\widehat{\widetilde{u}}\big((\lambda\omega)\cdot k,t\big)=\lambda\widehat u(\omega\cdot k,t)$
for each fixed $t$.  Since the weight $\langle k\rangle^{2s}$ in the norm $\|\widetilde{u}\|_{H^s_{qp}(\lambda\omega)}$ depends only on the Fourier index $k$ and is unaffected by the frequency scaling $\omega\mapsto\lambda\omega$, substituting the above identity into the definition of the isotropic norm gives
\[
\|\widetilde{u}\|_{H^s_{qp}(\lambda\omega)}^2
=\sum_{k\in\mathbb Z^2}\langle k\rangle^{2s}|\widehat{\widetilde{u}}((\lambda\omega)\cdot k)|^2
=\sum_{k\in\mathbb Z^2}\langle k\rangle^{2s}\lambda^2|\widehat{u}(\omega\cdot k)|^2
=\lambda^2\|u\|_{H^s_{qp}(\omega)}^2
\]
for every $s\in\mathbb{R}$.
However,  for the anisotropic space $H^{s_1,s_2}_{qp}$,  this homogeneity
fails. Indeed,
\[\|\widetilde{u}\|_{H^{s_1,s_2}_{qp}(\lambda\omega)}^2
=\lambda^2
\sum_{k\in\mathbb Z^2}
\big(\langle \lambda\omega\cdot k\rangle^{2s_1}
+\langle \lambda\omega^\perp\cdot k\rangle^{2s_2}\big)
|\hat u(k)|^2,
\] which cannot be expressed as a pure power of $\lambda$ times
$\|u\|_{H^{s_1,s_2}_{qp}(\omega)}$. Hence, the scaling iteration does not
apply in the anisotropic setting.
\end{rem}

\begin{rem} We compare our anisotropic well-posedness result (Theorem \ref{th2}) with the
anisotropic spaces employed by Papenburg \cite{Arxiv2025Papenburg}.   Papenburg \cite[Theorems 1.7 and 1.8]{Arxiv2025Papenburg} established local well-posedness for the Benjamin-Ono
equation in the anisotropic space $H^{s_1,s_2}_{qp}$ under the restrictive
conditions $s_2 \in (\frac{1}{2},1)$ and $ s_1$  sufficiently large depending on $ s_2$, with the dependence of $s_1$ on $s_2$ left implicit. In addition, for the weighted-space result in $Y^{\tilde{\sigma}}_\omega$,  \cite{Arxiv2025Papenburg} required the
Diophantine condition $ \mu(\omega_1/\omega_2)=2$ (Roth-Liouville
irrationality measure) and the embedding $H^s_{qp}\hookrightarrow
Y^{\tilde{\sigma}}_\omega$  holds only for $\tilde{\sigma}<s-1$ with
$ s>15/8$, which does not guarantee regularity preservation for
$s\in(15/8,2]$.

Theorem \ref{th2}  improves upon these results in three aspects:
\begin{enumerate}
\item[(i)] \textbf{(Explicit range of anisotropic regularities)}
 We provide the explicit conditions $s_2\in (\frac{1}{2},1]$ and  $ s_1>\frac{3s_2}{2s_2-1}$
      with the lower bound \(s_1 > \frac{3s_2}{2s_2-1}\) dictated by the
      anisotropic Sobolev embedding \(\|\partial_x u\|_{L^\infty}\lesssim
      \|u\|_{H^{s_1,s_2}_{qp}}\);
\item[(ii)] \textbf{(No Diophantine assumptions)} The well-posedness result  in Theorem \ref{th2} holds for every basic frequency
      $\omega=(\omega_1,\omega_2)\in\mathbb R^2$ with  $\frac{\omega_1}{\omega_2} \in\mathbb R\setminus\mathbb Q$, without any Diophantine condition on the irrationality measure of  $\frac{\omega_1}{\omega_2}$;
\item[(iii)] \textbf{(Persistence of initial regularity)} The  well-posedness result  in Theorem \ref{th2} ensures
      \[u\in C([0,T]; H^{s_1,s_2}_{qp}),\] meaning that the full anisotropic Sobolev regularity of the initial
      data is preserved by the ILW flow. This is in contrast to \cite[Theorems 1.1 and 1.4]{Arxiv2025Papenburg} where the solution is
      obtained in
      \[ C([0,1]; H^{s-\epsilon,s-1-\epsilon}_{qp})\cap L^4([0,1]; V^{1,\infty}_\omega),  \quad  0<\epsilon\ll 1, \]
      which does not guarantee $u\in C([0,1]; H^{s_1,s_2}_{qp})$. 
\end{enumerate}
\end{rem}

\begin{rem}\label{remark3}
\textbf{(Applicability to other dispersive models)}
The energy method and techniques developed in Sections \ref{est-iso} and \ref{est-anis} are not specific to the ILW
equation.  It is robust enough to handle the nonlocal dispersive
     equation without requiring any gauge
      transformation. It can be applied to other dispersive equation of the form
\[\partial_t u + L u + u\partial_x u = 0, \]
where $L$ is a Fourier multiplier operator satisfying the conditions:
(i). $L$ is skew-selfadjoint;  (ii). $L$ is bounded from $H^{s_1,s_2}_{qp}$ into
      $L^2_{qp}$;  (iii) $L$ commutes with the frequency projection operators $P_n$. 
Such operators include $\partial_x^3$ (from the KdV equation),  $\mathcal{H}\partial_x^2$ (from the Benjamin-Ono equation), $-i\partial^2_x$ (from the Schr\"odinger equation), $\partial_x[(1-\partial_x^2)^{\frac{1}{2}}-1] $ (from the Smith equation), and certain perturbations thereof (see \cite{APDE2015Molinet,Poincare2018Pilod,Arxiv2025Pilod} for more dispersive models).  
\end{rem}

Now, we state two corollaries of Theorems \ref{th1} and \ref{th2}  for classical  KdV equqtion \eqref{2a1} and  BO equation \eqref{2a2}
 under quasi-periodic setting, which will be useful  to study the deep-water and shallow-water limit problems for ILW equation later. 
 
\begin{cor}\label{cor1}\textbf{(Well-posedness  for KdV under  quasi-periodic setting) }
Let  $\omega\in \mathbb{R}^2$ be the basic frequency vector satisfying $\frac{\omega_1}{\omega_2}\in \mathbb{R}\setminus \mathbb{Q}$ and let the quasi-periodic data $u_0(x)$  be $u_0(x)=\sum_{k \in \mathbb{Z}^2} \hat{u}_0(\omega\cdot k) e^{i \omega \cdot k x}=\sum_{k \in \mathbb{Z}^2} \hat{U}_0(k) e^{i \omega\cdot k x}$.
\begin{itemize}
  \item   The KdV equation \eqref{2a1} is globally  well-posedness in  $ H^{s}_{qp}$  with $s>2$.
  \item   The KdV equation \eqref{2a1} is locally well-posedness in $ H^{s_1,s_2}_{qp}$ where  $(s_1,s_2)$ satisfies \eqref{cond4}.
\end{itemize}
\end{cor}

\begin{cor}\label{cor2}\textbf{(Well-posedness  for BO under  quasi-periodic setting) }
Under the same assumptions on $\omega$ as in Corollary \ref{cor1}, the well-posedness results therein hold  for the BO equation \eqref{2a2}; namely,  
\begin{itemize}
  \item The BO equation \eqref{2a2} is globally well-posedness in $ H^s_{qp}$ with $s>2$. 
  \item  The BO equation \eqref{2a2} is locally well-posedness in  $ H^{s_1,s_2}_{qp}$ where  $(s_1,s_2)$ satisfies  \eqref{cond4}.
\end{itemize}
\end{cor}

Our next result  establishes the deep-water and shallow-water limits of the ILW equation within the quasi-periodic framework.

\begin{thm}\label{th3}\textbf{(Deep-water limit and Shallow-water limit) }
Let the depth ratio $\delta=\frac{h_1}{h_2}\in (0,+\infty)$, $\omega\in \mathbb{R}^2$ be the basic frequency vector  satisfying $\frac{\omega_1}{\omega_2}\in \mathbb{R}\setminus \mathbb{Q}$, and the quasi-periodic data $u_0(x)=\sum_{k \in \mathbb{Z}^2} \hat{u}_0(\omega\cdot k) e^{i \omega \cdot k x}$ with $u_0\neq 0$.
\begin{enumerate}
  \item For any given $T\in \mathbb{R}^{+}$, let $u\in C([0,T]; H^s_{qp})$ be the unique global solution to the BO equation \eqref{2a2}  with the initial data $u_0\in H^{s}_{qp}$ where  $s>2$.  Let  $u_{\delta}\in C([0,T]; H^s_{qp})$ be the  unique global solution to the ILW equation  \eqref{ILW} with the quasi-periodic initial data $u_\delta(x,0)=u_{0, \delta}\in H^s_{qp}$ and with $\lim_{\delta\rightarrow +\infty}\|u_{0, \delta}-u_0\|_{H^s_{qp}}=0$.  
      Then,  as $\delta \rightarrow \infty$, $u_{\delta}$ converges to $u$ in $C([0,T] ; H^s_{qp})$.  More precisely,  
      \begin{equation}\label{2a3}\textbf{(Deep-water limit in $H^s_{qp}$)} \quad \lim_{\delta\rightarrow +\infty} \|u-u_{\delta}\|_{C_TH^s_{qp}}(t)=0. \end{equation}
       
       \item For any given $T\in (0,\frac{1}{2C\|u_0\|_{H^{s_1,s_2}_{qp}}}]$, let $u$ be the local solution to the BO equation \eqref{2a2}  with the initial data $u_0\in H^{s_1,s_2}_{qp}$ where $(s_1,s_2)$ satisfy the same condition  in Corollary \ref{cor2}.  Let  $u_{\delta}$ be the solution to the ILW equation  \eqref{ILW} with the quasi-periodic initial data $u_\delta(x,0)=u_{0, \delta}\in H^{s_1,s_2}_{qp}$ and with $\lim_{\delta\rightarrow +\infty}\|u_{0, \delta}-u_0\|_{H^{s_1,s_2}_{qp}}=0$.   
      Then, as $\delta \rightarrow \infty$, $u_{\delta}$ converges to $u$ in $C([0,T] ; H^{s_1,s_2}_{qp})$.  More precisely,  
      \begin{equation}\label{2a4}\textbf{(Deep-water limit in $H^{s_1,s_2}_{qp}$)} \quad\lim_{\delta\rightarrow +\infty}\|u-u_{\delta}\|_{C_TH^{s_1,s_2}_{qp}}=0. \end{equation}

  \item Let $u$ be the global solution to the KdV equation \eqref{2a1}  with the initial data $u_0\in H^{s}_{qp}$ where  $s>2$.  Let  $u_{\delta}$ be the global solution to the ILW equation  \eqref{ILW} with the quasi-periodic initial data $u_{\delta}(x,0)=\frac{\delta}{3}P_{a}u_0(x)$  with $a\in \mathbb{R}^{+}$.  
 After the scaling transform \begin{equation}\label{2scaling2} \widetilde{u}_{\delta}(x,t)=\frac{3}{\delta}u_{\delta}(x,\frac{3t}{\delta}),\quad \quad \frac{3t}{\delta}\in \mathbb{R}^{+}, \end{equation}
     for any given $T\in \mathbb{R}^{+}$,  we can find a solution sequence $\{\widetilde{u}_{\delta}\}$  by setting 
   \[0<\delta=\frac{1}{2^{10(n+1)}}<\gamma=\frac{1}{2^{10n}}<1,\quad n\in \mathbb{Z}^{+},\]
    \[1\ll a\leq \frac{1}{|\delta-\gamma|^{\frac{1}{10}}},\]
   such that  $\widetilde{u}_\delta$ converges to $u$ in $C([0,T] ; H^s_{qp})$  as $\delta \rightarrow 0$,  more precisely,  
      \begin{equation}\label{2a5}\textbf{(Shallow-water limit in $H^s_{qp}$)} \quad\lim_{\delta\rightarrow 0}\|u-\widetilde{u}_{\delta}\|_{C_TH^s_{qp}}=0. \end{equation}
\end{enumerate}
\end{thm}
\begin{rem}\label{rem3.1}Theorem \ref{th3} provides the first rigorous treatment of the shallow-water and deep-water limits of the ILW equation in both the isotropic quasi-periodic space \(H^s_{qp}\) and the anisotropic quasi-periodic space \(H^{s_1,s_2}_{qp}\) . We note that the limits of the ILW equation in the decaying \(L^2(\mathbb{R})\) and periodic \(L^2(\mathbb{T})\) settings have been recently justified in \cite{Arxiv2026Schippa,Arxiv2023Pilod,Arxiv2025Laurens}; however, these works do not cover the quasi-periodic setting addressed here.
\end{rem}


\begin{rem}\label{rem3.3}The shallow-water limit  in Theorem \ref{th3} is proved  in the isotropic setting $H_{qp}^s$ with $s>2$, and does not extend to the anisotropic setting $H_{qp}^{s_1,s_2}$. Indeed, the scaling transformation $\widetilde{u}_\delta(x,t)=\frac{3}{\delta}u_\delta(x,\frac{3t}{\delta})$ requires the original  $u_\delta$ to exist globally in time  as $\delta\to 0$. Such global existence is guaranteed in the isotropic setting (Theorem \ref{th1}) but remains unknown in the anisotropic setting. Therefore, the shallow-water limit in $H_{qp}^{s_1,s_2}$ is left open.
\end{rem}
\subsection{Strategy of the proof} \label{proofs}

In this section, we present the  main strategies employed in proving our main results (Theorems \ref{th1}, \ref{th11}, \ref{th2},  and \ref{th3}). The common thread is to lift the genuinely one-dimensional quasi-periodic problem to a (degenerate) two-dimensional periodic problem on the torus $\mathbb T^2$, where Fourier-analytic tools are available. We then develop a compactness--energy method in this lifted framework to construct strong solutions, and finally project them back to the quasi-periodic setting. For the limiting theorems, we compare the ILW dynamics directly with the target equations within the same quasi-periodic function spaces.

We now detail the proof of each theorem separately.

\subsubsection{Global well-posedness in the isotropic space  (Theorem~\ref{th1})}

The proof of Theorem\ref{th1} consists of four main steps, designed to overcome two fundamental difficulties: the failure of the Gagliardo--Nirenberg inequality in the quasi-periodic setting and the lack of dispersion in the perpendicular direction $\omega^{\perp}$ after lifting.

\begin{enumerate}
\item \textbf{Step 1. Lifting to a two-dimensional periodic problem.}
We first establish, in Proposition~\ref{prop0}, a connection between the original 1D quasi-periodic ILW equation and a 2D ILW equation on $\mathbb T^2$ of the form
\[
\partial_t U + \widetilde{\mathcal T}_\delta \partial_\omega^2 U + \frac{1}{\delta}\partial_\omega U + U\partial_\omega U = 0,
\]
where $\partial_\omega := \omega\cdot \nabla_\theta$. Specifically, we show that any solution to the lifted 2D ILW equation admitting a trace on the line $\theta=\omega x$, yields a solution to the 1D quasi-periodic ILW equation.  Moreover, the lifting maps the quasi-periodic Sobolev space $H^s_{qp}$ isometrically onto its image in the periodic Sobolev space $H^s(\mathbb T^2)$ with $s>2$, which allows us to study the quasi-periodic problem using standard Fourier techniques on the torus.

 \item \textbf{Step 2. Frequency truncation and uniform a priori estimates.}
To handle the nonlinearity in the degenerate periodic equation, we introduce a frequency truncation operator $P_n$ acting on $\mathbb T^2$. For each fixed $n$, the truncated equation becomes a finite-dimensional ODE, whose solution $P_n U$ exists on a time interval $[0,T]$ that is uniform in $n$. The key estimate, proved in Proposition~\ref{l2esti}, reads
\[\|P_n U\|_{L^\infty_T H^s(\mathbb T^2)} \lesssim \|U_0\|_{H^s(\mathbb T^2)},\]
and relies crucially on the skew-adjointness of the ILW dispersive operator $\widetilde{\mathcal T}_\delta\partial_\omega^2$ and a refined quasi-periodic commutator estimate (Lemma~\ref{commutator-1}).
\item \textbf{Step 3. Construction of Cauchy sequences and extraction of the limit.} This is the most delicate part of the proof. We choose the initial-data truncation parameter $a = a(n)$ to grow sufficiently slowly with $n$ (specifically, $a = n^{c^{-1}(s)}$, see \eqref{cond-a}),  so that the error from frequency truncation and the error from approximating the initial data can be balanced. In Propositions~\ref{Pro-Cauchy1}, \ref{Pro-Cauchy2}, and \ref{Pro-Cauchy3}, we prove that the resulting sequence $\{P_{a(n)} U_{a(n),n}\}_{n}$ is Cauchy in $L^\infty_T H^s(\mathbb T^2)$, and that the same holds for its derivatives, dispersive terms, and nonlinearities. A compactness argument then yields a limiting function $A \in L^\infty_T H^s(\mathbb T^2)$ that satisfies the 2D ILW equation in the distributional sense. 
\item \textbf{Step 4. Regularity in time and global extension.} We upgrade the distributional solution to a strong one by proving that $A \in C([0,T]; H^s(\mathbb T^2))$. This is achieved not by invoking abstract Lions--Magenes theorems, but by a direct argument establishing weak continuity, right-continuity, and left-continuity in time (see the proof of \textbf{Claims A} and \textbf{B}). Finally, to extend the local solution globally in time, we exploit the scaling covariance of the ILW equation: if $u$ solves ILW with depth parameter $\delta$ and frequency $\omega$, then $\tilde u(x,t) = \lambda u(\lambda x,\lambda^2 t)$ solves the same equation with a new parameter pair  $(\widetilde{\delta},\widetilde{\omega})=(\delta/\lambda, \lambda \omega)$.  For convenience, we provide a schematic diagram (see Figure \ref{Fig2} below) illustrating the scaling covariance, where $ ILW_{(\delta,\omega,u)}: \partial_t u+\mathcal{T}_\delta \partial_x^2 u+\frac{1}{\delta} \partial_x u+u \partial_x u=0$  and $ ILW_{(\widetilde{\delta},\widetilde{\omega},\widetilde{u})}: \partial_t \widetilde{u}+\mathcal{T}_{\widetilde{\delta}} \partial_x^2 \widetilde{u}+\frac{1}{\widetilde{\delta}} \partial_x \widetilde{u}+\widetilde{u} \partial_x \widetilde{u}=0$. Finally, by choosing $\lambda$ sufficiently large, we can dilate the local time interval to cover any prescribed $T>0$. This yields the global well-posedness claimed in Theorem~\ref{th1}.
    
    \begin{figure}[h]
    	\begin{center}
    		\begin{tikzpicture}
    			\draw[rounded corners,  thick]  (-5,0.5) rectangle (-3,-0.5);
            \node at (-4,0) {\footnotesize \textcolor{red}{ ILW$_{(\delta,\omega,u)}$}};
            \draw[->] (-2.90,0.23) -- (2.90,0.23);
             \draw[->] (2.90,-0.23) -- (-2.90,-0.23);
            \draw (-0.1,0.25) node[above]{\footnotesize scaling $\widetilde{u}(x,t)=\lambda u(\lambda x, \lambda^2 t)$};
            \draw (-0.1,-1.00) node[above]{\footnotesize  $u(x,t)=\sum_{k \in \mathbb{Z}^2} \widehat{u}(\omega\cdot k,t) e^{i(\omega\cdot k) x}$};
    \draw[rounded corners,  thick]  (3,0.5)rectangle (5,-0.5);
   \node at (4,0) {\footnotesize \textcolor{red}{ILW$_{(\widetilde{\delta},\widetilde{\omega},\widetilde{u})}$}};
    		\end{tikzpicture}
    	\end{center}
        \caption{Scaling covariance of ILW }\label{Fig2}
    \end{figure}
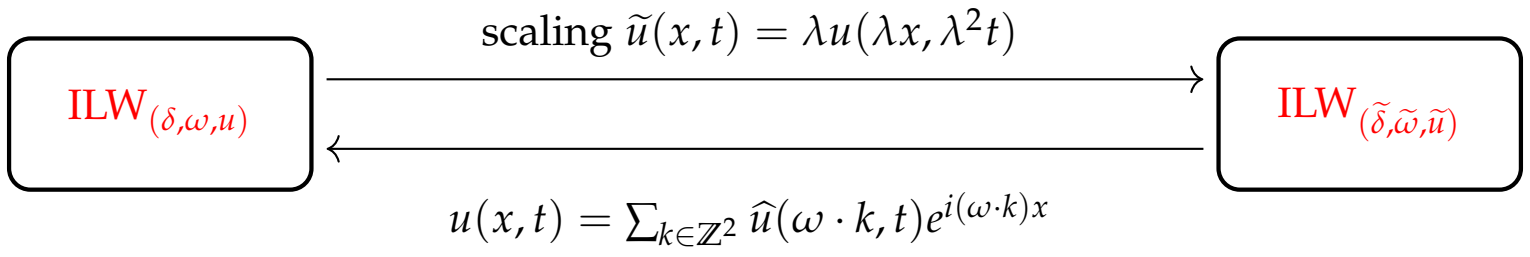
\end{enumerate}

\subsubsection{Local well-posedness  under small data  (Theorem~\ref{th11})}

The proof of Theorem \ref{th11} is based on a perturbative argument: we treat the ILW equation as a small deformation of the BO equation in the deep-water regime. We work within the short-time Fourier restriction framework based on $U^p$-$V^p$ spaces, introduced by Koch-Tataru \cite{CPAM2005Koch-Tataru,IMRN2007Koch-Tataru}, further developed by Hadac-Herr-Koch \cite{Poincare2009Koch}  for critical dispersive equations and recently adapted to the quasi-periodic setting by Schippa \cite{Arxiv2026Schippa}. This framework is particularly well suited for handling frequency-dependent time localizations and sharp cutoffs, which are essential to control the derivative loss in $u\partial_x u$ without gauge transformations.

\begin{enumerate}
  \item \textbf{Step 1. Reformulation as a perturbation of BO.} We write the ILW equation as
$\partial_t u - \mathcal H\partial_x^2 u = -u\partial_x u + \mathcal Q_\delta u$ where
$ \mathcal Q_\delta := (\mathcal H-\mathcal T_\delta)\partial_x^2 - \frac{1}{\delta}\partial_x$. A direct computation gives the uniform bound
\[\big|\,|\xi| - \xi\coth(\delta\xi)\,\big| \le \frac{1}{\delta},\]
which implies
\[\|\mathcal Q_\delta u\|_{\mathcal N^s(T)} \lesssim \frac{1}{\delta} \|u\|_{F^s(T)}.\]
Thus, for $\delta$ sufficiently large, the correction $\mathcal Q_\delta$ is small in the short-time norm.
  \item \textbf{Step 2. Short-time estimates for the BO equation.} For the BO equation in the quasi-periodic setting, the following estimates are known  \cite{Arxiv2026Schippa} for $s>\frac{3}{2}$:
\[ \|\partial_x(u^2)\|_{\mathcal N^s(T)} \lesssim \|u\|_{F^s(T)}^2,\]
\[\|u\|_{E^s(T)}^2 \lesssim \|u_0\|_{H_{qp}^s}^2 +  \|u\|_{F^s(T)}^3.\]
These estimates are uniform in $\delta$.
  \item \textbf{Step 3. Small-data bootstrap and continuity.} Assume $\|u_0\|_{H_{qp}^s} \le \epsilon$, with $\epsilon$ sufficiently small, and choose $\delta>0$ large enough so that the perturbative term can be absorbed. Combining the above estimates yields the closed bound
\[\|u\|_{F^s(T)} + \|u\|_{E^s(T)} \lesssim \epsilon,\qquad T\in [0,1].\] The $L^2$-Lipschitz continuity obtained from the difference estimates, together with the frequency-envelope argument of Tao \cite{JHDE2004Tao}, yields the continuity in the strong $H_{qp}^s$-topology. This completes the proof of the local well-posedness for small data and large depth.
\end{enumerate}

\subsubsection{Local well-posedness in the anisotropic space  (Theorem~\ref{th2})}

The proof of Theorem~\ref{th2} follows the same general strategy as the isotropic case, but faces an additional severe difficulty: in the lifted 2D ILW equation, the direction $\omega^\perp$ enjoys no dispersion whatsoever, making the control of the $H^{s_1,s_2}$-regularity in that direction highly nontrivial. The following modifications are therefore essential.

\begin{enumerate}
\item \textbf{Compactness-dependent local time.}
Unlike the isotropic setting, we do not seek a uniform time for a single initial datum, but rather for a compact subset $\mathcal K \subset H^{s_1,s_2}(\mathbb T^2)$. This is feasible because the crucial estimate $\|\partial_\omega U\|_{L^\infty} \lesssim \|U\|_{H^{s_1,s_2}}$ (see Lemma~\ref{lem5}) holds uniformly on $\mathcal K$ under the assumptions $s_2>1/2$ and $s_1 > 3s_2/(2s_2-1)$.

\item \textbf{Refined frequency truncation.} In order to construct Cauchy sequences, we introduce an additional parameter $\zeta(n)$, which controls the growth of the initial-data truncation in the $\omega^\perp$ direction. The growth rate is chosen carefully (see \eqref{anis-d6}) to balance the errors arising from the $n$-truncation and the anisotropic regularity loss. This delicate balance is the core technical innovation of the anisotropic theory.

\item \textbf{Anisotropic commutator and product estimates.} The Cauchy property of the truncated solutions in $H^{s_1,s_2}(\mathbb T^2)$ is established using the anisotropic commutator estimates (Lemma~\ref{commutator-2}) and the anisotropic product estimates (Lemma~\ref{lem5}) . The proof is significantly more involved than in the isotropic case, as it requires controlling the loss of regularity in the $\omega^\perp$ direction through a sequence of interpolation and dyadic decomposition arguments (see Section~\ref{anis-Cauchy}).
\end{enumerate}
After these preparatory estimates, the same compactness and limiting procedure as in the isotropic case yields a unique solution $A \in C([0,T]; H^{s_1,s_2}(\mathbb T^2))$. Owing to the lack of scaling covariance in the anisotropic quasi-periodic norm, the solution is local in time in Theorem \ref{th2}.

\subsubsection{Deep-water and shallow-water limits (Theorem~\ref{th3})}

The proof of Theorem~\ref{th3} is based on a unified perturbation principle: we view the ILW equation as a perturbation of the BO equation as $\delta\to\infty$, and of the KdV equation as $\delta\to0$ after a suitable scaling. The convergence is established directly in the quasi-periodic spaces $H^s_{qp}$ and $H^{s_1,s_2}_{qp}$.
\begin{enumerate}
\item \textbf{Deep-water limit $\delta \to \infty$.}
We rewrite the ILW as
\[\partial_t u_\delta - \mathcal H \partial_x^2 u_\delta = -\partial_x(u_\delta^2) + (\mathcal H - \mathcal T_\delta)\partial_x^2 u_\delta - \frac{1}{\delta}\partial_x u_\delta.\]
The key estimate, proved in Lemma~\ref{lem6}, will make
\[\|(\mathcal H - \mathcal T_\delta)\partial_x^2 f\|_{H^s_{qp}} \lesssim \frac{1}{\delta}\|f\|_{H^{s+1}_{qp}}, \qquad \delta>1.\]
Using this bound, we show that for two parameters $\delta,\gamma>1$, the difference $u_\delta-u_\gamma$ satisfies a differential inequality
$ \frac{d}{dt}\|u_\delta-u_\gamma\|_{H^s_{qp}} \lesssim \|u_\delta-u_\gamma\|_{H^s_{qp}} + \big(\tfrac1\delta+\tfrac1\gamma\big)$,  together with the uniform a priori bounds established in Theorem~\ref{th1},  which implies that $\{u_\delta\}_{\delta>1}$ is Cauchy in $C([0,T];H^s_{qp})$. Its limit satisfies the BO equation \eqref{2a2}. The anisotropic version follows by the same argument using the anisotropic energy estimates used in the proof of Theorem~\ref{th2}.
 
 \item \textbf{Shallow-water limit $\delta \to 0$.}
This limit is singular due to the presence of the term $\frac{1}{\delta}\partial_x u$. To compensate for this, we introduce the scaling transformation
\[\widetilde u_\delta(x,t) := \frac{3}{\delta} u_\delta(x,\frac{3t}{\delta}),\]
which converts the ILW into the equation
\[\partial_t \widetilde u_\delta + G_\delta(\widetilde u_\delta) + \widetilde u_\delta \partial_x \widetilde u_\delta = 0,\quad\quad (\text{see }\eqref{3a1})\]
where $G_\delta$ is an operator whose Fourier symbol converges uniformly to $-\partial_x^3$ as $\delta\to0$. Using the Mittag--Leffler expansion of $\coth(x)$, we prove the quantitative estimate
\[\|G_\delta(f) - G_\gamma(f)\|_{H^s_{qp}} \lesssim |\delta-\gamma|\, \|f\|_{H^{s+5}_{qp}}, \qquad 0<\delta,\gamma<1,
\]
which is the cornerstone of the argument. Although this estimate loses five derivatives, we compensate by picking  a sequence $\delta_n = 2^{-10n}$ and initial data truncated at frequency $a_n$ with $1\ll a_n \leq |\delta_n-\delta_{n+1}|^{-1/10}$. This allows us to absorb the derivative loss into the finite regularity of the initial data and prove that $\{\widetilde u_{\delta_n}\}_{n}$ is Cauchy in $C([0,T];H^s_{qp})$. Its limit solves the KdV equation \eqref{2a1}, establishing the shallow-water convergence \eqref{2a5}.
\begin{figure*}[h]
    \begin{center}
        \begin{tikzpicture}
            \draw[rounded corners, thick] (-2,0.8) rectangle (2,-0.8);
            \node at (0,0.3) {\footnotesize \textcolor{red}{ ILW$_{(\delta, \omega,u_{\delta})}$}};
            \node at (0,-0.2) {\footnotesize GWP in $H^{s}_{qp}$, Th. \ref{th1}};
            \node at (0,-0.6) {\footnotesize LWP in $H^{s_1,s_2}_{qp}$, Th. \ref{th2}};
            
            \draw[->] (2,0) -- (5,0);
            \draw (3.5,0.15) node[above]{\footnotesize $\delta\rightarrow +\infty$};
            
            \draw[rounded corners, thick] (5,0.8) rectangle (9,-0.8);
            \node at (7,0.3) {\footnotesize \textcolor{red}{ BO$_{(\omega, u)}$}};
            \node at (7,-0.2) {\footnotesize GWP in $H^{s}_{qp}$,  Cor.  \ref{cor2}};
            \node at (7,-0.6) {\footnotesize  LWP in $H^{s_1,s_2}_{qp}$,  Cor.  \ref{cor2}};
        \end{tikzpicture}
    \end{center}
    \caption{Deep-water limit ($\delta \to \infty$)}\label{Fig3}
\end{figure*}
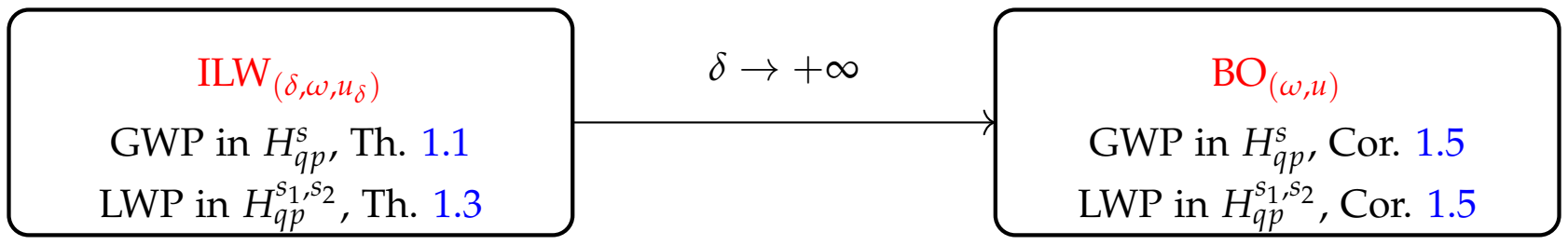

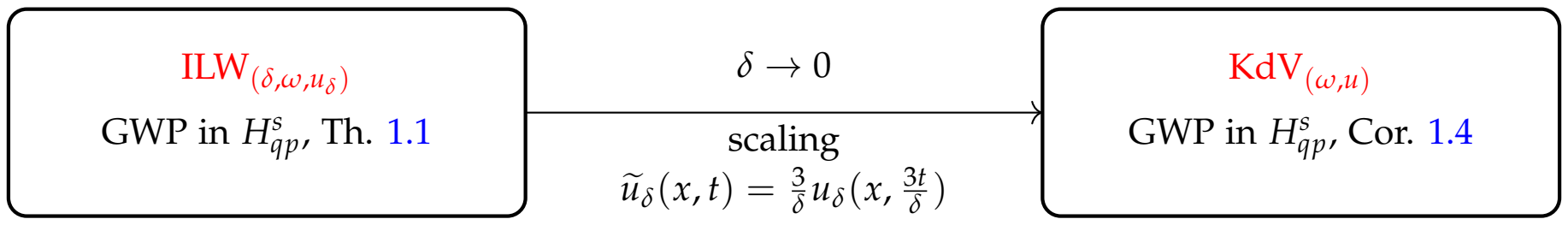
\begin{figure*}[h]
    \begin{center}
        \begin{tikzpicture}
            \draw[rounded corners, thick] (-2,0.8) rectangle (2,-0.8);
            \node at (0,0.3) {\footnotesize \textcolor{red}{ ILW$_{(\delta, \omega,u_{\delta})}$} };
            \node at (0,-0.2) {\footnotesize GWP in $H^{s}_{qp}$, Th.  \ref{th1}};
                        
            \draw[->] (2,0) -- (6,0);
            \draw (4,0.15) node[above]{\footnotesize $\delta\rightarrow 0$};
            \draw (4,-0.5) node[above]{\footnotesize  scaling };
            \draw (4,-0.9) node[above]{\footnotesize  $\widetilde{u}_\delta(x,t) = \frac{3}{\delta} u_\delta(x, \frac{3t}{\delta})$};
            \draw[rounded corners, thick] (6,0.8) rectangle (10,-0.8);
            \node at (8,0.3) {\footnotesize \textcolor{red}{KdV$_{(\omega, u)}$}};
            \node at (8,-0.2) {\footnotesize GWP in $H^{s}_{qp}$, Cor. \ref{cor1} };
    \end{tikzpicture}
    \end{center}
    \caption{Shallow-water limit ($\delta \to 0$)}\label{Fig4}
\end{figure*}
\end{enumerate}

The rest of this paper is structured as follows. In Section 2, we collect preliminaries on quasi-periodic spaces, the Bohr transform, and the projection from 2D periodic ILW equation to the  1D  quasi-periodic ILW equation. Section 3 is devoted to establishing uniform bounds and constructing Cauchy sequences for the frequency-truncated ILW in the isotropic space $H^s(\mathbb{T}^2)$. In Section 4, we develop analogous estimates in the anisotropic space $H^{s_1,s_2}(\mathbb{T}^2)$, where the loss of dispersion in the perpendicular direction introduces substantial additional difficulties.  Based on these preparations,  we  prove the global well-posedness in the isotropic space (Theorem \ref{th1}) in Section 5,  and in  Section \ref{sect:proth11} we   prove the small-data local well-posedness in the isotropic space (Theorem \ref{th11}) using the $U^p-V^p$ framework. In Section \ref{sect:proth2}, we prove the local well-posedness in the anisotropic space (Theorem \ref{th3}), and in  Section \ref{sect:proth3} we establish the deep-water and shallow-water limits (Theorem \ref{th3}). Finally, Appendix A provides a detailed comparison of seven quasi-periodic spaces, and Appendix B contains the proof of a technical lemma.

\section{Preparations}\label{sec2}
\setcounter{equation}{0}

This section collects the  functional-analytic tools required for the proofs of Theorems \ref{th1}, \ref{th11}, \ref{th2}, and \ref{th3}. We begin by recalling the precise definition of spatially quasi-periodic functions and the associated Bohr transform, which provides a rigorous Fourier-analytic framework for functions that are neither square-integrable on $\mathbb{R}$  nor periodic on a torus. Since our main strategy is to lift the one-dimensional quasi-periodic problem to a two-dimensional periodic problem, we then introduce the lifted ILW equation  on $\mathbb{T}^2$.  A central ingredient of our approach is the projection property established in Proposition~\ref{prop0}: any solution of the lifted 2D ILW equation admitting a trace on the line $\theta=\omega x$ can be pulled back to a solution of the original 1D ILW equation in the quasi-periodic setting. This one-directional implication is sufficient for our purposes, as we construct solutions directly in the lifted 2D framework and then project them down to 1D. We emphasize that we do not prove the converse statement---namely, that every 1D quasi-periodic solution lifts to a 2D solution---as this would require additional  conditions on the frequency vector $\omega$ (see Remark~\ref{remark7}). This lifting procedure is the central technical device of the paper, as it allows us to apply standard Fourier multiplier techniques and commutator estimates on the torus. We also collect several auxiliary results: frequency projection operators and their convergence properties; commutator estimates in the quasi-periodic setting; and basic properties of the anisotropic Sobolev spaces that will be used in the proof of Theorem \ref{th2}. Throughout this section, we fix the frequency vector $\omega = (\omega_1,\omega_2) \in \mathbb{R}^2$ with $\frac{\omega_1}{\omega_2}\in \mathbb{R}\setminus \mathbb{Q}$, and all implicit constants are independent of the frequency truncation parameters unless otherwise stated.

\subsection{Quasi-periodic functions and the Bohr transform}

 The solution of the ILW equation \eqref{ILW} is  in the form
 \begin{equation}\label{0a0}u(x,t)=\sum_{k \in \mathbb{Z}^2} \hat{u}(\omega \cdot k ,t) e^{i \omega \cdot k x},\quad \omega = (\omega_1,\omega_2) \in \mathbb{R}^2,\quad \frac{\omega_1}{\omega_2}\in \mathbb{R}\setminus \mathbb{Q},\end{equation}
so that the spatial quasi-periodicity is preserved by the flow.  Here, $u=u(x,t)$ is a real-valued and   the  coefficient $\hat{u}(\omega\cdot k,t)$ is extracted via the Bohr transformation \cite{M2018Bohr}
\begin{equation}\label{Br-transf}\hat{u}( \omega\cdot k,t)=\lim_{R\rightarrow +\infty}\frac{1}{2R}\int^{R}_{-R}u(x,t)e^{-i \omega \cdot kx}dx.\end{equation}
The dispersive operator $\mathcal{T}_{\delta} $  in \eqref{ILW} under the quasi-periodic setting is a 
Fourier multiplier, more precisely, 
\[\mathcal{F}\mathcal{T}_{\delta}[u](\omega\cdot k)=i\coth(\delta\omega\cdot k)\hat{u}(\omega \cdot k),\quad k\in \mathbb{Z}^2\setminus\{(0,0)\},\]
and \begin{equation}\label{0a11}\mathcal{F}\mathcal{T}_{\delta}[u]( \omega\cdot k)=0,\quad k=(0,0).\end{equation}
Then 
 \begin{equation}\label{0a1}\mathcal{T}_\delta \partial^2_xu(x,t):=-i\sum_{k\in \mathbb{Z}^2\setminus\{(0,0)\}}(\omega\cdot k)^2\coth(\delta \omega\cdot k)\hat{u}(\omega\cdot k,t)e^{ix(\omega\cdot k)}.\end{equation}
 In general, the zero mode of $v$
is a constant,  i.e., $\mathcal{F}v(\omega\cdot k,t)\big|_{k=(0,0)}=c_0$, where $c_0$ is independent of $t$. Since a constant shift does not affect
the quasi-periodic structure, we may assume, without loss of generality,
that the zero mode of $u(x,t)$ vanishes,
\begin{equation}\label{zero-mean}
\mathcal{F}u(\omega\cdot k,t)\big|_{k=(0,0)}=0.
\end{equation}
This zero-mean quasi-periodic solution of the ILW equation can be
transformed back to the non-zero-mean quasi-periodic solution under the standard Galilean transformation
$v(x,t)=u(x+c_0t,t)-c_0$.
 
Before proceeding, we provide rigorous definitions and fix some notation that will be used throughout the paper.

\begin{defn}\label{def:qp}\textbf{(A  quasi-periodic function)}
A function \(u : \mathbb{R} \to \mathbb{C}\) is said to be spatially quasi-periodic with the frequency vector \(\omega = (\omega_1, \omega_2) \in \mathbb{R}^2\) if it can be expressed as
\[u(x) = U(\omega x + \mathbb{Z}^2)\]
for some \(U \in L^2(\mathbb{T}^2)\), where the frequency ratio \(\frac{\omega_1}{\omega_2}\) is irrational.
\end{defn}

More explicitly, a spatially quasi-periodic function $u : \mathbb{R} \to \mathbb{C}$ with a given two-dimensional frequency vector $\omega = (\omega_1, \omega_2) \in \mathbb{R}^2$ satisfies:
\begin{enumerate}
\item the frequency vector $\omega$ has incommensurable entries, i.e., $\frac{\omega_1}{\omega_2}$ is irrational;
\item for fixed $x \in \mathbb{R}$, the function $u(x)$ can be expressed as
$u(x) = U(x\omega + \mathbb{Z}^2)$ where $U(\cdot) : \mathbb{R}^2 / \mathbb{Z}^2 \to \mathbb{C}$ is a periodic function on the torus.
\end{enumerate}
In other words, \(u\) is the restriction of a two-dimensional periodic function $U(\theta)$ to the line \(\theta = \omega x\). This representation is the starting point of our lifting strategy. Since $U$ is a periodic function on the torus $\mathbb{R}^2 / \mathbb{Z}^2$, the above defined quasi-periodic function $u$ admits a  representation
\begin{equation} \label{quasi-def}
u(x) = U(\omega x) = \sum_{k \in \mathbb{Z}^2} \widehat{U}(k) e^{i \omega\cdot k x}, \qquad x \in \mathbb{R}.
\end{equation}
From the expression \eqref{quasi-def}, it can be easily checked that the quasi-periodic function $u(x)$ is neither spatially decaying nor spatially periodic unless $\frac{\omega_1}{\omega_2}$ is rational. 
Consequently, if $u$ is a quasi-periodic function then \[u \notin L^2(\mathbb{R})\cup L^2(\mathbb{T}),\]  and then it does not possess a Fourier transform in the usual sense. 

Indeed, the Fourier transform of a quasi-periodic function is a discrete measure supported on a dense set,
\[\mathcal{F}[u](\xi) = \sum_{k \in \mathbb{Z}^N} \widehat{U}(k) \delta(\xi - \omega \cdot k), \qquad \xi \in \mathbb{R},\]
where $\delta(\cdot)$ is the Dirac distribution on $\mathbb{R}$. 
Using the condition that $\frac{\omega_1}{\omega_2}$ is irrational, one has $\widehat{u}(\omega \cdot k) = \widehat{U}(k)$; then \eqref{quasi-def} can be rewritten as
\begin{equation} \label{quasi-def2}
u(x) = U(\omega x) = \sum_{k \in \mathbb{Z}^2} \widehat{U}(k) e^{i\omega\cdot k x} = \sum_{k \in \mathbb{Z}^2} \widehat{u}(\omega\cdot k) e^{i x (\omega\cdot k)},
\end{equation}
where the coefficient $\widehat{u}(\omega\cdot k)$ is extracted via the Bohr transformation \eqref{Br-transf}.

\begin{defn}\label{def:qps}\textbf{(Quasiperiodic function spaces)}
The isotropic quasi-periodic space $H_{qp}^s$ and anisotropic quasi-periodic space $H_{qp}^{s_1,s_2}$ are defined as\footnote{Schippa \cite[Page 5, Remark 2.1]{Arxiv2026Schippa} introduced another anisotropic quasi-periodic space $H^{s_1,s_2}_{\Lambda}$ where $\Lambda=\omega_1\mathbb{Z}+\omega_2\mathbb{Z}$ but with the weight $\langle k\rangle^{s_1} \langle \omega \cdot k\rangle^{s_2}$ which is different from ours.}
\[H_{qp}^s:=\{u:  u\text{ is quasi-periodic with the frequency } \omega \text{ and } \|u\|_{H_{qp}^s}<+\infty\},\]
\[H_{qp}^{s_1,s_2}:=\{u:  u\text{ is quasi-periodic with the frequency } \omega \text{ and } \|u\|_{H_{qp}^{s_1,s_2}}<+\infty\},\]
 with the norm
\[\|u\|_{H_{qp}^s} := \left(\sum_{k\in\mathbb{Z}^2} \langle k\rangle^{2s} |\widehat{u}(\omega\cdot k)|^2\right)^{1/2},\quad\quad \langle k \rangle := (1 + |k|^2)^{1/2},\]
\[
\|u\|_{H_{qp}^{s_1,s_2}} := \left(\sum_{k\in\mathbb{Z}^2} \bigl(\langle \omega\cdot k\rangle^{2s_1} + \langle \omega^\perp\cdot k\rangle^{2s_2}\bigr)|\widehat{u}(\omega\cdot k)|^2\right)^{1/2},
\]respectively.  
\end{defn}
We also write $L_{qp}^2 =L^2= H_{qp}^0$ if no ambiguity caused.

\begin{defn}\label{def:periodic}\textbf{(Two weighted periodic function spaces)} The isotropic periodic space $H^s(\mathbb{T}^2)$ and 
the anisotropic periodic space $H^{s_1,s_2}(\mathbb{T}^2)$ with respect to the directions $\omega\in \mathbb{R}^2$ and $\omega^{\perp}\in \mathbb{R}^{2}$ in this paper are defined as
\[H^s(\mathbb{T}^2):=\{U:  U\text{ is periodic} \text{ and } \|u\|_{H^s(\mathbb{T}^2)}<+\infty\},\]
\[H^{s_1,s_2}(\mathbb{T}^2):=\{U:  U\text{ is periodic}  \text{ and } \|u\|_{H^{s_1,s_2}(\mathbb{T}^2)}<+\infty\},\]
 with the norm
\[\|U\|_{H^s(\mathbb{T}^2)} := \left(\sum_{k\in\mathbb{Z}^2} \langle k\rangle^{2s} |\widehat{U}(k)|^2\right)^{1/2},\]
\[\|U\|_{H^{s_1,s_2}(\mathbb{T}^2)} := (\sum_{k\in\mathbb{Z}^2} \bigl(\langle \omega\cdot k\rangle^{2s_1} + \langle \omega^\perp\cdot k\rangle^{2s_2}\bigr)|\widehat{U}(k)|^2)^{1/2},
\]respectively.
\end{defn}
From the Definitions \ref{def:qps} and \ref{def:periodic}, we know that 
\begin{equation}\label{ident1}
\|U\|_{H^{s}(\mathbb{T}^2)}=\|u\|_{H^{s}_{qp}}\quad\text{and}\quad \|U\|_{H^{s_1,s_2}(\mathbb{T}^2)}=\|u\|_{H^{s_1,s_2}_{qp}}\quad \text{if }\quad \widehat{U}(k)=\widehat{u}(\omega\cdot k).\end{equation}
\begin{rem}We distinguish carefully between the \emph{one-dimensional quasi-periodic} Sobolev spaces (denoted with the subscript ``$qp$'') and the \emph{two-dimensional periodic} Sobolev spaces on $\mathbb{T}^2$ (denoted without the subscript). This distinction is essential because our lifting argument (Section \ref{sec2-lift})  identifies the quasi-periodic function $u(x)$ with the torus function $U(\theta)$ via $u(x)=U(\omega x+\mathbb{Z}^2)$. In particular, the norms $\|\cdot\|_{H_{qp}^s}$ and $\|\cdot\|_{H^s(\mathbb{T}^2)}$ are isometric under this identification, but they are conceptually distinct: the former is defined on $\mathbb{R}$, the latter on $\mathbb{T}^2$. The same convention applies to the anisotropic spaces $H_{qp}^{s_1,s_2}$ and $H^{s_1,s_2}(\mathbb{T}^2)$.
\end{rem}

\textbf{Fractional derivatives on $\mathbb{T}^2$.}
For $s\in\mathbb{R}$, the homogeneous and inhomogeneous fractional derivative operators are defined by
\[\widehat{D_\theta^s f}(k) = |k|^s \widehat{f}(k),\qquad 
\widehat{\langle \partial_\theta \rangle^s f}(k) = \langle k\rangle^s \widehat{f}(k).\]

\textbf{Directional derivatives.}
For any $U \in C^{\infty}(\mathbb{T}^2)$, we define the directional derivatives
\[\partial_\omega U := (\omega\cdot\nabla_\theta)U = \omega_1\partial_{\theta_1}U + \omega_2\partial_{\theta_2}U,\quad\quad \omega=(\omega_1,\omega_2),\]
\[\partial_{\omega^\perp} U := (\omega^\perp\cdot\nabla_\theta)U = \omega_2\partial_{\theta_1}U - \omega_1\partial_{\theta_2}U,\quad\quad \omega^\perp = (\omega_2,-\omega_1),\]
\[\partial_\omega^2 U := (\omega \cdot \nabla_\theta)^2 U = \left( \omega_1 \frac{\partial}{\partial \theta_1} + \omega_2 \frac{\partial}{\partial \theta_2} \right)^2 U.\]
 The fractional powers of these directional derivatives are defined via the Fourier multipliers $\langle \partial_\omega\rangle^{s_1}$ with the symbol $\langle \omega\cdot k\rangle^{s_1}$, and $\langle \partial_{\omega^\perp}\rangle^{s_2}$ with the symbol $\langle \omega^\perp\cdot k\rangle^{s_2}$.

\textbf{Frequency projections.} For $n\in\mathbb{N}$, we define the radial frequency projection
\[\widehat{P_n f}(k) = \mathbf{1}_{|k|\leq n}(k)\,\widehat{f}(k).\]
For anisotropic truncations, we also use the notation
\[\widehat{P_{\alpha,\beta} f}(k) = \mathbf{1}_{|\omega\cdot k|\leq \alpha}(k)\,\mathbf{1}_{|\omega^\perp\cdot k|\leq \beta}(k)\,\widehat{f}(k).\]

\textbf{Time-space norms.} For a Banach space $X$ and $T>0$, we write
\[\|f\|_{L_T^\infty X} := \sup_{0\leq t\leq T}\|f(\cdot,t)\|_X,\]
and similarly for $L_T^p X$ and $C([0,T];X)$. For notational brevity, we often write $\|f\|_{L_T^\infty H^s(\mathbb{T}^2)}$ instead of $\|f\|_{L^\infty(0,T;H^s(\mathbb{T}^2))}$.

\textbf{Little-$o$ notation.}
We use the standard notation $f(n)=o(g(n))$ to mean $\frac{|f(n)|}{|g(n)|}\rightarrow 0$ as $n\rightarrow \infty $. In the compactness arguments of Sections \ref{est-iso} and \ref{est-anis}, we write $o_{n,m,a,b\to\infty}(1)$ to denote a quantity that tends to zero as all parameters $n,m,a,b$ tend to infinity under the prescribed constraints. We also write $o_{n\to\infty}(1)$ for a quantity tending to zero as $n\to\infty$, and similarly for other parameters.

We denote by $C$ a generic positive constant that may change from line to line. Any dependence of such constants on parameters such as $s$, $\delta$, $\omega$, or the initial data will be explicitly stated whenever any ambiguity may arise. The notation $A\lesssim B$ means $A\leq C B$ for some constant $C$ independent of $A$ or $B$.

In Section \ref{sect:proth2}, we employ the short-time Fourier restriction spaces $F^s(T)$, $E^s(T)$, and $\mathcal{N}^s(T)$ associated with the Benjamin-Ono equation. Their precise definitions are recalled in Section \ref{sect:proth2}; these spaces are standard in the $U^p$-$V^p$ framework and are used exclusively in the proof of Theorem \ref{th11}.

\subsection{Lifting to a 2D periodic problem}\label{sec2-lift}

With the Bohr transform in hand, we now lift the original  1D quasi-periodic ILW equation to a 2D periodic ILW equation. This lifting serves two purposes: first, it converts the quasi-periodic Sobolev space $H_{qp}^s$ isometrically into the standard periodic Sobolev space $H^s(\mathbb{T}^2)$, where classical Fourier analysis applies; second, it reveals the degenerate dispersive structure in the $\omega^{\perp}$ direction, which is the main source of difficulty in the anisotropic setting.

We define the lifted dispersive operator
\begin{equation} \label{def1}
\widetilde{\mathcal{T}}_\delta ((\omega \cdot \nabla_\theta)^2 U)(\theta) := (-i) \sum_{k \in \mathbb{Z}^2 \setminus \{(0,0)\}} (\omega \cdot k)^2 \widehat{U}(k) \coth(\delta \, \omega \cdot k) e^{i (\theta \cdot k)}.
\end{equation}

By the estimate established in Lemma~\ref{lem1} below, these definitions extend by continuity to $U \in H^s(\mathbb{T}^2)$ for every $s \ge 2$.

\begin{lem}\label{lem1} Let  $U(\theta)\in H^l(\mathbb{T}^2)$ with $l\geq2$.
 For the operator $\widetilde{\mathcal{T}}_\delta(\left(\omega \cdot \nabla_\theta\right)^2 U)(\theta)$ defined in \eqref{def1}, we have that  \[\widetilde{\mathcal{T}}_\delta((\omega \cdot \nabla_\theta)^2):H^l(\mathbb{T}^2)\rightarrow H^{l-2}(\mathbb{T}^2)\] is well-defined and bounded.
  Furthermore, \begin{itemize}
                 \item for any $U(\theta)\in H^s(\mathbb{T}^2)$ with  $s\geq0$, it follows
 \begin{equation}\label{1a3}\int_{\mathbb{T}^2}D_{\theta}^s[\widetilde{ \mathcal{T}}_{\delta} \partial_{\omega}^2 U]D_{\theta}^s Ud\theta=\sum_{k \in \mathbb{Z}^2}\mathcal{F}[\widetilde{ \mathcal{T}}_{\delta} \partial_{\omega}^2 D_{\theta}^s U](k)\overline{ \mathcal{F} [D_{\theta}^s U](k)}=0,
\end{equation} here $\overline{ f}$ denotes the conjugate of  $f$.
                 \item for any given  $n\in \mathbb{Z}^{+}$, $s_1,s_2\geq 0$, the operator $\widetilde{\mathcal{T}}_\delta((\omega \cdot \nabla_\theta)^2):H^{s_1,s_2}(\mathbb{T}^2)\rightarrow L^2(\mathbb{T}^2)$  is well-defined and bounded. Moreover,  
        \begin{equation}\label{anis-1a3}\int_{\mathbb{T}^2}\langle \partial_x\rangle^{s_1}[\widetilde{ \mathcal{T}}_{\delta} \partial_{\omega}^2 P_nU]\langle \partial_x\rangle^{s_1} P_nUdxdy=\sum_{k \in \mathbb{Z}^2}\mathcal{F}[\widetilde{ \mathcal{T}}_{\delta} \partial_{\omega}^2 \langle \partial_x\rangle^{s_1} U](k)\overline{ \mathcal{F} [\langle \partial_x\rangle^{s_1}U](k)}=0,   
        \end{equation}
        \begin{equation}\label{anis-1a4}\int_{\mathbb{T}^2}\langle \partial_y\rangle^{s_2}[\widetilde{ \mathcal{T}}_{\delta} \partial_{\omega}^2 P_nU]\langle \partial_y\rangle^{s_2} P_nUdxdy=\sum_{k \in \mathbb{Z}^2}\mathcal{F}[\widetilde{ \mathcal{T}}_{\delta} \partial_{\omega}^2 \langle \partial_y\rangle^{s_2} U](k)\overline{ \mathcal{F} [\langle \partial_y\rangle^{s_2}U](k)}=0,   
         \end{equation}       
               \end{itemize}  
\end{lem}

\begin{proof}  We need to be careful when dealing with \eqref{def1}.   Due to the Dirichlet approximation theorem \cite{M2012HST}, there are infinite  $k\in \mathbb{Z}^2$ such that  $|\omega\cdot k|<\frac{1}{|k_1|+|k_2|}$  for $ k=(k_1,k_2)\in \mathbb{Z}^2\setminus\{(0,0)\}$ which means that  $\operatorname{coth}(\delta (\omega\cdot k ))$ is unbounded, then the series \eqref{def1} might be divergent. 

For any  $k\in \mathbb{Z}^2\setminus\{(0,0)\}$, we analyze \eqref{def1} in two cases.

\textbf{Case 1}. If $\delta|\omega\cdot k| \geq 1$,  then  $|\operatorname{coth}(\delta \omega\cdot k)| \leq C_1$.  Hence
\[\left|(\omega\cdot k )^2 \operatorname{coth}(\delta  \omega\cdot k)\right| \leq C_1|\omega\cdot k|^2 \leq C_2|k|^2 .
\]

\textbf{Case 2}. If $0<\delta |\omega\cdot k|<1$, recalling $\operatorname{coth}(\delta \omega\cdot k)$ has the Laurent series
\begin{align*}
&\operatorname{coth}(\delta  (\omega\cdot k))=\frac{1}{\delta (\omega\cdot k)}+\frac{\delta (\omega\cdot k)}{3}-\frac{(\delta (\omega\cdot k))^3}{45}+O((\delta  (\omega\cdot k))^5),
\end{align*} then
\[| (\omega\cdot k)^2 \operatorname{coth}(\delta  (\omega\cdot k))| \leq \frac{|\omega\cdot k|}{\delta}+C_3  \leq \frac{|k|}{\delta }+C_3,\] under case 2. 

Combining  Cases 1 and 2, we get the uniform upper bound
\begin{equation}\label{04}
|(\omega\cdot k)^2 \operatorname{coth}(\delta \omega\cdot k)| \leq C(1+|k|^{2}), \quad \forall k\in \mathbb{Z}^2\setminus\{(0,0)\},
\end{equation} where the constant  $C$ depends on  $\delta$ only.
 Using the assumption $U\in H^l(\mathbb{T}^2)$, combining \eqref{04},   we  get that the series  \eqref{def1} are convergent and
\[\|\widetilde{\mathcal{T}}_\delta\left(\omega \cdot \nabla_\theta\right)^2U\|^2_{ H^{l-2}(\mathbb{T}^2)}\lesssim \sum_{k\in \mathbb{Z}^2}|\hat{U}(k)|^2(1+|k|^{2})^l\lesssim \|U\|^2_{H^{l}(\mathbb{T}^2)},\]
which means that  the operator $\widetilde{\mathcal{T}}_\delta\left(\omega \cdot \nabla_\theta\right)^2$ defined in  \eqref{def1} is well-defined and bounded from $H^l(\mathbb{T}^2)$ to  $H^{l-2}(\mathbb{T}^2)$. 
 
 Next, we aim to prove \eqref{1a3}. Using the definition of $\widetilde{\mathcal{T}}_{\delta}((\omega \cdot \nabla_\theta)^2 U)$ in \eqref{def1} and the fact that $U(\theta)$ is real-valued, it follows
\begin{align}
\int_{\mathbb{T}^2} D_\theta^s [\widetilde{\mathcal{T}}_\delta \partial_\omega^2 U] D_\theta^s U \, d\theta
&= \sum_{k \in \mathbb{Z}^2} \mathcal{F}[\widetilde{\mathcal{T}}_\delta \partial_\omega^2 D_\theta^s U](k) \, \overline{\mathcal{F}[D_\theta^s U](k)} \nonumber \\
&= \sum_{k \in \mathbb{Z}^2} i \coth(\delta \, \omega \cdot k) (i \omega \cdot k)^2 |k|^s \widehat{U}(k) \, \overline{|k|^s \widehat{U}(k)} \nonumber \\
&= \sum_{k \in \mathbb{Z}^2} i \coth(\delta \, \omega \cdot k) (i \omega \cdot k)^2 |k|^s \widehat{U}(k) \, |k|^s \overline{\widehat{U}(k)}. \nonumber
\end{align}
Since $U$ is real-valued, we have $\overline{\widehat{U}(k)} = \widehat{U}(-k)$. Replacing $k$ by $-k$ in the summation, and using the facts that $\coth(\cdot)$ is odd and $(i \omega \cdot k)^2$ is even, we obtain
\begin{align*}
\int_{\mathbb{T}^2} D_\theta^s [\widetilde{\mathcal{T}}_\delta \partial_\omega^2 U] D_\theta^s U \, d\theta
&= \sum_{k \in \mathbb{Z}^2} i \coth(\delta \, \omega \cdot (-k)) (i \omega \cdot (-k))^2 |k|^s \widehat{U}(-k) \, |k|^s \overline{\widehat{U}(-k)} \nonumber \\
&= \sum_{k \in \mathbb{Z}^2} (-i) \coth(\delta \, \omega \cdot k) (i \omega \cdot k)^2 |k|^s \widehat{U}(k) \, |k|^s \overline{\widehat{U}(k)} \nonumber \\
&= - \sum_{k \in \mathbb{Z}^2} \overline{\mathcal{F}[D_\theta^s U](k)} \, \mathcal{F}[\widetilde{\mathcal{T}}_\delta \partial_\omega^2 D_\theta^s U](k),
\end{align*}
which implies
\[\int_{\mathbb{T}^2} D_\theta^s [\widetilde{\mathcal{T}}_\delta \partial_\omega^2 U] D_\theta^s U \, d\theta = 0.\]
The identities \eqref{anis-1a3} and \eqref{anis-1a4} can be proved in the same manner by replacing $D_\theta^s$ with $\langle \partial_x \rangle^{s_1}$ or $\langle \partial_y \rangle^{s_2}$, respectively.
\end{proof}
\vspace{1cm}

With the definition \eqref{def1} in hand, we can construct the 2D  ILW equation on torus $\mathbb{T}^2$ in the form
\begin{equation} \label{lifted-ILW}
\partial_t U + \widetilde{\mathcal{T}}_\delta \partial_\omega^2 U
+ \frac{1}{\delta} \partial_\omega U + U \partial_\omega U = 0,
\qquad (\theta, t) \in \mathbb{T}^2 \times \mathbb{R}^+.
\end{equation} But the lifting alone is not sufficient: one must also ensure that solutions of the lifted two-dimensional equation can be projected back to solutions of the original one-dimensional equation. The following subsection establishes this projection property rigorously, up to a set of measure zero caused by the discontinuities of the fractional-part map.

\subsection{Projection from 2D to 1D}

Let $\omega = (\omega_1,\omega_2)\in\mathbb{R}^2$ satisfy
\begin{equation}\label{cond3}\frac{\omega_1}{\omega_2}\in \mathbb{R}\setminus \mathbb{Q},\qquad \omega_1\neq 0,\quad \omega_2\neq 0. \end{equation}
 Define the \textbf{exceptional set}
\begin{equation}\label{S}
S \;:=\; \Bigl\{ x\in\mathbb{R} \;:\; \omega_1 x\in\mathbb{Z}\ \ \text{or}\ \ \omega_2 x\in\mathbb{Z} \Bigr\}.
\end{equation}
Because $\omega_1,\omega_2\neq0$, each of the sets $\frac{1}{\omega_1}\mathbb{Z}$ and $\frac{1}{\omega_2}\mathbb{Z}$ is discrete; their intersection is empty since  $\omega_1 / \omega_2 \notin \mathbb{Q}$;  so the union 
$S$ is discrete and in particular has Lebesgue measure zero in $\mathbb{R}$.
Their union $S$ is therefore also discrete. In particular, $S$ has Lebesgue measure zero in $\mathbb{R}$.

We now establish a projection property that allows us to pass from the lifted 2D ILW equation to the original 1D ILW equation in the quasi-periodic setting.
 
\begin{prop}\textbf{(Projection property)}\label{prop0} 
Let $s\geq2$ and $T>0$.  Let $U\in C\bigl([0,T];H^s(\mathbb{T}^2)\bigr)$ be a solution of the lifted   2D ILW equation
\begin{equation}\label{ILW-1}
\boxed{
\partial_t U + \widetilde{\mathcal{T}}_\delta\partial_\omega^2 U + \frac1\delta\partial_\omega U + U\,\partial_\omega U = 0,\qquad (\theta,t)\in\mathbb{T}^2\times(0,T),
}
\end{equation}
where $\widetilde{\mathcal{T}}_\delta\partial_\omega^2$ is defined in \eqref{def1}.
Define the quasi-periodic function
\begin{equation} \label{0a2}
u(x,t) \;:=\; U\bigl(\{\omega x\},\,t\bigr),\qquad x\in\mathbb{R},\; t\in (0,T),\end{equation}
with $\{\omega x\} = (\{\omega_1 x\},\{\omega_2 x\})$  and  $\{a\}$ denotes the fractional part of  $a\in\mathbb{R}$. Then $u$ satisfies the 1D ILW equation
\begin{equation}\label{ILW-0}
\boxed{
\partial_t u + \mathcal{T}_\delta\partial_x^2 u + \frac1\delta\partial_x u + u\,\partial_x u = 0,
\qquad (x,t)\in\mathbb{R}\times(0,T),
}\end{equation}
in the sense of distributions.
\end{prop}

\begin{rem}\label{remark5}The set $S$ consists exactly of the points where $\{\omega_i x\}$ jumps.
At these points the function $u(x,t)$ defined by \eqref{0a2} may be discontinuous.
Nevertheless, the derivation shows that the 1D ILW equation \eqref{ILW-0} is satisfied
for almost every $x$; consequently,  the solution to \eqref{ILW-0}  is understood in the distributional sense: for any test function  $\varphi \in C_c^{\infty}((0, T) \times \mathbb{R})$, 
\begin{equation}\label{y1}\int_0^T \int_{\mathbb{R}}\left[u \partial_t \varphi+\mathcal{T}_\delta u \partial_x^2 \varphi+\frac{1}{\delta} u \partial_x \varphi+\frac{1}{2} u^2 \partial_x \varphi\right] d x d t=0.\end{equation}
This is sufficient for the well‑posedness theory in quasi‑periodic Sobolev spaces $H^s_{qp}$ for $s>2$,
because all energy estimates and the limiting procedures in Sections 3, 4, 5, and 6 rely only on
 $L^2$-based norms.
\end{rem}

\begin{rem}\label{remark6} \textbf{(On the passage from 2D to 1D)}
The transition from the 2D distributional solution $U$ to the 1D distributional
solution $u$ is justified via the Bohr transform. Indeed, for any 1D test
function $\varphi\in C_c^\infty((0,T)\times\mathbb R)$, the Parseval identity
for quasi-periodic functions gives
\[ \int_{\mathbb R} u(x,t)\varphi(x,t)\,dx= \sum_{k\in\mathbb Z^2} \widehat U(k,t)\,\widehat\varphi(\omega\cdot k,t),\]
where $\widehat U(k,t)$ is the Fourier coefficient of $U$ on $\mathbb T^2$ and
$\widehat\varphi(\omega\cdot k,t)$ is the Bohr--Fourier coefficient of
$\varphi$. Applying this identity term-by-term to each term in the 1D ILW
equation, and using the fact that $U$ satisfies the 2D ILW equation in the
distributional sense, we obtain the desired 1D distributional identity. This argument does
not rely on the anisotropic regularity exponents $s_1,s_2$; it only requires
that $U$ be regular enough so that all frequency sums converge absolutely,
which is guaranteed by the assumptions $s_1\ge 2$ and $s_2>\frac12$.
\end{rem}

\begin{rem} \label{remark7}\textbf{(On the passage from 1D to 2D)} Proposition \ref{prop0} establishes a 2D ILW distribution solution  $U$ to 1D ILW distribution solution $u$ which is enough for our tasks in this paper.  If one considers the inverse case, i.e., from the 1D ILW distribution solution  to 2D ILW distribution solution,  we need to add more restrictions on the basic frequency $\omega=(\omega_1,\omega_2)\in \mathbb{R}^2$ satisfying $\frac{\omega_1}{\omega_2}\in \mathbb{R}\setminus \mathbb{Q}$ .  For example, we need to require $\omega_1,\omega_2,1$ be linearly independent over 
$\mathbb{Q}$.
\end{rem}

\begin{rem} \label{remark8}\textbf{(Extension to the anisotropic and low-regularity settings)}
The projection result stated in Proposition \ref{prop0} is not confined to the
isotropic regularity index $s\geq 2$ only. It admits a natural extension to the
anisotropic spaces $H^{s_1,s_2}(\mathbb T^2)$ and, at the distributional
level, to much lower regularity in the following forms:

For any space
$X\in\{H^s(\mathbb T^2):s>2\}\cup\{H^{s_1,s_2}(\mathbb T^2):s_1>\frac{1}{2}, s_2>\frac12,\ 1/s_1+1/s_2<2\}$,
if $U\in C([0,T];X)$ is a distributional solution of  \eqref{ILW-1}, then its pullback
$u(x,t):=U(\{\omega x\},t)$ is a distributional solution of \eqref{ILW-0}.

Indeed,  when $U$ has low regularity (e.g., $U\in H^{s_1,s_2}_{\rm loc}$ with $s_1\geq 0$ and $s_2\geq 0$), the pointwise
pullback $u(x,t):=U(\{\omega x\},t)$ is not well-defined. In this case, the pullback is understood in the distributional
sense via the Bohr transform: for any test function $\varphi\in C_c^\infty(\mathbb R)$,
we set 
\[\langle u(\cdot,t),\varphi\rangle_{\mathbb R}:=\sum_{k\in\mathbb Z^2} \widehat U(k,t)\,\widehat{\varphi}(\omega\cdot k)=\int_{\mathbb{R}} U(\{\omega x\},t) \varphi(x,t) d x,\]
where $\hat U(k,t)$ is the Fourier coefficient of $U$ on $\mathbb T^2$, 
$\widehat{\varphi}(\omega\cdot k)$ is the Bohr--Fourier coefficient of
$\varphi$ and the last identity is the Parseval identity for the Bohr transform. This definition is well-posed whenever the right-hand side
converges, which is the case, for instance, if $U\in L^2(\mathbb T^2)$ and
$\varphi$ is sufficiently smooth. With this definition and the fact $\widetilde{\mathcal T}_\delta U$, $U$, $U^2\in L^2(\mathbb T^2)$ from the anisotropic Banach algebra property (Lemma  \ref{lem5})  under the stated
conditions on $s_1,s_2$,  the distributional identity \eqref{y1} follows directly from the 2D equation \eqref{ILW-1} by applying the
Bohr-transform Parseval identity term-by-term.
\end{rem}

\textbf{Proof of Propostion \ref{prop0}:}
 Let $U(\theta,t)$ be a solution of the two dimensional  ILW  \eqref{ILW-1}.  Owing to $\{\omega_i x\}=\omega_i x-[\omega_i x]$ where the notation $[a]$ denotes the maximum integer not larger than $a$,  it can be directly checked that 
\[x\rightarrow \{\omega_ix \} \text{ is not continuous in  }  S  \text{ defined in }\eqref{S},\]
\[\frac{d}{dx}\{\omega_ix\}=\omega_i,\quad \quad \forall x\in S^{c} \] since $\{\omega_ix\}$ is a segment for $x\in (\frac{n}{\omega_i}, \frac{n+1}{\omega_i}) $ with $n\in \mathbb{Z}$. 

Then using the definition $u(x,t)=U( \theta,t)|_{\theta=\{\omega x\}}$,  we have 
\begin{equation}\label{0a5}u_t=U_t|_{\theta=\{\omega x\}}, \quad\quad \forall x\in S^{c},\end{equation}
\begin{equation}\label{0a6}\frac{1}{\delta}u_x=\frac{1}{\delta}\left(\omega_1 \partial_{\theta_1}+\omega_2 \partial_{\theta_2}\right)U|_{\theta=\{\omega x\}}, \quad\quad\forall x\in S^{c},\end{equation}
\begin{equation}\label{0a7}uu_x=U\left(\omega_1 \partial_{\theta_1}+\omega_2 \partial_{\theta_2}\right)U|_{\theta=\{\omega x\}},\quad\quad\forall x\in S^{c}.\end{equation}

Next, we aim to compute $\mathcal{T}_\delta \partial_x^2 u$.  Due to  $u_{x x}=(\omega_1 \partial_{\theta_1}+\omega_2 \partial_{\theta_2})^2 U|_{\theta=\{\omega x\}}$,  the  vector $\omega=(\omega_1,\omega_2)\in \mathbb{R}^2$  with $\frac{\omega_1}{\omega_2}\in \mathbb{R}\setminus \mathbb{Q}$, and  $(\omega_1 \partial_{\theta_1}+\omega_2 \partial_{\theta_2})^2 U$ is periodic on $\mathbb{Z}^2$ for any fixed $t$,  then $u_{x x}$ is quasi-periodic with the same basic frequency $\omega = (\omega_1,\omega_2)$.  Thus $\mathcal{T}\partial^2_xu$ is also quasi-periodic. 
In order to make the expression of the quasi-periodic function $\mathcal{T}\partial^2_xu$ easier to understand, we let 
\[\partial^2_xu=g(x):=(\omega_1 \partial_{\theta_1}+\omega_2 \partial_{\theta_2})^2 U|_{\theta=\{\omega x\}}=\sum_{k\in \mathbb{Z}^2} [-( \omega\cdot k)^2] \widehat{U}(k,t)e^{i \omega \cdot kx}.\]
Recalling that  the dispersive operator $\mathcal{T}_{\delta} $  defined on a quasi-periodic function space is a 
Fourier multiplier, i.e., 
\[\mathcal{F}\mathcal{T}_{\delta}[g](\omega\cdot k)=i\coth(\delta \omega\cdot k)\hat{g}(\omega\cdot k),\]
then 
\begin{align}\label{0a3}\mathcal{T}_{\delta}g(x)&=i\sum_{k\in \mathbb{Z}^2}\coth(\delta \omega\cdot k)\hat{g}( \omega\cdot k)e^{i\omega \cdot  k x}\nonumber\\
&= i\sum_{k\in \mathbb{Z}^2}\coth(\delta \omega\cdot k)(i \omega\cdot k)^2\widehat{U}(k,t)e^{i  \omega\cdot k x}, \quad\quad\forall x\in S^{c}.\end{align}

Recalling the definition of $\widetilde{\mathcal{T}}_\delta((\omega \cdot \nabla_\theta)^2 U))$ in \eqref{def1},   $g(x)= \partial^2_xu$, it follows that 
\begin{equation}\label{0a4}\mathcal{T}_{\delta}\partial^2_xu=\mathcal{T}_{\delta}g=\widetilde{\mathcal{T}}_\delta((\omega \cdot \nabla_\theta)^2 U)|_{\theta=\{\omega x\}}.\end{equation}

Combining \eqref{0a5}, \eqref{0a6}, \eqref{0a7}, \eqref{0a4}, and \eqref{ILW-1}, we arrive at 
 \[\partial_t u+\mathcal{T}_\delta \partial_x^2 u+\frac{1}{\delta} \partial_x u+u \partial_x u=0, \quad(x, t) \in S^{c} \times \mathbb{R},\]
 which is \eqref{ILW-0}  due to the fact that the set $S$ has Lebesgue measure zero in $\mathbb{R}$.

\subsection{Commutator estimates and frequency projection}

Having established the projection property from 2D ILW equation to 1D ILW equation (Proposition \ref{prop0}), we next collect several commutator estimates that will be essential for controlling the nonlinearity $u \partial_x u$ in the energy estimates. 
These estimates will compensate for the failure of the standard Gagliardo--Nirenberg inequality in the quasi-periodic setting.

The following  commutator estimates under quasi-periodic setting were recently proved in \cite{Arxiv2025Papenburg} and \cite{Arxiv2024Aitzhan},  which are quite similar to  Kato-Ponce commutator estimate and Kenig-Ponce-Vega commutator estimate \cite{CPAM1988KP,CPAM1993KPV,DMJ2001KPV}.

\begin{lem}\label{commutator-2} (\textbf{Commutator estimates}) \cite[Lemma 3.3]{Arxiv2025Papenburg}
Let $f(x)$ and $g(x)$ be quasi-periodic functions with the same frequency vector  $\omega = (\omega_1,\omega_2) \in \mathbb{R}^2$ with $\frac{\omega_1}{\omega_2}\in \mathbb{R}\setminus \mathbb{Q}$.  Let $f(x)=F(\omega x+\mathbb{Z}^2)$ and  $g(x)=G(\omega x+\mathbb{Z}^2)$ where $F$ and $G$ are periodic on $\mathbb{T}^2$ with $\mathbb{Z}= \mathbb{R}\setminus \mathbb{Z}$.   Define
\[\omega\cdot\partial_{\theta}:=\omega_1\frac{\partial}{\partial_{\theta_1}}+\omega_2\frac{\partial}{\partial_{\theta_2}},\quad \omega^{\bot}\cdot\partial_{\theta}:=\omega_2\frac{\partial}{\partial_{\theta_1}}-\omega_1\frac{\partial}{\partial_{\theta_2}}. \]
1. Suppose $s_1 \geq 1$ and $2 \leq p<\infty$, then we have the quasi-periodic Kato-Ponce type commutator estimate
\begin{equation}\label{com3}
\|[\langle\omega\cdot\partial_{\theta}\rangle^{s_1}, F] G\|_{L^p(\mathbb{T}^2)} \lesssim\|\langle\omega\cdot\partial_{\theta}\rangle^{s_1} F\|_{L^p(\mathbb{T}^2)}\|G\|_{L^{\infty}(\mathbb{T}^2)}+\|\omega\cdot\partial_{\theta} F\|_{L^{\infty}(\mathbb{T}^2)}\|\langle\omega\cdot\partial_{\theta}\rangle^{s_1-1} G\|_{L^p(\mathbb{T}^2)}
\end{equation}
2. Suppose $0 \leq s_2 \leq 1$, and $p \in[1, \infty]$, then we have the quasi-periodic Kenig-Ponce-Vega type commutator estimate
\begin{equation}\label{com4}
\|[\langle\omega^{\bot}\cdot\partial_{\theta}\rangle^{s_2}, F] G\|_{L^p(\mathbb{T}^2)} \lesssim\|\langle\omega^{\bot}\cdot\partial_{\theta}\rangle^{s_2} F\|_{L^p(\mathbb{T}^2)}\|G\|_{L^{\infty}(\mathbb{T}^2)}.
\end{equation}
\end{lem}
\vspace{0.5cm}
At the present,  there are various commutator estimates available under different setting, such as  the refined Kato-Ponce commutator estimate on $\mathbb{R}^d$ (see \cite[Theorem 1.1]{RMI2019Lidong})
\begin{equation}\label{0b1}\|J^s(u v)-u J^s v\|_{L^p(\mathbb{R}^d)} \lesssim \|J^{s-1}\partial_x u\|_{L^{p}(\mathbb{R}^d)}\|v\|_{L^{\infty}}+\|\partial_x u\|_{L^{\infty}}\|J^{s-1} v\|_{L^{p}(\mathbb{R}^d)},\end{equation}with the restrictions  $s>0$, $J^s=J_{\mathbb{R}^d}^s=(1-\Delta)^{\frac{s}{2}}$  and $p\in (1,+\infty)$, and  the fractional Leibniz type commutator estimate on $\mathbb{T}^d$ (see \cite[Proposition 1]{PAMS2025Oh})
\begin{equation}\label{0b2}\|D^s(f g)\|_{L^r(\mathbb{T}^d)}  \lesssim\|D^s f\|_{L^{p_1(\mathbb{T}^d)}}\|g\|_{L^{q_1(\mathbb{T}^d)}}+\|f\|_{L^{p_2}(\mathbb{T}^d)}\|D^s g\|_{L^{q_2}(\mathbb{T}^d)},\end{equation}
\[\|J^s(f g)\|_{L^r(\mathbb{T}^d)}  \lesssim\|J^s f\|_{L^{p_1}(\mathbb{T}^d)}\|g\|_{L^{q_1}(\mathbb{T}^d)}+\|f\|_{L^{p_2}(\mathbb{T}^d)}\|J^s g\|_{L^{q_2}(\mathbb{T}^d)},\]
 where $ D^s=D_{\mathbb{T}^d}^s=(-\Delta)^{\frac{s}{2}}$, $J^s=J_{\mathbb{T}^d}^s=(1-\Delta)^{\frac{s}{2}}$  and with the restrictions $s>0$, $1 \leq p_j, q_j \leq \infty$,  $ j=1,2$, and $2 \leq r \leq \infty$ such that $\frac{1}{r}=\frac{1}{p_j}+\frac{1}{q_j}$.

For the isotropic setting, we will use the following refined commutator estimates.
\begin{lem}\label{commutator-1}  (\textbf{Commutator estimates} \cite[Proposition 7]{Arxiv2024Aitzhan})  Let $U(\theta)$ and $V(\theta)$ be two-dimensional periodic functions on $\mathbb{T}^2$  with $U \in H^{s}(\mathbb{T}^2) \cap H^{s_{0}+1}(\mathbb{T}^2)$ and $V \in H^{s_{0}}(\mathbb{T}^2) \cap H^{s-1}(\mathbb{T}^2)$ where $s>1$ and  $s_{0}>1$. Then
\begin{equation}\label{com2}\|[D_{\theta}^{s},U]V\|_{L^{2}(\mathbb{T}^2)} \lesssim\|D_{\theta}^{s}U\|_{L^{2}(\mathbb{T}^2)}\|V\|_{H^{s_{0}}(\mathbb{T}^2)}+\|U\|_{H^{s_{0}+1}(\mathbb{T}^2)}\|D^{s-1}_{\theta}V\|_{L^{2}(\mathbb{T}^2)}.\end{equation}
\begin{equation}\label{com1}\|[D_{\theta}^{s},U]V\|_{L^{2}(\mathbb{T}^2)} \lesssim\|U\|_{H^{s}(\mathbb{T}^2)}\|V\|_{H^{s_{0}}(\mathbb{T}^2)}+\|U\|_{H^{s_{0}+1}(\mathbb{T}^2)}\|V\|_{H^{s-1}(\mathbb{T}^2)}.\end{equation}
\end{lem}

The commutator estimates \eqref{com2} and \eqref{com1} look like a variant form of \eqref{0b1} and \eqref{0b2}. Recently, Aitzhan and Ambrose \cite[Proposition 7]{Arxiv2024Aitzhan}   have strictly proved \eqref{com1} with the multiplier   $D_{x}^{s}$ defined as $\mathcal{F} D_{x}^{s} u(k)=|k|^{s} \mathcal{F}(u)(k)$ and \eqref{com1}  replaced as $\|D^s_x(uv)-uD^s_xv\|_{L^{2}_{qp}} \lesssim\|u\|_{H^{s}_{qp}}\|v\|_{H^{s_{0}}_{qp}}+\|u\|_{H^{s_{0}+1}_{qp}}\|v\|_{H^{s-1}_{qp}}$.   In order to  unify the notations and avoid unnecessary confusions, we reexpress  Aitzhan and Ambrose's expression as \eqref{com1}.   Furthermore,  after reproducing the original proof of Aitzhan and Ambrose \cite[Proposition 7]{Arxiv2024Aitzhan}, we find that we have the stronger version in the form \eqref{com2}.

To construct solutions of the truncated ILW equation, we introduce a family of frequency projection operators.  These operators are used to regularize the equation by cutting off high frequencies; their convergence properties, collected below, will be crucial in the compactness arguments of Sections~\ref{est-iso} and~\ref{est-anis}.

For the frequency projection operator
\begin{equation} \label{def-Pn}
P_n U := \mathcal{F}^{-1} [ \mathbf{1}_{|k| \le n}(k) \, \mathcal{F} U(k) ], \qquad n \in \mathbb{N},
\end{equation}
the following lemma will be used several times in this paper. The proof is given in \cite{Arxiv2024Aitzhan}. \footnote{see Proposition 12 and Lemma 20 in \cite{Arxiv2024Aitzhan} .  As mentioned in Lemma \ref{commutator-1}, in order to  unify the notations and avoid unnecessary confusions, we reexpress  the notation $(u)_{\delta}$ as $P_{N}U$.}  

\begin{lem}\label{decayrate}\textbf{(Frequency projection operator properties)} Let $\mathcal{K} \subset H^s(\mathbb{T}^2)$ with $s\geq 0$ be a compact set in $H^s(\mathbb{T}^2)$. After borrowing  the classical notation $f(x)=o(g(x))$, i.e.,  $\frac{f(x)}{g(x)} \rightarrow 0$ as $x \rightarrow \infty$, for any $n, m \in \mathbb{N}$ and any $U \in \mathcal{K}$ we have 
\begin{enumerate}
  \item $\|P_nU\|_{H^{s+j}(\mathbb{T}^2)}  \lesssim_{ j} n^j\|P_nU\|_{H^s(\mathbb{T}^2)} \quad \forall j \geqslant 0$;
  \item $\|P_nU-U\|_{L^2(\mathbb{T}^2)} =o(n^{-l})$ with any given  $l\in (0,s]$ where $o(n^{-l})$ means that $n^l\|P_nU-U\|_{L^2(\mathbb{T}^2)}\to 0$ as $n\to\infty$;
  \item $\|P_nU-U\|_{H^s(\mathbb{T}^2)} =o_{n\rightarrow \infty}(1)$ where $o_{n\rightarrow \infty}(1)$ denotes a quantity that tends to zero as $n\to\infty$;
  \item $\|P_nU-P_mU\|_{L^2(\mathbb{T}^2)} \leqslant \max \{1 / n, 1 / m\}^l\|D_{\theta}^l U\|_{L^2(\mathbb{T}^2)} $ with any given $l>0$.
\end{enumerate} In particular, the rate of convergence in $\|P_nU-U\|_{L^2(\mathbb{T}^2)} =o(n^{-l})$ and $\|P_nU-U\|_{H^s(\mathbb{T}^2)} =o_{n\rightarrow \infty}(1)$ depends only on $\mathcal{K}$ and not on $U$.
 \end{lem}

The convergence properties established in Lemma~\ref{decayrate} will be used repeatedly in the compactness arguments of Sections~\ref{est-iso} and~\ref{est-anis}.  However, one cannot expect such compactness to hold in low-regularity quasi-periodic spaces. 
Indeed, the following lemma, due to \cite{Arxiv2024Aitzhan,SIAM2012Tsugawa}, shows that bounded sequences in \(H_{qp}^s\) need not have convergent subsequences when $s> \frac{1}{2}$ (if $N=2$).  This obstruction justifies our regularity assumptions \(s > 2\) in the isotropic setting and \(s_2 > 1/2\) with \(s_1 > 3s_2/(2s_2-1)\) in the anisotropic setting.

\begin{lem}\label{div}(\textbf{Divergence of bounded quasi-periodic sequences} \cite{Arxiv2024Aitzhan})  Let $s \leq \frac{1}{2}$. There exists a bounded quasi-periodic sequence $\{f_n\}\subset H^s_{qp}$  satisfying $\|f_n\|_{H^s_{qp}}\lesssim 1$. However,  the quasi-periodic sequence $\{f_n\}_{n\geq 1}$  does not converge  in distribution sense, \footnote{Tsugawa \cite{SIAM2012Tsugawa} also proved that there exists a bounded quasi-periodic sequence $\{g_n\}\subset G^{s,a}$ satisfying  $\|g_n\|_{G^{s,a}}\lesssim 1$ but  the quasi-periodic sequence $\{g_n\}_{n\geq 1}$ diverges in distribution sense. The quasi-periodic function $f \in G^{s,a} $ means $\|f\|_{G^{s, a}}:=\left\||\omega \cdot k|^a \prod_{j=1}^N\left\langle k_j\right\rangle^{\sigma_j} \widehat{f}(\omega\cdot k)\right\|_{l^2\left(\dot{\mathbb{Z}}^N\right)}$ where $a\in \mathbb{R}$, $\sigma_j \geq 0$ for all $ 0 \leq j \leq N$ and $ \sum_{j=1}^N \sigma_j \leq s$.  }
 i.e.,  there exists  $\phi \in \mathcal{S}$, where $\mathcal{S}$ denotes the Schwartz space, such that
\[\langle f_n, \mathcal{F}_x \phi\rangle=\langle\mathcal{F}_x f_n, \phi\rangle \rightarrow \infty,\quad  n \rightarrow \infty.\]
\end{lem}

We conclude this section by collecting several properties of anisotropic Sobolev spaces that will be needed in the proof of Theorem~\ref{th2}.
\begin{lem}\label{lem5}\textbf{(Properties of anisotropic Sobolev spaces \cite{Arxiv2025Papenburg}) } Let the basic frequency vector $\omega\in \mathbb{R}^2$ satisfying $\frac{\omega_1}{\omega_2}\in \mathbb{R}\setminus \mathbb{Q}$ and let the quasi-periodic data $u(x)=\sum_{k \in \mathbb{Z}^2} \hat{u}(\omega\cdot k) e^{i \omega \cdot k x}=\sum_{k \in \mathbb{Z}^2} \hat{U}(k) e^{i \omega\cdot k x}$.
\begin{itemize}
  \item For $s_1, s_2>\frac{1}{2}$ with $\frac{1}{s_1}+\frac{1}{s_2}<2$, we have
\begin{equation} ( \textbf{Anisotropic Sobolev inequality} )\label{1c1} \quad \|u\|_{L^{\infty}} \lesssim\|u\|_{H_{qp}^{s_1, s_2}} ,
\end{equation}
\begin{equation}  ( \textbf{Banach Algebra property} )\footnote{By the fractional Leibniz rule, the isotropic quasi-periodic Sobolev space \(H_{qp}^{s}\) is a Banach algebra for \(s > 1\).}\label{1c2}\quad
\|u v\|_{H^{s_1, s_2}_{qp}}  \lesssim\|u\|_{H^{s_1, s_2}_{qp}}\|v\|_{H^{s_1, s_2}_{qp}} . 
\end{equation}
  \item For  $s_2>\frac{1}{2}$ and $s_1>\frac{3 s_2}{2 s_2-1}$, we have 
  \begin{equation}  ( \textbf{Crucial estimate on $\partial_x u$} )\label{1c3}\quad
\|\partial_x u\|_{L^{\infty}} \lesssim\|u\|_{H^{s_1, s_2}_{qp}}. 
\end{equation}
  \item If  $0<\tilde{s}_1<s_1, 0<\tilde{s}_2<s_2$ and $\theta \in(0,1)$ with $\tilde{s}_1 \leq \theta s_1$ and $\tilde{s}_2 \leq \theta s_2$, we have  
      \begin{equation}  (\textbf{Interpolation} )\label{1c4}\quad
\|u\|_{H^{\widetilde{s}_1, \widetilde{s}_2}_{qp}} \leq\|u\|_{H^{s_1, s_2}_{qp}}^\theta \cdot\|u\|_{L^2_{qp}}^{1-\theta}, \quad\quad \theta=\max (\frac{\tilde{s}_1}{s_1}, \frac{\tilde{s}_2}{s_2}).
\end{equation}
 \item If $s_1, s_2\geq 0$, the following maps are bounded linear operators :
 \begin{equation}(\textbf{Boundedness of  $\partial_x^ku$} )\label{1c5}\quad 
\|\partial_x^ku\|_{H^{s_1-k, \frac{s_1-k}{s_1} s_2}_{qp}}\lesssim \|u\|_{H^{s_1, s_2}_{qp}} \quad \text { for } k<s_1.
 \end{equation}
\end{itemize}
\end{lem}
With these preparatory tools in hand, we now turn to the energy estimates in the isotropic and anisotropic quasi-periodic spaces in Sections~\ref{est-iso} and~\ref{est-anis}, respectively.

\section{ Estimates in isotropic quasi-periodic  space}\label{est-iso}
\setcounter{equation}{0}

This section establishes the compactness argument for the frequency-truncated ILW equation in the isotropic setting. The strategy is carried out in three main steps. First, in Proposition \ref{l2esti}, we prove uniform a priori bounds for the truncated solutions $P_nU$ in $H^s(\mathbb T^2)$; this relies crucially on the skew-adjointness of the ILW dispersive operator and the commutator estimates (Lemmas \ref{commutator-2} and \ref{commutator-1}).  Second, building on these uniform bounds, we show in Propositions \ref{Pro-Cauchy0} and \ref{Pro-Cauchy1} that a suitably chosen subsequence $\{P_{a(n)}U_{a(n),n}\}_n$ with the truncation parameter \(a(n)\) growing sufficiently slowly, is Cauchy in $L^\infty_T H^s(\mathbb T^2)$, thus guaranteeing convergence. Third, in Proposition \ref{Pro-Cauchy3}, we verify that the nonlinearity and the dispersive term converge in suitable lower-regularity spaces, which will be essential for passing to the limit in the equation. These compactness results will be applied in Section \ref{sect:proth1}  to construct the limiting solution.

Recalling the definition of the frequency projection operator
\begin{equation}\label{proj-1}P_nU:=\mathcal{F}^{-1}[I_{|k|\leqslant n}(k)\mathcal{F}U(k)],\end{equation} we truncate the solution of the  ILW \eqref{ILW-1} in the way
\begin{equation}\label{truncate-ILW}
\begin{cases}\partial_tP_nU+\widetilde{\mathcal{T}}_\delta\partial^2_{\omega} P_nU+\frac{1}{\delta}\partial_{\omega}P_nU+P_n(P_nU\partial_{\omega}P_nU)=0,\\
P_nU|_{t=0} =f_0,
\end{cases}
\end{equation}which becomes an ordinary differential equation for fixed $n\in \mathbb{N}$.

 \begin{prop}\label{prop1}(\textbf{Existence and uniqueness}) Given $n\in \mathbb{N}$ and $s>2$. Let the quasi-periodic data $f_0\in H^{s}(\mathbb{T}^2)$. There is a maximum existence time $T_n\in \mathbb{R}^{+}\cup\{\infty\}$ such that the frequency truncated system \eqref{truncate-ILW} admits a unique solution
 \[P_{n}U\in C([0,T_n);H^{s}(\mathbb{T}^2)).\]  Furthermore,  if  $T_n=+\infty$, the solution globally exists. If $T_{n}< +\infty$, the $H^{s}$-norm blows up as $t\to T_{n}^{-}$, i.e., $\lim_{t\to T_{n}^{-}}\|P_{n}U\|_{H^{s}(\mathbb{T}^{2})} = \infty$. 
 \end{prop}

 The proof of Proposition \ref{prop1} is standard. For completeness, we sketch the argument. For fixed $n$, the linear terms are uniformly Lipschitz on $H^{s}(\mathbb{T}^{2})$. For the nonlinear term, set $F(P_{n}U):=P_{n}((P_{n}U)\partial_{\omega}(P_{n}U))$. For $P_{n}U,P_{n}V\in H^{s}(\mathbb{T}^{2})$, writing $W:=P_{n}U-P_{n}V$, we have
\[F(P_{n}U)-F(P_{n}V)=P_{n}((P_{n}W)\partial_{\omega}(P_{n}U)+(P_{n}V)\partial_{\omega}(P_{n}W)).\]
Since $H^{s}(\mathbb{T}^{2})$ is a Banach algebra for $s>2$ and $P_{n}$ is bounded on $H^{s}$, it follows 
\[\|F(P_{n}U)-F(P_{n}V)\|_{H^{s}} \lesssim C(n)(\|P_{n}U\|_{H^{s}}+\|P_{n}V\|_{H^{s}})\|P_{n}U-P_{n}V\|_{H^{s}}.\]
Thus \(F\) is locally Lipschitz, the Picard--Lindel\"of theorem ensures the existence of a unique local solution \(P_{n}U\in C([0,T_{n}^{*});H^{s}(\mathbb{T}^{2}))\), which can then be extended to its maximal existence interval \([0,T_{n})\).

\subsection{Uniform estimates in $H^s(\mathbb{T}^2)$}
We prove a lower-order bound and a higher-order bound  for solutions of  the truncated ILW equation under quasi-periodic setting. 
\begin{prop}\textbf{(Uniform bounds)}\label{l2esti} For any given $n\in \mathbb{Z}^{+}$ and $s>2$,  the   truncated solution determined in Proposition \ref{prop1} have the following  estimates. 
\begin{enumerate}
  \item (\textbf{$L^2(\mathbb{T}^2)$ uniform bound}) For any $n\in \mathbb{Z}^{+}$ and $t\in [0,T_n]$, \begin{equation}\label{lower-est}\|P_nU(t)\|_{L^2(\mathbb{T}^2)}=\|f_{0}\|_{L^2(\mathbb{T}^2)}. \end{equation} 
  \item (\textbf{$H^s(\mathbb{T}^2)$ uniform bound}) Let $s>2$. If $f_{0}\not\equiv 0$, we  define  \begin{equation}\label{T}\tau_0=C^{-1}(\|f_0\|_{L^2(\mathbb{T}^2)}+\|D^{s}_{\theta}f_0\|_{L^2(\mathbb{T}^2)})^{-1}\end{equation} where  the constant $C$ depends on $s$.  If $f_{0}\equiv 0$, the conclusion is trivial since the solution is identically zero, so we assume $f_{0}\not\equiv 0$ in what follows. For any given $n\in \mathbb{Z}^{+}$, we have \begin{equation}\label{upper-est}\|P_nU(t)\|_{L^2(\mathbb{T}^2)}+\|D^s_{\theta}P_nU(t)\|_{L^2(\mathbb{T}^2)}\leq\frac{1}{C(\tau_0-t)},\quad \forall t\in [0,\tau_0)\cap [0,T_n),\end{equation}where $T_n$ is the same as in Proposition \ref{prop1}.
\item (\textbf{A common time interval})  There exists a common time interval $[0,T]\subseteq [0,T_n)$ satisfying $T=\frac{\tau_0}{2}$  and\footnote{In fact, here one could let $0<T<\tau_0=C^{-1}(\|f_0\|_{L^2(\mathbb{T}^2)}+\|D^{s}_{\theta}f_0\|_{L^2(\mathbb{T}^2)})^{-1}$. We explicitly choose $T=\frac{\tau_0}{2}$ to make it more understood. } 
\begin{equation}\label{upper-est1}\|P_nU(t)\|_{L^2(\mathbb{T}^2)}+\|D^s_{\theta}P_nU(t)\|_{L^2(\mathbb{T}^2)}\leq\frac{1}{C(\tau_0-t)}\leq \frac{2}{C\tau_0},\quad \forall t\in [0,T].\end{equation}
\end{enumerate}
\end{prop}

\begin{proof} 
The lower-order quasi-periodic estimate \eqref{lower-est} is an immediate consequence of the $L^2$-conservation law for the ILW equation.  Indeed, using the truncated equation \eqref{truncate-ILW}, we have
\begin{align}\label{5a3}
\frac{d}{dt}\|P_nU\|_{L^2(\mathbb{T}^2)}^2
&= 2\langle P_nU, \partial_t P_nU\rangle \nonumber \\
&= -2\langle P_nU, \widetilde{\mathcal{T}}_\delta\partial_\omega^2 P_nU\rangle
   -\frac{2}{\delta}\langle P_nU, \partial_\omega P_nU\rangle
   -2\langle P_nU, P_n(P_nU\partial_\omega P_nU)\rangle.
\end{align}
By Lemma \ref{lem1}, the operator $\widetilde{\mathcal{T}}_\delta\partial_\omega^2$ is skew-adjoint, and $\partial_\omega$ is also skew-adjoint, hence the first two terms in the right-hand side of \eqref{5a3} vanish. For the third term in the right-hand side of \eqref{5a3}, using the self-adjointness of the projection $P_n$ (i.e., $P_n^* = P_n$), we obtain
\[\langle P_nU, P_n(P_nU\partial_\omega P_nU)\rangle
= \langle P_nU, P_nU\partial_\omega P_nU\rangle
= \frac{1}{2}\int_{\mathbb{T}^2} \partial_\omega (P_nU)^3\,d\theta = 0, \]
where the last equality follows from integration by parts on the torus. Therefore, $\frac{d}{dt}\|P_nU\|_{L^2(\mathbb{T}^2)}^2 = 0$, which implies \eqref{lower-est}.

Now we prove the higher-order estimate \eqref{upper-est}. In view of the fact that $U$ is real-valued and the multiplier $1_{|k|\leqslant n}(k)$ is radially symmetric, $\mathcal{F}(P_nU)(k)$ satisfies the conjugate symmetry, i.e., $\mathcal{F}(P_nU)(-k)=\overline{\mathcal{F}(P_nU)(k)}$, then $P_nU$ is also real-valued.  Using the structure of  the ILW model \eqref{truncate-ILW}, $\partial_tP_nU=-\tilde{\mathcal{T}}_\delta\partial^2_{\omega} P_nU-\frac{1}{\delta}\partial_{\omega}P_nU-P_n(P_nU\partial_{\omega}P_nU)$,  and the abbreviation $U_n=P_nU$ if  no ambiguity arises, it can be directly checked that
\begin{align}\label{a12}\frac{d}{dt}\|D^s_{\theta}U_n\|^2_{L^2(\mathbb{T}^2)}&=\frac{d}{dt}\int_{[0,1]^2}D^s_{\theta}U_nD^s_{\theta}U_nd\theta\nonumber\\
&=2\int_{[0,1]^2}D^s_{\theta}\partial_tU_nD^s_{\theta}U_nd\theta\nonumber\\
&=-2\underbrace{\int_{[0,1]^2}D^s_{\theta}\widetilde{\mathcal{T}}_\delta\partial^2_{\omega}U_n D^s_{\theta}U_nd\theta-\frac{2}{\delta}\int_{[0,1]^2}D^s_{\theta}\partial_{\omega}U_nD^s_{\theta}U_nd\theta}_{\text{ Term }  I_1}\nonumber\\
&\quad\quad\underbrace{-2 \int_{[0,1]^2}D^s_{\theta}(U_n\partial_{\omega}U_n)D^s_{\theta}U_nd\theta}_{\text{Term } I_2}\nonumber\\
&=\text{Term }I_1+\text{Term }I_2.
\end{align}

For Term $ I_1$,  applying \eqref{1a3},  we have
\[\text{Term }I_1=0.\]

For Term $I_2$, after adding and subtracting $U_nD^{s}_{\theta}\partial_{\omega}U_n$, using the commutator 
\[D^s_{\theta}(U_n\partial_{\omega}U_n)- U_nD^{s}_{\theta}\partial_{\omega}U_n=[D^s_{\theta},U_n] \partial_{\omega}U_n,\]  Lemma \ref{commutator-1}, 
 Cauchy-Schwarz inequality, and  the embedding $H^{s_0}(\mathbb{T}^2)\hookrightarrow L^{\infty}(\mathbb{T}^2)$ for $s_0>1$,  it follows 
\begin{align*}\text{Term }I_2&=-2\int_{[0,1]^2}\left(D^s_{\theta}(U_n\partial_{\omega}U_n)-U_nD^{s}_{\theta}\partial_{\omega}U_n\right)D^s_{\theta}U_nd\theta-2\int_{[0,1]^2}U_nD^{s}_{\theta}\partial_{\omega}U_nD^s_{\theta}U_nd\theta\\
&=-2\int_{[0,1]^2}[D^s_{\theta},U_n]\partial_{\omega}U_n D^s_{\theta}U_nd\theta+\int_{[0,1]^2}\partial_{\omega}U_n(D^{s}_{\theta}U_n)^2d\theta\\
&\leq\| [D^s_{\theta},U_n]\partial_{\omega}U_n\|_{L^2(\mathbb{T}^2)}\|D^s_{\theta}U_n\|_{L^2(\mathbb{T}^2)}+\|\partial_{\omega}U_n\|_{L^{\infty}(\mathbb{T})}\|D^{s}_{\theta}U_n\|^2_{L^2(\mathbb{T}^2)}\\
&\lesssim  \left(\|U_n\|_{H^{s}(\mathbb{T}^2)}\|\partial_{\omega}U_n\|_{H^{s_{0}}(\mathbb{T}^2)}+\|U_n\|_{H^{s_{0}+1}(\mathbb{T}^2)}\|\partial_{\omega}U_n\|_{H^{s-1}(\mathbb{T}^2)}\right)\|D^s_{\theta}U_n\|_{L^2(\mathbb{T}^2)}\nonumber\\
&\quad\quad+\|\partial_{\omega}U_n\|_{H^{s_0}(\mathbb{T})}\|D^{s}_{\theta}U_n\|^2_{L^2(\mathbb{T}^2)}\quad\quad\quad\quad (s_0=s-1>1)\\
&\lesssim \|U_n\|^2_{H^s(\mathbb{T}^2)} \|D^{s}_{\theta}U_n\|_{L^2(\mathbb{T}^2)}.
\end{align*}

Substituting the estimates of Terms $I_1$ and  $I_2$  into \eqref{a12}, we arrive at
\begin{equation}\label{b0}\frac{d}{dt}\|D^s_{\theta}U_n\|^2_{L^2(\mathbb{T}^2)}=\text{Term } I_1+ \text{Term } I_2\lesssim \|U_n\|^2_{H^s(\mathbb{T}^2)} \|D^{s}_{\theta}U_n\|_{L^2(\mathbb{T}^2)}.\end{equation}
Since $\|U_n\|_{H^s(\mathbb{T}^2)} \lesssim \|U_n\|_{L^2(\mathbb{T}^2)}+\|D^{s}_{\theta}U_n\|_{L^2(\mathbb{T}^2)}$ and the identity \eqref{lower-est}, it follows
\begin{equation}\label{a14}\frac{d}{dt}\|D^s_{\theta}U_n\|_{L^2(\mathbb{T}^2)}
\leq C\left(\|f_0\|_{L^2(\mathbb{T}^2)}+\|D^{s}_{\theta}U_n\|_{L^2(\mathbb{T}^2)}\right)^2,
\end{equation}where the constant $C$ depends on $s$ only.

After letting $\eta(t)=\|f_0\|_{L^2(\mathbb{T}^2)}+\|D^{s}_{\theta}U_n\|_{L^2(\mathbb{T}^2)}$ and 
 \[\tau_0=C^{-1}(\|f_0\|_{L^2(\mathbb{T}^2)}+\|D^{s}_{\theta}f_0\|_{L^2(\mathbb{T}^2)})^{-1},\] \eqref{a14} implies $\eta(t)\leq\frac{1}{C(\tau_0-t)}$ for $ t\in[0,\tau_0)$. Then using the identity \eqref{lower-est}, we obtain 
\begin{equation}\label{b2}\|U_n(t)\|_{L^2(\mathbb{T}^2)}+\|D^s_{\theta}U_n(t)\|_{L^2(\mathbb{T}^2)}\leq\frac{1}{C(\tau_0-t)}\end{equation}
for any $t\in [0,\tau_0)\cap [0,T_n)$ and any $n\in \mathbb{Z}^{+}$, which is exactly \eqref{upper-est}. 

Finally, we let 
\[T=\frac{\tau_0}{2}.\] We will prove that $T<T_n$ for all $n\in \mathbb{Z}$.  In fact,  for any given $n\in \mathbb{N}$,  \eqref{b2} implies that $\|U_n(T)\|_{H^s(\mathbb{T}^2)}<+\infty$.  Then one  may take $U_n(\theta,T)\in H^s(\mathbb{T}^2)$ as the new initial data.  After applying Proposition \ref{prop1} again, there exists at least a small $\epsilon>0$ such that the solution $P_{n}U\in C([0,T+\epsilon);H^{s}(\mathbb{T}^2))$.  Since we have assumed that   $[0,T_n)$ is the maximum existence time interval in Proposition \ref{prop1}, we immediately have $T+\epsilon\leq T_n$,  i.e., $T<T_n$  for any $n\in \mathbb{Z}$.  Therefore,  we have constructed a common  time interval $[0,T]\subset [0,T_n)$ for any $n\in \mathbb{N}$ which satisfies  \eqref{upper-est1}.
\end{proof}

\begin{lem}\textbf{(Modified uniform bounds)}\label{lem4} For any given $n\in \mathbb{Z}^{+}$, $a>1$, $l>0$, and $s>2$,  let $U_{n, a}$ be the solution of the truncated two-dimensional ILW model on the time interval $[0,T]$ with  $T=\frac{\tau_0}{2}$ where $\tau_0$ has been defined in \eqref{T} and the initial  data $f_0\in H^s(\mathbb{T}^2)$,
\begin{equation}\label{trun-2}
\begin{cases}
\partial_tP_nU_{n, a}+\widetilde{\mathcal{T}}_\delta\partial^2_{\omega} P_nU_{n, a}+\frac{1}{\delta}\partial_{\omega}P_nU_{n, a}+P_n(P_nU_{n, a}\partial_{\omega}P_nU_{n, a})=0,\\
P_nU_{n, a}|_{t=0} =P_{a}f_0.
\end{cases}
\end{equation}
Then we have the uniform bound 
\begin{equation}\label{a3}\|P_nU_{n, a}\|_{H^{s+l}(\mathbb{T}^2)}\leq Ca^l\|f_0\|_{H^s (\mathbb{T}^2)},\quad \forall n\in \mathbb{Z}^{+},\quad  l>0, \quad s>2,\end{equation}where the constant $C$ depends on $\|f_0\|_{H^s (\mathbb{T}^2)}$ only. 
\end{lem}
\begin{rem}\label{rem3} Replacing  $f_0$ with $P_{a} f_0$  in \eqref{upper-est}, we immediately have another uniform estimate 
 \begin{align}\label{0b3}\|P_nU_{a}\|_{H^{s+l}(\mathbb{T}^2)}(t)&\leq\frac{1}{\left(\|P_{a}f_0\|_{L^2(\mathbb{T}^2)}+\|D^{s+l}_{\theta}P_{a}f_0\|_{L^2(\mathbb{T}^2)}\right)^{-1}-Ct}\nonumber\\
 &\leq\frac{1}{\left(\|f_0\|_{L^2(\mathbb{T}^2)}+\|D^{s+l}_{\theta}f_0\|_{L^2(\mathbb{T}^2)}\right)^{-1}-Ct}\nonumber\\
 &\leq 2(\|f_0\|_{L^2(\mathbb{T}^2)}+\|D^{s+l}_{\theta}f_0\|_{L^2(\mathbb{T}^2)}),\quad\quad \forall t\in [0,T], \quad \forall l\geq 0,\end{align}
which   is not better than \eqref{a3}, because we will need the explicit dependence on the parameter $a$ in the next subsection to construct several Cauchy sequences.
\end{rem}

 \begin{proof}Because $U_{n,a}$ and $f_0$ are real-valued, as analyzed in the proof of \eqref{upper-est},  both $P_{a}f_0$ and  $P_nU_{n,a}$ are real-valued.  Using the structure of  the ILW model \eqref{trun-2}, i.e., 
 $\partial_tP_nU_{n,a}=-\widetilde{\mathcal{T}}_\delta\partial^2_{\omega} P_nU_{n,a}-\frac{1}{\delta}\partial_{\omega}P_nU_{n,a}-P_n(P_nU_{n,a}\partial_{\omega}P_nU_{n,a})$,  
   it can be directly checked that
\begin{align}\label{a122}&\frac{d}{dt}\|D^{s+l}_{\theta}P_nU_{n,a}\|^2_{L^2(\mathbb{T}^2)}\nonumber\\
=&2\int_{[0,1]^2}D^{s+l}_{\theta}\partial_tP_nU_{n,a}D^{s+l}_{\theta}P_nU_{n,a}d\theta \nonumber\\
=&-2\underbrace{\int_{[0,1]^2}D^{s+l}_{\theta}\widetilde{\mathcal{T}}_\delta\partial^2_{\omega}P_nU_{n,a} D^{s+l}_{\theta}P_nU_{n,a}d\theta-\frac{2}{\delta}\int_{[0,1]^2}D^{s+l}_{\theta}\partial_{\omega}P_nU_{n,a}D^{s+l}_{\theta}P_nU_{n,a}d\theta}_{\text{ Term }  I_3}\nonumber\\
&\quad\quad\underbrace{-2 \int_{[0,1]^2}D^{s+l}_{\theta}(P_nU_{n,a}\partial_{\omega}P_nU_{n,a})D^{s+l}_{\theta}P_nU_{n,a}d\theta}_{\text{Term } I_4}\nonumber\\
&=\text{Term }I_3+\text{Term }I_4.
\end{align}

For Term $ I_3$,  applying \eqref{1a3},  we have
\[\text{Term }I_3=0.\]

For Term $I_4$, after adding and subtracting $P_nU_{n,a}D^{s+l}_{\theta}\partial_{\omega}P_nU_{n,a}$, using the commutator 
\[D^{s+l}_{\theta}(P_nU_{n,a}\partial_{\omega}P_nU_{n,a})- P_nU_{n,a}D^{s+l}_{\theta}\partial_{\omega}P_nU_{n,a}=[D^{s+l}_{\theta},P_nU_{n,a}] \partial_{\omega}P_nU_{n,a},\] \eqref{com2}  in Lemma \ref{commutator-1}, 
 Cauchy-Schwarz inequality, $H^{s_0}(\mathbb{T}^2)\hookrightarrow L^{\infty}(\mathbb{T}^2)$ for $s_0>1$, and the uniform estimate \eqref{0b3},  it follows 
\begin{align*}\text{Term }I_4&=-2\int_{[0,1]^2}\left(D^{s+l}_{\theta}(P_nU_{n,a}\partial_{\omega}P_nU_{n,a})-P_nU_{n,a}D^{s+l}_{\theta}\partial_{\omega}P_nU_{n,a}\right)D^{s+l}_{\theta}P_nU_{n,a}d\theta\\
&\quad-2\int_{[0,1]^2}P_nU_{n,a}D^{s+l}_{\theta}\partial_{\omega}P_nU_{n,a}D^{s+l}_{\theta}P_nU_{n,a}d\theta\\
&=-2\int_{[0,1]^2}[D^{s+l}_{\theta},P_nU_{n,a}]\partial_{\omega}P_nU_{n,a} D^{s+l}_{\theta}P_nU_{n,a}d\theta+\int_{[0,1]^2}\partial_{\omega}P_nU_{n,a}(D^{s+l}_{\theta}P_nU_{n,a})^2d\theta\\
&\leq\| [D^{s+l}_{\theta},P_nU_{n,a}]\partial_{\omega}P_nU_{n,a}\|_{L^2(\mathbb{T}^2)}\|D^{s+l}_{\theta}P_nU_{n,a}\|_{L^2(\mathbb{T}^2)}+\|\partial_{\omega}P_nU_{n,a}\|_{L^{\infty}(\mathbb{T})}\|D^{s+l}_{\theta}P_nU_{n,a}\|^2_{L^2(\mathbb{T}^2)}\\
&\lesssim  \left(\|D^{s+l}_{\theta}P_nU_{n,a}\|_{L^{2}(\mathbb{T}^2)}\|\partial_{\omega}P_nU_{n,a}\|_{H^{s_{0}}(\mathbb{T}^2)}+\|P_nU_{n,a}\|_{H^{s_{0}+1}(\mathbb{T}^2)}\|D^{s+l-1}_{\theta}P_nU_{n,a}\|_{L^{2}(\mathbb{T}^2)}\right)\\
&\quad\quad\times \|D^{s+l}_{\theta}P_nU_{n,a}\|_{L^2(\mathbb{T}^2)}+\|\partial_{\omega}P_nU_{n,a}\|_{H^{s_0}(\mathbb{T})}\|D^{s+l}_{\theta}P_nU_{n,a}\|^2_{L^2(\mathbb{T}^2)}\quad\quad (s_0>1)\\
&\lesssim\|D^{s+l}_{\theta}P_nU_{n,a}\|^2_{L^{2}(\mathbb{T}^2)}\quad\quad (s_0=s-1>1).
\end{align*}

Substituting the estimates of Terms $I_3$ and  $I_4$  into \eqref{a122}, we arrive at
\begin{equation}\label{b00}\frac{d}{dt}\|D^{s+l}_{\theta}P_nU_{n,a}\|^2_{L^2(\mathbb{T}^2)}=\text{Term } I_3+ \text{Term } I_4\lesssim  \|D^{s+l}_{\theta}P_nU_{n,a}\|^2_{L^2(\mathbb{T}^2)}.\end{equation}
After using  a Gronwall's type argument to \eqref{b00} and the fact \[\|D^{s+l}_{\theta}P_nU_{n,a}(\theta,0)\|_{L^2(\mathbb{T}^2)}\leq a^l\|D^{s}_{\theta}f_0\|_{L^2(\mathbb{T}^2)},\] we have 
\begin{equation}\label{b22}\|D^{s+l}_{\theta}P_nU_{n,a}\|_{L^2(\mathbb{T}^2)}(t)\leq\|D^{s+l}_{\theta}P_nU_{n,a}\|_{L^2(\mathbb{T}^2)} (0) \leq C(T)a^l\|D^{s}_{\theta}f_0\|_{L^2(\mathbb{T}^2)}\end{equation}
for any $t\in [0,T]$.  Then we immediately get  \eqref{a3}  after combining \eqref{b22}, the conserved quantity \eqref{lower-est} and  $\|P_af_0\|_{L^2(\mathbb{T}^2)}\leq a^l\|f_0\|_{L^2(\mathbb{T}^2)}$ for $a>1$ and $l>0$.
\end{proof}

\subsection{Several Cauchy sequences in $H^{s}(\mathbb{T}^2)$}
 In this subsection, we aim to select  a part of elements from the  double sequence
$(P_nU_{n,a})_{n,a\geq 1}$ such that their difference  is  small in $H^s(\mathbb{T}^2)$,  i.e.,
\[\|P_nU_{n,a}-P_mU_{m,b}\|_{H^s(\mathbb{T}^2)} \text{ with some restrictions on  $(n,m)$ and $(a,b)$},\]
where $P_n$ is the projection operator which has been defined in  \eqref{proj-1} and $U_{n,a}$ represents the solution to the two dimensional degenerate ILW equation
\begin{equation}
\begin{cases}\partial_tP_nU+\widetilde{\mathcal{T}}_\delta\partial^2_{\omega} P_nU+\frac{1}{\delta}\partial_{\omega}P_nU+P_n(P_nU\partial_{\omega}P_nU)=0,\\
P_nU|_{t=0} =P_{a}f_0,
\end{cases}
\end{equation}
with the initial data  $f_0\in H^s(\mathbb{T}^2)$. Observe that the set \(\mathcal{U}:=\{P_af_0: a \geqslant 0\} \cup \{f_0\}\) is a complete and totally bounded subset of \(H^s(\mathbb{T}^2)\) by the uniform bound, and hence compact. Therefore, by Proposition \ref{l2esti}, the doubly-indexed sequence \((U_{n,a})_{n,a\geq 1}\) is well-defined on a common time interval, say \([0,T]\), where \(T=\frac{\tau_0}{2}\) and \(\tau_0=C^{-1}(\|f_0\|_{L^2(\mathbb{T}^2)}+\|D^{s}_{\theta}f_0\|_{L^2(\mathbb{T}^2)})^{-1}\).

In order to represent clearly the equation structure of \begin{equation}\label{dif1}W=P_nU_{n,a}-P_mU_{m,b},\end{equation}
after letting 
\[\Phi=P_nU_{n,a},\quad\quad  \Psi=P_mU_{m,b}\] be the unique solution of the ILW equation
  \begin{equation}\label{sol-a}
\begin{cases}\partial_t\Phi+\tilde{\mathcal{T}}_\delta\partial^2_{\omega} \Phi+\frac{1}{\delta}\partial_{\omega}\Phi+P_n(\Phi \partial_{\omega}\Phi)=0,\\
\Phi|_{t=0} =P_{a}f_0,
\end{cases}
\end{equation}
 and 
  \begin{equation}\label{sol-b}
\begin{cases}\partial_t\Psi+\tilde{\mathcal{T}}_\delta\partial^2_{\omega} \Psi+\frac{1}{\delta}\partial_{\omega}\Psi+P_m(\Psi\partial_{\omega}\Psi)=0,\\
\Psi|_{t=0} =P_{b}f_0,
\end{cases}
\end{equation}respectively, it can be directly checked that $W=P_nU_{n,a}-P_mU_{m,b}=\Phi-\Psi$ solves the following ILW equation
\begin{equation}\label{trun-4}
\begin{cases}\partial_t W+\widetilde{\mathcal{T}}_\delta\partial^2_{\omega} W+\frac{1}{\delta}\partial_{\omega}W+(P_n-P_m) (\Phi \partial_{\omega}\Phi)+P_m(W\partial_{\omega}\Phi)+P_m(\Psi\partial_{\omega}W)=0,\\
W|_{t=0} =P_{a}f_0-P_{b}f_0.
\end{cases}
\end{equation}

\begin{prop}\textbf{(Lower-order Cauchy sequence)} \label{Pro-Cauchy0}Let $s>2$, $m, n \in \mathbb{N}$ and $a,b>0$.  For any $t\in [0,T]$ where $T=2^{-1}C^{-1}\left(\|f_0\|_{L^2(\mathbb{T}^2)}+\|D^{s}_{\theta}f_0\|_{L^2(\mathbb{T}^2)}\right)^{-1}$, we have 
 \begin{equation}\label{Cauchy-1}
\sup_{t\in [0,T]}\|(P_nU_{n,a}-P_mU_{m,b})(t)\|_{L^{2}(\mathbb{T}^2)} \lesssim \frac{1}{m}+\max \{\frac{1}{n},\frac{1}{m}\}^{s-2}+\|P_{a}f_0-P_{b}f_0\|_{L^{2}(\mathbb{T}^2)}, \end{equation}where the implicit constant does not depend on $n$ or $m$, but only depends on the uniform  time $T$ and $\|f_0\|_{H^s(\mathbb{T}^2)}$.
\end{prop}

\begin{proof} Since $W=P_nU_{n,a}-P_mU_{m,b}=\Phi-\Psi$ solves \eqref{trun-4} with $\Phi=P_nU_{n,a}$ and $ \Psi=P_mU_{m,b}$ solving \eqref{sol-a} and \eqref{sol-b}, respectively, after multiplying \eqref{trun-4} by $2W$ and integrating over $\mathbb{T}^2$, it follows
\begin{align}\label{b1}
\frac{d}{dt}\|W\|^2_{L^{2}(\mathbb{T}^2)}=&\underbrace{2\int_{[0,1]^2}\left(\widetilde{\mathcal{T}}_\delta\partial^2_{\omega} W+\frac{1}{\delta}\partial_{\omega}W\right)Wd\theta}_{\text{ Term } I_5}+\underbrace{2\int_{[0,1]^2}(P_n-P_m) (\Phi \partial_{\omega}\Phi)Wd\theta}_{\text{ Term } I_6}\nonumber\\
&\quad+\underbrace{2\int_{[0,1]^2}P_m(W\partial_{\omega}\Phi)Wd\theta}_{\text{ Term } I_7}+\underbrace{2\int_{[0,1]^2}P_m(\Psi\partial_{\omega}W)Wd\theta}_{\text{ Term } I_8}.
\end{align}

For Term $I_5$, using \eqref{1a3}, we have 
\[\text{ Term } I_5=0.\]

For Term $I_6$, using Lemma \ref{decayrate},  Cauchy-Schwarz inequality, and Proposition \ref{l2esti}, we have
\begin{align*}|\text{Term } I_6|&\lesssim \|(P_n-P_m) (\Phi \partial_{\omega}\Phi)\|_{L^2(\mathbb{T}^2)}\|W\|_{L^2(\mathbb{T}^2)}\nonumber\\
&\lesssim \max \{1 / n, 1 / m\}^l\|D_{\theta}^l(\Phi \partial_{\omega}\Phi)\|_{L^2(\mathbb{T}^2)}\|W\|_{L^2(\mathbb{T}^2)}\quad\quad (l>0)\nonumber\\
&\lesssim \max \{1 / n, 1 / m\}^{s-1}\|\Phi \partial_{\omega}\Phi\|_{H^{s-1}(\mathbb{T}^2)}\|W\|_{L^2(\mathbb{T}^2)}\quad (\text{choosing } l=s-1>1)\nonumber\\
&\lesssim \max \{1 / n, 1 / m\}^{s-1}\|\Phi \|^2_{H^{s}(\mathbb{T}^2)}\|W\|_{L^2(\mathbb{T}^2)}\nonumber\\
&\lesssim \max \{1 / n, 1 / m\}^{s-1}\|W\|_{L^2(\mathbb{T}^2)}.
 \end{align*}
 
For Term $I_7$, using Cauchy-Schwarz inequality,  $H^{1+\epsilon}(\mathbb{T}^2)\hookrightarrow L^{\infty}(\mathbb{T}^2)$ where $\epsilon>0$, and Proposition \ref{l2esti}, we have
\begin{align*}|\text{Term } I_7|&\lesssim \|P_m(W\partial_{\omega}\Phi)\|_{L^2(\mathbb{T}^2)}\|W\|_{L^2(\mathbb{T}^2)}\nonumber\\
&\lesssim \|W\partial_{\omega}\Phi\|_{L^2(\mathbb{T}^2)}\|W\|_{L^2(\mathbb{T}^2)}\nonumber\\
&\lesssim \|\Phi\|_{H^{s}(\mathbb{T}^2)}\|W\|^2_{L^2(\mathbb{T}^2)}\quad (s>2)\nonumber\\
&\lesssim \|W\|^2_{L^2(\mathbb{T}^2)}.
 \end{align*}

For Term $I_8$,  after adding and substracting the term $\int_{[0,1]^2}\Psi\partial_{\omega}W Wd\theta$,  applying the second item in Lemma \ref{decayrate} by letting $l=1$, using integration by parts on the torus $\mathbb{T}^2$,  the embedding $H^{1+\epsilon}(\mathbb{T}^2)\hookrightarrow L^{\infty}(\mathbb{T}^2)$ where $\epsilon>0$, and Proposition \ref{l2esti},  it follows
\begin{align*}|\text{ Term } I_8|&=2|\int_{[0,1]^2}[P_m(\Psi\partial_{\omega}W)-\Psi\partial_{\omega}W]Wd\theta+2 \int_{[0,1]^2}\Psi\partial_{\omega}WW d\theta|\nonumber\\
&\leq 2|\int_{[0,1]^2}[P_m(\Psi\partial_{\omega}W)-\Psi\partial_{\omega}W]Wd\theta|+ |\int_{[0,1]^2}\partial_{\omega}\Psi W^2 d\theta|\nonumber\\
&\lesssim \|P_m(\Psi\partial_{\omega}W)-\Psi\partial_{\omega}W\|_{L^{2}(\mathbb{T}^2)}\|W\|_{L^2(\mathbb{T}^2)}+\|\partial_{\omega}\Psi\|_{L^{\infty}(\mathbb{T}^2)}\|W\|^2_{L^2(\mathbb{T}^2)}\nonumber\\
&\lesssim \frac{1}{m} \|\Psi\partial_{\omega}W\|_{H^1(\mathbb{T}^2)}\|W\|_{L^2(\mathbb{T}^2)}+\|\partial_{\omega}\Psi\|_{L^{\infty}(\mathbb{T}^2)}\|W\|^2_{L^2(\mathbb{T}^2)}\\
&\lesssim  \frac{1}{m} \|\Psi\|_{H^s(\mathbb{T}^2)}\|W\|_{H^s(\mathbb{T}^2)}\|W\|_{L^2(\mathbb{T}^2)}+\|\Phi\|_{H^{s}(\mathbb{T}^2)}\|W\|^2_{L^2(\mathbb{T}^2)}\quad (s>2)\nonumber\\
&\lesssim \frac{1}{m}\|W\|_{L^2(\mathbb{T}^2)}+\|W\|^2_{L^2(\mathbb{T}^2)}.
 \end{align*}

Combining the estimates of Terms $I_j$ where $j=5,6,7,8$, it follows 
\[\frac{d}{dt} \|W\|^2_{L^{2}(\mathbb{T}^2)}\lesssim \left(\frac{1}{m}+\max \{\frac{1}{n}, \frac{1}{m}\}^{s-1}\right)\|W\|_{L^2(\mathbb{T}^2)}+\|W\|^2_{L^2(\mathbb{T}^2)},
\]which becomes
\begin{equation}\label{b3}\frac{d}{dt}\|W\|_{L^{2}(\mathbb{T}^2)} \lesssim \frac{1}{m}+\max \{\frac{1}{n}, \frac{1}{m}\}^{s-1}+\|W\|_{L^2(\mathbb{T}^2)}.
\end{equation} Then, using Gronwall's inequality, it  yields
\[\|W(t)\|_{L^{2}(\mathbb{T}^2)} \leq e^{Ct}\left(\|P_af_0-P_bf_0\|_{L^2(\mathbb{T}^2)}+\frac{1}{m}+\max \{\frac{1}{n}, \frac{1}{m}\}^{s-1}\right),\quad \forall t\in [0,T], \] which implies \eqref{Cauchy-1}.
\end{proof}

\begin{prop}\textbf{(Higher-order Cauchy sequence)}\label{Pro-Cauchy1} For any given small $\epsilon>0$, $s\geq  2+\epsilon$, $m, n \in \mathbb{N}$ and $a,b>0$.  Assume 
\begin{equation}\label{c5} 1\ll n<m,\end{equation}
\begin{equation}\label{c6} 1\ll a<\min\{b, n^{\frac{1-\epsilon}{2}}, n^{\frac{1}{s}-\epsilon}, n^{1-\frac{2}{s}-\epsilon}\},\end{equation}
\begin{equation}\label{c7} 0<\epsilon<\min\{\frac{1}{s}, 1-\frac{2}{s},s-2\}.\end{equation}
 For any $t\in [0,T]$ where $T=2^{-1}C^{-1}\left(\|f_0\|_{L^2(\mathbb{T}^2)}+\|D^{s}_{\theta}f_0\|_{L^2(\mathbb{T}^2)}\right)^{-1}$,  we have 
 \begin{equation}\label{Cauchy-2}\sup_{t\in [0,T]}\|(P_nU_{n,a}-P_mU_{m,b})(t)\|_{H^{s}(\mathbb{T}^2)} =o_{n,m,a,b\to\infty}(1), \end{equation}
where the notation $o_{n,m,a,b\to\infty}(1)$ denotes a quantity that tends to zero as $n,m,a,b\to\infty$ under the constraints \eqref{c5}-\eqref{c7}.  In addition,  the implicit constant in \eqref{Cauchy-2} does not depend on $n$, $m$, $a$ or $b$, but only depends on the uniform time $T$ and $\|f_0\|_{H^s(\mathbb{T}^2)}$.
\end{prop}

 \begin{proof} Since $W=P_nU_{n,a}-P_mU_{m,b}=\Phi-\Psi$ solves \eqref{trun-4} with $\Phi=P_nU_{n,a}$ and $ \Psi=P_mU_{m,b}$ solving \eqref{sol-a} and \eqref{sol-b}, respectively, after multiplying $D^s_{\theta}W$ on both sides of \eqref{trun-4} and integrating over $\mathbb{T}^2$, it follows
\begin{align}\label{b4}
\frac{d}{dt}&\|D^s_{\theta}W\|^2_{L^{2}(\mathbb{T}^2)}\nonumber\\
&=\underbrace{2\int_{[0,1]^2}\left(D^s_{\theta}\widetilde{\mathcal{T}}_\delta\partial^2_{\omega} W+D^s_{\theta}\frac{1}{\delta}\partial_{\omega}W\right)D^s_{\theta}Wd\theta}_{\text{ Term } I_9}+\underbrace{2\int_{[0,1]^2}(P_n-P_m)D^s_{\theta} (\Phi \partial_{\omega}\Phi)D^s_{\theta}Wd\theta}_{\text{ Term } I_{10}}\nonumber\\
&\quad+\underbrace{2\int_{[0,1]^2}D^s_{\theta}P_m(W\partial_{\omega}\Phi)D^s_{\theta}Wd\theta}_{\text{ Term } I_{11}}+\underbrace{2\int_{[0,1]^2}D^s_{\theta}P_m(\Psi\partial_{\omega}W)D^s_{\theta}Wd\theta}_{\text{ Term } I_{12}}.
\end{align}

For Term $I_9$, using the fact $D^s_{\theta}\partial_{\omega}=\partial_{\omega}D^s_{\theta}$ and  \eqref{1a3}, we directly have 
\[\text{ Term } I_9=0.\]

Observing that we will encounter the difficult terms $D^s_{\theta}P_m(W\partial_{\omega}\Phi)$ and $D^s_{\theta}P_m(\Psi\partial_{\omega}W)$  in Terms $I_{10}$ and $I_{11}$,  we need to  prepare the following estimates for
\[\|D_{\theta}^{s+l}(\Phi \partial_{\omega}\Phi)\|_{L^2(\mathbb{T}^2)},\quad \|D_{\theta}^{s}(W \partial_{\omega}\Phi)\|_{L^2(\mathbb{T}^2)}. \]

Recalling Lemma \ref{lem4} and $\Phi=P_nU_{n,a}$, it follows 
\[\|\Phi\|_{H^{s+l}(\mathbb{T}^2)}=\|P_nU_{n,a}\|_{H^{s+l}(\mathbb{T}^2)}\lesssim a^{l}\|f_0\|_{H^{s}(\mathbb{T}^2)},\quad \forall s,l>0.\]
Recalling Proposition \ref{l2esti},  the embedding $H^{1+\epsilon}(\mathbb{T}^2)\hookrightarrow L^{\infty}(\mathbb{T}^2)$ where $\epsilon>0$ and \eqref{0b3}, we  have 
\begin{align}\label{b5}
\|&D_{\theta}^{s+l}(\Phi \partial_{\omega}\Phi)\|_{L^2(\mathbb{T}^2)}\nonumber\\
&= \|[D_{\theta}^{s+l},\Phi] \partial_{\omega}\Phi+\Phi D^{s+l}_{\theta}\partial_{\omega}\Phi\|_{L^2(\mathbb{T}^2)}\nonumber\\
&\lesssim \|D_{\theta}^{s+l}\Phi\|_{L^{2}(\mathbb{T}^2)}\|\partial_{\omega}\Phi\|_{H^{s_{0}}(\mathbb{T}^2)}+\|\Phi\|_{H^{s_{0}+1}(\mathbb{T}^2)}\|D^{s+l-1}_{\theta}\partial_{\omega}\Phi\|_{L^{2}(\mathbb{T}^2)}\quad (s_0>1)\nonumber\\
&\quad +\|\Phi\|_{L^{\infty}(\mathbb{T}^2)}\|D^{s+l}_{\theta}\partial_{\omega}\Phi\|_{L^2(\mathbb{T}^2)}\nonumber\\
&\lesssim \|\Phi\|_{H^{s+l+1}(\mathbb{T}^2)}\|\Phi\|_{H^{s}(\mathbb{T}^2)}\quad\quad ( s_0=s-1>1)\nonumber\\
&\lesssim a^{l+1}\|f_0\|_{H^{s}(\mathbb{T}^2)}\|U_{n,a}\|_{H^{s}(\mathbb{T}^2)}\nonumber\\
&\lesssim a^{l+1}.
\end{align}
Repeating a similar argument as above and  using the interpolation $[L^2,H^{s}]_{\frac{s-1}{s}}=H^{s-1}$, we have 
\begin{align}\label{b6}
\|&D_{\theta}^{s}(W \partial_{\omega}\Phi)\|_{L^2(\mathbb{T}^2)}\nonumber\\
&= \|[D_{\theta}^{s},W] \partial_{\omega}\Phi+W D^{s}_{\theta}\partial_{\omega}\Phi\|_{L^2(\mathbb{T}^2)}\nonumber\\
&\lesssim  \|D_{\theta}^{s}W\|_{L^{2}(\mathbb{T}^2)}\|\partial_{\omega}\Phi\|_{H^{s_{0}}(\mathbb{T}^2)}+\|W\|_{H^{s_{0}+1}(\mathbb{T}^2)}\|D^{s-1}_{\theta}\partial_{\omega}\Phi\|_{L^{2}(\mathbb{T}^2)}\quad (s_0>1)\nonumber\\
&\quad +\|W\|_{L^{\infty}(\mathbb{T}^2)}\|D^{s}_{\theta}\partial_{\omega}\Phi\|_{L^2(\mathbb{T}^2)}\nonumber\\
&\lesssim \|W\|_{H^{s}(\mathbb{T}^2)}\|\Phi\|_{H^{s}(\mathbb{T}^2)}+\|W\|_{H^{s-1}(\mathbb{T}^2)}\|\Phi\|_{H^{s+1}(\mathbb{T}^2)}\quad (s_0=s-1>1)
\nonumber\\
&\lesssim  \|W\|_{L^{2}(\mathbb{T}^2)}+\|D^s_{\theta}W\|_{L^{2}(\mathbb{T}^2)}+ a\|W\|^{\frac{1}{s}}_{L^{2}(\mathbb{T}^2)}\|W\|^{1-\frac{1}{s}}_{H^{s}(\mathbb{T}^2)}\nonumber\\
&\lesssim  \|W\|_{L^{2}(\mathbb{T}^2)}+\|D^s_{\theta}W\|_{L^{2}(\mathbb{T}^2)}+ a\|W\|^{\frac{1}{s}}_{L^{2}(\mathbb{T}^2)}.
\end{align}

For Term $I_{10}$,  using Lemma \ref{decayrate},  Cauchy-Schwarz inequality, \eqref{b5}, and \eqref{upper-est}, for any given $l>0$, we have
\begin{align*}|\text{Term} I_{10}|&\leq 2\|(P_n-P_m) D^s_{\theta}(\Phi \partial_{\omega}\Phi)\|_{L^2(\mathbb{T}^2)}\|D^s_{\theta}W\|_{L^2(\mathbb{T}^2)}\nonumber\\
&\leq 2\max \{\frac{1}{n},\frac{1}{m}\}^l\|D_{\theta}^{s+l}(\Phi \partial_{\omega}\Phi)\|_{L^2(\mathbb{T}^2)}\|D^s_{\theta}W\|_{L^2(\mathbb{T}^2)}\quad (l>0)\nonumber\\
&\lesssim \max \{\frac{1}{n},\frac{1}{m}\}^{l}a^{l+1}\|D^s_{\theta}W\|_{L^2(\mathbb{T}^2)}\nonumber\\
&\lesssim  \max \{\frac{1}{n},\frac{1}{m}\}a^{2}\|D^s_{\theta}W\|_{L^2(\mathbb{T}^2)}, \quad (l=1).
 \end{align*}
 
For Term $I_{11}$, using Cauchy-Schwarz inequality and \eqref{b6}, we have
\begin{align}\label{y111}|\text{Term} I_{11}|&=|2\int_{[0,1]^2}D^s_{\theta}P_m(W\partial_{\omega}\Phi)D^s_{\theta}Wd\theta|\nonumber\\
&\leq 2\|P_mD_{\theta}^{s}(W\partial_{\omega}\Phi)\|_{L^2(\mathbb{T}^2)}\|D_{\theta}^{s}W\|_{L^2(\mathbb{T}^2)}\nonumber\\
&\lesssim \left(\|W\|_{L^{2}(\mathbb{T}^2)}+\|D^s_{\theta}W\|_{L^{2}(\mathbb{T}^2)}+ a\|W\|^{\frac{1}{s}}_{L^{2}(\mathbb{T}^2)} \right)\|D_{\theta}^{s}W\|_{L^2(\mathbb{T}^2)}\nonumber\\
&\lesssim \|W\|_{L^{2}(\mathbb{T}^2)}\|D_{\theta}^{s}W\|_{L^2(\mathbb{T}^2)}+ a\|W\|^{\frac{1}{s}}_{L^{2}(\mathbb{T}^2)}\|D_{\theta}^{s}W\|_{L^2(\mathbb{T}^2)}+\|D^s_{\theta}W\|^2_{L^{2}(\mathbb{T}^2)}.
\end{align}

For Term $I_{12}$,  after adding $2\int_{[0,1]^2}\Psi D^s_{\theta}\partial_{\omega}W D^s_{\theta}Wd\theta$ and reducing the same term,  using Lemma \ref{commutator-1}, the fact 
\[P_mW=P_mP_nU_{n,a}-P_mP_{m}U_{m,b}=P_nU_{n,a}-P_{m}U_{m,b}=W\quad  \text{ if } n<m,\] and integration by parts on the torus $\mathbb{T}^2$ as well as  Cauchy-Schwarz inequality,  it follows
\begin{align}\label{y11}|\text{Term}I_{12}|&=|2\int_{[0,1]^2}D^s_{\theta}P_m(\Psi\partial_{\omega}W)D^s_{\theta}Wd\theta|\nonumber\\
&=2|\int_{[0,1]^2}(D^s_{\theta}(\Psi\partial_{\omega}W)-\Psi D^s_{\theta}\partial_{\omega}W)P_mD^s_{\theta}Wd\theta+2 \int_{[0,1]^2}\Psi D^s_{\theta} \partial_{\omega}WP_mD^s_{\theta}W d\theta|\nonumber\\
&\leq 2|\int_{[0,1]^2}\left([D^s_{\theta},\Psi]\partial_{\omega}W\right)P_mD^s_{\theta}Wd\theta|+ |\int_{[0,1]^2}\partial_{\omega}\Psi (P_mD^s_{\theta}W)^2 d\theta|\nonumber\\
&\lesssim \left(\|\Psi\|_{H^s(\mathbb{T}^2)}\|\partial_{\omega}W\|_{H^{s_0}(\mathbb{T}^2)}+\|\Psi\|_{H^{s_0+1}(\mathbb{T}^2)}\|D^{s-1}_{\theta}\partial_{\omega}W\|\right)\|D^s_{\theta}W\|_{L^2(\mathbb{T}^2)}\nonumber\\
&\quad\quad +\|\partial_{\omega}\Phi\|_{L^{\infty}(\mathbb{T}^2)}\|D^s_{\theta}W\|^2_{L^2(\mathbb{T}^2)}\nonumber\\
&\lesssim \|\Psi\|_{H^s(\mathbb{T}^2)}\|W\|_{H^{s}(\mathbb{T}^2)}\|D^s_{\theta}W\|_{L^2(\mathbb{T}^2)}+\|\Phi\|_{H^{s}(\mathbb{T}^2)}\|D^s_{\theta}W\|^2_{L^2(\mathbb{T}^2)}\quad\quad(s_0=s-1>1)\nonumber\\
&\lesssim \|W\|_{L^2(\mathbb{T}^2)}\|D^s_{\theta}W\|_{L^2(\mathbb{T}^2)}+\|D^s_{\theta}W\|^2_{L^2(\mathbb{T}^2)}.
 \end{align}

Combining the estimates of Terms $I_j$ where $j=9, 10, 11, 12$, it follows 
\begin{equation}\label{b7}
\begin{split}
\frac{d}{dt}\|D^s_{\theta}W\|^2_{L^{2}(\mathbb{T}^2)}
&\lesssim  \max \{\frac{1}{n},\frac{1}{m}\}a^{2}\|D^s_{\theta}W\|_{L^2(\mathbb{T}^2)}+\|W\|_{L^{2}(\mathbb{T}^2)}\|D_{\theta}^{s}W\|_{L^2(\mathbb{T}^2)}\\
&\quad+ a\|W\|^{\frac{1}{s}}_{L^{2}(\mathbb{T}^2)}\|D_{\theta}^{s}W\|_{L^2(\mathbb{T}^2)}
+\|D^s_{\theta}W\|^2_{L^{2}(\mathbb{T}^2)},
\end{split}
\end{equation}
which becomes
\begin{align}\label{b8}\frac{d}{dt}\|D^s_{\theta}W\|_{L^{2}(\mathbb{T}^2)} \lesssim  \max \{\frac{1}{n},\frac{1}{m}\}a^{2}+\|W\|_{L^{2}(\mathbb{T}^2)}+ a\|W\|^{\frac{1}{s}}_{L^{2}(\mathbb{T}^2)}+\|D^s_{\theta}W\|_{L^{2}(\mathbb{T}^2)}.
\end{align} 
Recalling Proposition \ref{Pro-Cauchy0}, we have proved 
 \[\sup_{t\in [0,T]}\|W(t)\|_{L^{2}(\mathbb{T}^2)} \lesssim \frac{1}{m}+\max \{\frac{1}{n},\frac{1}{m}\}^{s-2}+\|P_{a}f_0-P_{b}f_0\|_{L^{2}(\mathbb{T}^2)}. \]
An application of the second item in  Lemma \ref{decayrate} yields
\[\|P_{a}f_0-P_{b}f_0\|_{L^{2}(\mathbb{T}^2)}\leq \|P_{a}f_0-f_0\|_{L^{2}(\mathbb{T}^2)}+\|f_0-P_{b}f_0\|_{L^{2}(\mathbb{T}^2)}\leq o(a^{-s})+o(b^{-s}),\] where the notation $o(a^{-s})$ in the sequel means a quantity that decays faster than $a^{-s}$ as $a\to\infty$.

 Substituting them into \eqref{b8}, it follows 
\begin{align}\label{b9}\frac{d}{dt}\|D^s_{\theta}W\|_{L^{2}(\mathbb{T}^2)} &\lesssim  \max \{\frac{1}{n},\frac{1}{m}\}a^{2}+\frac{1}{m}+\max \{\frac{1}{n},\frac{1}{m}\}^{s-2}+o(a^{-s})+o(b^{-s})\nonumber\\
&\quad\quad+ a\left(\frac{1}{m}+\max \{\frac{1}{n},\frac{1}{m}\}^{s-2}+o(a^{-s})+o(b^{-s}) \right)^{\frac{1}{s}}+\|D^s_{\theta}W\|_{L^{2}(\mathbb{T}^2)}.
\end{align} 
For any given sufficiently small $\epsilon\in (0,1)$,   after further requiring
\[1<n<m,\quad s\geq 2+\epsilon, \]
\begin{equation}\label{c1} 0<a\leq \min\{n^{\frac{1-\epsilon}{2}}, n^{\frac{1}{s}-\epsilon}, n^{1-\frac{2}{s}-\epsilon}\}, \end{equation} 
which makes 
\[  \max \{\frac{1}{n},\frac{1}{m}\}a^{2}+\frac{1}{m}+\max \{\frac{1}{n},\frac{1}{m}\}^{s-2}\lesssim n^{-\epsilon},\]
\[ a(\frac{1}{m}+\max \{\frac{1}{n},\frac{1}{m}\}^{s-2} )^{\frac{1}{s}}\lesssim n^{-\epsilon}.\]
We can continue to estimate from \eqref{b9} and obtain that
\begin{align}\label{c2}\frac{d}{dt}\|D^s_{\theta}W\|_{L^{2}(\mathbb{T}^2)} &\lesssim n^{-\epsilon}+o(a^{-s})+o(b^{-s})+ a\left(o(a^{-s})+o(b^{-s}) \right)^{\frac{1}{s}}+\|D^s_{\theta}W\|_{L^{2}(\mathbb{T}^2)}.
\end{align} 

Next, if 
\begin{equation}\label{cond2}1<a<b,\quad 0<\epsilon<\min\{\frac{1}{s}, 1-\frac{2}{s}\},\end{equation}
we can choose a  sufficiently large $a\gg1$ which still satisfying \eqref{c1} and a sufficiently large $n\gg 1$ such that 
\[n^{-\epsilon}\backsim o(a^{-s})\backsim o(b^{-s})\backsim  a(o(a^{-s})+o(b^{-s}))^{\frac{1}{s}}\backsim o_{n,m,a,b\to\infty}(1),\] 
substituting this into \eqref{c2},  we deduce that
\begin{align}\label{c3}\frac{d}{dt}\|D^s_{\theta}W\|_{L^{2}(\mathbb{T}^2)} &\lesssim o_{n,m,a,b\to\infty}(1)+\|D^s_{\theta}W\|_{L^{2}(\mathbb{T}^2)}.
\end{align} 
Recalling \eqref{b3} and the above restrictions on $n,m,a,b$, we also have 
\begin{equation}\label{c4}\frac{d}{dt}\|W\|_{L^{2}(\mathbb{T}^2)} \lesssim o_{n,m,a,b\to\infty}(1)+\|W\|_{L^2(\mathbb{T}^2)}.
\end{equation}
Therefore, combining \eqref{c3} and \eqref{c4}, using Gronwall's inequality as well as $\|P_af_0-P_bf_0\|_{H^s(\mathbb{T}^2)}\leq \|P_af_0-f_0\|_{H^s(\mathbb{T}^2)}+\|f_0-P_bf_0\|_{H^s(\mathbb{T}^2)}\lesssim o(1)$, it  follows
\begin{align*}\|W(t)\|_{L^{2}(\mathbb{T}^2)}+\|D^s_{\theta}W(t)\|_{L^{2}(\mathbb{T}^2)}& \lesssim e^{t}\left(\|P_af_0-P_bf_0\|_{H^s(\mathbb{T}^2)}+o_{n,m,a,b\to\infty}(1)\right)\nonumber\\
& \lesssim e^{t}o_{n,m,a,b\to\infty}(1),\quad \forall t\in [0,T], 
\end{align*}which implies \eqref{Cauchy-2}.
\end{proof}

Proposition~\ref{Pro-Cauchy1} establishes the convergence of the truncated solutions for a fixed initial datum, but this alone is insufficient to derive the continuity of the data-to-solution map. To this end, we prove Proposition~\ref{Pro-Cauchy2} below, which extends the aforementioned convergence to the continuous dependence on the initial data over compact sets, thereby laying the foundation for the proof of continuity in the well-posedness theory in  Section \ref{sect:proth1}.

\begin{prop}\textbf{(Continuity of the truncated solution map)}\label{Pro-Cauchy2}  Let $U_0,V_0\in \mathcal{K}\subset H^s(\mathbb{T}^2)$ where $\mathcal{K}$ is compact in $H^s(\mathbb{T}^2)$.   For any given small $\eta>0$, $\epsilon>0$, $s\geq  2+\epsilon$, $m, n \in \mathbb{N}$ and $a>0$, we assume that  
\begin{equation}\label{c10} 0<\epsilon<\min\{\frac{1}{s}, 1-\frac{2}{s}\},\end{equation}
\begin{equation}\label{c8} 1<n \leq m,\end{equation}
\begin{equation}\label{c9} 1< a\leq \min\{ n^{\frac{1-\epsilon}{2}}, n^{\frac{1}{s}-\epsilon}, n^{1-\frac{2}{s}-\epsilon}\},\end{equation}
whenever $n$ is large enough to satisfy
\[n\geq\max\{ 4^{\frac{1}{\epsilon}}T^{\frac{1}{\epsilon}}e^{\frac{C_1T}{\epsilon}}\eta^{-\frac{1}{\epsilon}},4^{\frac{1}{\epsilon}}C^{\frac{1}{\epsilon}}_1\eta^{-\frac{1}{\epsilon}}\}\gg 1,\]
\[ T:=2^{-1}C^{-1}(\max_{f\in \mathcal{K}}\|f\|_{L^2(\mathbb{T}^2)}+\max_{f\in \mathcal{K}}\|D^s_{\theta}f\|_{L^2(\mathbb{T}^2)})^{-1}.\]
Let $U_{n,a}$ and $V_{m,a}$ be the solution to the system
\begin{eqnarray*}
\left\{
\begin{array}{llll}\partial_tP_nU+\widetilde{\mathcal{T}}_\delta\partial^2_{\omega} P_nU+\frac{1}{\delta}\partial_{\omega}P_nU+P_n(P_nU\partial_{\omega}P_nU)=0,\\
P_nU|_{t=0} =P_{a}U_0,
\end{array}
\right.
\end{eqnarray*}
 and 
 \begin{eqnarray*}
\left\{
\begin{array}{llll}\partial_tP_mV+\widetilde{\mathcal{T}}_\delta\partial^2_{\omega} P_mV+\frac{1}{\delta}\partial_{\omega}P_mV+P_m(P_mV\partial_{\omega}P_mV)=0,\\
P_mV|_{t=0} =P_{a}V_0,
\end{array}
\right.
\end{eqnarray*}
 respectively.   Then
   \[P_nU_{n,a},\quad P_mV_{m,a}\in C([0,T]; H^s(\mathbb{T}^2)).\]
Furthermore,  there exists $\widetilde{\eta}=\min\{\frac{\eta}{4}e^{-C_1T},\frac{\eta}{4C_1},n^{-1}\}>0$, such that if $\|U_0-V_0\|_{H^s(\mathbb{T}^2)}< \widetilde{\eta}$,  then
\begin{equation}\label{c11}
\sup_{t\in [0,T]}\|P_nU_{n,a}-P_mV_{m,a}\| _{H^s(\mathbb{T}^2)}(t)< \eta. 
\end{equation}
\end{prop}

\begin{proof} For any given $n, m\in \mathbb{Z}^{+}$, from Proposition \ref{prop1}, there exist $T_n, T_m\in \mathbb{R}^{+}$ such that $P_nU_{n,a}\in C([0,T_n]; H^s(\mathbb{T}^2))$ and $P_mV_{m,a}\in C([0,T_m]; H^s(\mathbb{T}^2))$.  Applying Proposition \ref{l2esti},  one can set \[T_n=2^{-1}C^{-1}(\|P_{a}U_0\|_{L^2(\mathbb{T}^2)}+\|D^{s}_{\theta}P_{a}U_0\|_{L^2(\mathbb{T}^2)} )^{-1},\]
\[T_m=2^{-1}C^{-1}(\|P_{a}V_0\|_{L^2(\mathbb{T}^2)}+\|D^{s}_{\theta}P_{a}V_0\|_{L^2(\mathbb{T}^2)} )^{-1}.\] Due to the assumption  $U_0,V_0\in \mathcal{K}\subset H^s(\mathbb{T}^2)$ where $\mathcal{K}$ is compact in $H^s(\mathbb{T}^2)$, one immediately has
\[T_n, T_m\geq T:=2^{-1}C^{-1}(\max_{f\in \mathcal{K}}\|f\|_{L^2(\mathbb{T}^2)}+\max_{f\in \mathcal{K}}\|D^s_{\theta}f\|_{L^2(\mathbb{T}^2)})^{-1}.\]

Next, we aim to prove \eqref{c11}.  

Recalling Proposition \ref{Pro-Cauchy0}, we have that 
\begin{equation}\label{c12}
\sup_{t\in [0,T]}\|(P_nU_{n,a}-P_mU_{m,a})(t)\|_{L^{2}(\mathbb{T}^2)} \lesssim \frac{1}{m}+\max \{\frac{1}{n},\frac{1}{m}\}^{s-2}+\|P_{a}U_0-P_{a}V_0\|_{L^{2}(\mathbb{T}^2)}. \end{equation}
On the other hand, we use the estimates from  \eqref{b4} to \eqref{b8} in the proof of  Proposition \ref{Pro-Cauchy1}, to deduce that 
\begin{align}
\frac{d}{dt}\|D^s_{\theta}\left(P_nU_{n,a}-P_mU_{m,a}\right)\|_{L^{2}(\mathbb{T}^2)} &\lesssim \max \{\frac{1}{n},\frac{1}{m}\}a^{2}+\|P_nU_{n,a}-P_mU_{m,a}\|_{L^{2}(\mathbb{T}^2)}+ a\|P_nU_{n,a}-P_mU_{m,a}\|^{\frac{1}{s}}_{L^{2}(\mathbb{T}^2)}\nonumber\\
&\quad+\|D^s_{\theta}\left(P_nU_{n,a}-P_mU_{m,a}\right)\|_{L^{2}(\mathbb{T}^2)}.\nonumber
\end{align} 
 
Since $ \|U_0-V_0\|_{L^{2}(\mathbb{T}^2)}\leq \widetilde{\eta}$, we immediately have 
 $\|P_{a}U_0-P_{a}V_0\|_{L^{2}(\mathbb{T}^2)}\leq \widetilde{\eta}$.  Substituting it into \eqref{c12} and then in the above estimate, we arrive at 
\begin{equation}\label{c14}
\begin{split}\frac{d}{dt}\|D^s_{\theta}\left(P_nU_{n,a}-P_mU_{m,a}\right)\|_{L^{2}(\mathbb{T}^2)}  \lesssim & \max \{\frac{1}{n},\frac{1}{m}\}a^{2}+\frac{1}{m}+\max \{\frac{1}{n},\frac{1}{m}\}^{s-2}+\widetilde{\eta} \\
&\quad+ a\left(\frac{1}{m}+\max \{\frac{1}{n},\frac{1}{m}\}^{s-2}+\widetilde{\eta} \right)^{\frac{1}{s}}\\
&\quad+\|D^s_{\theta}\left(P_nU_{n,a}-P_mU_{m,a}\right)\|_{L^{2}(\mathbb{T}^2)}.
\end{split}
\end{equation} 
For any given small $\epsilon\in (0,1)$, using the assumptions $1\ll n<m$ and $s\geq 2+\epsilon$, we choose a sufficiently large  $a$ and a sufficiently small $\widetilde{\eta}$ satisfying 
\begin{equation}\label{c13}  \epsilon<\min\{\frac{1}{s},1-\frac{2}{s}, s-2\},\end{equation}
\begin{equation}\label{c15} a\leq \min\{n^{\frac{1-\epsilon}{2}}, n^{\frac{1}{s}-\epsilon}, n^{1-\frac{2}{s}-\epsilon}\},\end{equation}
\begin{equation}\label{c17} \widetilde{\eta}\leq \min\{n^{-1}, n^{-\epsilon}\}=n^{-1},\end{equation}
which make that the term \[\max \{\frac{1}{n},\frac{1}{m}\}a^{2}+ \frac{1}{m}+ \max \{\frac{1}{n},\frac{1}{m}\}^{s-2}+ \widetilde{\eta}+  a\left(\frac{1}{m}+\max \{\frac{1}{n},\frac{1}{m}\}^{s-2}+\widetilde{\eta}\right)^{\frac{1}{s}}\] be  bounded by $n^{-\epsilon}$  with a constant $C_1$ depending on $s$, then \eqref{c14} can be rewritten as 
\begin{align}\label{c18}&\frac{d}{dt}\|D^s_{\theta}\left(P_nU_{n,a}-P_mU_{m,a}\right)\|_{L^{2}(\mathbb{T}^2)} \leq  C_1n^{-\epsilon}+C_1\|D^s_{\theta}\left(P_nU_{n,a}-P_mU_{m,a}\right)\|_{L^{2}(\mathbb{T}^2)}.
\end{align}
Therefore, the use of  Gronwall's argument and the condition
\[\|P_aU_{0}-P_aV_{0}\|_{H^{s}(\mathbb{T}^2)}\leq\widetilde{ \eta}\leq \frac{\eta}{4}e^{-C_1T},\quad\quad n\geq 4^{\frac{1}{\epsilon}}T^{\frac{1}{\epsilon}}e^{\frac{C_1T}{\epsilon}}\eta^{-\frac{1}{\epsilon}}\gg 1,\] 
lead to 
 \begin{align}\label{c19}\sup_{t\in [0,T]}\|D^s_{\theta}\left(P_nU_{n,a}-P_mU_{m,a}\right)\|_{L^{2}(\mathbb{T}^2)}(t)  
 &\leq  \left(\|D^s_{\theta}(P_aU_{0}-P_aV_{0})\|_{L^{2}(\mathbb{T}^2)}+C_1n^{-\epsilon}T\right)e^{C_1T}\nonumber\\
& \leq  \left(\widetilde{\eta}+n^{-\epsilon}T\right)e^{C_1T}\nonumber\\
&\leq  \frac{\eta}{2}.
\end{align} 
From \eqref{c12} and the  condition $\|P_aU_{0}-P_aV_{0}\|_{H^{s}(\mathbb{T}^2)}\leq \widetilde{\eta}$, we obtain 
\begin{align}\label{c20}
\sup_{t\in [0,T]}\|P_nU_{n,a}-P_mU_{m,a}\|_{L^{2}(\mathbb{T}^2)}(t) 
& \leq C_1\|P_aU_{0}-P_aV_{0}\|_{L^{2}(\mathbb{T}^2)}+C_1n^{-\epsilon}\nonumber\\
& \leq   C_1\widetilde{\eta}+C_1n^{-\epsilon}\nonumber\\
& \leq  \frac{\eta}{2},
\end{align}
where in last step we require $\widetilde{\eta}<\frac{\eta}{4C_1}$ and a large $n$ satisfying 
$n>4^{\frac{1}{\epsilon}}C^{\frac{1}{\epsilon}}_1\eta^{-\frac{1}{\epsilon}}\gg 1$.

Finally, combining \eqref{c19} and  \eqref{c20}, we arrive at  \eqref{c11}.
\end{proof}

Having established the Cauchy properties of the truncated solutions in Propositions~\ref{Pro-Cauchy0}, \ref{Pro-Cauchy1}, and \ref{Pro-Cauchy2}, we now verify the convergence of the nonlinearities and dispersive terms in the appropriate lower-regularity spaces. This is a crucial step in passing to the limit in the truncated equation: to ensure that the limit function satisfies the original ILW equation, we must demonstrate that the frequency-truncated products and dispersive operators converge in spaces where the limiting identities are meaningful. The following proposition addresses this issue.

\begin{prop}\label{Pro-Cauchy3}Under the same restrictions on the parameters $s,m,n,a,b$ and $T$ in Proposition \ref{Pro-Cauchy1}, let  $P_nU_{n,a}$ and $P_mU_{m,b}$ solving \eqref{sol-a} and \eqref{sol-b},  respectively, then for any given small $\gamma>0$ satisfying $s-2-\gamma>0$,  we have
  \begin{align}\label{d1}
&\sup_{t\in [0,T]}\|P_n[(P_nU_{n,a})(P_n\partial_{\omega}U_{n,a})]-P_m[(P_mU_{m,b})(P_m\partial_{\omega}U_{m,b})]\|_{H^{s-1-\gamma}}(t)\nonumber\\ \lesssim &\max \{1 / n, 1 / m\}^{\gamma}+o_{n,m,a,b\rightarrow \infty}(1).
\end{align}Moreover, 
\begin{equation} \label{d2}
\sup_{t\in [0,T]}\|P_n\widetilde{ \mathcal{T}}\partial^2_{\omega}U_{n,a}-P_m\widetilde{ \mathcal{T}}\partial^2_{\omega}U_{m,b}\|_{H^{s-2}} (t)= o_{n,m,a,b\rightarrow \infty}(1).
\end{equation}
\begin{equation} \label{d3}
\sup_{t\in [0,T]}\|P_n\partial_{\omega}U_{n,a}-P_m\partial_{\omega}U_{m,b}\|_{H^{s-1}} (t)= o_{n,m,a,b\rightarrow \infty}(1).
\end{equation}
\end{prop}

\begin{proof}  We continue to use the notation introduced in the proof of Proposition \ref{Pro-Cauchy1}, i.e., 
$W=P_nU_{n,a}-P_mU_{m,b}=\Phi-\Psi$ solves \eqref{trun-4} with $\Phi=P_nU_{n,a}$ and $ \Psi=P_mU_{m,b}$ solving \eqref{sol-a} and \eqref{sol-b}, separately.    

From \eqref{trun-4}, we know that 
\begin{align*}P_n[&(P_nU_{n,a})(P_n\partial_{\omega}U_{n,a})]-P_m[(P_mU_{m,b})(P_m\partial_{\omega}U_{m,b})]\\
=&(P_n-P_m) (\Phi \partial_{\omega}\Phi)+P_m(W\partial_{\omega}\Phi)+P_m(\Psi\partial_{\omega}W).
\end{align*}
Then applying Lemma \ref{decayrate},  the fact that $H^{s-1-\gamma}(\mathbb{T}^2)$ is a Banach algebra since $s-2-\gamma>0$, and  Proposition \ref{Pro-Cauchy2}, it is not difficult to derive the estimate
\begin{align*}
&\|P_n[(P_nU_{n,a})(P_n\partial_{\omega}U_{n,a})]-P_m[(P_mU_{m,b})(P_m\partial_{\omega}U_{m,b})]\|_{H^{s-1-\gamma}(\mathbb{T}^2)}\\
&\lesssim \| (P_n-P_m) (\Phi \partial_{\omega}\Phi)\|_{H^{s-1-\gamma}(\mathbb{T}^2)}+\|P_m(W\partial_{\omega}\Phi)\|_{H^{s-1-\gamma}(\mathbb{T}^2)}+\|P_m(\Psi\partial_{\omega}W)\|_{H^{s-1-\gamma}(\mathbb{T}^2)}\\
&\lesssim \max \{1 / n, 1 / m\}^{\gamma}\| \Phi \partial_{\omega}\Phi\|_{H^{s-1}(\mathbb{T}^2)}+\|W\partial_{\omega}\Phi\|_{H^{s-1-\gamma}(\mathbb{T}^2)}+\|\Psi\partial_{\omega}W\|_{H^{s-1-\gamma}(\mathbb{T}^2)}\\
&\lesssim \max \{1 / n, 1 / m\}^{\gamma}\| \Phi \|^2_{H^{s}(\mathbb{T}^2)}+\|W\|_{H^{s-1-\gamma}(\mathbb{T}^2)}\|\Phi\|_{H^{s-\gamma}(\mathbb{T}^2)}+\|\Psi\|_{H^{s-1-\gamma}(\mathbb{T}^2)}\|W\|_{H^{s-\gamma}(\mathbb{T}^2)}\\
&\lesssim  \max \{1 / n, 1 / m\}^{\gamma}+o_{n,m,a,b\rightarrow \infty}(1),
\end{align*}
which is \eqref{d1}.

Since
\[P_n\widetilde{ \mathcal{T}}\partial^2_{\omega}U_{n,a}-P_m\widetilde{ \mathcal{T}}\partial^2_{\omega}U_{m,b}=\widetilde{\mathcal{T}}_\delta\partial^2_{\omega} W,\] $\partial_{\omega}U=\omega\cdot\nabla_{\theta}U$, the definition of $\widetilde{ \mathcal{T}}$ defined in \eqref{def1},  and the fact \eqref{04}, i.e., 
\[|(\omega\cdot k)^2 \operatorname{coth}(\delta \omega\cdot k)| \leq C(1+|k|^{2}), \quad \forall k\in \mathbb{Z}^2\setminus\{(0,0)\},\]  it can be directly proved that 
\begin{align*}\|P_n\widetilde{ \mathcal{T}}\partial^2_{\omega}U_{n,a}-P_m\widetilde{ \mathcal{T}}\partial^2_{\omega}U_{m,b}\|_{H^{s-2}(\mathbb{T}^2)}&=\|\widetilde{\mathcal{T}}_\delta\partial^2_{\omega} W\|_{H^{s-2}(\mathbb{T}^2)}
\lesssim \|W\|_{H^{s}(\mathbb{T}^2)}=o_{n,m,a,b\rightarrow \infty}(1),
\end{align*}which is \eqref{d2}.
 
 Owing to $P_n\partial_{\omega}U_{n,a}-P_m\partial_{\omega}U_{m,b}=\partial_{\omega}W$,  one can directly check that 
\[\|P_n\partial_{\omega}U_{n,a}-P_m\partial_{\omega}U_{m,b}\|_{H^{s-1}(\mathbb{T}^2)}=\|\partial_{\omega}W\|_{H^{s-1}(\mathbb{T}^2)}\leq \|W\|_{H^{s}(\mathbb{T}^2)}=o_{n,m,a,b\rightarrow \infty}(1),\]which is \eqref{d3}.
\end{proof}

To summarize the results of this section, we have constructed a double-indexed family $\{P_nU_{n,a}\}_{n,a\geq 1}$ of smooth solutions to the truncated system \eqref{trun-2}. By choosing the initial-data truncation parameter $a = a(n)$ such that $a(n) \to \infty$ as $n \to \infty$ but with 
 an appropriately slow growth rate to balance the frequency truncation errors (as specified in Proposition~\ref{Pro-Cauchy1}),
 the sequence $\{P_{a(n)}U_{a(n),n}\}_{n\geq 1}$ is Cauchy in $L_T^\infty H^s(\mathbb{T}^2)$ (Proposition~\ref{Pro-Cauchy1}).
Moreover, Proposition \ref{Pro-Cauchy3} ensures the convergence of the nonlinearities and dispersive terms in the appropriate lower-regularity spaces. These compactness properties will be applied in Section~\ref{sect:proth1} to extract a limiting solution $A\in C([0,T];H^s(\mathbb T^2))$ of the 2D ILW equation \eqref{ILW-1}.

\section{ Estimates in anisotropic quasi-periodic  space}\label{est-anis}
\setcounter{equation}{0}

This section extends the compactness argument of Section~\ref{est-iso} to the anisotropic setting. The overall strategy is the same: frequency truncation, uniform bounds, and Cauchy sequences.  However,  the anisotropic nature of the Sobolev space $H^{s_1,s_2}(\mathbb T^2)$ introduces a new difficulty: the radial frequency truncation $P_n$ used in Section~\ref{est-iso} is isotropic, whereas the anisotropic norm requires separate control of regularity in the $\omega$ and $\omega^\perp$ directions. To overcome this mismatch, we introduce an additional parameter $\zeta(n)$ to truncate the initial data independently in the two directions. The delicate balance between $n$ and $\zeta(n)$ is the main technical innovation of this section. The main result is Proposition~\ref{anis-prop2}, which establishes that the sequence of truncated solutions is Cauchy in $H^{s_1,s_2}(\mathbb T^2)$.

We begin by recalling the frequency projection operator notation $P_n$ defined in \eqref{proj-1}, i.e., 
\begin{equation}\label{anis-def1}P_nU=\mathcal{F}^{-1}[I_{|k|\leqslant n}(k)\mathcal{F}U(k)],\quad\quad k\in \mathbb{Z}^2,\end{equation}  which naturally implies that
$|w\cdot k|\leq n$ and  $|w^{\perp}\cdot k|\leq n$ for $|\omega|\leq 1$. 
For any fixed $n\in \mathbb{Z}^{+}$, we truncate the solution of the  ILW \eqref{ILW-1} in the way
\begin{equation}\label{truncate-2}
\begin{cases}\partial_tP_nU+\widetilde{\mathcal{T}}_\delta\partial^2_{\omega} P_nU+\frac{1}{\delta}\partial_{\omega}P_nU+P_n(P_nU\partial_{\omega}P_nU)=0,\\
P_nU(\cdot,0) =U^{\zeta(n)}_0,
\end{cases}
\end{equation}
where the parameter $1<\zeta(n) \leq n$ is an increasing function of $n$ to be determined later, the truncated initial data
\begin{equation}\label{1c7}U^{\zeta(n)}_0=P_{\zeta(n)^{1/s_1},\zeta(n)^{1/s_2}}U_0\end{equation} with  the  new frequency projection operator notation \[P_{\zeta(n)^{1/s_1},\zeta(n)^{1/s_2}}U_0:=\mathcal{F}^{-1}[I_{|w\cdot k|\leq \zeta(n)^{1/s_1} }(k)I_{|w^{\perp}\cdot k|\leq \zeta(n)^{1/s_2} }(k)\mathcal{F}U_0(k)],\quad\quad k\in \mathbb{Z}^2.\]
Here and throughout  this section, \(P_nU\) denotes the unique solution to the truncated system \eqref{truncate-2}, rather than the spatial projection of the solution to the 2D ILW equation \eqref{ILW-1}; the distinction is evident from the initial data in \eqref{truncate-2}.

We first state the existence and uniqueness of the solution to the system \eqref{truncate-2},
which becomes an ordinary differential equation for fixed $n\in \mathbb{N}$.

 \begin{prop}\label{prop11}(\textbf{Existence and uniqueness}) Given $n\in \mathbb{N}$,  $s_2>\frac{1}{2}$ and $s_1>\frac{3 s_2}{2 s_2-1}>\frac{3}{2}$. There is a maximum existence time $T_n\in \mathbb{R}^{+}\cup\{\infty\}$ such that the frequency truncated system \eqref{truncate-2}-\eqref{1c7} admits a unique solution
 \[P_{n}U\in C([0,T_n);H^{s_1,s_2}(\mathbb{T}^2)).\]  Furthermore,  if  $T_n=\infty$, the solution globally exists. If 
  $T_n<\infty$, the solution locally exists and  
  \begin{equation*}
  \lim_{t\rightarrow T^{-}_n}\|P_{n}U\|_{H^{s_1,s_2}(\mathbb{T}^2)}=\infty.
  \end{equation*}
 \end{prop}

The proof of Proposition \ref{prop11} follows the same argument as that of Proposition \ref{prop1}, the only difference being that the local Lipschitz property of the nonlinear term now relies on the anisotropic Banach algebra property (Lemma~\ref{lem5})  rather than the isotropic one. For completeness, we note that the linear terms are uniformly Lipschitz after Fourier truncation, and the nonlinear term satisfies
\begin{align*}
&\|P_n(P_nU\partial_\omega P_nU)-P_n(P_nV\partial_\omega P_nV)\|_{H^{s_1,s_2}}\nonumber\\
\lesssim& C(n)(\|P_nU\|_{H^{s_1,s_2}}+\|P_nV\|_{H^{s_1,s_2}})\|P_nU-P_n V\|_{H^{s_1,s_2}},
\end{align*}
by Lemma~\ref{lem5}.  An application of the Picard-Lindel\"of theorem then ensures  the local existence and uniqueness of the solution $P_nU\in C([0,T^{*}_n);H^{s_1,s_2}(\mathbb{T}^2))$.  Later, we extend the solution $P_nU$ up to its maximal existence time, i.e.,   $C([0,T_n);H^{s_1,s_2}(\mathbb{T}^2))$ where $T^{*}_n\leq T_n$ and $T_n\in \mathbb{R}^{+}\cup\{\infty\}$.

\subsection{Uniform estimates in $H^{s_1,s_2}(\mathbb{T}^2)$}
We prove an a priori estimate for the  function sequence $\{P_nU\}_{n\geq 1}$  where $U$ is the solution  to  the truncated ILW model \eqref{truncate-2} in the  anisotropic quasi-periodic  space $H^{s_1,s_2}(\mathbb{T}^2)$ with some appropriate $s_1,s_2 \in \mathbb{R}^{+}$ to be determined later. 
\begin{prop}\textbf{(Uniform bounds in  $H^{s_1,s_2}(\mathbb{T}^2)$)}\label{anis-l2esti} Let $\mathcal{K}\subset H^{s_1,s_2}(\mathbb{T}^2)$ be a compact set.  For any given $n\in \mathbb{Z}^{+}$, $s_2>\frac{1}{2}$ and $s_1>\frac{3 s_2}{2 s_2-1}$, there exists an absolute constant $C>0$ and an explicit time 
\begin{equation}\label{anis-T}\tau_0:=\frac{1}{C\sup_{U_0\in \mathcal{K}}\|U_0\|_{H^{s_1, s_2}(\mathbb{T}^2)}}\end{equation} such that the solution $U$ to  the truncated ILW model \eqref{truncate-2} satisfying
$P_{n}U\in C([0,\tau_0);H^{s_1,s_2}(\mathbb{T}^2))$ uniformly for any initial data from a compact set of the anisotropic space $H^{s_1, s_2}(\mathbb{T}^2)$.  Moreover, for any $0<T\leq  \frac{\tau_0}{2}$, we have 
\begin{equation}\label{anisupper-est}
\|P_nU(t)\|_{H^{s_1,s_2}(\mathbb{T}^2)}\leq 2\sup_{U_0\in \mathcal{K}}\|U_0\|_{H^{s_1,s_2}(\mathbb{T}^2)},\quad \forall  t\in (0, T].\end{equation}
\end{prop}

\begin{proof}Applying the multiplier $\langle \partial_x\rangle^{s_1}$ on both sides of \eqref{truncate-2}, 
 multiplying it  by  $\langle \partial_x\rangle^{s_1} P_nU$,  and integrating over $\mathbb{T}^2$, using the fact 
\eqref{anis-1a3}, it  follows 
\begin{align}\label{anis-1c8}
\frac{d}{d t}\|\langle\partial_x\rangle^{s_1} P_nU\|_{L^2}^2 & =-\int_{\mathbb{T}^2}\langle\partial_x\rangle^{s_1}[\widetilde{\mathcal{T}}_\delta\partial^2_{\omega} P_nU+\frac{1}{\delta}\partial_{\omega}P_nU] \langle\partial_x\rangle^{s_1} P_nUdxdy\nonumber\\
&\quad\quad+\frac{1}{2} \int_{\mathbb{T}^2} \partial_x\langle\partial_x\rangle^{s_1} (P_nU)^2\langle\partial_x\rangle^{s_1} P_nUdxdy\nonumber \\
& =\int_{\mathbb{T}^2} [\langle\partial_x\rangle^{s_1}, P_nU] \partial_x P_nU\langle\partial_x\rangle^{s_1} P_nUdxdy\nonumber\\
&\quad\quad+\int_{\mathbb{T}^2}\left(P_nU\partial_x\langle\partial_x\rangle^{s_1} P_nU\right)\langle\partial_x\rangle^{s_1} P_nUdxdy .
\end{align}
Applying H\"older inequality, the anisotropic commutator estimate \eqref{com3} with the fact 
\[\partial_x=\omega\cdot\partial_{\theta}:=\omega_1\frac{\partial}{\partial_{\theta_1}}+\omega_2\frac{\partial}{\partial_{\theta_2}},\]
the crucial estimate for $\partial_x u=\omega\cdot\partial_{\theta}U$ in \eqref{1c3},  and  the identity \eqref{ident1},  which makes 
\[\|\omega\cdot\partial_{\theta}P_nU\|_{L^{\infty}}=\|\partial_xP_nu\| _{L^{\infty}}\lesssim \|P_nu\|_{H^{s_1, s_2}_{qp}}=\|P_nU\|_{H^{s_1, s_2}(\mathbb{T}^2)},\quad\quad\quad s_2>\frac{1}{2},\quad s_1>\frac{3 s_2}{2 s_2-1},\]
we derive  an upper bound of the  last identity in \eqref{anis-1c8} 
 \begin{align}\label{anis-1c9}
\frac{d}{d t}\|\langle\partial_x\rangle^{s_1} P_nU\|_{L^2}^2 
& \leq \| [\langle\partial_x\rangle^{s_1}, P_nU] \partial_x P_nU\|\|\langle\partial_x\rangle^{s_1} P_nU\|+\|\langle\partial_x\rangle^{s_1} P_nU\|^2\|\partial_x P_nU\|_{L^{\infty}}\nonumber\\
& \lesssim \|\langle\partial_x\rangle^{s_1} P_nU\|^2\|\partial_x P_nU\|_{L^{\infty}}\nonumber\\
& \lesssim \|\langle\partial_x\rangle^{s_1} P_nU\|^2\|P_nU\|_{H^{s_1,s_2}(\mathbb{T}^2)}\nonumber\\
& \lesssim \|P_nU\|^3_{H^{s_1,s_2}(\mathbb{T}^2)}.
\end{align}
 
Analogously,  using $\partial_y=\omega^{\bot}\cdot\partial_{\theta}$ and $\|\omega\cdot\partial_{\theta}P_nU\|_{L^{\infty}} \lesssim\|P_nU\|_{H^{s_1, s_2}(\mathbb{T}^2)}$ again, we can get 
  \begin{align}\label{anis-1d0}
\frac{d}{d t}\|\langle\partial_y\rangle^{s_2} P_nU\|_{L^2}^2 \lesssim\|P_nU\|^3_{H^{s_1,s_2}(\mathbb{T}^2)}.
\end{align}
Combining  \eqref{anis-1c9} and \eqref{anis-1d0},  there exists  an absolute constant $C$  satisfying 
\begin{equation}\label{anis-1d1}
\frac{d}{d t} \|P_nU(t)\|_{H^{s_1,s_2}(\mathbb{T}^2)}\leq C\|P_nU\|^2_{H^{s_1,s_2}(\mathbb{T}^2)}.
\end{equation}
Then, using the nonlinear generalization of Gronwall-type inequality and  the truncated initial data $P_nU_0$ satisfying \[\|P_nU_0\|_{H^{s_1,s_2}}=\|U^{\zeta(n)}_0\|_{H^{s_1,s_2}(\mathbb{T}^2)}\leq \|U_0\|_{H^{s_1,s_2}(\mathbb{T}^2)}\leq \sup_{U_0\in \mathcal{K}}\|U_0\|_{H^{s_1,s_2}(\mathbb{T}^2)}\] for the parameter $1<\zeta(n)\leq n$,  it follows
\begin{equation}\label{1z8}\|P_nU(t)\|_{H^{s_1,s_2}}\leq \frac{1}{\|P_nU_0\|^{-1}_{H^{s_1,s_2}}-Ct}\leq \frac{1}{(\sup_{U_0\in \mathcal{K}}\|U_0\|_{H^{s_1,s_2}})^{-1}-Ct},\end{equation}
which implies the uniform time upper bound \eqref{anis-T} and the uniform estimate \eqref{anisupper-est}.
\end{proof}

\subsection{Several Cauchy sequences in $H^{s_1,s_2}(\mathbb{T}^2)$}\label{anis-Cauchy}

With the uniform a priori bounds established in Proposition~\ref{anis-l2esti} in hand, we now turn to the compactness argument. The goal is to show that the sequence of truncated solutions is Cauchy in the anisotropic norm.  Unlike the isotropic case, however, the frequency truncation $P_n$ is radial, while the anisotropic norm distinguishes between the $\omega$ and $\omega^\perp$ directions. To handle this mismatch, we introduce a second truncation parameter $\zeta(n)$ for the initial data. The main technical challenge is to choose $\zeta(n)$ so that the errors from the radial truncation and the initial-data truncation can be balanced simultaneously in both anisotropic directions.

We begin by deriving a Cauchy property in the lower-order $L^2$ norm, and then bootstrap to the full anisotropic norm.
In order to represent clearly the equation structure of \begin{equation}\label{anis-dif1}W=P_nU-P_mU,\end{equation}
after letting 
\[\Phi=P_nU,\quad\quad  \Psi=P_mU\] be the unique solution of the ILW
  \begin{equation}\label{anis-sol-a}
 \begin{cases}\partial_t\Phi+\widetilde{\mathcal{T}}_\delta\partial^2_{\omega} \Phi+\frac{1}{\delta}\partial_{\omega}\Phi+P_n(\Phi \partial_{\omega}\Phi)=0,\\
\Phi|_{t=0} =U^{\zeta(n)}_0,
 \end{cases}
\end{equation}
 and 
  \begin{equation}\label{anis-sol-b}
  \begin{cases}
\partial_t\Psi+\widetilde{\mathcal{T}}_\delta\partial^2_{\omega} \Psi+\frac{1}{\delta}\partial_{\omega}\Psi+P_m(\Psi\partial_{\omega}\Psi)=0,\\
\Psi|_{t=0} =U^{\zeta(m)}_0,
 \end{cases}
\end{equation}separately, it can be checked that 
\begin{equation}\label{anis-difer1}W=P_nU-P_mU=\Phi-\Psi\end{equation} solves the following ILW 
\begin{equation}\label{anis-trun-4}
 \begin{cases}\partial_t W+\widetilde{\mathcal{T}}_\delta\partial^2_{\omega} W+\frac{1}{\delta}\partial_{\omega}W+(P_n-P_m) (\Phi \partial_{\omega}\Phi)+P_m(W\partial_{\omega}\Phi)+P_m(\Psi\partial_{\omega}W)=0,\\
W|_{t=0} =U^{\zeta(n)}_0-U^{\zeta(m)}_0.
 \end{cases}
\end{equation}

\begin{lem}\textbf{(Cauchy sequence in $L^2(\mathbb{T}^2)$)} \label{anis-lemma1} Let $U_0$ and $T$ be as in Proposition \ref{anis-l2esti}. Let  $ n\leq m$,  $s_2>\frac{1}{2}$, $s_1>\frac{3 s_2}{2 s_2-1}>\frac{3}{2}$ and $0<q\leq \frac{s_2(s_1-1) }{s_1}$. The sequence $\{P_nU\}_{n\geq 1}$ is Cauchy in $L^{\infty}(0, T; L^2(\mathbb{T}^2))$. Moreover, there exists an absolute  constant which only depends on the  given compact set $\mathcal{K} \subseteq H_\omega^{s_1, s_2}$. More precisely, 
$$\|P_nU-P_mU\|_{L^{\infty}(0, T; L^2(\mathbb{T}^2))} \leq Cn^{-q}Te^{CT}+C\zeta^{-1}(n)e^{CT}o_{n,m\rightarrow \infty}(1), \quad n\leq m . $$  
\end{lem}
\begin{rem}\label{anis-rem1} 
The regularity assumptions on $s_1$ and $s_2$ in Lemma \ref{anis-lemma1} differ from those in Papenburg \cite{Arxiv2025Papenburg}; in particular, we do not require $s_2<1$. 
\end{rem}

\begin{proof}
Since $W=P_nU-P_mU=\Phi-\Psi$ solves \eqref{anis-trun-4} with $\Phi=P_nU$ and $ \Psi=P_mU$ solving \eqref{anis-sol-a} and \eqref{anis-sol-b}, separately, after multiplying \eqref{anis-trun-4} by $2W$ and integrating over $\mathbb{T}^2$, it follows
\begin{align}\label{anis-b1}
\frac{d}{d t}\|W\|^2_{L^{2}(\mathbb{T}^2)}=&\underbrace{2\int_{[0,1]^2}\left(\tilde{\mathcal{T}}_\delta\partial^2_{\omega} W+\frac{1}{\delta}\partial_{\omega}W\right)Wd\theta}_{\text{ Term } II_1}+\underbrace{2\int_{[0,1]^2}(P_n-P_m) (\Phi \partial_{\omega}\Phi)Wd\theta}_{\text{ Term } II_2}\nonumber\\
&\quad+\underbrace{2\int_{[0,1]^2}P_m(W\partial_{\omega}\Phi)Wd\theta}_{\text{ Term } II_3}+\underbrace{2\int_{[0,1]^2}P_m(\Psi\partial_{\omega}W)Wd\theta}_{\text{ Term } II_4}.
\end{align}

Comparing  Term $II_1$ and Term $I_5$,  we immediately have  
\[\text{ Term } II_1=0.\]

 Observe that the terms $II_2$, $II_3$ and $II_4$ have expressions similar to those of terms $I_6$, $I_7$ and $I_8$,  respectively. However, we can no longer use the estimates of  terms $I_6$, $I_7$ and $I_8$  because they require the homogeneous space $H^{s}(\mathbb{T}^2)$ with the index $s>2$.  
 
  For Term $II_3$,  using Cauchy-Schwarz inequality, Lemma \ref{lem5}, and Proposition \ref{anis-l2esti}, it follows 
 \begin{align*}|\text{ Term } II_3|&=| 2\int_{[0,1]^2}P_m(W\partial_{\omega}\Phi)Wd\theta|\nonumber\\
 &\lesssim \|W\partial_{\omega}\Phi\|\|W\| \nonumber\\
 &\lesssim \|W\|^2\|\partial_{\omega}\Phi\|_{L^{\infty}} \nonumber\\
 &\lesssim \|W\|^2\|\Phi\|_{H^{s_1,s_2}}.
 \end{align*}
 
 In order to estimate Term $II_2$ and $II_4$, we need\\ 
 \textbf{Fact 1.} For any $ n\leq m$ and $ f\in L^2(\mathbb{T}^2)$, it holds
 \begin{equation}\label{ani-f1}\|\frac{\langle \partial^{\perp}_{\omega}\rangle^q }{\langle \partial^{\perp}_{\omega}\rangle^q}(P_n-P_m)f\|\lesssim  n^{-q} \|\langle \partial^{\perp}_{\omega}\rangle^q (P_n-P_m)f\|.\end{equation}
 \textbf{Fact 2.} For any $ n\leq m$, $ s_1>1$, $0<q\leq \frac{s_2(s_1-1) }{s_1}$, it holds
    \begin{equation}\label{ani-f2}\|\langle \partial^{\perp}_{\omega}\rangle^q (P_n-P_m)\partial_{\omega}f\|\lesssim \|f\|_{H^{s_1,s_2}}. \end{equation}
\textbf{Fact 3.} For any $ n\leq m$, it holds
 \begin{equation}\label{ani-f3}P_mW=P_m(P_nU-P_mU) =P_nU-P_mU=W,\quad \forall n\leq m.\end{equation}
  Facts 1 and 3 can be proved from the definition of the truncate projector $P_n$ which makes the frequency $k\in \mathbb{Z}^2$ satisfying $|\omega^{\perp}\cdot k|\leq n$  and the assumption $n\leq m$.  Fact 2 follows from the boundedness of $\langle \partial^{\perp}_{\omega}\rangle^q \partial_{\omega}(P_n-P_m): H_\omega^{s_1, s_2} \rightarrow L^2$ due to the space frequency $k$ of $\langle \partial^{\perp}_{\omega}\rangle^q (P_n-P_m)\partial_{\omega}f$ satisfying
$$
|\omega \cdot k| \langle {\omega}^{\perp}\cdot k\rangle^q\leq  \langle \omega \cdot k\rangle^{s_1}+ \langle \omega^{\perp} \cdot k\rangle^{\frac{qs_1}{s_1-1}}\leq  \langle \omega \cdot k\rangle^{s_1}+ \langle \omega^{\perp} \cdot k\rangle^{s_2}.
$$ for any $ s_1>1$ and $0<q\leq \frac{s_2(s_1-1) }{s_1}$.

  For Term $II_2$,    using  Cauchy-Schwarz inequality,  Facts 1,  2, and the Banach algebra property of the space $H^{s_1,s_2}_{qp}$ for  $s_1, s_2>\frac{1}{2}$ with $\frac{1}{s_1}+\frac{1}{s_2}<2$,  we have
\begin{align*}|\text{Term} II_2|&\lesssim \|(P_n-P_m) (\Phi \partial_{\omega}\Phi)\|_{L^2(\mathbb{T}^2)}\|W\|_{L^2(\mathbb{T}^2)}\nonumber\\
&\lesssim  \|\frac{\langle \partial^{\perp}_{\omega}\rangle^q }{\langle \partial^{\perp}_{\omega}\rangle^q}(P_n-P_m) (\Phi \partial_{\omega}\Phi)\|_{L^2(\mathbb{T}^2)}\|W\|_{L^2(\mathbb{T}^2)}\nonumber\\
&\lesssim  n^{-q} \|\langle \partial^{\perp}_{\omega}\rangle^q (P_n-P_m) (\Phi \partial_{\omega}\Phi)\|_{L^2(\mathbb{T}^2)}\|W\|_{L^2(\mathbb{T}^2)}\nonumber\\
&\lesssim  n^{-q} \|\langle \partial^{\perp}_{\omega}\rangle^q \partial_{\omega}(P_n-P_m) \Phi^2\|_{L^2(\mathbb{T}^2)}\|W\|_{L^2(\mathbb{T}^2)}\nonumber\\
&\lesssim  n^{-q} \|\Phi^2\|_{H^{s_1,s_2}(\mathbb{T}^2)}\|W\|_{L^2(\mathbb{T}^2)}\nonumber\\
&\lesssim  n^{-q} \|\Phi\|^2_{H^{s_1,s_2}(\mathbb{T}^2)}\|W\|_{L^2(\mathbb{T}^2)}.
 \end{align*}
  For Term $II_4$,    using  Fact 3, $P_mW=W$ for $n\leq m$,  and Lemma \ref{lem5} under the condition  $s_2>\frac{1}{2}$ and $s_1>\frac{3 s_2}{2 s_2-1}$,  it follows
\begin{align*}|\text{Term} II_4|&=|2\int_{[0,1]^2}P_m(\Psi\partial_{\omega}W)Wd\theta|\nonumber\\
&=|\int_{[0,1]^2}\partial_{\omega}\Psi W^2d\theta|\nonumber\\
&\lesssim  \|W\|^2_{L^2(\mathbb{T}^2)}\|\partial_{\omega}\Psi\|_{L^{\infty}(\mathbb{T}^2)}\nonumber\\
&\lesssim   \|W\|^2_{L^2(\mathbb{T}^2)}\|\Psi\|_{H^{s_1,s_2}(\mathbb{T}^2)}.
 \end{align*}
 Combining the upper bounds of Terms $II_1$, $II_2$, $II_3$ and $II_4$ together,  applying Proposition \ref{anis-l2esti}, we  obtain
\begin{align}\label{anis-b2}
\frac{d}{dt}\|W\|^2_{L^{2}(\mathbb{T}^2)}&\lesssim \|W\|^2_{L^2(\mathbb{T}^2)}\left(\|\Phi\|_{H^{s_1,s_2}}+\|\Psi\|_{H^{s_1,s_2}(\mathbb{T}^2)}\right)+ n^{-q} \|\Phi\|^2_{H^{s_1,s_2}(\mathbb{T}^2)}\|W\|_{L^2(\mathbb{T}^2)}\nonumber\\
&\lesssim \|W\|^2_{L^2(\mathbb{T}^2)}\sup_{U_0\in \mathcal{K}}\|U_0\|_{H^{s_1,s_2}}+ n^{-q} \|W\|_{L^2(\mathbb{T}^2)} \sup_{U_0\in \mathcal{K}}\|U_0\|^2_{H^{s_1,s_2}}\nonumber\\
&\lesssim \|W\|^2_{L^2(\mathbb{T}^2)}+ n^{-q} \|W\|_{L^2(\mathbb{T}^2)} .
\end{align}
Then \begin{align}\label{anis-b22}
\sup_{t\in [0,T]}\|W(t)\|_{L^{2}(\mathbb{T}^2)} \leq Ce^{CT}\|W(0)\|_{L^{2}(\mathbb{T}^2)}+CTn^{-q}e^{CT}.
\end{align}

 Recalling the definition of  $U^{\zeta(n)}_0=P_{\zeta(n)^{1/s_1},\zeta(n)^{1/s_2}}U_0$ in \eqref{1c7},  $ W|_{t=0} =U^{\zeta(n)}_0-U^{\zeta(m)}_0=P_{\zeta(n)^{1/s_1},\zeta(n)^{1/s_2}}U_0-P_{\zeta(m)^{1/s_1},\zeta(m)^{1/s_2}}U_0$ and $n\leq m$, we immediately know that the  support of the frequency $k$ on the Fourier transform of $U^{\zeta(n)}_0-U^{\zeta(m)}_0$ satisfies 
 \[|w\cdot k|\geq \zeta(n)^{1/s_1},\quad |w^{\perp}\cdot k|\geq \zeta(n)^{1/s_2}, \]
combining the condition $U_0\in \mathcal{K}$ and $\mathcal{K}\subseteq H^{s_1,s_2}$ is compact, which implies 
 \begin{align}\label{anis-b3}\|W(0)\|&=\|U^{\zeta(n)}_0-U^{\zeta(m)}_0\|\nonumber\\
 &=\|\frac{\langle \omega \cdot k\rangle^{s_1}+\langle \omega^{\perp} \cdot k\rangle^{s_2}}{\langle \omega \cdot k\rangle^{s_1}+\langle \omega^{\perp} \cdot k\rangle^{s_2}}\mathcal{F}(U^{\zeta(n)}_0-U^{\zeta(m)}_0)(k)\|\nonumber\\
 &\leq \zeta(n)^{-1}\|U^{\zeta(n)}_0-U^{\zeta(m)}_0\|_{H^{s_1.s_2}}\nonumber\\
 &\leq \zeta(n)^{-1}o_{n,m\rightarrow \infty}(1).
 \end{align}
Finally, combining \eqref{anis-b2}, \eqref{anis-b3} and using Gronwall's inequality, there is an absolute constant $C$ such that 
\[\|W(t)\|_{L^{2}(\mathbb{T}^2)} \leq Cn^{-q}Te^{CT}+C\zeta^{-1}(n)e^{CT}o_{n,m\rightarrow \infty}(1),\quad \forall t\in [0,T], \] which implies Lemma \ref{anis-lemma1}.
\end{proof}

In order to continue to prove that $\{P_nU\}_{n\gg 1}$ is a Cauchy sequence in $H^{s_1, s_2}$, we need a technical lemma. 

\begin{lem}\label{anis-tech} 
Let $s_1, s_2>\frac{1}{2}$,  $ \frac{1}{s_1}+\frac{1}{s_2}<2$  and $s_1>\frac{3s_2}{2s_2-1}$.   For any small 
\begin{equation}\label{anis-tech1}0<\varepsilon<\min\{\varepsilon_A,\varepsilon_B,\varepsilon_C \} \end{equation}
where 
\[\varepsilon_A=\min (s_1-\frac{1}{2}, s_2-\frac{1}{2}),\]
\[\varepsilon_B=\frac{s_1+s_2-1-\sqrt{(s_1-s_2)^2+1}}{2},\]
\[\varepsilon_C= \frac{s_1+s_2-2-\sqrt{(s_1-s_2-1)^2+3}}{2},\]
the following four restrictions still hold,
\[s_1-\varepsilon >\frac{1}{2},\quad  s_2-\varepsilon >\frac{1}{2},\quad  \frac{1}{s_1-\varepsilon}+\frac{1}{s_2-\varepsilon}<2,\quad  s_1-\varepsilon>\frac{3(s_2-\varepsilon)}{2(s_2-\varepsilon)-1}.\]
\end{lem}
We move the  proof of this technical lemma  to  \ref{App.B}.

The following lemma establishes the Cauchy property in the $\omega$-direction, corresponding to the regularity index $s_1$. This direction is easier to handle because the radial truncation $P_n$ provides favorable estimates in this direction, and the dispersive operator acts along $\omega$.

\begin{lem}\textbf{(Cauchy sequence in $\{\langle \partial_{\omega}\rangle^{s_1} P_nU\}_{n\geq 1}$)} \label{anis-lemma2} Let 
$P_nU$ be the unique solution  of the ILW equation
  \begin{equation*}
\begin{cases}\partial_t\Phi+\widetilde{\mathcal{T}}_\delta\partial^2_{\omega} \Phi+\frac{1}{\delta}\partial_{\omega}\Phi+P_n(\Phi \partial_{\omega}\Phi)=0,\quad\quad (\theta,t)\in \mathbb{T}^2\times (0,T),\\
\Phi|_{t=0} =U^{\zeta(n)}_0=P_{\zeta(n)^{1/s_1},\zeta(n)^{1/s_2}}U_0,
\end{cases}
\end{equation*} where the  parameters $T, s_1,s_2$, and $\zeta(n)$ satisfy 
\[0<T\leq \frac{\tau_0}{2}:=\frac{1}{2C\sup_{U_0\in \mathcal{K}}\|U_0\|_{H^{s_1, s_2}(\mathbb{T}^2)}},\quad  \mathcal{K} \subseteq H^{s_1, s_2}(\mathbb{T}^2) \text { is compact}\] 
\[s_2>\frac{1}{2},\quad s_1>\frac{3s_2}{2s_2-1}>\frac{3}{2}.\]
\[1<\zeta(n)<\min\{n^{\frac{s_1}{8}}, n^{\frac{q}{2}}\},\quad 0<q\leq \frac{s_2(s_1-1)}{s_1}.\]
The sequence $\{\langle \partial_{\omega}\rangle^{s_1}P_nU\}_{n\geq 1}$ is Cauchy in $L^{\infty}(0, T; L^2(\mathbb{T}^2))$. More precisely,  for any $ n\leq m$,  we have 
\begin{equation}\label{anis-b10}
\sup_{t\in [0,T]}\|\langle \partial_{\omega}\rangle^{s_1}(P_nU-P_mU)(t)\|_{L^{2}(\mathbb{T}^2)}\leq C o_{n,m\rightarrow \infty}(1),
\end{equation} where  the absolute  constant $C$ which only depends on the  given compact set $\mathcal{K} \subseteq H^{s_1, s_2}(\mathbb{T}^2)$. 
\end{lem}


\begin{proof}
Since $W=P_nU-P_mU=\Phi-\Psi$ solves \eqref{anis-trun-4} with $\Phi=P_nU$ and $ \Psi=P_mU$ solving \eqref{anis-sol-a} and \eqref{anis-sol-b}, respectively,  applying $\langle \partial_{\omega}\rangle^{s_1}$ on both sides of \eqref{anis-trun-4}, multiplying it  by $2\langle \partial_{\omega}\rangle^{s_1} W$ and integrating over $\mathbb{T}^2$, it follows
\begin{align}\label{anis-b4}
\frac{d}{dt}\|\langle \partial_{\omega}\rangle^{s_1}W\|^2_{L^{2}(\mathbb{T}^2)}=&\underbrace{2\int_{[0,1]^2}\left(\widetilde{\mathcal{T}}_\delta\partial^2_{\omega} \langle \partial_{\omega}\rangle^{s_1}W+\frac{1}{\delta}\partial_{\omega}\langle \partial_{\omega}\rangle^{s_1}W\right)\langle \partial_{\omega}\rangle^{s_1}Wd\theta}_{\text{ Term } II_5}\nonumber\\
&\quad +\underbrace{2\int_{[0,1]^2}(P_n-P_m)\langle \partial_{\omega}\rangle^{s_1} (\Phi \partial_{\omega}\Phi)\langle \partial_{\omega}\rangle^{s_1}Wd\theta}_{\text{ Term } II_6}\nonumber\\
&\quad+\underbrace{2\int_{[0,1]^2}P_m\langle \partial_{\omega}\rangle^{s_1}(W\partial_{\omega}\Phi)\langle \partial_{\omega}\rangle^{s_1}Wd\theta}_{\text{ Term } II_7}\nonumber\\
&\quad +\underbrace{2\int_{[0,1]^2}P_m\langle \partial_{\omega}\rangle^{s_1}(\Psi\partial_{\omega}W)\langle \partial_{\omega}\rangle^{s_1}Wd\theta}_{\text{ Term } II_8}.
\end{align}
For Term $II_5$, from Lemma \ref{lem1}, we  already know
\[\text{Term} II_5=0.\]
For Term $II_6$,  due to the fact that the radius of the frequency support of $(P_n-P_m)f$ is larger than $n$ for any  $n\leq m$ and $f\in L^2(\mathbb{T}^2)$, using Plancheral identity, Cauchy-Schwarz inequality, and the Banach algebra property of $H^{s_1+2,s_2}$ since $s_1,s_2>\frac{1}{2}$ and $\frac{1}{s_1}+\frac{1}{s_2}<2$, we have 
\begin{align*}|\text{Term} II_6|&=|2\int_{[0,1]^2}\frac{\langle \partial_{\omega}\rangle}{\langle \partial_{\omega }\rangle }(P_n-P_m)\langle \partial_{\omega}\rangle^{s_1} (\Phi \partial_{\omega}\Phi)\langle \partial_{\omega}\rangle^{s_1}Wd\theta|\nonumber\\
&\lesssim n^{-1}\|\langle \partial_{\omega}\rangle^{s_1}W\|\|\langle \partial_{\omega}\rangle^{s_1+2}\Phi^2 \|\nonumber\\
&\lesssim n^{-1}\|\langle \partial_{\omega}\rangle^{s_1}W\|\|\Phi^2 \|_{H^{s_1+2,s_2}(\mathbb{T}^2)}\nonumber\\
&\lesssim n^{-1}\|\langle \partial_{\omega}\rangle^{s_1}W\|\|\Phi \|^2_{H^{s_1+2,s_2}(\mathbb{T}^2)}.
\end{align*}
Recalling $\Phi=P_nU$ and Proposition \ref{anis-l2esti}, we have 
$$\|\Phi\|_{H^{ s_1+2, s_2}(\mathbb{T}^2)} \leq 2\|U_0^{\zeta(n)}\|_{H^{s_1+2, s_2}(\mathbb{T}^2)} \lesssim \zeta^{\frac{2}{s_1}}(n)\|U_0^{\zeta(n)}\|_{H^{s_1, s_2}}  \lesssim \zeta^{\frac{2}{s_1}}(n).
$$
Thus, imposing the growth condition
\begin{equation}\label{anis-b5} \zeta(n) \lesssim n^{\frac{s_1}{8}},\end{equation}
we obtain
\[|\text{Term}II_6|\lesssim n^{-\frac{1}{2}}\|\langle \partial_{\omega}\rangle^{s_1}W\|.\]

For Term $II_7$, using Fact 3, $P_mW=W$,  Cauchy-Schwarz inequality, Lemma \ref{commutator-2}, and Lemma \ref{lem5} under the condition  $s_2>\frac{1}{2}$ and $s_1>\frac{3 s_2}{2 s_2-1}>\frac{3}{2}$,  it follows
\begin{align}\label{anis-b6}
|\text{Term}II_7|&=|2\int_{[0,1]^2}P_m\langle \partial_{\omega}\rangle^{s_1}(W\partial_{\omega}\Phi)\langle \partial_{\omega}\rangle^{s_1}Wd\theta|\nonumber\\
&=|2\int_{[0,1]^2}[\langle \partial_{\omega}\rangle^{s_1},W]\partial_{\omega}\Phi\langle \partial_{\omega}\rangle^{s_1}W+W\langle \partial_{\omega}\rangle^{s_1}\partial_{\omega}\Phi \langle \partial_{\omega}\rangle^{s_1}Wd\theta|\nonumber\\
&\lesssim \|[\langle \partial_{\omega}\rangle^{s_1},W]\partial_{\omega}\Phi\|\|\langle \partial_{\omega}\rangle^{s_1}W\|+\|W\|\|\langle \partial_{\omega}\rangle^{s_1}\partial_{\omega}\Phi \|_{L^{\infty}}\|\langle \partial_{\omega}\rangle^{s_1}W\|\nonumber\\
&\lesssim \|\langle \partial_{\omega}\rangle^{s_1}W\|^2\|\partial_{\omega}\Phi\|_{L^{\infty}}+\|\partial_{\omega}W\|_{L^{\infty}}\|\langle \partial_{\omega}\rangle^{s_1-1}\partial_{\omega}\Phi\|\|\langle \partial_{\omega}\rangle^{s_1}W\|\nonumber\\
&\quad+\|W\|\|\langle \partial_{\omega}\rangle^{s_1}\partial_{\omega}\Phi\|_{L^{\infty}}\|\langle \partial_{\omega}\rangle^{s_1}W\|\nonumber\\
&\lesssim \|\langle \partial_{\omega}\rangle^{s_1}W\|^2\|\Phi\|_{H^{s_1,s_2}}+\|\partial_{\omega}W\|_{L^{\infty}}\|\Phi\|_{H^{s_1,s_2}}\|\langle \partial_{\omega}\rangle^{s_1}W\|\nonumber\\
&\quad+\|W\|\|\Phi\|_{H^{2s_1,2s_2}}\|\langle \partial_{\omega}\rangle^{s_1}W\|.
\end{align}

Next, applying  Lemmas \ref{anis-tech},  \ref{lem5}  and \ref{anis-lemma1},  the interpolation \eqref{1c4}, and Proposition \ref{anis-l2esti}, we have 
\begin{equation}\label{anis-c1}\|\partial_{\omega}W\|_{L^{\infty}}\lesssim \|W\|_{H^{s_1-\varepsilon,s_2-\varepsilon}}\lesssim \|W\|^{1-\theta}\|W\|^{\theta}_{H^{s_1,s_2}}\lesssim n^{-q(1-\theta)}+\zeta^{-(1-\theta)}(n) o_{n,m\rightarrow \infty}(1)\end{equation}
where $\varepsilon$ satisfies \eqref{anis-tech1} and $\theta=\max (\frac{s_1-\varepsilon}{s_1}, \frac{s_2-\varepsilon}{s_2})$.
Applying  Proposition \ref{anis-l2esti} and Lemma \ref{anis-lemma1} again, we have
\[\|W\|\|\Phi\|_{H^{2s_1,2s_2}}\lesssim \|W\|\|U^{\zeta(n)}_0\|_{H^{s_1,s_2}}\zeta(n)\lesssim (n^{-q}+\zeta^{-1}(n)\,o_{n,m\rightarrow \infty}(1))\zeta(n),\]where $0<q\leq \frac{s_2(s_1-1)}{s_1}$.
Imposing the growth condition
\begin{equation}\label{anis-b7} 1<\zeta(n) \lesssim n^{\frac{q}{2}},\end{equation}
and substituting the upper bound of $\|\partial_{\omega}W\|_{L^{\infty}}$ and $\|W\|\|\Phi\|_{H^{2s_1,s_2}}$ into the last line in 
\eqref{anis-b6}, we  get
\[|\text{Term}II_7|\lesssim \|\langle \partial_{\omega}\rangle^{s_1}W\|^2+\|\langle \partial_{\omega}\rangle^{s_1}W\|o_{n,m\rightarrow \infty}(1).\]

For Term $II_8$, using Fact 3, $P_mW=W$,  $ \Psi=P_mU$, Lemma \ref{lem5} under the condition  $s_2>\frac{1}{2}$ and $s_1>\frac{3 s_2}{2 s_2-1}$ , Proposition \ref{anis-l2esti} as well as $\|\partial_{\omega}W\|_{L^{\infty}}\lesssim o_{n,m\rightarrow \infty}(1)$ which has been proved in \eqref{anis-c1},  we have 
\begin{align}\label{2c5}
|\text{Term}II_8|&=|2\int_{[0,1]^2}\langle \partial_{\omega}\rangle^{s_1}P_m(\Psi\partial_{\omega}W)\langle \partial_{\omega}\rangle^{s_1}Wd\theta|\nonumber\\
&=|2\int_{[0,1]^2}[\langle \partial_{\omega}\rangle^{s_1},\Psi]\partial_{\omega}W\langle \partial_{\omega}\rangle^{s_1}W+\Psi\langle \partial_{\omega}\rangle^{s_1}\partial_{\omega}W \langle \partial_{\omega}\rangle^{s_1}Wd\theta|\nonumber\\
&\lesssim  \|[\langle \partial_{\omega}\rangle^{s_1},\Psi]\partial_{\omega}W\|\|\langle \partial_{\omega}\rangle^{s_1}W\|+\|\partial_{\omega}\Psi\|_{L^{\infty}}\|\langle \partial_{\omega}\rangle^{s_1}W\|^2\nonumber\\
&\lesssim \|\langle \partial_{\omega}\rangle^{s_1}\Psi\|\|\partial_{\omega}W\|_{L^{\infty}}\|\langle \partial_{\omega}\rangle^{s_1}W\|+\|\partial_{\omega}\Psi\|_{L^{\infty}}\|\langle \partial_{\omega}\rangle^{s_1-1}\partial_{\omega}W\|\|\langle \partial_{\omega}\rangle^{s_1}W\|\nonumber\\
&\quad+\|\Psi\|_{H^{s_1,s_2}}\|\langle \partial_{\omega}\rangle^{s_1}W\|^2\nonumber\\
&\lesssim \|\Psi\|_{H^{s_1,s_2}}\|\partial_{\omega}W\|_{L^{\infty}}\|\langle \partial_{\omega}\rangle^{s_1}W\|+\|\Psi\|_{H^{s_1,s_2}}\|\langle \partial_{\omega}\rangle^{s_1}W\|^2\nonumber\\
&\lesssim \|\langle \partial_{\omega}\rangle^{s_1}W\|o_{n,m\rightarrow \infty}(1)+\|\langle \partial_{\omega}\rangle^{s_1}W\|^2.
\end{align}
Finally, substituting the upper bounds of Terms $II_5$, $II_6$, $II_7$ and $II_8$ into \eqref{anis-b4},  we obtain
\begin{equation}\label{anis-b8}\frac{d}{dt}
\|\langle \partial_{\omega}\rangle^{s_1}W\|^2_{L^{2}(\mathbb{T}^2)}\lesssim \|\langle \partial_{\omega}\rangle^{s_1}W\|^2+\|\langle \partial_{\omega}\rangle^{s_1}W\|o_{n,m\rightarrow \infty}(1).
\end{equation}
Therefore,  after applying  Gronwall's inequality to \eqref{anis-b8}, we immediately have 
\begin{equation}\label{anis-b9}
\sup_{t\in [0,T]}\|\langle \partial_{\omega}\rangle^{s_1}W(t)\|_{L^{2}(\mathbb{T}^2)}\leq C(T)(\|\langle \partial_{\omega}\rangle^{s_1}W(0)\|_{L^{2}(\mathbb{T}^2)}+ o_{n,m\rightarrow \infty}(1))\leq o_{n,m\rightarrow \infty}(1),
\end{equation}
which is Lemma \ref{anis-lemma2}.
\end{proof}

The next lemma establishes the Cauchy property in the \(\omega^\perp\)-direction, which is the core difficulty of the anisotropic analysis. Unlike the \(\omega\)-direction, where the radial truncation \(P_n\) directly controls the \(\langle\partial_\omega\rangle^{s_1}\)-norm, the \(\omega^\perp\)-direction is hindered by the discrepancy between the isotropic truncation \(P_n\) and the anisotropic norm. More precisely, the radial truncation does not distinguish between the two directions, whereas the anisotropic norm requires independent control of the contributions in each direction. The parameter \(\zeta(n)\) is introduced precisely to compensate for this asymmetry. Additionally, the estimates in this direction require the anisotropic Sobolev embedding and interpolation (Lemma~\ref{lem5}) to transfer regularity from the \(\omega\)-direction, making the proof significantly more involved than that of Lemma~\ref{anis-lemma2}.

\begin{lem}\textbf{(Cauchy sequence in $\{\langle \partial_{\omega^{\perp}}\rangle^{s_2} P_nU\}_{n\geq 1}$)} \label{anis-lemma3} 
Let $P_nU$ be the unique solution  of the ILW equation
  \begin{equation*}
\begin{cases}\partial_t\Phi+\widetilde{\mathcal{T}}_\delta\partial^2_{\omega} \Phi+\frac{1}{\delta}\partial_{\omega}\Phi+P_n(\Phi \partial_{\omega}\Phi)=0,\quad\quad (\theta,t)\in \mathbb{T}^2\times (0,T),\\
\Phi|_{t=0} =U^{\zeta(n)}_0=P_{\zeta(n)^{1/s_1},\zeta(n)^{1/s_2}}U_0,
\end{cases}
\end{equation*} 
where the  parameters $T, s_1,s_2$, and $\zeta(n)$ satisfy 
\[0<T\leq \frac{\tau_0}{2}:=\frac{1}{2C\sup_{U_0\in \mathcal{K}}\|U_0\|_{H^{s_1, s_2}(\mathbb{T}^2)}},\quad  \mathcal{K} \subseteq H^{s_1, s_2}(\mathbb{T}^2) \text { is compact},\] 
\[s_2>\frac{1}{2},\quad s_1>\frac{3s_2}{2s_2-1}>\frac{3}{2}, \quad s_1\geq s_2,\]
\[1<\zeta(n)<\min\{n^{\frac{s_1(s_1-1)}{4(s_1+s_2)}}, n^{\frac{q}{2}}\},\quad 0<q\leq \frac{s_2(s_1-1)}{s_1},\]
and \(C\) is a constant depending only on $s_1$, $s_2$,  and \(\mathcal{K}\).
Then the sequence $\{\langle \partial_{\omega^{\perp}}\rangle^{s_2}P_nU\}_{n\geq 1}$ is Cauchy in $L^{\infty}(0, T; L^2(\mathbb{T}^2))$. More precisely,  for any $ n\leq m$,  we have 
\begin{equation}\label{anis-c0}
\sup_{t\in [0,T]}\|\langle \partial_{\omega^{\perp}}\rangle^{s_2}(P_nU-P_mU)(t)\|_{L^{2}(\mathbb{T}^2)}= o_{n,m\rightarrow \infty}(1).
\end{equation} 
\end{lem}

\begin{proof}To prove Lemma \ref{anis-lemma3}, we apply arguments analogous to those used in Lemma \ref{anis-lemma2}. 
Operating $\langle \partial_{\omega^{\perp}}\rangle^{s_2}$ on both sides of \eqref{anis-trun-4}, multiplying it  by $2\langle \partial_{\omega^{\perp}}\rangle^{s_2} W$ and integrating over $\mathbb{T}^2$, it follows
\begin{align}\label{anis-c4}
\frac{d}{dt}\|\langle \partial_{\omega^{\perp}}\rangle^{s_2}W\|^2_{L^{2}(\mathbb{T}^2)}=&\underbrace{2\int_{[0,1]^2}\left(\widetilde{\mathcal{T}}_\delta\partial^2_{\omega} \langle \partial_{\omega^{\perp}}\rangle^{s_2}W+\frac{1}{\delta}\partial_{\omega}\langle \partial_{\omega^{\perp}}\rangle^{s_2}W\right)\langle \partial_{\omega^{\perp}}\rangle^{s_2}Wd\theta}_{\text{ Term } III_{1}}\nonumber\\
&\quad +\underbrace{2\int_{[0,1]^2}(P_n-P_m)\langle \partial_{\omega^{\perp}}\rangle^{s_2} (\Phi \partial_{\omega}\Phi)\langle \partial_{\omega^{\perp}}\rangle^{s_2}Wd\theta}_{\text{ Term } III_{2}}\nonumber\\
&\quad+\underbrace{2\int_{[0,1]^2}P_m\langle \partial_{\omega^{\perp}}\rangle^{s_2}(W\partial_{\omega}\Phi)\langle \partial_{\omega^{\perp}}\rangle^{s_2}Wd\theta}_{\text{ Term } III_{3}}\nonumber\\
&\quad +\underbrace{2\int_{[0,1]^2}P_m\langle \partial_{\omega^{\perp}}\rangle^{s_2}(\Psi\partial_{\omega}W)\langle \partial_{\omega^{\perp}}\rangle^{s_2}Wd\theta}_{\text{ Term } III_{4}}.
\end{align}
For Term $III_1$, from Lemma \ref{lem1}, we have
\[\text{ Term } III_1=0.\]
For Term $III_2$,  because of  the fact that the radius of the frequency support of $(P_n-P_m)f$ is larger than $n$ for any  $n\leq m$ and $f\in L^2(\mathbb{T}^2)$, using Plancheral's identity, and Cauchy-Schwarz inequality,  it follows
\begin{align*}
|\text{Term} III_2|&=|2\int_{[0,1]^2}\frac{\langle \partial_{\omega^{\perp}}\rangle}{\langle \partial_{\omega^{\perp} }\rangle }(P_n-P_m)\langle \partial_{\omega^{\perp}}\rangle^{s_2} (\Phi \partial_{\omega}\Phi)\langle \partial_{\omega^{\perp}}\rangle^{s_2}Wd\theta|\nonumber\\
&\lesssim n^{-1}\|\langle \partial_{\omega^{\perp}}\rangle^{s_2}W\|\|\Phi \partial_{\omega}\Phi\|_{H^{0,s_2+1}(\mathbb{T}^2)}\nonumber\\
&\lesssim n^{-1/2}\|\langle \partial_{\omega^{\perp}}\rangle^{s_2}W\|\underbrace{n^{-1/2}\|\partial_{\omega}\Phi^2\|_{H^{0,s_2+1}(\mathbb{T}^2)}}_{B}.
\end{align*}

Using \eqref{ident1}, \eqref{1c5},  \eqref{1c2} and Proposition \ref{anis-l2esti}, we have 
\begin{align*}\|\partial_{\omega}\Phi^2\|_{H^{0,s_2+1}(\mathbb{T}^2)}&\leq\|\partial_{\omega}\Phi^2\|_{H^{s_1-1,\frac{(s_2+1)s_1}{s_1-1}\cdot\frac{s_1-1}{s_1}}(\mathbb{T}^2)}\nonumber\\
& \lesssim \|\Phi^2\|_{H^{s_1,\frac{(s_2+1)s_1}{s_1-1}}(\mathbb{T}^2)}\nonumber\\
&\lesssim  \|\Phi \|^2_{H^{s_1,\frac{(s_2+1)s_1}{s_1-1}}(\mathbb{T}^2)} \quad (s_1, s_2>1/2, \frac{1}{s_1}+\frac{s_1-1}{(s_2+1)s_1}<2 )\nonumber\\
&\lesssim \|U_0^{\zeta(n)}\|^2_{H^{s_1,\frac{(s_2+1)s_1}{s_1-1}}(\mathbb{T}^2)}. \end{align*}
Since 
\[\|U_0^{\zeta(n)}\|_{H^{s_1,\frac{(s_2+1)s_1}{s_1-1}}} \lesssim \zeta^{\frac{\frac{(s_2+1)s_1}{s_1-1}-s_2}{s_1}}(n)\|U_0^{\zeta(n)}\|_{H_\omega^{s_1, s_2}}  \lesssim\zeta^{\frac{s_1+s_2}{s_1(s_1-1)}}(n),\]
after imposing the growth condition
\begin{equation}\label{anis-c5} 1<\zeta(n) \lesssim n^{\frac{s_1(s_1-1)}{4(s_1+s_2)}},\end{equation} we know that $B=n^{-1/2}\|\partial_{\omega}\Phi^2\|_{H^{0,s_2+1}(\mathbb{T}^2)}$ is uniformally bounded, then we arrive at 
\[|\text{Term} III_2|\lesssim n^{-\frac{1}{2}}\|\langle \partial_{\omega^{\perp}}\rangle^{s_2}W\|.\]

For Term $III_3$, using Fact 3, $P_mW=W$,  Cauchy-Schwarz inequality,  and Lemmas \ref{commutator-2} and  \ref{lem5} under the condition  $s_2>\frac{1}{2}$ and $s_1>\frac{3 s_2}{2 s_2-1}$,  it follows
\begin{align}\label{anis-c6}
|\text{Term}III_3|&=|2\int_{[0,1]^2}P_m\langle \partial_{\omega^{\perp}}\rangle^{s_2}(W\partial_{\omega}\Phi)\langle \partial_{\omega^{\perp}}\rangle^{s_2}Wd\theta|\nonumber\\
&=|2\int_{[0,1]^2}[\langle \partial_{\omega^{\perp}}\rangle^{s_2},W]\partial_{\omega}\Phi\langle \partial_{\omega^{\perp}}\rangle^{s_2}W+W\langle \partial_{\omega^{\perp}}\rangle^{s_2}\partial_{\omega}\Phi \langle \partial_{\omega^{\perp}}\rangle^{s_2}Wd\theta|\nonumber\\
&\lesssim \|[\langle \partial_{\omega^{\perp}}\rangle^{s_2},W]\partial_{\omega}\Phi\|\|\langle \partial_{\omega^{\perp}}\rangle^{s_2}W\|+\|W\|\|\langle \partial_{\omega^{\perp}}\rangle^{s_2}\partial_{\omega}\Phi \|_{L^{\infty}}\|\langle \partial_{\omega^{\perp}}\rangle^{s_2}W\|.
\end{align}
If $s_2>1$,  using the condition  $s_1\geq s_2$ which makes $\frac{s_1(s_2-1)}{s_1-1}\leq s_2$,  we show that the right-hand side of \eqref{anis-c6} satisfies 
\begin{align*}
\text{RHS of } \eqref{anis-c6}&\lesssim \|\langle \partial_{\omega^{\perp}}\rangle^{s_2}W\|^2\|\partial_{\omega}\Phi\|_{L^{\infty}}+\|\partial_{\omega}W\|_{L^{\infty}}\|\langle \partial_{\omega^{\perp}}\rangle^{s_2-1}\partial_{\omega}\Phi\|\|\langle \partial_{\omega^{\perp}}\rangle^{s_2}W\|\nonumber\\
&\quad+\|W\|\|\langle \partial_{\omega^{\perp}}\rangle^{s_2}\Phi\|_{H^{s_1,s_2}(\mathbb{T}^2)}\|\langle \partial_{\omega^{\perp}}\rangle^{s_2}W\|\nonumber\\
&\lesssim \|\langle \partial_{\omega^{\perp}}\rangle^{s_2}W\|^2\|\Phi\|_{H^{s_1,s_2}(\mathbb{T}^2)}+\|\partial_{\omega}W\|_{L^{\infty}}\|\Phi\|_{H^{s_1,\frac{s_1(s_2-1)}{s_1-1}}(\mathbb{T}^2)}\|\langle \partial_{\omega^{\perp}}\rangle^{s_2}W\|\nonumber\\
&\quad+\|W\|\|\Phi\|_{H^{2s_1,2s_2}(\mathbb{T}^2)}\|\langle \partial_{\omega^{\perp}}\rangle^{s_2}W\|\nonumber\\
\lesssim &\|\langle \partial_{\omega^{\perp}}\rangle^{s_2}W\|^2\|\Phi\|_{H^{s_1,s_2}(\mathbb{T}^2)}+\|\partial_{\omega}W\|_{L^{\infty}}\|\Phi\|_{H^{s_1,s_2}(\mathbb{T}^2)}\|\langle \partial_{\omega^{\perp}}\rangle^{s_2}W\|\nonumber\\
&\quad+\|W\|\|\Phi\|_{H^{2s_1,2s_2}(\mathbb{T}^2)}\|\langle \partial_{\omega^{\perp}}\rangle^{s_2}W\|. 
\end{align*}
If $s_2\in (\frac{1}{2}, 1]$,  the right-hand side of \eqref{anis-c6} also satisfies 
\begin{align*}
\text{RHS of } \eqref{anis-c6} &\lesssim \|\langle \partial_{\omega^{\perp}}\rangle^{s_2}W\|^2\|\partial_{\omega}\Phi\|_{L^{\infty}}+\|W\|\|\langle \partial_{\omega^{\perp}}\rangle^{s_2}\Phi\|_{H^{s_1,s_2}(\mathbb{T}^2)}\|\langle \partial_{\omega^{\perp}}\rangle^{s_2}W\|\nonumber\\
&\lesssim \|\langle \partial_{\omega^{\perp}}\rangle^{s_2}W\|^2\|\Phi\|_{H^{s_1,s_2}(\mathbb{T}^2)}+\|W\|\|\Phi\|_{H^{2s_1,2s_2}(\mathbb{T}^2)}\|\langle \partial_{\omega^{\perp}}\rangle^{s_2}W\|.
\end{align*}
Since
\begin{equation}\label{anis-c11} 
\|\Phi\|_{H_\omega^{2 s_1, 2s_2}(\mathbb{T}^2)} \leq 2\|U_0^{\zeta(n)}\|_{H^{2s_1, 2s_2}(\mathbb{T}^2)} \lesssim \zeta(n)\|U_0^{\zeta(n)}\|_{H^{s_1, s_2}(\mathbb{T}^2)}  \lesssim \zeta(n), \end{equation}after imposing the condition 
\begin{equation}\label{anis-c7}\zeta(n)\lesssim n^{\frac{q}{2}},\end{equation}
and substituting which into the right-hand side of \eqref{anis-c6},  using  $\|W\|_{ L^2(\mathbb{T}^2)} \lesssim n^{-q}+\zeta^{-1}(n)o_{n,m\rightarrow \infty}(1)$ and  $\|\partial_{\omega}W\|_{L^{\infty}(\mathbb{T}^2)} \lesssim  o_{n,m\rightarrow \infty}(1)$  which have been proved in Lemma \ref{anis-lemma1} and  \eqref{anis-c1}, respectively,  it follows 
\begin{align*}
|\text{Term} III_3|\lesssim 
\|\langle \partial_{\omega^{\perp}}\rangle^{s_2}W\|^2+\|\langle \partial_{\omega^{\perp}}\rangle^{s_2}W\|\,o_{n,m\rightarrow+\infty}(1).
\end{align*}

For Term $III_4$, using Fact 3, $P_mW=W$,  $ \Psi=P_mU$, Lemma \ref{lem5} under the condition  $s_2>\frac{1}{2}$ and $s_1>\frac{3 s_2}{2 s_2-1}$ , Proposition \ref{anis-l2esti} as well as $\|\partial_{\omega}W\|_{L^{\infty}}\lesssim o_{n,m\rightarrow \infty}(1)$ which has been proved in \eqref{anis-c1},  we have 
\begin{align}\label{anis-c88}
 |\text{Term} III_4|&=|2\int_{[0,1]^2}\langle \partial_{\omega^{\perp}}\rangle^{s_2}P_m(\Psi\partial_{\omega}W)\langle \partial_{\omega^{\perp}}\rangle^{s_2}Wd\theta|\nonumber\\
&=|2\int_{[0,1]^2}[\langle \partial_{\omega^{\perp}}\rangle^{s_2},\Psi]\partial_{\omega}W\langle \partial_{\omega^{\perp}}\rangle^{s_2}W+\Psi\langle \partial_{\omega^{\perp}}\rangle^{s_2}\partial_{\omega}W \langle \partial_{\omega^{\perp}}\rangle^{s_2}Wd\theta|\nonumber\\
&\lesssim \|[\langle \partial_{\omega^{\perp}}\rangle^{s_2},\Psi]\partial_{\omega}W\|\|\langle \partial_{\omega^{\perp}}\rangle^{s_2}W\|+\|\partial_{\omega}\Psi\|_{L^{\infty}}\|\langle \partial_{\omega^{\perp}}\rangle^{s_2}W\|^2.
\end{align}

If $s_2>1$, using the condition
\begin{equation}\label{anis-c9}1<s_2<s_1,\end{equation}
and choosing any $\eta\in (1-\frac{1}{s_2},1-\frac{1}{s_1}) $ which makes $\frac{1}{1-\eta}<s_1
 $ and $\frac{s_2-1}{\eta}<s_2$, then from Young's inequality and interpolation, it follows
\begin{equation}\label{anis-d0}\|\langle \partial_{\omega^{\perp}}\rangle^{s_2-1}\partial_{\omega}W\|\lesssim \|W\|_{H^{\frac{1}{1-\eta}, \frac{s_2-1}{\eta}}(\mathbb{T}^2)}\lesssim \|W\|^{1-\widetilde{\eta}}\|W\|^{\widetilde{\eta}}_{H^{s_1,s_2}(\mathbb{T}^2)}\lesssim o_{n\rightarrow +\infty}(1),\end{equation}
where \[\widetilde{\eta}=\max\{\frac{1}{s_1(1-\eta)},\frac{s_2-1}{s_2\eta}\}\in (0,1).\]
Hence, using $\|\partial_{\omega}W\|_{L^{\infty}}\lesssim o_{n,m\rightarrow \infty}(1)$ again, we can continue to estimate the  right-hand side of \eqref{anis-c88} as 
\begin{align}\text{ RHS of  } \eqref{anis-c88} &\lesssim \|\langle \partial_{\omega^{\perp}}\rangle^{s_2}\Psi\|\|\partial_{\omega}W\|_{L^{\infty}}\|\langle \partial_{\omega^{\perp}}\rangle^{s_2}W\|+\|\partial_{\omega^{\perp}}\Psi\|_{L^{\infty}}\|\langle \partial_{\omega^{\perp}}\rangle^{s_2-1}\partial_{\omega}W\|\|\langle \partial_{\omega^{\perp}}\rangle^{s_2}W\|\nonumber\\
&\quad+\|\Psi\|_{H^{s_1,s_2}(\mathbb{T}^2)}\|\langle \partial_{\omega^{\perp}}\rangle^{s_2}W\|^2\nonumber\\
&\lesssim \|\Psi\|_{H^{s_1,s_2}(\mathbb{T}^2)}\|\partial_{\omega}W\|_{L^{\infty}}\|\langle \partial_{\omega^{\perp}}\rangle^{s_2}W\|+\|\Psi\|_{H^{s_1,s_2}(\mathbb{T}^2)}\|\langle \partial_{\omega}\rangle^{s_1}W\|o_{n,m\rightarrow\infty}(1)\nonumber\\
&\quad+\|\Psi\|_{H^{s_1,s_2}(\mathbb{T}^2)}\|\langle \partial_{\omega^{\perp}}\rangle^{s_2}W\|^2\nonumber\\
&\lesssim \|\langle \partial_{\omega}\rangle^{s_1}W\|o_{n,m\rightarrow \infty}(1)+\|\langle \partial_{\omega}\rangle^{s_1}W\|^2.
\end{align}

If $s_2\in (\frac{1}{2}, 1]$, using the  commutator estimate \eqref{com4} and \eqref{anis-c1}, we can continue to estimate the  right-hand side of \eqref{anis-c88} as 
\begin{align}\label{2c6} \text{RHS of  } \eqref{anis-c88}&\lesssim \|\langle \partial_{\omega^{\perp}}\rangle^{s_2}\Psi\|\|\partial_{\omega}W\|_{L^{\infty}}\|\langle \partial_{\omega^{\perp}}\rangle^{s_2}W\|+\|\Psi\|_{H^{s_1,s_2}(\mathbb{T}^2)}\|\langle \partial_{\omega^{\perp}}\rangle^{s_2}W\|^2\nonumber\\
&\lesssim \|\Psi\|_{H^{s_1,s_2}(\mathbb{T}^2)}\|\partial_{\omega}W\|_{L^{\infty}}\|\langle \partial_{\omega^{\perp}}\rangle^{s_2}W\|+\|\Psi\|_{H^{s_1,s_2}(\mathbb{T}^2)}\|\langle \partial_{\omega^{\perp}}\rangle^{s_2}W\|^2\nonumber\\
&\lesssim \|\langle \partial_{\omega^{\perp}}\rangle^{s_2}W\|o_{n,m\rightarrow \infty}(1)+\|\langle \partial_{\omega^{\perp}}\rangle^{s_2}W\|^2.
\end{align}
Therefore, for  Term $III_4$, we have 
\begin{align*}|\text{Term } III_4|\lesssim &\|\langle \partial_{\omega^{\perp}}\rangle^{s_2}W\|o_{n,m\rightarrow \infty}(1)+\|\langle \partial_{\omega^{\perp}}\rangle^{s_2}W\|^2.
\end{align*}

Finally, substituting the upper bounds of Terms $III_1$, $III_2$, $III_3$ and $III_4$ into \eqref{anis-b4},  we obtain
\begin{equation}\label{anis-d1}
\frac{d}{dt}\|\langle \partial_{\omega^{\perp}}\rangle^{s_2}W\|^2_{L^{2}(\mathbb{T}^2)}\lesssim \|\langle \partial_{\omega^{\perp}}\rangle^{s_2}W\|^2+\|\langle \partial_{\omega^{\perp}}\rangle^{s_2}W\|o_{n,m\rightarrow \infty}(1).
\end{equation}
Therefore,  after applying  Gronwall's inequality to \eqref{anis-d0}, we immediately have 
\begin{equation}\label{anis-d2}
\sup_{t\in [0,T]}\|\langle \partial_{\omega^{\perp}}\rangle^{s_2}W(t)\|_{L^{2}(\mathbb{T}^2)}\leq C(T)(\|\langle \partial_{\omega^{\perp}}\rangle^{s_2}W(0)\|_{L^{2}(\mathbb{T}^2)}+ o_{n,m\rightarrow \infty}(1))=o_{n,m\rightarrow \infty}(1),
\end{equation}
which is Lemma \ref{anis-lemma3}.
\end{proof}

\begin{prop} \label{anis-prop2}\textbf{(Cauchy sequence in $H^{s_1,s_2}(\mathbb{T}^2)$)} Let $P_nU$ be the unique solution  of the ILW equation
  \begin{equation*}
\begin{cases}\partial_t\Phi+\widetilde{\mathcal{T}}_\delta\partial^2_{\omega} \Phi+\frac{1}{\delta}\partial_{\omega}\Phi+P_n(\Phi \partial_{\omega}\Phi)=0,\quad\quad (\theta,t)\in \mathbb{T}^2\times (0,T)\\
\Phi|_{t=0} =U^{\zeta(n)}_0=P_{\zeta(n)^{1/s_1},\zeta(n)^{1/s_2}}U_0,
\end{cases}
\end{equation*} 
where the  parameters $T, s_1,s_2$, and $\zeta(n)$ satisfy 
\begin{equation}\label{anis-d4}0<T\leq \frac{\tau_0}{2}:=\frac{1}{2C\sup_{U_0\in \mathcal{K}}\|U_0\|_{H^{s_1, s_2}(\mathbb{T}^2)}},\quad  \mathcal{K} \subseteq H^{s_1, s_2}(\mathbb{T}^2) \text { is compact },\end{equation}
\begin{equation}\label{anis-d5}s_2>\frac{1}{2},\quad s_1>\frac{3s_2}{2s_2-1}>\frac{3}{2}, \quad s_1\geq s_2,\end{equation}
\begin{equation}\label{anis-d6}1<\zeta(n)<\min\{n^{\frac{s_1}{8}}, n^{\frac{q}{2}}, n^{\frac{s_1(s_1-1)}{4(s_1+s_2)}}\},\quad 0<q\leq \frac{s_2(s_1-1)}{s_1},\end{equation}
and \(C\) is a constant depending only on $s_1$, $s_2$,  and \(\mathcal{K}\).
Then the sequence $\{P_nU\}_{n\geq 1}$ is Cauchy in \newline $L^{\infty}(0, T; H^{s_1,s_2}(\mathbb{T}^2))$. More precisely,  for any $ n\leq m$,  we have 
\begin{equation}\label{anis-d3}
\sup_{t\in [0,T]}\|(P_nU-P_mU)(t)\|_{H^{s_1,s_2}(\mathbb{T}^2)}= o_{n,m\rightarrow \infty}(1),
\end{equation} 
\end{prop}

\begin{proof}  For any $n\leq m$, applying Lemmas \ref{anis-lemma2} and \ref{anis-lemma3} together with the definition of $H^{s_1,s_2}$, we obtain 
\begin{align*}
\|(P_nU-P_mU)(t)\|_{H^{s_1,s_2}(\mathbb{T}^2)}
&\leq \|\langle \partial_{\omega} \rangle^{s_1}(P_nU-P_mU)(t)\|_{L^{2}(\mathbb{T}^2)}+ \|\langle \partial_{\omega^{\perp}} \rangle^{s_1}(P_nU-P_mU)(t)\|_{L^{2}(\mathbb{T}^2)}\\
&= o_{n,m\rightarrow \infty}(1)
\end{align*} holds for every $t\in [0,T]$ and for all parameters satisfying \eqref{anis-d4}, \eqref{anis-d5}, and \eqref{anis-d6}.
\end{proof}

Having established the Cauchy property of the sequence $\{P_nU\}$ in the full anisotropic norm, we now verify that the corresponding dispersive terms and nonlinearities also converge in the appropriate lower-regularity spaces. These convergence properties will be essential in Section~\ref{sect:proth2} when passing to the limit in the equation.

\begin{cor}\label{anis-prop4}(\textbf{$\{P_n \widetilde{\mathcal{T}} \partial_\omega^2 U\}_{n \geq 1}$, $\{P_n \partial_\omega U\}_{n \geq 1}$ are Cauchy}) Let the sequence $\{P_n U\}_{n \geq 1}$, the parameters $s_1, s_2, T, \zeta(n)$ be the same given in Proposition \ref{anis-prop2}. Then the sequences $\{P_n  \widetilde{\mathcal{T}} \partial_\omega^2 U\}_{n \geq 1}$ and  $\{P_n \partial_\omega U\}_{n \geq 1}$ are Cauchy in the space $L^{2}(\mathbb{T}^2)$  and $H^{s_1-1, 0}(\mathbb{T}^2)$ with $s_1\geq 2$, respectively. More precisely, for any $n \leq m$, we have
\begin{equation}\label{anis-d8} \sup _{t \in[0, T]}\|(P_n\widetilde{\mathcal{T}}\partial_\omega^2 U-P_m\widetilde{\mathcal{T}} \partial_\omega^2 U)(t)\|_{L^{2}(\mathbb{T}^2)} = o_{n,m \rightarrow \infty}(1) . \quad\footnote{ This is the only place in the paper which requires $s_1\geq 2$. The main reason lies in the tangential derivative in dispersive operators, i.e., $\widetilde{\mathcal{T}}\partial_\omega^{k} U$ where $k\in \mathbb{R}^{+}$.  It can be directly checked that if  $\|\partial_\omega^{k} U\|_{\widetilde{s}_1,0}\leq \|U\|_{H^{s_1,s_2}}$ one needs $\max\{\widetilde{s}_1+k,k\}\leq s_1$. }\end{equation}
\begin{equation}\label{anis-d9} \sup _{t \in[0, T]}\|(P_n \partial_\omega U-P_m \partial_\omega U)(t)\|_{H^{s_1-1, 0}(\mathbb{T}^2)} = o_{n, m \rightarrow \infty}(1) .\end{equation}
\end{cor}

\begin{proof}For any $n \leq m$, using  Proposition \ref{anis-prop2} and the additional restriction $s_1\geq 2$, it can be directly checked
\[\|P_n \widetilde{\mathcal{T}} \partial_\omega^2 U-P_m \widetilde{\mathcal{T}} \partial_\omega^2 U\|_{H^{0, 0}(\mathbb{T}^2)} \leq\|P_n U-P_m U\|_{H^{2,0}(\mathbb{T}^2)} \leq\|P_n U-P_m U\|_{H^{s_1, s_2}(\mathbb{T}^2)} \lesssim o_{n, m \rightarrow \infty}(1) .\]
Similarly, using the condition $ s_1>1$ and Proposition \ref{anis-prop2},
\[\|P_n \partial_\omega U-P_m \partial_\omega U\|_{H^{ s_1-1, 0}(\mathbb{T}^2)} \leq\|P_n U-P_m U\|_{H^{ s_1,0}(\mathbb{T}^2)} \leq\|P_n U-P_m U\|_{H^{s_1, s_2}(\mathbb{T}^2)} \lesssim o_{n, m \rightarrow \infty}(1) .\]
\end{proof}

\begin{prop}\label{anis-prop3}\textbf{($\{P_n[\partial_\omega(P_n U)^2]\}_{n \geq 1}$ is Cauchy)} Let the sequence $\{P_n U\}_{n \geq 1}$, the parameters $s_1$,  $s_2$,  $T$, and  $\zeta(n)$ be the same given in Proposition \ref{anis-prop2}.  There  exist $\widetilde{s}_1>0$, $\widetilde{s}_2>0$, and $\gamma>0$, such that the nonlinear sequence $\{P_n[\partial_\omega(P_n U)^2]\}_{n \geq 1}$ is a Cauchy sequence in the anisotropic quasi-periodic space $H^{\widetilde{s_1}-\gamma, \widetilde{s_2}-\gamma}(\mathbb{T}^2)$. More precisely, for any $n \leq m$, we have
\begin{equation}\label{anis-e^{-iomega xcdot k}{-iomega cdot k x}}
\sup _{t \in[0, T]}\|(P_n[\partial_\omega(P_n U)^2]-P_m[\partial_\omega(P_m U)^2])(t)\|_{H^{\widetilde{s_1}-\gamma, \widetilde{s_2}-\gamma}(\mathbb{T}^2)}= o_{n, m \rightarrow \infty}(1), \end{equation}
where
\begin{equation}\label{anis-e^{-iomega xcdot k}{-iomega cdot k x}}
\frac{1}{2}<\widetilde{s}_1 \leq s_1-1, \quad \frac{1}{2}<\widetilde{s}_2 \leq \frac{s_2}{1+\frac{1}{\widetilde{s}_1}}, \quad \frac{1}{\widetilde{s}_1}+\frac{1}{\widetilde{s}_2}<2 , \end{equation}
\begin{equation}\label{anis-e^{-iomega xcdot k}{-iomega cdot k x}}0<\gamma<\min \{\gamma_A, \gamma_B\}, \end{equation}
\[\gamma_A=\min \{\widetilde{s}_1-\frac{1}{2}, \widetilde{s}_2-\frac{1}{2}\},\]
\[\gamma_B=\frac{\widetilde{s}_1+\widetilde{s}_2-1+\sqrt{(\widetilde{s}_1-\widetilde{s}_2)^2+1}}{2}.\]
\end{prop}

\begin{proof} We continue to use the notation  introduced in the proof of Lemma \ref{anis-lemma1}, i.e., $W=P_n U-P_m U=\Phi-\Psi$ solves \eqref{anis-trun-4} with $\Phi=P_n U$ and $\Psi=P_m U$ solving \eqref{anis-sol-a} and \eqref{anis-sol-b}, respectively.

From \eqref{anis-trun-4}, we know that
\begin{align*}
& P_n[(P_n U)(P_n \partial_\omega U)]-P_m[(P_m U)(P_m \partial_\omega U)] \\
= &(P_n-P_m)(\Phi \partial_\omega \Phi)+P_m(W \partial_\omega \Phi)+P_m(\Psi \partial_\omega W) .
\end{align*}
Now, we set $\widetilde{s}_1 \in \mathbb{R}^{+}, \widetilde{s}_2 \in \mathbb{R}^{+}$ and $\gamma \in \mathbb{R}^{+}$satisfying
\begin{equation}\label{1c8}
\widetilde{s}_1>\frac{1}{2}, \quad \widetilde{s}_2>\frac{1}{2}, \quad \frac{1}{\widetilde{s}_1}+\frac{1}{\widetilde{s}_2}<2,  \end{equation}
\begin{equation}\label{1c9}0<\gamma<\min \{\widetilde{s}_1-\frac{1}{2}, \widetilde{s}_2-\frac{1}{2}, \frac{\widetilde{s}_1+\widetilde{s}_2-1-\sqrt{(\widetilde{s}_1-\widetilde{s}_2)^2+1}}{2}\}
\end{equation}
which makes both $H^{\widetilde{s}_1, \widetilde{s}_2}(\mathbb{T}^2)$ and $H^{\widetilde{s}_1-\gamma, \widetilde{s}_2-\gamma}(\mathbb{T}^2)$ be Banach algebras. Then applying Lemma \ref{decayrate}, it can be directly checked that 
\begin{align}\label{1d5}
&\|P_n[(P_n U)(P_n \partial_\omega U)]-P_m[(P_m U)(P_m \partial_\omega U_{m, b})]\|_{H^{\widetilde{s}_1}-\gamma, \widetilde{s}_2-\gamma(\mathbb{T}^2)} \nonumber\\
&\lesssim \|(P_n-P_m)(\Phi \partial_\omega \Phi)\|_{H^{\widetilde{s}_1-\gamma, \widetilde{s}_2-\gamma}(\mathbb{T}^2)}+\| P_m(W \partial_\omega \Phi)\|_{H^{\widetilde{s}_1-\gamma, \widetilde{s}_2-\gamma}(\mathbb{T}^2)}+\| P_m(\Psi \partial_\omega W) \|_{H^{\widetilde{s}_1-\gamma, \widetilde{s}_2-\gamma}(\mathbb{T}^2)} \nonumber\\
&\lesssim  \frac{1}{n^\gamma}\|\Phi \partial_\omega \Phi\|_{H^{\widetilde{s}_1, \widetilde{s}_2}(\mathbb{T}^2)}+\|W \partial_\omega \Phi\|_{H^{\widetilde{s}_1-\gamma, \widetilde{s}_2-\gamma}(\mathbb{T}^2)}+\|\Psi \partial_\omega W\|_{H^{\widetilde{s}_1-\gamma, \widetilde{s}_2-\gamma}(\mathbb{T}^2)}\nonumber\\
&\lesssim  \frac{1}{n^\gamma}\|\Phi\|_{H^{\widetilde{s}_1, \widetilde{s}_2}(\mathbb{T}^2)}\|\partial_\omega \Phi\|_{H^{\widetilde{s}_1, \widetilde{s}_2}(\mathbb{T}^2)}+\|W\|_{H^{\widetilde{s}_1-\gamma, \widetilde{s}_2-\gamma}(\mathbb{T}^2)}\|\partial_\omega \Phi\|_{H^{\widetilde{s}_1-\gamma, \widetilde{s}_2-\gamma}(\mathbb{T}^2)}\nonumber\\
& \quad+\|\Psi\|_{H^{\widetilde{s}_1-\gamma, \widetilde{s}_2-\gamma}(\mathbb{T}^2)}\|\partial_\omega W\|_{H^{\widetilde{s}_1-\gamma, \widetilde{s}_2-\gamma}(\mathbb{T}^2)}.
\end{align}
Now, using the condition
\begin{equation}\label{1d1}
0<\widetilde{s}_1<s_1-1, \quad \widetilde{s}_2+\frac{\widetilde{s}_2}{\widetilde{s}_1}<s_2, \quad \gamma>0,
\end{equation}
and $\|\Phi\|_{H^{s_1, s_2}(\mathbb{T}^2)} \leq C(\|U_0\|_{H^{s_1, s_2}(\mathbb{T}^2)}),\|\Psi\|_{H^{s_1, s_2}} \leq C(\|U_0\|_{H^{s_1, s_2}(\mathbb{T}^2)})$, we have
\[\|\Phi\|_{H^{\widetilde{s}_1, \widetilde{s}_2}(\mathbb{T}^2)} \lesssim\|\Phi\|_{H^{s_1, s_2}(\mathbb{T}^2)} \lesssim 1\]
\[\|\partial_\omega \Phi\|_{H^{\widetilde{s}_1, \widetilde{s}_2}(\mathbb{T}^2)} \lesssim\|\Phi\|_{H^{\widetilde{s}_1+1, \widetilde{s}_2}+\frac{\widetilde{s}_2}{\widetilde{s}_1}(\mathbb{T}^2)} \lesssim\|\Phi\|_{H^{s_1, s_2}(\mathbb{T}^2)} \lesssim 1 \]
\[\|\partial_\omega \Phi\|_{H^{\widetilde{s}_1-\gamma, \widetilde{s}_2-\gamma}(\mathbb{T}^2)} \lesssim\|\partial_\omega \Phi\|_{H^{\widetilde{s}_1, \widetilde{s}_2}(\mathbb{T}^2)} \lesssim 1\]
\[\|\Psi\|_{H^{\widetilde{s}_1-\gamma, \widetilde{s}_2-\gamma}(\mathbb{T}^2)} \lesssim\|\Psi\|_{H^{\widetilde{s}_1, \widetilde{s}_2}(\mathbb{T}^2)} \lesssim\|\Psi\|_{H^{s_1, s_2}(\mathbb{T}^2)} \lesssim 1.\]
For $\gamma>0$, using the condition \eqref{1d1} and  Proposition \ref{anis-prop2}, we have
\[\|W\|_{H^{\widetilde{s}_1-\gamma, \widetilde{s}_2-\gamma}(\mathbb{T}^2)} \leq\|W\|_{H^{\widetilde{s}_1, \widetilde{s}_2}(\mathbb{T}^2)}=\|W\|_{H^{s_1, s_2}(\mathbb{T}^2)} \lesssim o_{n, m \rightarrow+\infty}(1), \]
\[\|\partial_\omega W\|_{H^{\widetilde{s}_1-\gamma, \widetilde{s}_2-\gamma}(\mathbb{T}^2)} \leq \|\partial_\omega W\|_{H^{\widetilde{s}_1, \widetilde{s}_2}(\mathbb{T}^2)} \leq\|W\|_{H^{\widetilde{s}_1+1, \widetilde{s}_2+\frac{\widetilde{s}_2}{s_1}}(\mathbb{T}^2)} \leq\|W\|_{H^{s_1, s_2}(\mathbb{T}^2)}=o_{n, m \rightarrow \infty}(1) .\]
Finally, substituting the estimates of $\|\Phi\|_{H^{\widetilde{s}_1, \widetilde{s}_2}(\mathbb{T}^2)}$, $\|\partial_\omega \Phi\|_{H^{\widetilde{s}_1,\widetilde{s}_2}(\mathbb{T}^2)}$, $\|\partial_\omega \Phi\|_{H^{\widetilde{s}_1-\gamma, \widetilde{s}_2-\gamma}(\mathbb{T}^2)}$, $\|\Psi\|_{H^{\widetilde{s}_1-\gamma, \widetilde{s}_2-\gamma}(\mathbb{T}^2)}$, $\|\partial_\omega W\|_{H^{\widetilde{s}_1-\gamma, \widetilde{s}_2-\gamma}(\mathbb{T}^2)}$, $\|W\|_{H^{\widetilde{s}_1-\gamma, \widetilde{s}_2-\gamma}(\mathbb{T}^2)}$ into the right-hand side of \eqref{1d5}, we arrive at
\begin{equation}\label{1d6}
 \|P_n[P_n U \partial_\omega P_n U]-P_m[P_m U \partial_\omega P_m U]\|_{H^{\widetilde{s}_1-\gamma, \widetilde{s}_2-\gamma}(\mathbb{T}^2)} 
= o_{n, m \rightarrow \infty}(1) 
\end{equation}if $\gamma$ satisfies \eqref{1c8}, \eqref{1c9} and \eqref{1d1}.
\end{proof}

To summarize, we have constructed a sequence $\{P_nU\}_{n\ge1}$ of smooth solutions to the truncated anisotropic ILW equation \eqref{truncate-2}, with initial data truncated by the parameter $\zeta(n)$. Propositions \ref{anis-prop2} and \ref{anis-prop3} establish that this sequence is Cauchy in $L^\infty_T H^{s_1,s_2}(\mathbb T^2)$, and that its nonlinearities and dispersive terms converge in the appropriate spaces. These compactness properties will be used in Section~\ref{sect:proth2} to construct a limiting solution $A\in C([0,T];H^{s_1,s_2}(\mathbb T^2))$ of the 2D ILW equation \eqref{ILW-1}.

\section{Proof of Theorem \ref{th1}} \label{sect:proth1}
\setcounter{equation}{0}

This section is devoted to the proof of Theorem~\ref{th1}, namely 
the global well-posedness of the 1D ILW equation, 
\begin{equation}\label{ILW-00}
\partial_t u+\mathcal{T}_\delta \partial_x^2 u+\frac{1}{\delta} \partial_x u+u \partial_x u=0, \quad\quad (x,t)\in \mathbb{R}\times \mathbb{R}^{+},
\end{equation}
with the quasi-periodic initial data $u(x,0)$ in the isotropic Sobolev space $H^s_{qp}$.  Using the 
compactness results from Section~\ref{est-iso}, we first construct a 
local solution to the lifted 2D ILW equation (Proposition~\ref{prop0}), 
\begin{equation}\label{Z11}
\begin{cases}
A_t+\widetilde{\mathcal{T}}_\delta(\omega \cdot \nabla_\theta)^2A+\frac{1}{\delta}(\omega \cdot \nabla_\theta) A+A(\omega \cdot \nabla_\theta) A=0, \quad(\theta, t) \in \mathbb{T}^2 \times \mathbb{R}^{+},  \\
A(\theta, 0)=g_0,
\end{cases}
\end{equation}where the operator $\widetilde{\mathcal{T}}_\delta((\omega \cdot \nabla_\theta)^2 A)$ has been defined in \eqref{def1} and the initial data $g_0 \in H^s(\mathbb{T}^2)$, then project it to the 1D quasi-periodic setting via Proposition~\ref{prop0}. 
Uniqueness is established by a direct energy argument, and global existence follows from the scaling covariance of the ILW equation \eqref{ILW-00} under quasi-periodic setting.

\begin{prop}\label{Pro-LWP} \textbf{(Local well-posedness in isotropic  quasi-periodic space) }Let $s>2$ and $g_0\in H^s(\mathbb{T}^2)$.  There exists a time $T(\|g_0\|_{H^s(\mathbb{T}^2)}):=2^{-1}C^{-1}(\|g_0\|_{L^2(\mathbb{T}^2)}+\|D_\theta^s g_0\|_{L^2(\mathbb{T}^2)})^{-1}$, where $C$ is an absolute constant, such that 2D ILW equation $\eqref{Z11}$  has a unique solution $A(\theta,t; g_0)\in C([0,T]; H^s(\mathbb{T}^2))$ satisfying 
\begin{equation}\label{2b1}\|A\|_{C([0,T]; H^s(\mathbb{T}^2))}\leq 2\|g_0\|_{H^s_{qp}}.\end{equation} Furthermore, the data-to-solution map is continuous. More precisely,  for any initial data $g_0,f_0\in H^{s}(\mathbb{T}^2)$ and any $\eta>0$,  there exists a sufficiently large constant $n>0$ and then a sufficiently small constant $\widetilde{\eta}:=\min\{\frac{\eta}{4}e^{-C_1T},\frac{\eta}{4C_1},n^{-1}\}$, if  $\|g_0-f_0\|_{H^s(\mathbb{T}^2)}<\widetilde{\eta}$,  we have
 \[\|A(\theta, t ; g_0)-A(\theta, t ; f_0)\|_{ C([0,T]; H^s(\mathbb{T}^2))}\lesssim  \eta . \]
\end{prop}

\begin{proof} \textbf{ Step 1. (Existence of the solution)}  For the given initial data $g_0 \in H^s(\mathbb{T}^2)$, recalling the notations $P_n U_{n, a}, P_m U_{m, b}$ as well as the restrictions on $n, m, a, b$, especially the restriction \eqref{c6} in Proposition \ref{Pro-Cauchy1}, after truncating \eqref{Z11} in an appropriate way, we will get a solution sequence $\left\{U_{a^{c(s)},  a}\right\}_{a=1}^{\infty}$ which solves
\begin{equation}
\begin{cases}\label{z22}
\partial_t P_{a^{c(s)}} U_{a^{c(s)}, a}+\widetilde{\mathcal{T}}_\delta \partial_\omega^2 P_{a^{c(s)}} U_{a^{c(s)}, a}+\frac{1}{\delta} \partial_\omega P_{a^{c(s)}} U_{a^{c(s)}, a} +P_{a^{c(s)}}\left(P_{a^{c(s)}} U_{a^{c(s)}, a} \partial_\omega P_{a^{c(s)}} U_{a^{c(s)}, a}\right)=0,  \\
\left.P_{a^{c(s)}} U_{a^{c(s)}, a}\right|_{t=0}=P_a g_0,
\end{cases}
\end{equation} where
\begin{equation}\label{cond-a}a=n^{\min \{\frac{1-\epsilon}{2},\frac{1}{s}-\epsilon, 1-\frac{2}{s}-\epsilon\}}:=n^{\frac{1}{c(s)}}, \quad c(s)=[\min\{\frac{1-\epsilon}{2}, \frac{1}{s}-\epsilon, 1-\frac{2}{s}-\epsilon\}]^{-1}>0.\end{equation}

Applying Proposition \ref{l2esti}, we immediately have
\begin{equation}\label{z2}
\|P_{a^{c(s)}} U_{a^{c(s)}, a}(t)\|_{L^2(\mathbb{T}^2)}=\|P_a g_0\|_{L^2(\mathbb{T}^2)} \leq\|g_0\|_{L^2(\mathbb{T}^2)},\quad t\in [0,T].\end{equation}
Recalling \eqref{0b3},  it readily follows that  
 \begin{align}\label{z3}
\|P_{a^{c(s)}} U_{a^{c(s)}, a}(t)\|_{L^2(\mathbb{T}^2)}+\|D_\theta^s P_{a^{c(s)}} U_{a^{c(s)}, a}(t) \|_{L^2(\mathbb{T}^2)} 
\leq &  2(\|g_0\|_{L^2(\mathbb{T}^2)}+\|D^{s}_{\theta}g_0\|_{L^2(\mathbb{T}^2)}),\quad\quad \forall t\in [0,T]. 
\end{align} 

Furthermore, applying Proposition \ref{Pro-Cauchy1}, we know that the sequence $\{P_{a^{c(s)}} U_{a^{c(s)}, a}\}_{a \gg 1}^{\infty}$ is a Cauchy sequence in $L_T^1 H^s(\mathbb{T}^2)$, then there exists an element $A(\theta, t) \in L_T^{\infty} H^s(\mathbb{T}^2)$ satisfying
\begin{equation}\label{z4}
P_{a^{c(s)}} U_{a^{c(s)}, a}\rightarrow A  \text { in } L_T^{\infty} H^s(\mathbb{T}^2) \text { as } a \rightarrow+\infty.
\end{equation}

Owing to Propositions \ref{Pro-Cauchy3}, we know that the three sequences
\[
\left\{P_{a^{c(s)}}\left[\left(P_{a^{c(s)}} U_{a^{c(s)}, a}\right) \partial_\omega\left(P_{a^{c(s)}} U_{a^{c(s)}, a}\right)\right]\right\}_{a \gg 1}^{\infty}\]
\[\left\{P_{a^{c(s)}} \widetilde{\mathcal{T}} \partial_\omega^2\left(P_{a^{c(s)}} U_{a^{c(s)}, a}\right)\right\}_{a \gg 1}^{\infty} \]
\[\left\{P_{a^{c(s)}} \partial_\omega U_{a^{c(s)}, a}\right\}_{a \gg 1}^{\infty}
\] are Cauchy sequences in $L_T^{\infty} H^{s-1-\gamma}\left(\mathbb{T}^2\right), L_T^{\infty} H^{s-2}\left(\mathbb{T}^2\right)$ and $L_T^{\infty} H^{s-1}\left(\mathbb{T}^2\right)$, respectively,  for given small $\gamma>0$ satisfying $s-2-\gamma>0$. 

Then we aim to prove that 
\begin{equation}\label{z7} P_{a^{c(s)}} \partial_\omega U_{a^{c(s)}, a} \rightarrow \partial_\omega A  \text {  in  } L_T^{\infty} H^{s-1}\left(\mathbb{T}^2\right)  \text {  as  }  a \rightarrow+\infty,
\end{equation}
\begin{equation}\label{z6} 
P_{a^{c(s)}} \widetilde{\mathcal{T}} \partial_\omega^2\left(P_{a^{c(s)}} U_{a^{c(s)}, a}\right) \rightarrow \widetilde{\mathcal{T}} \partial_\omega^2 A \text { in } L_T^{\infty} H^{s-2}\left(\mathbb{T}^2\right) \text { as } a \rightarrow+\infty, \end{equation}
\begin{equation}\label{z5} P_{a^{c(s)}}\left[\left(P_{a^{c(s)}} U_{a^{c(s)}, a}\right) \partial_\omega\left(P_{a^{c(s)}} U_{a^{c(s)}, a}\right)\right]\rightarrow A \partial_\omega A \text { in } L_T^{\infty} H^{s-1-\gamma}\left(\mathbb{T}^2\right) \text { as } a \rightarrow+\infty.\end{equation}

Indeed, applying \eqref{z4}, it follows
$$
\left\|P_{a^{c(s)}} \partial_\omega U_{a^{c(s)}, a}-\partial_\omega A\right\|_{H^{s-1}\left(\mathbb{T}^2\right)} \lesssim\left\|P_{a^{c(s)}} U_{a^{c(s)}, a}-A\right\|_{H^s\left(\mathbb{T}^2\right)} \backsim o_{a\rightarrow \infty}(1)
$$ which implies \eqref{z7}. Owing to $\widetilde{\mathcal{T}}_\delta \partial_\omega^2 U=\widetilde{\mathcal{T}}_\delta\left(\omega \cdot \nabla_\theta\right)^2 U$, the definition of $\widetilde{\mathcal{T}}_\delta(\omega$. $\left.\nabla_\theta\right)^2 U$ in \eqref{def1}, and the uniform upper bound \eqref{04}, we have $\|\widetilde{\mathcal{T}}_\delta \partial_\omega^2 U\|_{H^l(\mathbb{T}^2)} \lesssim \|U\|_{H^{l+2}(\mathbb{T}^2)}$ for any $l \in \mathbb{R}$. The latter
combined with \eqref{z4} lead to
$$
\|P_{a^{c(s)}} \widetilde{\mathcal{T}} \partial_\omega^2(P_{a^{c(s)}} U_{a^{c(s)}, a})-\widetilde{\mathcal{T}} \partial_\omega^2 A\|_{H^{s-2}(\mathbb{T}^2)} \lesssim\|P_{a^{c(s)}} U_{a^{c(s)}, a}-A\|_{H^s(\mathbb{T}^2)} \backsim o_{a\rightarrow \infty}(1)
$$ which is \eqref{z6}.

Using the Banach algebra of $H^{s-1-\gamma}(\mathbb{T}^2)$ for $s-1-\gamma>1$,  \eqref{z4}, $A \partial_\omega A \in H^{s-1-\gamma}(\mathbb{T}^2)$ as well as the third item in Lemma \ref{decayrate}, it can be directly estimated that
\begin{align*}
& \|P_{a^{c(s)}}[(P_{a^{c(s)}} U_{a^{c(s)}, a}) \partial_\omega(P_{a^{c(s)}} U_{a^{c(s)}, a})]-A \partial_\omega A\|_{H^{s-1-\gamma}(\mathbb{T}^2)} \\
 &\leq \|P_{a^{c(s)}}[(P_{a^{c(s)}} U_{a^{c(s)}, a}) \partial_\omega(P_{a^{c(s)}} U_{a^{c(s)}, a})]-P_{a^{c(s)}}[A \partial_\omega(P_{a^{c(s)}} U_{a^{c(s)}, a})]\|_{H^{s-1-\gamma}(\mathbb{T}^2)} \\
& \quad+\|P_{a^{c(s)}}[A \partial_\omega(P_{a^{c(s)}} U_{a^{c(s)}, a})]-P_{a^{c(s)}}[A \partial_\omega A]\|_{H^{s-1-\gamma}(\mathbb{T}^2)} \\
& \quad+\|P_{a^{c(s)}}[A \partial_\omega A]-A \partial_\omega A\|_{H^{s-1-\gamma}(\mathbb{T}^2)} \\
 &\leq \|(P_{a^{c(s)}} U_{a^{c(s)}, a}-A) \partial_\omega(P_{a^{c(s)}} U_{a^{c(s)}, a}) \|_{H^{s-1-\gamma}(\mathbb{T}^2)} +\| A \partial_\omega(P_{a^{c(s)}} U_{a^{c(s)}, a}-A)] \|_{H^{s-1-\gamma}(\mathbb{T}^2)} \\
& \quad+\|P_{a^{c(s)}}[A \partial_\omega A]-A \partial_\omega A\|_{H^{s-1-\gamma}(\mathbb{T}^2)} \\
 &\lesssim  \|P_{a^{c(s)}} U_{a^{c(s)}, a}-A\|_{H^{s-1-\gamma}(\mathbb{T}^2)}\|U_{a^{c(s)}, a}\|_{H^{s-\gamma}(\mathbb{T}^2)} +\|A\|_{H^{s-1-\gamma}(\mathbb{T}^2)}\|P_{a^{c(s)}} U_{a^{c(s)}, a}-A\|_{H^{s-\gamma}(\mathbb{T}^2)} \\
& \quad+\|P_{a^{c(s)}}[A \partial_\omega A]-A \partial_\omega A\|_{H^{s-1-\gamma}(\mathbb{T}^2)}\\
&\backsim  o_{a\rightarrow \infty}(1),
\end{align*}
 which implies \eqref{z5}. Next, integrating over time $(0, t)$ with $t \in(0, T]$ on the first equation in \eqref{z22} , we have
\begin{align}\label{z8}
P_{a^{c(s)}} U_{a^{c(s)}, a}(\theta, t)&=P_a g_0(\theta)-\int_0^t \widetilde{\mathcal{T}}_\delta \partial_\omega^2 P_{a^{c(s)}} U_{a^{c(s)}, a}+\frac{1}{\delta} \partial_\omega P_{a^{c(s)}} U_{a^{c(s)}, a} d \tau \nonumber\\
&\quad\quad -\int_0^t P_{a^{c(s)}}\left(P_{a^{c(s)}} U_{a^{c(s)}, a} \partial_\omega P_{a^{c(s)}} U_{a^{c(s)}, a}\right) d \tau.
\end{align}

Now, letting $a \rightarrow+\infty$ on both sides of \eqref{z8}, due to $P_a g_0(\theta) \rightarrow g_0$, \eqref{z4}, \eqref{z7}, \eqref{z6} and \eqref{z5}, we obtain that
\begin{equation}\label{z9}
A(\theta, t)=g_0(\theta)-\int_0^t \widetilde{\mathcal{T}}_\delta \partial_\omega^2 A+\frac{1}{\delta} \partial_\omega A+A \partial_\omega A d \tau,
\end{equation} holds in $H^{s-2}(\mathbb{T}^2)$ and $A(\theta,t)$ solves \eqref{Z11}.

Hence, if  $s-2\in (0,1]$, \eqref{z9} holds in the sense of distributions.  If $s-2>1$, by the Sobolev embedding $H^{s-2}(\mathbb{T}^2)\hookrightarrow C(\mathbb{T}^2)$, \eqref{z9} holds point-wise. 
\vspace{1cm}

 \textbf{ Step 2. (Uniqueness of the solution to 2D ILW equation)} Suppose that  the equation $\eqref{Z11}$ with the initial data $g_0 \in H^s(\mathbb{T}^2)$  has another solution  $B(\theta, t ; g_0) \in L^{\infty}(0, T ; H^s(\mathbb{T}^2))$.  It can be directly checked  
 \[\partial_t(A-B)+\widetilde{\mathcal{T}}_\delta \partial^2_{\omega} (A-B)+\frac{1}{\delta}\partial_{\omega}(A-B)+\frac{\partial_{\omega}}{2}(A^2 -B^2) =0 ,\]
 where $(\theta,t)\in \mathbb{T}^2\times (0,T)$.  Now, multiplying both sides of the equation on $A-B$ by the multiplier $A-B$, and using \eqref{1a3} in  Lemma \ref{lem1},  it follows
 \begin{align}\label{z1}\frac{d}{dt}\|A-B\|^2_{L^2(\mathbb{T}^2)}&=-\frac{1}{4}\int_{\mathbb{T}^2}\partial_{\omega}(A+B)(A-B)^2d\theta\nonumber\\
 &\lesssim (\|A\|_{H^s(\mathbb{T}^2)}+\|B\|_{H^s(\mathbb{T}^2)})\|A-B\|^2_{L^2(\mathbb{T}^2)},\quad\quad s>2, \quad t\in (0,T),
 \end{align}
then  
\begin{align*}\|(A-B)(t)\|&\leq C\int^t_0 (\|A\|_{H^s(\mathbb{T}^2)}+\|B\|_{H^s(\mathbb{T}^2)})(\tau)\|(A-B)(\tau)\|d\tau+\|(A-B)(t=0)\|,\quad t\in (0,T). 
\end{align*}
Using the fact $A(\theta, 0 ; g_0)-B(\theta, 0 ; g_0)=g_0-g_0=0$ and $A, B\in L^1_TH^{s}(\mathbb{T}^2)$ with $s>2$ as well as the Gronwall's inequality in integral form, we have 
\begin{equation}\label{z10} A(\theta,t; g_0)=B(\theta, t; g_0),\quad\quad\quad  \text{ a.e. } \theta\in \mathbb{T}^2 \text{ and } t\in (0,T).  \end{equation}
Since $H^s(\mathbb{T}^2)\hookrightarrow C(\mathbb{T}^2)$, both  $A$ and $B$ are continuous with respect to the space variable $\theta\in \mathbb{T}^2$.  Combining \eqref{z10}, we arrive at 
$A(\theta,t; g_0)=B(\theta, t; g_0)$ for all $(\theta,t)\in \mathbb{T}^2\times (0,T)$ which implies the uniqueness. 
\vspace{1cm}

  \textbf{ Step 3.  (Continuity  on the time variable) } It can be directly checked that $A\in L^2(0,T;H^s(\mathbb{T}^2))$ and $\partial_tA\in L^2(0,T;H^{-s}(\mathbb{T}^2))$, then applying  Lions-Magenes theorem, after redefining $A$ on a zero measure set, we conclude that $A\in C([0,T];L^2(\mathbb{T}^2))$ which implies $A\in C([0,T];H^{s-\epsilon}(\mathbb{T}^2))$ by interpolation for any small $\epsilon>0$. However,  we still do not know whether $A\in C([0,T];H^{s}(\mathbb{T}^2))$. This is why we finish the task by proving the  weakly continuous in time, right-continuity and left-continuity without redefined the solution on a zero measure. 
  
In order to finish the task, we first prepare the following claim A which is neither obvious nor trivial.

\textbf{Claim A:}  The solution $A(\theta,t; g_0)$ is weakly continuous in time, i.e., $A(\theta,t; g_0)\in C_W([0, T] ; H^s(\mathbb{T}^2)) $. 

Without any ambiguity caused in this step, we  abbreviate  $A(\theta,t; g_0)$ as $A(t)$.   For any $\phi \in H^{-s}(\mathbb{T}^2)$,  we  have 
\begin{align}\label{1z3}\langle\phi, A(t_1)-A(t_2)\rangle &=\langle\phi, A(t_1)-P_{a^{c(s)}} U_{a^{c(s)}, a}(t_1)\rangle \nonumber\\
&+\langle\phi, P_{a^{c(s)}} U_{a^{c(s)}, a}(t_1)-P_{a^{c(s)}} U_{a^{c(s)}, a}(t_2)\rangle\nonumber\\
&+\langle\phi, P_{a^{c(s)}} U_{a^{c(s)}, a}(t_2)-A(t_2)\rangle .\end{align}

From the definition of $P_{a^{c(s)}} U_{a^{c(s)}, a}$, we have already have $P_{a^{c(s)}} U_{a^{c(s)}, a}\in C([0,T];H^{s}(\mathbb{T}^2))$.    Then for any small $\epsilon>0$, if $|t_1-t_2|$ is sufficiently small, we have 
\begin{equation}\label{1z4}|\langle\phi, P_{a^{c(s)}} U_{a^{c(s)}, a}(t_1)-P_{a^{c(s)}} U_{a^{c(s)}, a}(t_2)\rangle|\leq \frac{\epsilon}{3}.\end{equation}

For any $0\leq m\leq s-2-\gamma$, using the fact that  $H^{-m}(\mathbb{T}^2)$ is dense in   $H^{-s}(\mathbb{T}^2)$,  there exists $\tilde{\phi}\in H^{-m}(\mathbb{T}^2)$  such that $\|\phi-\tilde{\phi}\|_{H^{-s}(\mathbb{T}^2)} \leq \frac{\varepsilon}{12} $.  Then for the first term in the right-hand side of \eqref{1z3} we have 
\begin{align}\label{1z5}
&|\langle\phi, A(t_1)-P_{a^{c(s)}} U_{a^{c(s)}, a}(t_1)\rangle| \nonumber\\
&=|\langle\phi-\tilde{\phi}, A(t_1)\rangle+\langle\tilde{\phi}, A(t_1)-P_{a^{c(s)}} U_{a^{c(s)}, a}(t_1)\rangle+\langle\tilde{\phi}-\phi, P_{a^{c(s)}} U_{a^{c(s)}, a}(t_1)\rangle| \nonumber\\
&\leq |\langle\phi-\tilde{\phi}, A(t_1)\rangle|+|\langle\tilde{\phi}, A(t_1)-P_{a^{c(s)}} U_{a^{c(s)}, a}(t_1)\rangle|+|\langle\tilde{\phi}-\phi, P_{a^{c(s)}} U_{a^{c(s)}, a}(t_1)\rangle| \nonumber\\
&\leq \|\phi-\tilde{\phi}\|_{H^{-s}}\| A(t_1)\|_{H^{s}}+\|\tilde{\phi}\|_{H^{-m}} \|A(t_1)-P_{a^{c(s)}} U_{a^{c(s)}, a}(t_1)\|_{H^{m}}+\|\tilde{\phi}-\phi\|_{H^{-s}}\|P_{a^{c(s)}} U_{a^{c(s)}, a}(t_1)\|_{H^{s}}\nonumber\\
&\lesssim \frac{\varepsilon}{6}+\|A(t_1)-P_{a^{c(s)}} U_{a^{c(s)}, a}(t_1)\|_{H^{m}}.
\end{align}
From \eqref{z8} and \eqref{z9}, 
\begin{align*}
A(t_1)-P_{a^{c(s)}} U_{a^{c(s)}, a}(t_1)=&g_0(\theta)-P_a g_0(\theta)+\int_0^{t_1}\widetilde{\mathcal{T}}_\delta \partial_\omega^2[ P_{a^{c(s)}} U_{a^{c(s)}, a}- A]d\tau\\
&\quad\quad + \frac{1}{\delta}\int_0^{t_1} \partial_\omega [P_{a^{c(s)}} U_{a^{c(s)}, a}-A] d \tau \nonumber\\
&\quad\quad+\int_0^{t_1} \left [P_{a^{c(s)}}(P_{a^{c(s)}} U_{a^{c(s)}, a}\partial_\omega P_{a^{c(s)}} U_{a^{c(s)}, a}) -A\partial_{\omega}A\right]d \tau.
\end{align*}
Then using \eqref{z4}-\eqref{z5},
\[\|g_0(\theta)-P_a g_0(\theta)\|_{H^{m}}\leq \|g_0(\theta)-P_a g_0(\theta)\|_{H^{s}}= o_{a\rightarrow  \infty}(1),\]
\begin{align*}\|\int_0^{t_1}\widetilde{\mathcal{T}}_\delta \partial_\omega^2[ P_{a^{c(s)}} U_{a^{c(s)}, a}- A]d\tau\|_{H^{m}}&\leq T\| P_{a^{c(s)}} U_{a^{c(s)}, a}- A\|_{L^{\infty}_TH^{m+2}}\\
& \lesssim \| P_{a^{c(s)}} U_{a^{c(s)}, a}- A\|_{L^{\infty}_TH^{s}}\\
& = o_{a\rightarrow \infty}(1),
\end{align*}
\begin{align*}
\|\int_0^{t_1} \partial_\omega [P_{a^{c(s)}} U_{a^{c(s)}, a}-A] d \tau\|_{H^{m}}&\leq T\| P_{a^{c(s)}} U_{a^{c(s)}, a}- A\|_{L^{\infty}_TH^{m+1}}\\
& \lesssim \| P_{a^{c(s)}} U_{a^{c(s)}, a}- A\|_{L^{\infty}_TH^{s}}\\
& =o_{a\rightarrow \infty}(1),
\end{align*}
\begin{align*}
\|\int_0^{t_1}& \left [P_{a^{c(s)}}[P_{a^{c(s)}} U_{a^{c(s)}, a}\partial_\omega P_{a^{c(s)}} U_{a^{c(s)}, a}] -A\partial_{\omega}A\right]d \tau\|_{H^{m}}\\
&\leq  T\| \left [P_{a^{c(s)}}[P_{a^{c(s)}} U_{a^{c(s)}, a}\partial_\omega P_{a^{c(s)}} U_{a^{c(s)}, a}] -A\partial_{\omega}A\right]\|_{L^{\infty}_TH^{m}}\\
& \lesssim  \| \left [P_{a^{c(s)}}[P_{a^{c(s)}} U_{a^{c(s)}, a}\partial_\omega P_{a^{c(s)}} U_{a^{c(s)}, a}] -A\partial_{\omega}A\right]\|_{L^{\infty}_TH^{s-2-\gamma}}\\
& =  o_{a\rightarrow \infty}(1).
\end{align*}
Substituting the above four terms estimates into the last term in \eqref{1z5}, we arrive at 
\begin{align}\label{1z55}
|\langle\phi, A(t_1)-P_{a^{c(s)}} U_{a^{c(s)}, a}(t_1)\rangle| \lesssim \frac{\varepsilon}{3}\quad\quad \forall t_1\in [0,T] \text{ and  fixed } a\gg1.
\end{align}
Finally, substituting \eqref{1z5} and \eqref{1z4} into the righthand side of \eqref{1z3}, we deduce that 
\[|\langle\phi, A(t_1)-A(t_2)\rangle|<\epsilon,\]
which proves $A \in C_W([0, T] ; H^s(\mathbb{T}^2))$.

\textbf{Claim B:}  The solution $A(\theta,t; g_0)$ is  right continuous at $t=0^{+}$, i.e.,$\|g_0\|_{H^{s}(\mathbb{T}^2)}=\lim_{t_n\rightarrow 0^{+}}\|u(t_n)\|_{H^{s}(\mathbb{T}^2)} $. 

Recalling the uniform estimates \eqref{upper-est1} and \eqref{T},  we have
\begin{equation}\label{1z6}\|P_{a^{c(s)}} U_{a^{c(s)}, a}U(t)\|_{L^2(\mathbb{T}^2)}+\|D^s_{\theta}P_{a^{c(s)}} U_{a^{c(s)}, a}(t)\|_{L^2(\mathbb{T}^2)}\leq\frac{1}{C(\tau_0-t)},\quad t\in [0,\frac{\tau_0}{2}]\end{equation}
where  \begin{align*}\tau_0=C^{-1}(\| g_0 \|_{L^2(\mathbb{T}^2)}+\|D^{s}_{\theta} g_0 \|_{L^2(\mathbb{T}^2)})^{-1}\leq  C^{-1}(\|P_a g_0\|_{L^2(\mathbb{T}^2)}+\|D^{s}_{\theta} P_a g_0 \|_{L^2(\mathbb{T}^2)})^{-1}.\end{align*} 
After letting $a \rightarrow \infty$ on both sides of \eqref{1z6},  we have
\begin{equation}\label{1z7}\|A(t)\|_{L^2(\mathbb{T}^2)}+\|D^s_{\theta}A(t)\|_{L^2(\mathbb{T}^2)}\leq\frac{1}{C(\tau_0-t)},\quad t\in [0,\frac{\tau_0}{2}].\end{equation}

Now, setting  the time  $t_n=\frac{\tau_0}{n^2}$ in \eqref{1z7} and taking the $\limsup$  as $t_n \rightarrow 0$, we  readily obtain that 
\begin{align*}\limsup _{t_n \rightarrow 0}\left(\|A(t_n)\|_{L^2(\mathbb{T}^2)}+\|D^s_{\theta}A(t_n)\|_{L^2(\mathbb{T}^2)}\right)&\leq \limsup _{t_n \rightarrow 0} \frac{1}{C(\tau_0-t_n)}\\
&= \| g_0 \|_{L^2(\mathbb{T}^2)}+\|D^{s}_{\theta} g_0 \|_{L^2(\mathbb{T}^2)}.
\end{align*}

Recalling \textbf{Claim A}, we have proved the continuity of $A(x,t)$ in $H^s$ which  implies that $A(t_n) \rightharpoonup g(0)$.  Then by the lower semi-continuity of the norm and the above estimate, we have
\begin{align*}\| g_0 \|_{L^2(\mathbb{T}^2)}+\|D^{s}_{\theta} g_0 \|_{L^2(\mathbb{T}^2)} &\leq \liminf _{t_n \rightarrow 0}(\|A(t_n)\|_{L^2(\mathbb{T}^2)}+\|D^s_{\theta}A(t_n)\|_{L^2(\mathbb{T}^2)})\\
&\leq \limsup _{t_n \rightarrow 0}(\|A(t_n)\|_{L^2(\mathbb{T}^2)}+\|D^s_{\theta}A(t_n)\|_{L^2(\mathbb{T}^2)})\\
&\leq\| g_0 \|_{L^2(\mathbb{T}^2)}+\|D^{s}_{\theta} g_0 \|_{L^2(\mathbb{T}^2)} .
\end{align*}

Therefore, 
\[\| g_0 \|_{L^2(\mathbb{T}^2)}+\|D^{s}_{\theta} g_0 \|_{L^2(\mathbb{T}^2)}=\lim _{t_n \rightarrow 0}(\|A(t_n)\|_{L^2(\mathbb{T}^2)}+\|D^s_{\theta}A(t_n)\|_{L^2(\mathbb{T}^2)}).\]

This shows \textbf{Claim B}.

Now, for any $T^* \in (0, T)$, we regard $T^*$ as a new initial time and repeat the preceding existence and uniqueness argument for the regularized ILW equation. This yields a solution to the original ILW equation on some interval containing $T^*$. By the previous right-continuity result, this solution is right-continuous at $t = T^*$. Uniqueness then implies that the solution emanating from $T^*$ coincides with the original solution starting at $t = 0$. Since $T^* \in (0, T)$ was arbitrary, it follows that the solution is right-continuous throughout $(0, T)$.

For left-continuity, we invoke the invariance of the ILW equation under the space-time reversal transformation $v(x,t)=u(-x,-t)$ and the fact $\mathcal{T}_\delta \partial_x^2 v(x, t)=-\mathcal{T}_\delta \partial_x^2 u(-x,-t)$. Applying the preceding right-continuity argument to the time-reversed equation yields left-continuity on $(0, T)$. Therefore, the solution 
 $A \in C([0, T] ; H^s(\mathbb{T}^2))$.

\vspace{1cm}  
  
 \textbf{ Step 4. (Continuity  on the initial data ) }To show the continuity  on the initial data of  the solution  $A(\theta, t ; g)$   to the ILW model  
   \[
\begin{cases}
A_t+(\widetilde{\mathcal{T}}_\delta\partial^2 _{\omega}+\frac{1}{\delta}\partial_{\omega})A+A\partial_{\omega} A=0, \quad(\theta, t) \in \mathbb{T}^2 \times(0,+\infty),  \\
A(\theta, 0)=g,
\end{cases}
\] is to show that  for any $\eta>0$, there exists $\widetilde{\eta}>0$, if the  initial data $g,f\in H^{s}(\mathbb{T}^2)$  satisfy $\|g-f\|_{H^s(\mathbb{T}^2)}<\tilde{\eta}$,  then
  \begin{equation}\label{z14}\|A(\theta, t ; g)-A(\theta, t ; f)\|_{L^{\infty}(0,T; H^s(\mathbb{T}^2))}\lesssim   \eta . \end{equation}
  
 Recalling the notation $U_{a^{c(s)}, a}(\theta,t; P_ag_0)$ which we have introduced in \eqref{z22}, i.e.,   $U_{a^{c(s)}, a}(\theta,t; P_ag)$ solves    
\[
\begin{cases}
\partial_t P_{a^{c(s)}} U_{a^{c(s)}, a}+(\widetilde{\mathcal{T}}_\delta \partial_\omega^2 +\frac{1}{\delta} \partial_\omega) P_{a^{c(s)}}U_{a^{c(s)}, a}+P_{a^{c(s)}}\left(P_{a^{c(s)}} U_{a^{c(s)}, a} \partial_\omega P_{a^{c(s)}} U_{a^{c(s)}, a}\right)=0, \\
P_{a^{c(s)}} U_{a^{c(s)}, a}|_{t=0}=P_a g,
\end{cases}
\] we immediately have 
\begin{align*}A(\theta, t ; g)-A(\theta, t ; f)=&A(\theta, t ; g)-P_{a^{c(s)}} U_{a^{c(s)}, a}(\theta,t; P_ag)+P_{a^{c(s)}} U_{a^{c(s)}, a}(\theta,t; P_ag)\nonumber\\
&\quad -P_{a^{c(s)}} U_{a^{c(s)}, a}(\theta,t; P_af)+P_{a^{c(s)}} U_{a^{c(s)}, a}(\theta,t; P_af)-A(\theta, t ; f).
\end{align*}
Then
\begin{align}\label{z15}\|A(\theta, t ; g)-A(\theta, t ; f)\|_{L^{\infty}_TH^s(\mathbb{T}^2)}\leq &\|A(\theta, t ; g)-P_{a^{c(s)}} U_{a^{c(s)}, a}(\theta,t; P_ag)\|_{L^{\infty}_TH^s(\mathbb{T}^2)}\nonumber\\
&+\|P_{a^{c(s)}} U_{a^{c(s)}, a}(\theta,t; P_ag)-P_{a^{c(s)}} U_{a^{c(s)}, a}(\theta,t; P_af)\|_{L^{\infty}_TH^s(\mathbb{T}^2)}\nonumber\\
&+\|P_{a^{c(s)}} U_{a^{c(s)}, a}(\theta,t; P_af)-A(\theta, t ; f)\|_{L^{\infty}_TH^s(\mathbb{T}^2)}.
\end{align}

For any $\eta>0$,  applying \eqref{z4} and choosing a  sufficiently large $a\in \mathbb{R}^{+}$,  for the first and third term on the right-hand side of \eqref{z15}, we  have 
\begin{equation}\label{z16}\|A(\theta, t ; g)-P_{a^{c(s)}} U_{a^{c(s)}, a}(\theta,t; P_ag)\|_{L^{\infty}_TH^s(\mathbb{T}^2)}\leq \frac{\eta}{3}, \end{equation}
\begin{equation}\label{z17}\|P_{a^{c(s)}} U_{a^{c(s)}, a}(\theta,t; P_af)-A(\theta, t ; f)\|_{L^{\infty}_TH^s(\mathbb{T}^2)}\leq \frac{\eta}{3}. \end{equation}
For the second term on the right-hand side of \eqref{z15}, after applying Proposition \ref{Pro-Cauchy2} by setting $n=m$ in \eqref{c11} and 
\[\|P_ag-P_af\|_{H^s(\mathbb{T}^2)}\leq  \|g-f\|_{H^s(\mathbb{T}^2)}\leq \widetilde{\eta}=\min\{\frac{\eta}{4}e^{-C_1T},\frac{\eta}{4C_1},(a^{c(s)})^{-1}\}\] where $a^{c(s)}=n$, it follows
\begin{equation}\label{z18}\|P_{a^{c(s)}} U_{a^{c(s)}, a}(\theta,t; P_ag)-P_{a^{c(s)}} U_{a^{c(s)}, a}(\theta,t; P_af)\|_{L^{\infty}_TH^s(\mathbb{T}^2)}\lesssim  \eta. \end{equation}

Therefore, substituting \eqref{z16}, \eqref{z17} and \eqref{z18} into \eqref{z15}, we obtain \eqref{z14}.
\end{proof}

Now, we are ready to prove Theorem \ref{th1}. 

\textbf{Proof of Theorem \ref{th1}.}

\textbf{Step 1.  Existence to 1D ILW equation. }For any given real-valued and spatially quasi-periodic function  $u_0\in H^s_{qp}$ with $s>2$,  suppose that $u_0$ can be expressed as 
\[u_0(x)=\sum_{k\in \mathbb{Z}^2}\widehat{u}_0(k\cdot \omega) e^{i \omega \cdot k x}=\sum_{k\in \mathbb{Z}^2}\widehat{U}_0(k) e^{i\omega \cdot k x},\quad\]
where $ \omega = (\omega_1,\omega_2) \in \mathbb{R}^2$, $ \frac{\omega_1}{\omega_2}\in \mathbb{R}\setminus \mathbb{Q}$,  the coefficient $\widehat{u}_0(k\cdot \omega)$ can  be  extracted via the Bohr transformation \cite{M2018Bohr},  $\widehat{u}_0(k\cdot \omega)=\lim_{R\rightarrow +\infty}\frac{1}{2R}\int^{R}_{-R}u_0(x)e^{-i\omega\cdot  k x}dx=\int_{\mathbb{T}^2}U_0(\theta)e^{-i \theta \cdot k}d\theta$, and $u_0(x)=U_0(\omega x+\mathbb{Z}^2)$ with $U_0:\mathbb{T}^2\rightarrow \mathbb{R}$ and $\mathbb{T}=\mathbb{R}/ \mathbb{Z}$.

From  Proposition \ref{Pro-LWP}, it follows that 2D ILW equation $\eqref{Z11}$ with the initial data $U_0\in H^s(\mathbb{T}^2)$  has the unique solution  \[A(\theta,t; U_0)\in C([0,T]; H^s(\mathbb{T}^2)),\quad\quad s>2.\]
Then Proposition \ref{prop0} implies that 
\begin{equation}\label{2a9}u(x,t)=A(\theta,t; U_0)|_{\theta=\omega x}\in C([0,T]; H^s_{qp}),\quad\quad s>2,\end{equation}
solves the 1D ILW equation \eqref{ILW-0} with the initial data $u_0\in H^{s}_{qp}$. 
 
\textbf{ Step 2.  Uniqueness of the solution to  1D ILW equation. }

Without loss of generality, we suppose that there exists another  quasi-periodic solution $v(x,t)\in C([0,T]; H^s_{qp})$ to the  1D ILW equation \eqref{ILW} with the same initial data $u_0\in H^{s}_{qp}$.  After setting \[\phi(x,t)=u(x,t)-v(x,t)=\sum_{k\in  \mathbb{Z}^2}\widehat{\phi}(k\cdot \omega )e^{i\omega \cdot  kx},\quad\quad (x,t)\in \mathbb{R}\times [0,T], \] we know that $\phi(x,t)$ solves 
\begin{equation}\label{dif2}
\begin{cases}
\phi_t+\mathcal{T}_\delta\partial_x^2\phi+\frac{1}{\delta}\partial_x \phi+\phi\partial_xu+v\partial_x\phi=0, \quad(x, t) \in \mathbb{R}\times \mathbb{R}^{+},  \\
\phi(x, 0)=0.
\end{cases}
\end{equation}

 In order to get the $L^2_{qp}$ estimate from the one dimensional ILW equation \eqref{dif2}, we need  the following identities.   For any real-valued and quasi-periodic function  
 \[\phi(x):=\sum_{k\in \mathbb{Z}^2}\hat{\phi}(\omega\cdot k)e^{i\omega\cdot kx},\] we have 
 \begin{equation}\label{1b1}\sum_{k\in \mathbb{Z}^2 }\mathcal{F}(\partial_x\phi)(\omega\cdot k)\overline{\mathcal{F}\phi(\omega\cdot k)}=0,
\end{equation} 
\begin{equation}\label{1b2}\sum_{k\in \mathbb{Z}^2 }\mathcal{F}(\partial_x\phi^2)(\omega\cdot k)\overline{\mathcal{F}\phi(\omega\cdot k)}=0,
\end{equation}
\begin{equation}\label{1b3}\sum_{k\in \mathbb{Z}^2\setminus \{(0,0)\} }\mathcal{F}\mathcal{T}_\delta(\partial^2_x\phi)(\omega\cdot k)\overline{\mathcal{F}\phi(\omega\cdot k)}=0, 
\end{equation}where $\overline{\mathcal{F}\phi(\omega\cdot k)}$ denotes the conjugate of  $\mathcal{F}\phi(\omega\cdot k)$.
The identities  \eqref{1b1}-\eqref{1b3} are trivial for periodic function.  Here, we require $\phi(x)$ to be quasi-periodic and real-valued.  Then the coefficient $\mathcal{F}\phi(\omega\cdot k)$ extracted by Bohr transformation have the property that $\overline{\mathcal{F}\phi(\omega\cdot k)}=\mathcal{F}\phi(-(\omega\cdot k))$.

 In fact, using the convolution, it can be checked that 
\begin{align*}\sum_{k\in \mathbb{Z}^2 }\mathcal{F}(\partial_x\phi)(\omega\cdot k)\overline{\mathcal{F}\phi(\omega\cdot k)}&=\sum_{k\in \mathbb{Z}^2 }\mathcal{F}(\partial_x\phi)(\omega\cdot k)\mathcal{F}\phi(-(\omega\cdot k))\nonumber\\
&=\mathcal{F}(\frac{\partial_x\phi^2}{2})(\omega\cdot k)|_{k=(0,0)}\nonumber\\
&=0.\end{align*} 
Similarly,  
 \begin{align*}\sum_{k\in \mathbb{Z}^2 }\mathcal{F}(\partial_x\phi^2)(\omega\cdot k)\overline{\mathcal{F}\phi(\omega\cdot k)}=\mathcal{F}(\frac{\partial_x\phi^3}{3})(\omega\cdot k)|_{k=(0,0)}=0,\end{align*} 
 and 
\begin{align*}\sum_{k\in \mathbb{Z}^2\setminus \{(0,0)\} }\mathcal{F}\mathcal{T}_\delta(\partial^2_x\phi)(\omega\cdot k)\overline{\mathcal{F}\phi(\omega\cdot k)}&=\sum_{k\in \mathbb{Z}^2 \setminus \{(0,0)\} }(-i)\coth(\delta \omega\cdot k)(i\omega \cdot k)^2\mathcal{F}\phi(\omega\cdot k)\mathcal{F}\phi(-(\omega\cdot k))\nonumber\\
&=-\sum_{\widetilde{k}=-k\in \mathbb{Z}^2 \setminus \{(0,0)\} }(-i)\coth(\delta \omega\cdot \widetilde{k})(i\omega \widetilde{k})^2\mathcal{F}\phi(-(\omega\cdot \widetilde{k}))\mathcal{F}\phi(\omega\cdot \widetilde{k})\nonumber\\
&=-\sum_{k\in \mathbb{Z}^2\setminus \{(0,0)\} }\mathcal{F}\mathcal{T}_\delta(\partial^2_x\phi)(\omega\cdot k)\overline{\mathcal{F}\phi(\omega\cdot k)},\end{align*} 
which implies $\sum_{k\in \mathbb{Z}^2\setminus \{(0,0)\} }\mathcal{F}\mathcal{T}_\delta(\partial^2_x\phi)(\omega\cdot k)\overline{\mathcal{F}\phi(\omega\cdot k)}=0$. 

Now, taking the Bohr transformation on both sides of \eqref{dif2} at the frequency $\omega\cdot k$ with $k\in \mathbb{Z}^2$,  multiplying it by $\overline{\mathcal{F}\phi(\omega\cdot k)}$, summing $k\in \mathbb{Z}^2\setminus\{(0,0)\}$ together,  and applying the identities \eqref{1b1}-\eqref{1b3}, we arrive at the identity
\begin{equation}\label{1b4}\sum_{k\in \mathbb{Z}^2 }\mathcal{F}(\partial_t\phi)(\omega\cdot k)\overline{\mathcal{F}\phi(\omega\cdot k)}=-\sum_{k\in \mathbb{Z}^2 }\mathcal{F}(\phi\partial_xu+v\partial_x\phi)(\omega\cdot k)\overline{\mathcal{F}\phi(\omega\cdot k)}.\end{equation}

Applying the  Cauchy-Schwarz inequality and Young's inequality in convolution form, for the right-hand side of \eqref{1b4} we have 
\begin{align}\label{istro-1}\text{RHS of }\eqref{1b4}&\leq \sum_{k\in \mathbb{Z}^2 }|\mathcal{F}(\phi\partial_xu)(\omega\cdot k)\overline{\mathcal{F}\phi(\omega\cdot k)}|+\frac{1}{2}\sum_{k\in \mathbb{Z}^2 }|\mathcal{F}(\partial_xv\phi)(\omega\cdot k)||\overline{\mathcal{F}\phi(\omega\cdot k)}|\nonumber\\
&\lesssim \left(\sum_{k\in \mathbb{Z}^2 }|\mathcal{F}(\phi\partial_xu)(\omega\cdot k)|^2\right)^{\frac{1}{2}}\left(\sum_{k\in \mathbb{Z}^2 }|\overline{\mathcal{F}\phi(\omega\cdot k)}|^2\right)^{\frac{1}{2}}\nonumber\\
&\quad\quad +\left(\sum_{k\in \mathbb{Z}^2 }|\mathcal{F}(\partial_xv\phi)(\omega\cdot k)|^2\right)^{\frac{1}{2}}\left(\sum_{k\in \mathbb{Z}^2 }|\overline{\mathcal{F}\phi(\omega\cdot k)}|^2\right)^{\frac{1}{2}}\nonumber\\
&\leq \left(\|\mathcal{F}(\partial_xu)(\omega\cdot k)\|_{l^1_k}+\|\mathcal{F}(\partial_xv)(\omega\cdot k)\|_{l^1_k}\right)\|\mathcal{F}\phi(\omega\cdot k)\|^2_{l^2_k}.
\end{align}

Similarly,  one can directly check that 
\begin{equation}\label{1b44}
\begin{split}
\sum_{k\in \mathbb{Z}^2 }\overline{\mathcal{F}(\partial_t\phi)(\omega\cdot k)}\mathcal{F}\phi(\omega\cdot k)
&=-\sum_{k\in \mathbb{Z}^2 }\overline{\mathcal{F}(\phi\partial_xu+v\partial_x\phi)(\omega\cdot k)}\mathcal{F}\phi(\omega\cdot k)\\
&\leq \left(\|\mathcal{F}(\partial_xu)(\omega\cdot k)\|_{l^1_k}+\|\mathcal{F}(\partial_xv)(\omega\cdot k)\|_{l^1_k}\right)
\|\mathcal{F}\phi(\omega\cdot k)\|^2_{l^2_k}.
\end{split}
\end{equation}
Combining \eqref{1b4}, \eqref{istro-1},  and \eqref{1b44}, we obtain
\begin{equation}\label{istro-2}\frac{d}{dt}\|\phi\|_{L^2_{qp}}\lesssim \left(\|\mathcal{F}(\partial_xu)(\omega\cdot k)\|_{l^1_k}+\|\mathcal{F}(\partial_xv)(\omega\cdot k)\|_{l^1_k}\right)\|\phi\|_{L^2_{qp}}.\end{equation}

Recalling the initial data $\phi(x,0)=u(x,0)-v(x,0)=0$, and for any $s>2$, we have 
\begin{align*}\|\mathcal{F}(\partial_xu)(\omega\cdot k)(t)\|_{l^1_k}+\|\mathcal{F}(\partial_xv)(\omega\cdot k)(t)\|_{l^1_k}\lesssim &\sup_{t\in [0,T]}\|u(t)\|_{H^{s}_{qp}}+\sup_{t\in [0,T]} \|v(t)\|_{H^{s}_{qp}}\\
\lesssim &C(\|u_0\|_{H^s_{qp}}),\end{align*}
and $\phi(x,t)=u(x,t)-v(x,t)\in C([0,T]; H^s_{qp})$, then \eqref{istro-2} implies that 
$\phi(x,t)=0$ for all $t\in [0,T]$.

\textbf{ Step 3. Continuity  of the solution map to  1D ILW equation. }

From the existence and uniqueness proved in steps 1 and 2, we may set the  solution map to the 1D ILW equation as $\Gamma(\cdot) $ by 
\[\Gamma: H^s_{qp}\rightarrow C([0,T]; H^s_{qp}),\quad \quad s>2.\]
Then for any given quasi-periodic initial data $u_0, v_0\in H^s_{qp}$ with $s>2$,  we can set
\[\Gamma(u_0)=A(\theta,t; U_0)|_{\theta=\omega x},\]
\[\Gamma(v_0)=A(\theta,t;V_0 )|_{\theta=\omega x},\]
where $u_0(x)=U_0(\omega x+\mathbb{Z}^2)$ with $U_0: \mathbb{R}^2\setminus \mathbb{Z}^2\rightarrow \mathbb{R}$,  $v_0(x)=V_0(\omega x+\mathbb{Z}^2)$ with $V_0: \mathbb{R}^2\setminus \mathbb{Z}^2\rightarrow \mathbb{R}$, and  $A(\theta,t; U_0)$  denotes the unique solution to the 2D ILW equation $\eqref{Z11}$ with the initial data $U_0$. 

Now, for any $\eta>0$, we  choose any $u_0,v_0\in H^s_{qp}$ satisfying $\|u_0-v_0\|_{H^s_{qp}}\leq \widetilde{\eta}$ where 
\[\widetilde{\eta}=\min\{\frac{\eta}{4}e^{-C_1T},\frac{\eta}{4C_1},(a^{c(s)})^{-1}\},\quad a\gg 1\text{ is given},\]
then $\|U_0-V_0\|_{H^s(\mathbb{T}^2)}=\left(\sum_{k\in \mathbb{Z}^2}\langle k\rangle^{2s}|\mathcal{F}(U_0-V_0)(k)|^2\right)^{\frac{1}{2}}=\|u_0-v_0\|_{H^s_{qp}}\leq \widetilde{\eta}$. 
 
 Therefore, applying  Proposition \ref{Pro-LWP}, it follows  
 \begin{align}\label{1b7}\|\Gamma(u_0)-\Gamma(v_0)\|_{ C([0,T]; H^s_{qp})}=\|A(\theta, t ; U_0)-A(\theta, t ; V_0)\|_{ C([0,T]; H^s(\mathbb{T}^2))}\lesssim  \eta. \end{align}

\textbf{ Step 4.  From local solution to global solution. }

We first prepare Claim C below, which implies that  although   ILW equation \eqref{ILW} does not have the scaling invariance, it  possesses the scaling covariant properties.

\textbf{Claim C.  (Scaling covariance)}  Let $u(x,t)=\sum_{k \in \mathbb{Z}^2} \widehat{u}(\omega\cdot k,t) e^{i\omega\cdot k x}$ where $\omega=(\omega_1,\omega_2)\in \mathbb{R}^2$ and $\frac{\omega_1}{\omega_2}\in \mathbb{R}\setminus \mathbb{Q}$.  Suppose  that $u(x,t)$ solves the ILW equation \eqref{ILW}, i.e., 
\begin{equation}\label{ILW-a} ILW_{(\delta,\omega,u)}:\quad\quad \partial_t u+\mathcal{T}_\delta \partial_x^2 u+\frac{1}{\delta} \partial_x u+u \partial_x u=0. \end{equation} After making the scaling transform $\widetilde{u}(x,t)=\lambda u(\lambda x, \lambda^2 t)$ where $ \lambda>0$,  $\widetilde{u}(x,t)$ satisfies the ILW equation but with some modifications on the depth parameter $\delta$ and the basic frequency $\omega$, more precisely,  $\widetilde{u}(x,t)$ satisfies 
\begin{equation}\label{ILW-b} ILW_{(\widetilde{\delta},\widetilde{\omega},\widetilde{u})}:\quad\partial_t \widetilde{u}+\mathcal{T}_{\widetilde{\delta}} \partial_x^2 \widetilde{u}+\frac{1}{\widetilde{\delta}} \partial_x \widetilde{u}+\widetilde{u} \partial_x \widetilde{u}=0, \end{equation} where 
\[ (\widetilde{\delta},\widetilde{\omega},\widetilde{u}(x,t))=(\frac{\delta}{\lambda},\lambda \omega,\lambda u(\lambda x, \lambda^2 t)).\]

Indeed, since the scaling transform $\widetilde{u}(x, t)=\lambda u(\lambda x, \lambda^2 t)$ and $\lambda>0$, we  let 
\begin{equation}\label{scaling1}u(X, Y)=\frac{1}{\lambda}\widetilde{u}(x, t),\quad X=\lambda x, \quad Y=\lambda^2 t.  \end{equation}
Then 
\[\widetilde{u}(x, t)=\lambda \sum_{k \in \mathbb{Z}^2} \widehat{u}(\omega\cdot k,Y) e^{i(\omega\cdot k)X}=\sum_{k \in \mathbb{Z}^2} \lambda \widehat{u}(\omega\cdot k,Y) e^{i((\lambda \omega)\cdot k) x} .\]
Hence, $\widetilde{u}(x, t)$ is another quasi-periodic function  with the new basic frequency $\widetilde{\omega}=\lambda \omega$ and with the new Fourier coefficient $\lambda \widehat{u}(\omega\cdot k,Y)$ via the Bohr transformation \cite{M2018Bohr} at the time $t=\frac{Y}{\lambda^2}$.  

Furthermore, using \eqref{scaling1} and $(\widetilde{\delta},\widetilde{\omega})=(\frac{\delta}{\lambda}, \lambda \omega) $, we can check that 
\[\partial_t\widetilde{u}(x,t)=\lambda^3 \partial_Y u(X,Y),\]
\[\widetilde{u}(x,t) \partial_x\widetilde{u}(x,t)=\lambda^3 u(X,Y) \partial_Xu (X,Y),\]
\[\frac{1}{\widetilde{\delta}}\partial_x\widetilde{u}(x,t)=\frac{\lambda^2}{\widetilde{\delta}}\partial_Xu(X,Y)=\frac{\lambda^3}{\delta}  \partial_Xu(X,Y),\]
\begin{align*}
\mathcal{T}_{\widetilde{\delta}} \partial^2_x\widetilde{u} (x,t)& =\sum_{k \neq 0}[i \operatorname{coth}(\widetilde{\delta} \cdot(\widetilde{\omega} \cdot k))] \cdot[-(\widetilde{\omega} \cdot k)^2] \cdot \widehat{\widetilde{u}}(\widetilde{\omega}\cdot k,t)\cdot e^{i(\widetilde{\omega} \cdot k) x}  \\
& =\sum_{k \neq 0}i \operatorname{coth}(\delta (\omega \cdot k)) \cdot [-\lambda^2(\omega \cdot k)^2] \cdot[\lambda \widehat{u}(\omega\cdot k, Y)] \cdot e^{i \lambda(\omega \cdot k) x} \\
& =\lambda^3 \sum_{k \neq 0}i \operatorname{coth}(\delta(\omega \cdot k)) \cdot[-(\omega \cdot k)^2] \cdot \widehat{u}(\omega\cdot k, Y) \cdot e^{i (\omega \cdot k) X}\\
&=\lambda^3\mathcal{T}_\delta\partial^2_X u(X,Y). 
\end{align*}
Adding the left hand sides and the right hand sides of the above four identities together and using the assumption that $u(X,Y)$ solves \eqref{ILW-a}, we arrive at 
\begin{equation}\label{ILW-c}\partial_t\widetilde{u}+\mathcal{T}_{\widetilde{\delta}} \partial^2_x\widetilde{u}+\frac{1}{\widetilde{\delta}}\partial_x\widetilde{u}+\widetilde{u} \partial_x\widetilde{u}=\lambda^3[\partial_Yu+\mathcal{T}_{\delta} \partial^2_Xu+\frac{1}{\delta}\partial_Xu+u \partial_Xu]=0.\end{equation}
Since the scaling transformation \eqref{scaling1} is invertible,  because of \eqref{ILW-c}, we get 
\[ILW_{(\omega, \delta, u)} \Leftrightarrow ILW_{(\widetilde{\omega}, \widetilde{\delta}, \widetilde{u})},\quad  ( \widetilde{\delta}, \widetilde{\omega},  \widetilde{u}(x,t))=(\frac{\delta}{\lambda},\lambda \omega,\lambda u(\lambda x,\lambda^2t)),\]
which is  \textbf{ Claim C}.

 For a more intuitive illustration of the scale covariant mathematical structure inherent in the aforementioned ILW model, the key variables are depicted schematically in the following Figure \ref{fig5}, where $\delta$ denotes the depth parameter, $\omega=(\omega_1,\omega_2)$ is the basic frequency and the arrows indicate the scaling transformation of each variable $(\delta,\omega,u)$ to $(\widetilde{\delta},\widetilde{\omega},\widetilde{u})$. 
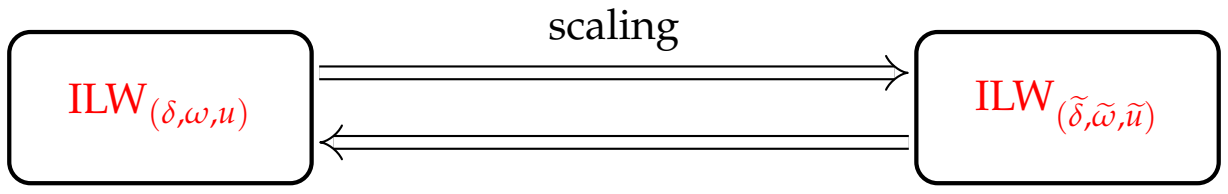
\begin{figure}[h]
    	\begin{center}
    		\begin{tikzpicture}
    			\draw[rounded corners,  thick]  (-4,0.5) rectangle (-2,-0.5);
            \node at (-3,0) {\footnotesize \textcolor{red}{ ILW$_{(\delta,\omega,u)}$}};
            \draw[-Implies, double, double distance=2pt] (-1.95,0.23) -- (1.95,0.23);
             \draw[-Implies, double, double distance=2pt] (1.95,-0.23) -- (-1.95,-0.23);
            \draw (0,0.25) node[above]{\footnotesize scaling};
    \draw[rounded corners,  thick]  (2,0.5)rectangle (4,-0.5);
   \node at (3,0) {\footnotesize \textcolor{red}{ILW$_{(\widetilde{\delta},\widetilde{\omega},\widetilde{u})}$}};
    		\end{tikzpicture}
    	\end{center}
        \caption{Scaling covariance of ILW }\label{fig5}
    \end{figure}

 In the following, we aim to prove that the intermediate long wave equation  ILW$_{(\delta, \omega,u)}$  \eqref{ILW-a} with any given initial data $u(x,0)\in H^{s}_{qp}$ admits 
 a unique global quasi-periodic solution 
\begin{equation}\label{iso-sol.1} u(x,t)\in C([0,T];H^s_{qp}),\quad \quad  \forall \quad  0<T<\infty. \end{equation}
 
In fact, using Proposition \ref{Pro-LWP}, the intermediate long wave equation  ILW$_{(\widetilde{\delta}, \widetilde{\omega},\widetilde{u})}$ \eqref{ILW-b} with any given initial data $\widetilde{u}(x,0)\in H^{s}_{qp}$ admits a unique quasi-periodic solution $\widetilde{u}(x,t)$ and with the local existence time depending on $\|\widetilde{u}(x,0)\|_{H^{s}_{qp}}=\lambda \|u(x,0)\|_{H^{s}_{qp}}$, namely,
\begin{equation}\label{iso-time1}\widetilde{u}(x,t)\in C([0,\frac{1}{2C\lambda\|u(x,0)\|_{H^{s}_{qp}} }];H^s_{qp}),\end{equation}
here the constant $C$ depends only on $s$, and is uniform in $\delta>0$.

Recalling the scaling transform \eqref{scaling1} again, we define the original solution  to \eqref{ILW-a}  via the inverse scaling
$u(x, t):=\frac{1}{\lambda}\widetilde{u}(\frac{x}{\lambda}, \frac{t}{\lambda^2})$. From \eqref{iso-time1}, we have
 \begin{equation}\label{iso-lamb}\frac{t}{\lambda^2}\in [0,\frac{1}{2C\lambda\|u(x,0)\|_{H^{s}_{qp}} }].\end{equation}
Therefore, for any $T\in \mathbb{R}^{+}$, choosing $\lambda=2C\|u(x,0)\|_{H^{s}_{qp}} T$, we know that $u(x,t)$ solves \eqref{ILW-a} and  \[ u(x,t)\in C([0,T];H^s_{qp}),\quad \quad \forall \quad 0<T<\infty. \]

 \section{Proof of Theorem \ref{th11}} \label{sect:proth11}
\setcounter{equation}{0}
In this section, we aim to prove the local well-posedness of the 1D ILW equation, namely
\begin{equation}\label{ILW-002}
\partial_t u+\mathcal{T}_\delta \partial_x^2 u+\frac{1}{\delta} \partial_x u+u \partial_x u=0, \quad\quad (x,t)\in \mathbb{R}\times \mathbb{R}^{+},
\end{equation}
with the quasi-periodic initial data $u(x,0)$ in an isotropic space $H^{s}_{qp}$ where $s>\frac{3}{2}$.  We rewrite \eqref{ILW-002} as 
\begin{equation}\label{BO-pert}
\partial_t u-\mathcal{H}\partial_x^2 u=\mathcal{Q}_{\delta} u-u \partial_x u, \quad\quad (x,t)\in \mathbb{R}\times \mathbb{R}^{+},
\end{equation}
where 
\begin{equation}\label{pert}\mathcal{Q}_{\delta} u=-\mathcal{H}\partial_x^2 u-\mathcal{T}_\delta \partial_x^2 u-\frac{1}{\delta} \partial_x u.\end{equation}

We begin by recalling the short-time Fourier restriction spaces that will be used in the proof of  Theorem \ref{th11}. These spaces are standard in the $U^p-V^p$ framework for dispersive equations with derivative nonlinearities; for a detailed exposition, we refer to \cite[Chapter 2]{Thesis-Schippa}.

Let $\{P_N\}_{N\in 2^{\mathbb{N}_0}}$ denote a dyadic frequency decomposition on $\Lambda = \omega\mathbb{Z}^2$ (or on $\mathbb{T}^2$ after lifting). Let $U_{\mathrm{BO}}(t)=e^{t\mathcal{H}\partial_x^2}$ be the unitary group generated by the Benjamin--Ono equation. For an interval $I\subseteq [0,T]$, the adapted $U^p$-$V^p$ spaces $U_{\mathrm{BO}}^2(I;L^2)$ and $DU_{\mathrm{BO}}^2(I;L^2)$ are defined by
\[\|u\|_{U_{\mathrm{BO}}^2(I;L^2)} := \|U_{\mathrm{BO}}(-t)u(t)\|_{U^2(I;L^2)},\]
\[\|f\|_{DU_{\mathrm{BO}}^2(I;L^2)} := \|U_{\mathrm{BO}}(-t)f(t)\|_{DU^2(I;L^2)},\]
where $U^2(I;L^2)$ and $DU^2(I;L^2)$ are the standard spaces of functions of bounded $p$-variation and their distributional derivatives (see \cite[Definitions 2.3.1 and 2.3.5]{Thesis-Schippa}).

For $0<T\leq 1$ and $s\in\mathbb{R}$, we define the short-time function spaces as follows:
\[\|u\|_{F^s(T)}^2 := \sum_{N\in 2^{\mathbb{N}_0}} N^{2s}
\sup_{\substack{|I|=\min(N^{-1},T)\\ I\subseteq[0,T]}}
\|\mathbf{1}_I P_N u\|_{U_{\mathrm{BO}}^2(I;L^2)}^2,\]
\[\|f\|_{\mathcal{N}^s(T)}^2 := \sum_{N\in 2^{\mathbb{N}_0}} N^{2s}
\sup_{\substack{|I|=\min(N^{-1},T)\\ I\subseteq[0,T]}}
\|\mathbf{1}_I P_N f\|_{DU_{\mathrm{BO}}^2(I;L^2)}^2,\]
\[\|u\|_{E^s(T)}^2 := \sum_{N\in 2^{\mathbb{N}_0}} N^{2s}\sup_{t\in[0,T]} \|P_N u(t)\|_{L^2}^2.\]


The key  estimate for these spaces is the short-time linear energy estimate in the Lemma below.

\begin{lem} \label{lem7}\textbf{(Short-time linear energy estimate) } Let $s \geq 0$.  Let $u \in F^s(T)$, $v \in L^1([0, T], H_{qp}^s)$ be a Duhamel solution to the linearized Benjamin-Ono equation
\begin{equation}\label{BO-1}
\partial_tu -\mathcal{H}\partial^2_x u=\mathcal{Q}_{\delta} u+v.\end{equation}
Then it holds 
$$
\|u\|_{F^s(T)} \lesssim\|u\|_{E^s(T)}+\|\mathcal{Q}_{\delta} u\|_{\mathcal{N}^s(T)}+\|v\|_{\mathcal{N}^s(T)} .
$$
\end{lem}
One may refer to \cite[Proposition 2.5.2]{Thesis-Schippa} for the proof of Lemma \ref{lem7}. 

The following Lemmas \ref{lem8} and \ref{lem9} were proved  in \cite[section 6.3 by setting $r^{'}=r>\frac{3}{2}$]{Arxiv2026Schippa} without the  linear term $\mathcal{Q}_{\delta} u$.  With the linear term $\mathcal{Q}_{\delta} u$,  we found that $\mathcal{Q}_{\delta} u$ contributes to the solution space $F^s(T)$  norm but does not contribute the energy space $E^s(T)$ norm due to   $\int^T_0\int_{\mathbb{R}}\mathcal{Q}_{\delta} uudxdt=0$.  Therefore, we omit the  proof of Lemmas \ref{lem8} and \ref{lem9} below. 

\begin{lem} \label{lem8}  Let $s> \frac{3}{2}$ and $T\in (0,1]$.  Let  $u \in F^s(T)$ be a solution to the Benjamin-Ono equation \eqref{BO-1} with the initial data  $u(x,0)\in H^s_{qp}$, and the source term $v=\partial_xu^2$.  We have 
$$\|\partial_x(u^2)\|_{\mathcal{N}^{s}(T)}  \lesssim\|u\|^2_{F^s(T)},$$
$$\|u\|_{E^{s}(T)}^2  \lesssim \|u(0)\|_{H_{qp}^{s}}^2+\|u\|_{F^{s}(T)}^3.$$
\end{lem}

\begin{lem} \label{lem9}(\textbf{Difference estimates}) Let $s> \frac{3}{2}$ and $T\in (0,1]$. Let  $u_j \in F^s(T)$ be a solution to the Benjamin-Ono equation \eqref{BO-1} with the initial data  $u_j(x,0)\in H^s_{qp}$ satisfying $\|u_j(x,0)\|_{H_{qp}^s}\leq c$ and the source term $v_j=\partial_x(u^2_j)$ where $j=1,2$. We have  
$$\|\partial_x((u_1-u_2)(u_1+u_2))\|_{\mathcal{N}^0(T)} \lesssim \|u_1-u_2\|_{F^0(T)}(\|u_1\|_{F^s(T)}+\|u_2\|_{F^s(T)}),$$
\begin{align*}\|u_1-u_2\|_{E^0(T)}^2  & \lesssim\|(u_1-u_2)(0)\|_{H^0_{qp}}^2+\|u_1-u_2\|_{F^0(T)}^2(\|u_1\|_{F^s(T)}+\|u_2\|_{F^s(T)}). \end{align*}
\end{lem}

Next, we will estimate $\|\mathcal{Q}_{\delta} u\|_{\mathcal{N}^s(T)}$.  We need  the following technical Lemma  \ref{lem6} that quantifies the difference between the ILW and BO dispersive operators in the deep-water regime.

\begin{lem}\label{lem6} Let the depth ratio $\delta=\frac{h_1}{h_2}\in \mathbb{R}^{+}$ and the basic frequency vector $\omega\in \mathbb{R}^2$ satisfying $\frac{\omega_1}{\omega_2}\in \mathbb{R}\setminus \mathbb{Q}$. Then we have 
\begin{equation}\label{2a6}||\omega\cdot \xi|-(\omega\cdot \xi)\coth(\delta\omega\cdot \xi)|\leq \frac{1}{\delta},\quad\quad \forall \xi\in \mathbb{R}^2. \end{equation}
\end{lem}
\begin{proof} Let $x=\delta\omega\cdot \xi$.  To prove \eqref{2a6} is equivalent to prove $||x|-x\coth(x)|\leq1$ for any $x\in \mathbb{R}$.  Since $|x|-x\coth x$ is even and $\coth x>1$ for any $x>0$,  we only need to prove $0\leq x(\coth(x)-1)\leq 1$ for any $x>0$, which can be directly obtained through the  basic inequality $\coth(x)=\frac{e^{2x}+1}{e^{2x}-1}\leq 1+\frac{1}{x}$ for any $x>0$.
\end{proof}

\begin{prop}\label{lemm:pert-est} (\textbf{Linear perturbation operator  estimates}) For any $T\in \mathbb{R}^{+}$, $s\geq 0$, and $\delta>0$, let $\mathcal{Q}_{\delta} u=-\mathcal{H}\partial_x^2 u-\mathcal{T}_\delta \partial_x^2 u-\frac{1}{\delta} \partial_x u$.  We have 
\begin{equation}\label{pert-est}\|\mathcal{Q}_{\delta} u\|_{\mathcal{N}^s(T)}\leq \frac{1}{\delta}\|u\|_{F^s}.\end{equation}
\end{prop}
\begin{proof}For any given $N\in \mathbb{Z}^{+}$ and $T\in \mathbb{R}^{+}$, let $|I|=\min\{N^{-1},T\}$, using the embedding $L^1(I;L^2_x)\hookrightarrow DU^2(I; L^2_x)$ and $U^2(I; L^2_x)\hookrightarrow L^{\infty}(I; L^2_x)$,  we have
\begin{align*}\|1_{I}P_N(\mathcal{Q}_{\delta}u)\|_{DU^2(I; L^2_x)}&\lesssim \|1_{I}P_N(\mathcal{Q}_{\delta}u)\|_{L^1(I; L^2_x)}\nonumber\\
&\lesssim |I|\|P_N(\mathcal{Q}_{\delta}u)\|_{L^{\infty}(I; L^2_x)}\nonumber\\
&\lesssim  |I|\|P_N(\mathcal{Q}_{\delta}u)\|_{U^2(I;L^2_x)}.
\end{align*}
Since \[\mathcal{Q}_{\delta} u=-\mathcal{H}\partial_x^2 u-\mathcal{T}_\delta \partial_x^2 u-\frac{1}{\delta} \partial_x u,\]
taking the Fourier transformation on both sides of the above identity, it can be  checked that 
\begin{equation}\label{3a8}\widehat{\mathcal{Q}_{\delta} u}(\omega\cdot k)=[-sgn(\omega\cdot k)+\coth(\delta \omega\cdot k)](\omega\cdot k) (i\omega\cdot k)\widehat{u}(\omega\cdot k)-\frac{i\omega\cdot k}{\delta}\widehat{u}(\omega\cdot k).\end{equation}
Then  using Lemma \ref{lem6}, we  get from \eqref{3a8} that
\begin{align*}|\widehat{P_N(\mathcal{Q}_{\delta} u)}(\omega\cdot k)|&\lesssim |[|\omega\cdot k|-(\omega\cdot k) \coth(\delta \omega\cdot k)| ||(\omega\cdot k)\widehat{ P_Nu}(\omega\cdot k)|+|\frac{\omega\cdot k}{\delta}\widehat{P_Nu}(\omega\cdot k)|\nonumber\\
&\lesssim \frac{1}{\delta} |(\omega\cdot k)\widehat{P_Nu}(\omega\cdot k)|+|\frac{\omega\cdot k}{\delta}\widehat{P_Nu}(\omega\cdot k)|\nonumber\\
&\lesssim \frac{\langle N\rangle}{\delta} |\widehat{P_Nu}(\omega\cdot k)|,\end{align*}
where in the last line of the above estimate we have used the assumption that $|k|\leq N$, which implies 
\begin{align}\label{4a4}\|1_{I}P_N(\mathcal{Q}_{\delta}u)\|_{DU^2(I; L^2_x)}&\lesssim  \frac{ |I|\langle N\rangle}{\delta}\| |1_{I}P_Nu\|_{U^2(I;L^2_x)}.
\end{align}
Therefore, 
\begin{align}\label{4a3}\|\mathcal{Q}_{\delta} u\|^2_{\mathcal{N}^s(T)}&=\sum_{N\in 2^{\mathbb{N}}\cup \{0\}}(1+N)^{2s}\sup_{|I|=\min\{N^{-1},T\}}\|1_{I}P_N(\mathcal{Q}_{\delta}u)\|^2_{DU^2(I; L^2_x)}\nonumber\\
&\lesssim \frac{1}{\delta^2}\sum_{N\geq 1}N^{2s+2}\sup_{|I|=\min\{N^{-1},T\}}|I|^2\|1_{I}P_Nu\|^2_{U^2(I; L^2_x)}\nonumber\\
&\lesssim \frac{1}{\delta^2}\sum_{N\geq 1}\sup_{|I|=\min\{N^{-1},T\}}\|1_{I}P_Nu\|^2_{U^2(I; H^{s}_{qp})}\nonumber\\
&\lesssim \frac{1}{\delta^2}\|u\|^2_{F^{s}},
\end{align}
which is \eqref{pert-est}.
\end{proof}

\textbf{Proof of Theorem \ref{th11}}: 
\begin{proof}  For any given $T\in (0,1]$ and $s>\frac{3}{2}$, let us define the time-dependent norm
\[X(T) := \|u\|_{E^s(T)} + \|u\|_{F^s(T)},\]
where $E^s(T)$ and $F^s(T)$ denote the energy and short-time Fourier restriction norms, respectively, introduced before.

Combining Lemma \ref{lem7},  Lemma \ref{lem8} and Proposition \ref{lemm:pert-est},  after setting $v=u\partial_xu$ in \eqref{BO-1},  it can be checked that
\begin{equation} \label{4a5}
X(T) \leq C_1 \|u_0\|_{H^s_{qp}} +\frac{C_2}{\delta} X(T)+C_3(X^2(T) +X^3(T) ).
\end{equation}

If \begin{equation}\label{4a6} \delta>2C_2, \end{equation} we get a closed a priori estimate from \eqref{4a5}
\begin{equation} \label{4a7}
X(T) \leq  2C_1 \|u_0\|_{H^s_{qp}} +2C_3(X^2(T) +X^3(T) ),\quad T\in (0,1].
\end{equation}

Therefore, we claim that  if the initial datum  is  small  
\begin{equation}\label{4a9}\|u_0\|_{H^s_{qp}} \leq \epsilon,\end{equation}
where the small $\epsilon>0$ satisfying 
\begin{equation}\label{4a10}2 C_3((4 C_1 \epsilon)^2+(4 C_1 \epsilon)^3)<2 C_1 \epsilon \quad \text{and } \quad 0< \epsilon<\min\{\frac{\delta}{4C_1},1\}, \end{equation}
we have 
\begin{equation}\label{5a1}X(T) \leq 4 C_1 \varepsilon,\quad\quad T\in (0,1].
\end{equation}

Indeed, we get from \eqref{4a10} that 
$2 C_3((4 C_1 \epsilon)^2+(4 C_1 \epsilon)^3)< \frac{\delta}{2}$. 
From the definition of the function spaces $X(T)$ , we have  that $X(T)$ is continuous on $T$ and satisfies 
$\lim_{T \to 0^+} X(T) \leq 2C_1 \|u_0\|_{H^s}=\frac{\delta}{2}<\delta. $  Then there exists $T_0 > 0$ such that for every 
\begin{equation}\label{5a2}X(T) \leq \delta,\quad\quad \forall T\in (0,T_0]\subset (0,1].\end{equation}Define the set $\mathcal{S} := \bigl\{ T \in (0,1]: X(s) \le \delta,\; \forall\, 0 \le s \le T\}$.  
By \eqref{5a2}, the set $\mathcal{S}$ is nonempty. Let $T_{\ast}:= \sup \mathcal{S} \in (0, 1]$.  We claim that $T_{\ast} = 1$.  Suppose, for contradiction, that $T_{\ast} <1$. Since $X$ is continuous in $T$, we have $
X(T_{\ast}) \leq \delta$.  From the closed estimate \eqref{4a7}, we have  
\begin{equation*}
X(T_{\ast}) \leq 2C_1 \|u_0\|_{H^s_{qp}} +2 C_3 (X^2(T_{\ast}+X^3(T_{\ast}) \leq 2C_1 \epsilon +2 C_3 (\delta^2+\delta^3)<\delta.
\end{equation*}
By continuity, there exists $\eta > 0$ such that $T_{\ast}+ \eta \leq 1$ and $X(T_{\ast}+ \eta)<\delta$, which contradicts to the definition of  $T_*$. Hence, $T_{\ast} = \sup \mathcal{S} = 1$,  consequently,
\[X(T) \leq \delta =4 C_1 \epsilon \qquad \text{for all } T \in (0,1], \]
which is \eqref{5a1}.

With the a priori estimates \eqref{5a1}  in the original topology and the Lipschitz dependence of solutions in a weaker topology at hand (Lemma \ref{lem9} and Proposition \ref{lemm:pert-est}), we can conclude the continuous dependence of solutions in the $H_{qp}^{s}$-norm via frequency envelopes \cite{JHDE2004Tao}. 

Combining the a priori bounds in the strong topology \eqref{5a1}  with the Lipschitz continuity established in the weaker $F^0(T)$ space, $N^0(T)$ space, and $E^0(T)$ space  (Lemma \ref{lem9} and Proposition \ref{lemm:pert-est}), the existence and continuity in the $H^{s}_{qp}$ with $s>\frac{3}{2}$ follows from the standard frequency-envelope argument introduced by Tao \cite{JHDE2004Tao}. 
\end{proof}

\section{Proof of Theorem \ref{th2}} \label{sect:proth2}
\setcounter{equation}{0}
In this section, we aim to prove the local well-posedness of the 1D ILW equation, i.e., 
\begin{equation}\label{ILW-001}
\partial_t u+\mathcal{T}_\delta \partial_x^2 u+\frac{1}{\delta} \partial_x u+u \partial_x u=0, \quad\quad (x,t)\in \mathbb{R}\times \mathbb{R}^{+},
\end{equation}
with the quasi-periodic initial data $u(x,0)$ in an anisotropic space $H^{s_1,s_2}_{qp}$.  The idea of the proof of  Theorem \ref{th2} is analogous to that of Theorem \ref{th1}.  We first prove the existence, uniqueness, the continuity on time and the continuity on the initial data  for 2D ILW equation
\begin{equation}\label{Z111}
\begin{cases}
A_t+\widetilde{\mathcal{T}}_\delta(\omega \cdot \nabla_\theta)^2A+\frac{1}{\delta}(\omega \cdot \nabla_\theta) A+A(\omega \cdot \nabla_\theta) A=0, \quad(\theta, t) \in \mathbb{T}^2 \times \mathbb{R}^{+},  \\
A(\theta, 0)=g_0,
\end{cases}
\end{equation}where the operator $\widetilde{\mathcal{T}}_\delta((\omega \cdot \nabla_\theta)^2 U)$ has been defined in \eqref{def1} and the initial data $g_0 \in H^{s_1,s_2}(\mathbb{T}^2)$ .  Then we apply Proposition \ref{prop0} to get the existence of the 1D ILW  \eqref{ILW-001}.

\begin{prop}\label{Pro-LWP1}
Let the parameters $ s_1,s_2,T$, and $\zeta(n)$ satisfy
\begin{equation}\label{anis-d55}
s_2>\frac{1}{2},\quad s_1>\frac{3s_2}{2s_2-1}>\frac{3}{2}, \quad s_1\geq s_2.
\end{equation}
\begin{equation}\label{anis-d44}
0<T\leq \frac{\tau_0}{2}:=\frac{1}{2C\sup_{U_0\in \mathcal{K}}\|U_0\|_{H^{s_1, s_2}(\mathbb{T}^2)}},\quad  \mathcal{K} \subseteq H_{qp}^{s_1, s_2} \text { is compact }
\end{equation}
\begin{equation}\label{anis-d66}
1<\zeta(n)<\min\{n^{\frac{s_1}{8}}, n^{\frac{q}{2}}, n^{\frac{s_1(s_1-1)}{4(s_1+s_2)}}\},\quad 0<q\leq \frac{s_2(s_1-1)}{s_1}.
\end{equation}
 Then the  2D ILW equation \eqref{Z111} with any initial data  $g_0\in \mathcal{K}$  has a unique solution  
 \[
 A(\theta,t; g_0)\in C([0,T]; H^{s_1,s_2}(\mathbb{T}^2)),
 \]
 satisfying 
  \begin{equation}\label{2c4}
  \|A\|_{C([0,T]; H^{s_1,s_2}(\mathbb{T}^2)}\lesssim 2C\|g_0\|_{H^{s_1,s_2}(\mathbb{T}^2)}
  \end{equation} 
Furthermore, the data-to-solution map is Lipschitz continuous, i.e., for any initial data $g_0,f_0\in H^{s_1,s_2}(\mathbb{T}^2)$ and any $\eta>0$,  
there exists a constant $\widetilde{\eta}$,
\[
\widetilde{\eta}=\min\{\frac{\eta}{4}e^{-C_1T},\frac{\eta}{4C_1},(a^{c(s)})^{-1}\},\quad a\gg 1\text{ is given},
\]
such that, if  $\|g_0-f_0\|_{H^{s_1,s_2}(\mathbb{T}^2)}<\tilde{\eta}$,  we have
 \[\|A(\theta, t ; g_0)-A(\theta, t ; f_0)\|_{ C([0,T]; H^{s_1,s_2}(\mathbb{T}^2))}\lesssim  \eta . \]
\end{prop}

\begin{proof} \textbf{Step 1. (the existence of the solution)} For the given initial data $G_0 \in H^{s_1,s_2}(\mathbb{T}^2)$,  recalling the notations $P_n U$  and $G^{\zeta(n)}_0$ in Section \ref{est-anis},  we will get a solution sequence $\{P_n U\}_{n=1}^{\infty}$ which solves
\begin{equation}\label{trun-22}
\begin{cases}\partial_tP_nU+\widetilde{\mathcal{T}}_\delta\partial^2_{\omega} P_nU+\frac{1}{\delta}\partial_{\omega}P_nU+P_n(P_nU\partial_{\omega}P_nU)=0,\\
P_nU|_{t=0} =U^{\zeta(n)}_0.
\end{cases}
\end{equation}
Recalling Propositions \ref{anis-l2esti} and \ref{anis-prop2}, 
we know that the sequence $\{P_n U\}_{n=1}^{\infty}$ is a Cauchy sequence in $L_T^1 H^{s_1,s_2}(\mathbb{T}^2)$, then there exists an element $A(\theta, t) \in L_T^{\infty} H^s(\mathbb{T}^2)$ satisfying
\begin{equation}\label{z44}
P_{n} U \rightarrow A \text { in } L_T^{\infty} H^{s_1,s_2}(\mathbb{T}^2) \text { as } n \rightarrow+\infty.
\end{equation}
Using Proposition \ref{anis-prop3} and Corollary \ref{anis-prop4} , we know that the  sequences
\[\{P_{n}[P_{n} U \partial_\omega P_{n} U)]\}_{n\gg 1}^{\infty},\quad \{P_{n} \widetilde{\mathcal{T}} \partial_\omega^2(P_{n} U)\}_{n \gg 1}^{\infty} ,\quad \{P_{n} \partial_\omega U\}_{a \gg 1}^{\infty}\]  are Cauchy  in $L_T^{\infty} H^{\widetilde{s}_1-\gamma,\widetilde{s}_2-\gamma}(\mathbb{T}^2)$, $L_T^{\infty} L^{2}(\mathbb{T}^2)$ and $L_T^{\infty} H^{s_1-1,0}(\mathbb{T}^2)$, respectively, where $\widetilde{s}_1$, $\widetilde{s}_2$  and $\gamma$  satisfy  
\eqref{anis-e^{-iomega xcdot k}{-iomega cdot k x}}.
Moreover, we know that  
\begin{equation}\label{z77}
\partial_\omega P_{n}  U \rightarrow \partial_\omega A  \text {  in  } L_T^{\infty} H^{s_1-1,0}(\mathbb{T}^2)  \text {  as  }  n \rightarrow+\infty,
\end{equation}
\begin{equation}\label{z66} 
P_{n} \widetilde{\mathcal{T}} \partial_\omega^2(P_{n} U) \rightarrow \widetilde{\mathcal{T}} \partial_\omega^2 A \text { in } L_T^{\infty} L^{2}(\mathbb{T}^2) \text { as } n \rightarrow+\infty, \end{equation}
\begin{equation}\label{z55} P_{n}[(P_{n} U) \partial_\omega P_{n} U)] \rightarrow A \partial_\omega A \text { in } L_T^{\infty} H^{\widetilde{s}_1-\gamma,\widetilde{s}_2-\gamma}(\mathbb{T}^2) \text { as }n \rightarrow+\infty,\quad\quad \end{equation}
where $\widetilde{s}_1$, $\widetilde{s}_2$, and $\gamma$ from Proposition \ref{anis-prop3}  make $H^{\widetilde{s}_1-\gamma,\widetilde{s}_2-\gamma}(\mathbb{T}^2)$ and $H^{\widetilde{s}_1,\widetilde{s}_2}(\mathbb{T}^2)$ Banach algebras.   The proof of \eqref{z77}-\eqref{z55} are analogous to that of   \eqref{z7}-\eqref{z5},  the main ingredients are Propositions \ref{anis-prop2} and \ref{anis-prop3} and Corollary \ref{anis-prop4}.  Then we will omit the details here. 

Next, integrating over time $(0, t)$ with $t \in(0, T]$ on the first equation in \eqref{trun-22}, we have
\begin{align}\label{z88}
P_{n} U(\theta, t)&=P_n G_0(\theta)-\int_0^t \widetilde{\mathcal{T}}_\delta \partial_\omega^2 P_{n} U+\frac{1}{\delta} \partial_\omega P_{n} U d \tau -\int_0^t P_{n} (P_{n} U \partial_\omega P_n U) d \tau.
\end{align}

Now, letting $n\rightarrow+\infty$ on both sides of \eqref{z88}, due to $P_n G_0(\theta) \rightarrow G_0$, \eqref{z44}, \eqref{z77}, \eqref{z66} and \eqref{z55}, we obtain that
\begin{equation}\label{z99}
A(\theta, t)=G_0(\theta)-\int_0^t \widetilde{\mathcal{T}}_\delta \partial_\omega^2 A+\frac{1}{\delta} \partial_\omega A+A \partial_\omega A d \tau.
\end{equation}
Hence, if  $s_1\in (\frac{3}{2},2]$ satisfies \eqref{anis-d55}, \eqref{z99} holds in the sense of distributions.  If $s_1>2$ satisfies \eqref{anis-d55}, \eqref{z9} holds point-wise. 
\vspace{1cm}

 \textbf{Step 2. (The uniqueness of the solution to 2D ILW equation)} Suppose that  the equation \eqref{Z111} with the initial data $g_0 \in H^{s_1,s_2}(\mathbb{T}^2)$  has another solution  $B(\theta, t ; g_0) \in L^{\infty}(0, T ; H^s(\mathbb{T}^2))$.   Recalling the first identity in \eqref{z1} and the estimate \eqref{1c3},  it follows
\begin{align}\label{1z1}\frac{d}{dt}\|A-B\|^2_{L^2(\mathbb{T}^2)}&=-\frac{1}{4}\int_{\mathbb{T}^2}\partial_{\omega}(A+B)(A-B)^2d\theta\nonumber\\
 &\lesssim (\|A\|_{H^{s_1,s_2}(\mathbb{T}^2)}+\|B\|_{H^{s_1,s_2}(\mathbb{T}^2)})\|A-B\|^2_{L^2(\mathbb{T}^2)}, \quad t\in (0,T),
 \end{align}
then
\begin{align*}\|(A-B)(t)\|&\leq C\int^t_0 \left(\|A(\tau)\|_{H^{s_1,s_2}(\mathbb{T}^2)}+\|B(\tau)\|_{H^{s_1,s_2}(\mathbb{T}^2)}\right)\|(A-B)(\tau)\|d\tau\nonumber\\
&\quad\quad +\|(A-B)(0)\|,\quad t\in (0,T). 
\end{align*}
Using the fact $A(\theta, 0 ; g_0)-B(\theta, 0 ; g_0)=g_0-g_0=0$ and $A, B\in L^1_TH^{s_1,s_2}(\mathbb{T}^2)$ as well as the Gronwall's inequality in integral form, we have 
\begin{equation}\label{1z10} A(\theta,t; g_0)=B(\theta, t; g_0),\quad\quad\quad  \text{ a.e. } \theta\in \mathbb{T}^2 \text{ and } t\in (0,T).  \end{equation}
\vspace{0.5cm}

\textbf{ Step 3.  (The continuity  on the time variable) } As analyzed in the footnote of step 3 in Proposition \ref{Pro-LWP}, we will not apply  Lions-Magenes theorem or redefined the solution  on a zero measure. 
  
We need to prepare another  two  claims.

\textbf{Claim D.}  The solution $A(\theta,t; g_0)$ is weakly continuous in time, i.e., $A(\theta,t; g_0)\in C_W([0, T] ; H^{s_1,s_2}(\mathbb{T}^2)) $. 

The proof of  Claim D is analogous to that of Claim A. The main difference here  lies in the test function  $\phi\in H^{-s_1,-s_2}(\mathbb{T}^2)$ which is the conjugate space of $H^{s_1,s_2}(\mathbb{T}^2)$ and we choose an approximate element 
$\widetilde{\phi}\in L^2(\mathbb{T}^2)$ which is a dense subset space of $H^{-s_1,-s_2}(\mathbb{T}^2)$ satisfying $\|\phi -\widetilde{\phi} \|_{L^2(\mathbb{T}^2)}<\frac{\epsilon}{12}$ for any given small $\epsilon >0$. 

Without any ambiguity caused, we  also abbreviate  $A(\theta,t; g_0)$ as $A(t)$.   For any small $\epsilon>0$, $\phi \in H^{-s_1,-s_2}(\mathbb{T}^2)$ and the chosen $\widetilde{\phi}\in L^2(\mathbb{T}^2)$,   recalling \eqref{1z3}-\eqref{1z5},  using \eqref{z44}, and Proposition \ref{anis-l2esti}, if $|t_1-t_2|$ is sufficiently small, we have
\begin{align}\label{1z33}
&|\langle\phi, A(t_1)-A(t_2)\rangle| \nonumber\\
&\leq |\langle\phi, A(t_1)-P_{n} U(t_1)\rangle | +|\langle\phi, P_{n} U(t_1)-P_{n} U(t_2)\rangle|+|\langle\phi, P_{n} U(t_2)-A(t_2)\rangle|\nonumber\\
&\leq 2\sup_{t_1\in [0,T]} |\langle\phi, A(t_1)-P_{n} U(t_1)\rangle |+\frac{\epsilon}{3}\nonumber\\
&\leq 2\sup_{t_1\in [0,T]}(\frac{\varepsilon}{6}+\|A(t_1)-P_{n} U(t_1)\|_{L^{2}})+\frac{\epsilon}{3}\nonumber\\
&\leq \frac{2\epsilon}{3}+2\sup_{t_1\in [0,T]}\|A(t_1)-P_{n} U(t_1)\|_{L^{2}}.\end{align}

From \eqref{z88} and \eqref{z99}, 
\begin{align*}A(t_1)-P_{n} U(t_1)=&g_0(\theta)-P_n g_0(\theta)+\int_0^{t_1}\widetilde{\mathcal{T}}_\delta \partial_\omega^2[ P_{n} U- A]d\tau+ \frac{1}{\delta}\int_0^{t_1} \partial_\omega [P_{n} U-A] d \tau \nonumber\\
&\quad\quad+\int_0^{t_1} \left [P_{n}[P_{n} U\partial_\omega P_{n} U] -A\partial_{\omega}A\right]d \tau,\quad \forall t_1\in [0,T].
\end{align*}
Then using  the definition of $P_n$,  \eqref{z77}-\eqref{z55}, it can be verified that 
\begin{align}\label{11z5}
\sup_{t_1\in [0,T]}\|A(t_1)-P_{n} U(t_1)\|_{L^{2}} \lesssim \frac{\varepsilon}{3}\quad\quad \text{ if } n\gg1.
\end{align}
Finally, substituting \eqref{11z5}  into the right-hand side of \eqref{1z33}, we  deduce that
\[| A(t_1)-A(t_2)|<\epsilon,\]
which implies  $A \in C_W([0, T] ; H^{s_1,s_2}(\mathbb{T}^2))$.

\textbf{Claim E.}  The solution $A(\theta,t; g_0)$ is  right continuous at $t=0^{+}$, i.e.,\[\|g_0\|_{H^{s_1,s_2}(\mathbb{T}^2)}=\lim_{t_n\rightarrow 0^{+}}\|u(t_n)\|_{H^{s_1,s_2}(\mathbb{T}^2)} .\]

Claim E can be proved by substituting \eqref{1z6} as \eqref{1z8} without any new difficulties. Thus we will omit the details here.  

With Claims D and E in hand,  using the uniqueness of the solution $A\in L^{\infty}(0, T; H^s(\mathbb{T}^2))$ and the invariance of the ILW equation under the space-time reversal transformation $v(x,t)=u(-x,-t)$ again, we get that the solution is right-continuous as well as left-continuous  throughout $(0, T)$ in $H^{s_1,s_2}(\mathbb{T}^2)$.  Therefore, the solution 
 $A \in C([0, T] ; H^{s_1,s_2}(\mathbb{T}^2))$.

 \vspace{1cm}  
  
 \textbf{Step 4. (The continuity  on the initial data) }To show the continuity  on the initial data of  the solution  $A(\theta, t ; g)$   to the ILW equation
   \[
\begin{cases}
A_t+(\widetilde{\mathcal{T}}_\delta\partial^2 _{\omega}+\frac{1}{\delta}\partial_{\omega})A+A\partial_{\omega} A=0, \quad(\theta, t) \in \mathbb{T}^2 \times(0,+\infty),  \\
A(\theta, 0)=g,
\end{cases}
\] we need to prove that  for any $\eta>0$, there exists $\widetilde{\eta}>0$, such that if the  initial data $g,f\in H^{s_1,s_2}(\mathbb{T}^2)$  satisfy $\|g-f\|_{H^{s_1,s_2}(\mathbb{T}^2)}<\tilde{\eta}$,  we have
  \begin{equation}\label{z144}\|A(\theta, t ; g)-A(\theta, t ; f)\|_{L^{\infty}(0,T; H^{s_1,s_2}(\mathbb{T}^2))}\lesssim   \eta . \end{equation}
We can estimate 
\begin{align}\label{z155}\|A(\theta, t ; g)-A(\theta, t ; f)\|_{L^{\infty}_TH^{s_1,s_2}(\mathbb{T}^2)}\leq &\|A(\theta, t ; g)-P_{n} U(\theta,t; g^{\zeta(n)})\|_{L^{\infty}_TH^{s_1,s_2}(\mathbb{T}^2)}\nonumber\\
&+\|P_{n} U(\theta,t; g^{\zeta(n)})-P_{n} U(\theta,t; f^{\zeta(n)})\|_{L^{\infty}_TH^{s_1,s_2}(\mathbb{T}^2)}\nonumber\\
&+\|P_{n} U(\theta,t; f^{\zeta(n)})-A(\theta, t ; f)\|_{L^{\infty}_TH^{s_1,s_2}(\mathbb{T}^2)}.
\end{align}

For any $\eta>0$,   applying \eqref{z44}, after choosing a  sufficiently large $n\in \mathbb{R}^{+}$,  for the first and third terms on the right-hand side of \eqref{z155} we have 
\begin{equation}\label{z166}\|A(\theta, t ; g)-P_{n} U(\theta,t; g^{\zeta(n)})\|_{L^{\infty}_TH^{s_1,s_2}(\mathbb{T}^2)}\leq \frac{\eta}{3}, \end{equation}
\begin{equation}\label{z177}\|P_{n} U(\theta,t; f^{\zeta(n)})-A(\theta, t ; f)\|_{L^{\infty}_TH^{s_1,s_2}(\mathbb{T}^2)}\leq \frac{\eta}{3}. \end{equation}
In order to estimate the second term on the right-hand side of \eqref{z155}, recalling the definition of $W=P_nU(\theta,t; U^{\zeta(n)}_0))-P_mU(\theta,t; U^{\zeta(m)}_0))$ in \eqref{anis-difer1}, we set 
\begin{equation}\label{anis-difer2}\widetilde{W}(\theta,t)=P_nU(\theta,t; g^{\zeta(n)}_0))-P_nU(\theta,t; f^{\zeta(n)}_0)).\end{equation}
\begin{equation}\label{anis-difer3}\widetilde{W}(\theta,0)= g^{\zeta(n)}_0-f^{\zeta(n)}_0.\end{equation}
Recalling \eqref{anis-b22}, \eqref{anis-b9}, \eqref{anis-d2}, we have 
\[\sup_{t\in [0,T]}\|\widetilde{W}(t)\|_{L^{2}(\mathbb{T}^2)} \leq Ce^{CT}\|\widetilde{W}(0)\|_{L^{2}(\mathbb{T}^2)}+CTn^{-q}e^{CT},\]
\[\sup_{t\in [0,T]}\|\langle \partial_{\omega}\rangle^{s_1}\widetilde{W}(t)\|_{L^{2}(\mathbb{T}^2)}\leq C(T)(\|\langle \partial_{\omega}\rangle^{s_1}\widetilde{W}(0)\|_{L^{2}(\mathbb{T}^2)}+ o_{n\rightarrow \infty}(1)),\]
\[\sup_{t\in [0,T]}\|\langle \partial_{\omega^{\perp}}\rangle^{s_2}\widetilde{W}(t)\|_{L^{2}(\mathbb{T}^2)}\leq C(T)(\|\langle \partial_{\omega^{\perp}}\rangle^{s_2}\widetilde{W}(0)\|_{L^{2}(\mathbb{T}^2)}+ o_{n\rightarrow \infty}(1)),\]
respectively. 
If the  initial data $g,f\in H^{s_1,s_2}(\mathbb{T}^2)$  satisfy  
\[
\|\widetilde{W}(0)\|_{H^{s_1,s_2}(\mathbb{T}^2)}=\|g-f\|_{H^{s_1,s_2}(\mathbb{T}^2)}<\frac{1}{n^2},
\] 
then the above three inequalities imply that 
\begin{equation}\label{anis-difer4}
\|P_{n} U(\theta,t; g^{\zeta(n)})-P_{n} U(\theta,t; f^{\zeta(n)})\|_{L^{\infty}_TH^{s_1,s_2}(\mathbb{T}^2)}\leq \sup_{t\in [0,T]}\|\widetilde{W}\|_{H^{s_1,s_2}(\mathbb{T}^2)}(t) \leq \frac{\eta}{3}, 
\end{equation}
if $n\gg 1$. 

Therefore, substituting \eqref{z166}, \eqref{z177}, and \eqref{anis-difer4} into \eqref{z155}, we get \eqref{z144}.
\end{proof}

Now, we are ready to prove Theorem \ref{th2}. 

\textbf{Proof of Theorem \ref{th2}.}

\textbf{Step 1.  Existence to 1D ILW equation. }For any given real-valued and spatially quasi-periodic function  $u_0\in H^{s_1,s_2}_{qp}$,  suppose that $u_0$ can be expressed as 
\[
u_0(x)=\sum_{k\in \mathbb{Z}^2}\widehat{u}_0(k\cdot \omega) e^{i \omega \cdot k x}=\sum_{k\in \mathbb{Z}^2}\widehat{U}_0(k) e^{i\omega \cdot k x},\quad
\]
where $ \omega = (\omega_1,\omega_2) \in \mathbb{R}^2$, $ \frac{\omega_1}{\omega_2}\in \mathbb{R}\setminus \mathbb{Q}$,  
the coefficient $\widehat{u}_0(\omega\cdot k)$ can  be  extracted via the Bohr transformation \cite{M2018Bohr},  $\widehat{u}_0(\omega\cdot k)=\lim_{R\rightarrow +\infty}\frac{1}{2R}\int^{R}_{-R}u_0(x)e^{-i\omega x \cdot k}{-i\omega\cdot k x} dx$, and $u_0(x)=U_0(\omega x+\mathbb{Z}^2)$ with $U_0:\mathbb{T}^2\rightarrow R$ and $\mathbb{T}=\mathbb{R}/ \mathbb{Z}$.

From Proposition \ref{Pro-LWP1}, we know that  2D ILW equation $\eqref{Z11}$ with the initial data $U_0\in H^{s_1,s_2}(\mathbb{T}^2)$  has a unique solution  \[A(\theta,t; U_0)\in C([0,T]; H^{s_1,s_2}(\mathbb{T}^2)).\]
Then Proposition \ref{prop0} implies that 
\[u(x,t)=A(\theta,t; U_0)|_{\theta=\omega x}\in C([0,T]; H^{s_1,s_2}_{qp}),\]
which solves the 1D ILW equation \eqref{ILW-0} with the initial data $u_0\in H^{s_1,s_2}_{qp}$. 
 
\textbf{ Step 2.  Uniqueness of the solution to  1D ILW equation.} In previous steps, we  have constructed a quasi-periodic solution $u\in C([0,T]; H^{s_1,s_2}_{qp}) $ to the  1D ILW equation \eqref{ILW-0} with the initial data $u_0\in H^{s_1,s_2}_{qp}$.  Without loss of generality, we suppose that there is another  quasi-periodic solution $v\in C([0,T]; H^{s_1,s_2}_{qp})$ to the  1D ILW equation \eqref{ILW-0} with the same initial data. 

After setting 
\[
\phi(x,t)=u(x,t)-v(x,t)=\sum_{k\in  \mathbb{Z}^2}\widehat{\phi}(k\cdot \omega )e^{i\omega\cdot k},\quad\quad (x,t)\in \mathbb{R}\times [0,T], 
\] 
we know that $\phi$ solves  \eqref{dif2}. 
 Recalling the uniqueness argument in Theorem \ref{th1},  we also have \eqref{istro-2},  i.e., 
 \begin{equation}\label{istro-22}\frac{d}{dt}\|\phi\|_{L^2_{qp}}\lesssim \left(\|\mathcal{F}(\partial_xu)(\omega\cdot k)\|_{l^1_k}+\|\mathcal{F}(\partial_xv)(\omega\cdot k)\|_{l^1_k}\right)\|\phi\|_{L^2_{qp}}.\end{equation}

It can be checked that 
\begin{align}\label{anis-d7}
&\|\mathcal{F}(\partial_xu)(\omega\cdot k)(t)\|_{l^1_k}+\|\mathcal{F}(\partial_xv)(\omega\cdot k)(t)\|_{l^1_k}\nonumber\\
&=\sum_{k\in \mathbb{Z}^2}\frac{(\langle \omega\cdot k\rangle^{s_1}+\langle \omega^{\perp}\cdot k\rangle^{s_2}) \langle \omega\cdot k\rangle }{\langle \omega\cdot k\rangle^{s_1}+\langle \omega^{\perp}\cdot k\rangle^{s_2}}|\mathcal{F}u(\omega\cdot k)|(t)+\sum_{k\in \mathbb{Z}^2}\frac{(\langle \omega\cdot k\rangle^{s_1}+\langle \omega^{\perp}\cdot k\rangle^{s_2}) \langle \omega\cdot k\rangle }{\langle \omega\cdot k\rangle^{s_1}+\langle \omega^{\perp}\cdot k\rangle^{s_2}}|\mathcal{F}v(\omega\cdot k)|(t)\nonumber\\
&\leq \left(\|u(t)\|_{H^{s_1,s_2}_{qp}}+\|v(t)\|_{H^{s_1,s_2}_{qp}}\right)\left(\sum_{k\in \mathbb{Z}^2}\frac{ \langle \omega\cdot k\rangle ^2}{\langle \omega\cdot k\rangle^{2s_1}+\langle \omega^{\perp}\cdot k\rangle^{2s_2}}\right)^{\frac{1}{2}}\nonumber\\
&\lesssim  \|u(t)\|_{H^{s_1,s_2}_{qp}}+\|v(t)\|_{H^{s_1,s_2}_{qp}}\quad\quad (s_2>\frac{1}{2}, s_1>\frac{3s_2}{2s_2-1})\nonumber\\
&\lesssim C(\|u_0\|_{H^{s_1,s_2}_{qp}})
\end{align}
for any $t\in [0,T]$. 

Therefore, substituting \eqref{anis-d7} into  \eqref{istro-22},  it follows $\frac{d}{dt}\|\phi\|_{L^2_{qp}}\lesssim C(\|u_0\|_{H^{s_1,s_2}_{qp}})\|\phi\|_{L^2_{qp}}$.  Then,  applying  Gronwall's argument and using the fact $\phi(x,0)=u(x,0)-v(x,0)=0$, we arrive at $\phi(x,t)=0$ for all $t\in [0,T]$.

\textbf{ Step 3. Continuity  of the solution map to  1D ILW equation. }
From the existence and uniqueness proved in steps 1 and 2, we may set the  solution map to the 1D ILW equation as $\Gamma(\cdot) $ by 
\[\Gamma: H^s_{qp}\rightarrow C([0,T]; H^{s_1,s_2}_{qp}).\]
Then for any given quasi-periodic initial data $u_0, v_0\in H^{s_1,s_2}_{qp}$,  we can set
\[\Gamma(u_0)=A(\theta,t; U_0)|_{\theta=\omega x},\]
\[\Gamma(v_0)=A(\theta,t;V_0 )|_{\theta=\omega x},\]
where $u_0(x)=U_0(\omega x+\mathbb{Z}^2)$ with $U_0: \mathbb{R}^2\setminus \mathbb{Z}^2\rightarrow \mathbb{R}$,  $v_0(x)=V_0(\omega x+\mathbb{Z}^2)$ with $V_0: \mathbb{R}^2\setminus \mathbb{Z}^2\rightarrow \mathbb{R}$, and  $A(\theta,t; U_0)$  denotes the unique solution to the 2D ILW equation $\eqref{Z11}$ with the initial data $U_0$. 

Now, for any $\eta>0$,  there exists $\widetilde{\eta}$  satisfying  $\|U_0-V_0\|_{H^{s_1,s_2}(\mathbb{T}^2)}=\|u_0-v_0\|_{H^s_{qp}}\leq \widetilde{\eta}$ and 
\[\|A(\theta, t ; U_0)-A(\theta, t ; V_0)\|_{L^{\infty}(0,T; H^{s_1,s_2}(\mathbb{T}^2))}\lesssim   \eta\]
 by Proposition \ref{Pro-LWP1}. 
  Therefore, we obtain 
 \begin{align}\label{1b77}\|\Gamma(u_0)-\Gamma(v_0)\|_{ C([0,T]; H^s_{qp})}=\|A(\theta, t ; U_0)-A(\theta, t ; V_0)\|_{ C([0,T]; H^s(\mathbb{T}^2))}\lesssim  \eta. \end{align}

 \section{Proof of Theorem \ref{th3}} \label{sect:proth3}
\setcounter{equation}{0}

This section is devoted to the proof of Theorem~\ref{th3}, which establishes 
the deep-water limit ($\delta\to\infty$) and shallow-water limit ($\delta\to 0$) 
of the ILW equation within the quasi-periodic framework.  The proof proceeds in three cases. First, we prove the deep-water limit in the 
isotropic space $H^s_{qp}$ (Case 1), then extend the argument to the anisotropic 
space $H^{s_1,s_2}_{qp}$ (Case 2). The shallow-water limit (Case 3) is more 
delicate: it requires a scaling transformation to remove the singular term 
$\frac{1}{\delta}\partial_x u$, and the convergence is established by comparing 
the scaled ILW with the KdV equation.

\medskip

\textbf{Proof of Theorem \ref{th3}}.  
 
 \begin{proof} 
\textbf{Case 1.}  \textbf{(Deep-water limit in $H^s_{qp}$)}  If $ 1\ll \delta$, $u_0\in H^{s}_{qp}$ with $s>2$, let
 $u_{\delta}$ solves 
\begin{equation}\label{ILW-delta}
\begin{cases}\partial_t  u_{\delta}-\mathcal{H}\partial^2_xu_{\delta}+ \underbrace{\mathcal{H}\partial^2_xu_{\delta}+\mathcal{T}_\delta\partial_x^2 u_{\delta} + \frac{1}{\delta}\partial_x u_{\delta}}_{K_{\delta}\partial_{x}u_{\delta}}+ u_{\delta}\partial_xu_{\delta} = 0,\quad\quad (x,t)\in\mathbb{R}\times(0,T),\\
u_{\delta}(x,0)=P_au_{0}(x),
\end{cases}
\end{equation}the constant $a$ only depending on $\delta\gg1$ and $s>2$ will be determined later, and  \begin{equation}\label{2b8}\lim_{\delta \rightarrow +\infty}\|u_{0,\delta}-u_0(x)\|_{H^{s}_{qp}}=0\quad \text{where}\quad u_{0,\delta}(x)=u_{\delta}(x,0).\end{equation}
 If $ 1\ll \delta$ and $u_0\in H^{s}_{qp}$ with $s>2$ , we  claim that 
\begin{equation}\label{2a7}\|u_{\delta}\|_{C([0,T]; H^s_{qp})}\leq 2C\|u_0\|_{H^{s}_{qp}},\quad \quad \forall \delta\gg 1,\quad T\in \mathbb{R}^{+},\end{equation}
and 
\begin{equation}\label{2a8}
\{u_{\delta}\}_{\delta\gg 1} \text{is Cauchy in }   C([0,T]; H^s_{qp}),\quad \quad \forall  T\in \mathbb{R}^{+}.
\end{equation}

Indeed, recalling \eqref{2b1},  using the fact $\|U_{0,\delta}\|_{H^{s}(\mathbb{T}^2)}=\|u_{\delta}(0)\|_{H^s_{qp}}$ if 
$u_{\delta}(x,0)=\sum_{k\in \mathbb{Z}^2}\widehat{U}_{0,\delta}(k)e^{i\omega\cdot k}$ by \eqref{ident1}, and   the assumption \eqref{2b8},  we have 
\[
\|u_{\delta}\|_{C([0,T]; H^s_{qp})}\leq 2\|U_{0,\delta}\|_{H^s(\mathbb{T}^2)}=2\|u_{\delta}(0)\|_{H^s_{qp}}\lesssim \|u_{0}\|_{H^s_{qp}},
\]
which is \eqref{2a7}.
In order to prove $\{u_{\delta}\}_{\delta\gg 1}$ is Cauchy in $  C([0,T]; H^s_{qp})$,  we set $ 1\ll \delta<\gamma$,
\begin{equation}\label{2b2} 
z=u_{\delta}-u_{\gamma}\in H^s_{qp},
\end{equation} 
\begin{equation}\label{2b3} 
K_{\delta}f=(\mathcal{H}\partial_x+\mathcal{T}_\delta \partial_x+\frac{1}{\delta} )f,
\end{equation} 
where $u_{\gamma}$ solves 
\begin{equation}\label{ILW-gamma}
\begin{cases}
\partial_t  u_{\gamma}-\mathcal{H}\partial^2_xu_{\gamma}+ 
\underbrace{\mathcal{H}\partial^2_xu_{\gamma}+ \mathcal{T}_\gamma\partial_x^2 u_{\gamma} + \frac{1}{\gamma}\partial_x u_{\gamma}}_{K_{\gamma}\partial_{x}u_{\gamma}}+ u_{\gamma}\partial_xu_{\gamma} = 0,\quad\quad (x,t)\in\mathbb{R}\times(0,T),\\
u_{\gamma}(x,0)=P_au_{0}(x).
\end{cases}
\end{equation}
Then it can be checked that $z$ satisfies 
\begin{equation}\begin{cases}
\partial_t  z-\mathcal{H}\partial^2_xz+K_{\delta}\partial_xz= -z\partial_xu_{\delta}-u_{\gamma}\partial_xz-(K_{\delta}-K_{\gamma})\partial_xu_{\gamma},\quad (x,t)\in\mathbb{R}\times(0,T),\\
z(x,0)=0.
\end{cases}
\end{equation}
 Now, we let 
 \begin{equation}\label{2b6}
 z(x,t)=U_{\delta}(x\omega,t)-U_{\gamma}(x\omega,t):=Z(x\omega,t).
 \end{equation}
Then 
\begin{equation}\label{2b4}
\partial_t  Z-\mathcal{H}\partial^2_{\omega}Z+\widetilde{K}_{\delta}\partial_{\omega}Z= -U_{\gamma}\partial_{\omega}Z-Z\partial_{\omega}U_{\delta}-(\widetilde{K}_{\delta}-\widetilde{K}_{\gamma})\partial_{\omega}U_{\gamma},
\end{equation}
where
\[ 
\widetilde{K}_{\delta}Z=(\mathcal{H}\partial_{\omega}+\widetilde{\mathcal{T}}_\delta \partial_{\omega}+\frac{1}{\delta})Z.
\]

Using the fact that $\widetilde{K}_{\delta}$ is  skew-symmetric, the embedding $H^{1+\epsilon}(\mathbb{T}^2)\hookrightarrow L^{\infty}(\mathbb{T}^2) $, Proposition \ref{Pro-LWP} and \eqref{ident1}, we have 
\begin{align*}
\|\partial_{\omega}U_{\delta}\|_{L^{\infty}}+\|\partial_{\omega}U_{\gamma}\|_{L^{\infty}}&\lesssim  \|U_{\delta}\|_{L^{\infty}_TH^{s}(\mathbb{T}^2)}+\|U_{\gamma}\|_{L^{\infty}_TH^{s}(\mathbb{T}^2)}\quad\quad (s>2)\nonumber\\
&\lesssim \|U_{0,\delta}\|_{H^{s}(\mathbb{T}^2)}+\|U_{0,\gamma}\|_{H^{s}(\mathbb{T}^2)}\nonumber\\
&\lesssim\|u_0\|_{H^{s}_{qp}}.\end{align*}  Applying the  technical Lemma \ref{lem6}, it follows 
\begin{align}\label{2b5}\|(\widetilde{K}_{\delta}-\widetilde{K}_{\gamma})F\|_{L^2(\mathbb{T}^2)}
&=\|(\widetilde{\mathcal{T}}_\delta \partial_{\omega}-\widetilde{\mathcal{T}}_\delta \partial_{\omega})F+(\frac{1}{\delta}-\frac{1}{\gamma})F\|_{L^2(\mathbb{T}^2)}\nonumber\\
&\leq (\frac{1}{\delta} +\frac{1}{\gamma})\|F\|_{L^2(\mathbb{T}^2)}+(\frac{1}{\delta}-\frac{1}{\gamma})\|F\|_{L^2(\mathbb{T}^2)},\quad
\forall F\in L^2(\mathbb{T}^2).
\end{align}
Then, combining the two estimates above with \eqref{2b4}, we have  
\begin{align}\label{2b777}
\frac{d}{dt}\|Z\|^2_{L^2(\mathbb{T}^2)}(t)&=\int_{\mathbb{T}^2}(-U_{\gamma}\partial_{\omega}Z-Z\partial_{\omega}U_{\delta}-(\widetilde{K}_{\delta}-\widetilde{K}_{\gamma})\partial_{\omega}U_{\gamma}) Zd\theta\nonumber\\
&\leq (\|\partial_{\omega}U_{\delta}\|_{L^{\infty}}+\|\partial_{\omega}U_{\gamma}\|_{L^{\infty}} )\|Z\|^2_{L^2(\mathbb{T}^2)}+\|(\widetilde{K}_{\delta}-\widetilde{K}_{\gamma})\partial_{\omega}U_{\gamma})\|\|Z\|_{L^2(\mathbb{T}^2)}\nonumber\\
&\lesssim \|Z\|^2_{L^2(\mathbb{T}^2)}+(\frac{1}{\delta}+\frac{1}{\gamma})\|Z\|_{L^2(\mathbb{T}^2)}+(\frac{1}{\delta}-\frac{1}{\gamma}).
\end{align}
Because of $Z(\omega x,0)=0$, $1\ll \delta<\gamma$  and \eqref{2b6},  the above estimate implies that $\{u_{\delta}\}_{\delta\gg1}$ is Cauchy in $ C([0,T]; L^2_{qp})$. 

We next use the  fact that  $\{u_{\delta}\}_{\delta\gg1}$ is Cauchy in $ C([0,T]; L^2_{qp})$  to prove that it is also Cauchy in $ C([0,T]; H^s_{qp})$.
From \eqref{2b4}, we also have  
\begin{align}\label{2b7}\frac{d}{dt}\|D^s_{\theta}Z\|^2_{L^2(\mathbb{T}^2)}(t)&=-\int_{\mathbb{T}^2}D^s_{\theta}(U_{\gamma}\partial_{\omega}Z)D^s_{\theta}Zd\theta-\int_{\mathbb{T}^2}D^s_{\theta}(Z\partial_{\omega}U_{\delta})D^s_{\theta}Zd\theta\nonumber\\
&\quad-\int_{\mathbb{T}^2}(\widetilde{K}_{\delta}-\widetilde{K}_{\gamma})D^s_{\theta}\partial_{\omega}U_{\gamma} D^s_{\theta}Zd\theta.
\end{align}

For the first term on the right-hand side of \eqref{2b7},  as in the estimate for \(I_{12}\) in \(\eqref{y11}\), we obtain
\begin{align*}&|-\int_{\mathbb{T}^2}D^s_{\theta}(U_{\gamma}\partial_{\omega}Z)D^s_{\theta}Zd\theta|\lesssim \|Z\|_{L^2(\mathbb{T}^2)}\|D^s_{\theta}Z\|_{L^2(\mathbb{T}^2)}+\|D^s_{\theta}Z\|^2_{L^2(\mathbb{T}^2)}.
 \end{align*}

For the second term on the right-hand side of \eqref{2b7}, as in the estimate for \(I_{11}\), especially the first line and the last line  in \eqref{y111}, we have 
\begin{align*}&|-\int_{\mathbb{T}^2}D^s_{\theta}(Z\partial_{\omega}U_{\delta})D^s_{\theta}Zd\theta|\lesssim\left(\|Z\|_{L^{2}(\mathbb{T}^2)}+\|D^s_{\theta}Z\|_{L^{2}(\mathbb{T}^2)}+ a\|Z\|^{\frac{1}{s}}_{L^{2}(\mathbb{T}^2)} \right)\|D_{\theta}^{s}Z\|_{L^2(\mathbb{T}^2)},
 \end{align*}
 the constant $a$ is related with \eqref{b6},  for our case the constant $a$ is from the initial data of $u_{\delta}(x,0)$, i.e.,
 \begin{equation}\label{2a10}u_{\delta}(x,0):=P_{a}u_0(x),\quad  \text{we set } a=\delta^{\frac{1}{2s}},\end{equation}
which satisfies \eqref{2b8}. 

For the third term on the right-hand side of \eqref{2b7}, using \eqref{2b5} we have 
\begin{align*}|-\int_{\mathbb{T}^2}(\widetilde{K}_{\delta}-\widetilde{K}_{\gamma})D^s_{\theta}\partial_{\omega}U_{\gamma} D^s_{\theta}Zd\theta|&\lesssim \|(\widetilde{K}_{\delta}-\widetilde{K}_{\gamma})D^s_{\theta}\partial_{\omega}U_{\gamma}\|\|D^s_{\theta}Z\|\nonumber\\
&\lesssim (\frac{1}{\delta} +\frac{1}{\gamma})\|U_{\gamma}\|_{H^{s+1}(\mathbb{T}^2)}\|D_{\theta}^{s}Z\|_{L^2(\mathbb{T}^2)}\nonumber\\
&\lesssim (\frac{1}{\delta} +\frac{1}{\gamma})\|U_{0,\gamma}\|_{H^{s+1}(\mathbb{T}^2)}\|D_{\theta}^{s}Z\|_{L^2(\mathbb{T}^2)}\nonumber\\
&\lesssim (\frac{1}{\delta} +\frac{1}{\gamma})a\|U_{0,\gamma}\|_{H^{s}(\mathbb{T}^2)}\|D_{\theta}^{s}Z\|_{L^2(\mathbb{T}^2)},
 \end{align*}
where the constant $a$ in the last line  is from the initial data of $u_{\gamma}(x,0)$, i.e., 
 \begin{equation}\label{2c1}u_{\gamma}(x,0):=P_{a}u_0(x),\quad  \text{we set } a=\delta^{\frac{1}{2s}},\end{equation}
which satisfies \eqref{2b8}. 

Substituting the above estimates on the three terms in the right-hand side of \eqref{2b7}, we obtain
\begin{align}\label{2b77}\frac{d}{dt}\|D^s_{\theta}Z\|^2_{L^2(\mathbb{T}^2)}(t)&\lesssim \|Z\|_{L^2(\mathbb{T}^2)}\|D^s_{\theta}Z\|_{L^2(\mathbb{T}^2)}+\|D^s_{\theta}Z\|^2_{L^2(\mathbb{T}^2)}+a\|Z\|^{\frac{1}{s}}_{L^{2}(\mathbb{T}^2)} \|D_{\theta}^{s}Z\|_{L^2(\mathbb{T}^2)}\nonumber\\
&\quad +(\frac{1}{\delta} +\frac{1}{\gamma})a\|D_{\theta}^{s}Z\|_{L^2(\mathbb{T}^2)}.
\end{align}
Next, substituting  $1\ll\delta<\gamma$,  $a=\delta^{\frac{1}{2s}}$ into \eqref{2b77},  using the fact $D^s_{\theta}Z(\omega x,0)=z(x,0)=0$ and $\|Z\|_{L^2(\mathbb{T}^2)}(t)=o_{\delta\rightarrow +\infty}(1)$  since  $\{u_{\delta}\}_{\delta\gg1}$ is Cauchy in $ C([0,T]; L^2_{qp})$,  \eqref{2b77} and \eqref{2b777} imply that $\{ u_{\delta}\}_{\delta\gg1}$ is Cauchy in $ C([0,T]; H^s_{qp})$.

Therefore, there exists $u\in C([0,T]; H^s_{qp})$ such that 
\begin{equation}\label{2c2} \lim_{\delta\rightarrow +\infty}\|u-u_{\delta}\|_{H^s_{qp}}(t)=0,\quad t\in [0,T]. \end{equation}
After writing out the definition of distribution solution $u_{\delta}$ to \eqref{ILW-delta}, using Lemma \ref{lem6}, and letting $\delta\rightarrow +\infty$, 
we readily see that $u\in C([0,T]; H^s_{qp})$  is  the solution of  the BO equation \eqref{2a2}  with the initial data $u_0\in H^{s}_{qp}$ where  $s>2$.

\textbf{Case 2.}  \textbf{(Deep-water limit in $H^{s_1,s_2}_{qp}$)}  
The proof strategy for the deep-water wave limit in the anisotropic case is essentially consistent with that in the isotropic case.  If $ 1\ll \delta<\gamma$, $u_0\in H^{s_1,s_2}_{qp}$ with $s_1,s_2$ satisfying the condition in Theorem \ref{th2}, we  claim that 
\begin{equation}\label{2a77}\|u_{\delta}\|_{C([0,T]; H^{s_1,s_2}_{qp})}\leq 2C\|u_0\|_{H^{s_2,s_2}_{qp}},\quad \quad \forall \delta\gg 1,\quad T\in [0,\frac{1}{2C\|u_0\|_{H^{s_1,s_2}_{qp}}}],\end{equation}
and 
\begin{equation}\label{2a88}
\{u_{\delta}\}_{\delta\gg 1} \text{ is Cauchy in }   C([0,T]; H^{s_1,s_2}_{qp}),\quad \quad \forall  T\in [0,\frac{1}{2C\|u_0\|_{H^{s_1,s_2}_{qp}}}],
\end{equation}
where 
\begin{equation}\label{ILW-delta1}
\begin{cases}\partial_t  u_{\delta}-\mathcal{H}\partial^2_xu_{\delta}+ \underbrace{\mathcal{H}\partial^2_xu_{\delta}+\mathcal{T}_\delta\partial_x^2 u_{\delta} + \frac{1}{\delta}\partial_x u_{\delta}}_{K_{\delta}\partial_{x}u_{\delta}}+ u_{\delta}\partial_xu_{\delta} = 0,\quad\quad (x,t)\in\mathbb{R}\times(0,T),\\
u_{\delta}(x,0)=u_{0,\zeta (a)}(x),
\end{cases}
\end{equation}
\begin{equation}\label{ILW-gamma1}
\begin{cases}\partial_t  u_{\gamma}-\mathcal{H}\partial^2_xu_{\gamma}+ 
\underbrace{\mathcal{H}\partial^2_xu_{\gamma}+ \mathcal{T}_\gamma\partial_x^2 u_{\gamma} + \frac{1}{\gamma}\partial_x u_{\gamma}}_{K_{\gamma}\partial_{x}u_{\gamma}}+ u_{\gamma}\partial_xu_{\gamma} = 0,\quad\quad (x,t)\in\mathbb{R}\times(0,T),\\
u_{\gamma}(x,0)=u_{0,\zeta (a)}(x)
\end{cases}
\end{equation}where $\zeta (a)$ will be determined later and 
 \begin{equation}\label{2c3}\lim_{a\rightarrow +\infty}\|u_{0,\zeta (a)}-u_0\|_{H^{s}_{qp}}=0.\end{equation}

Indeed, recalling \eqref{2a9} and  \eqref{2b1}, using the fact 
\[
\|u_{\delta}(x,0)\|_{H^{s_1,s_2}_{qp}}=\|U^{\zeta(a)}_{0}\|_{H^{s_1,s_2}(\mathbb{T}^2)}\leq \|u_0\|_{H^{s_1,s_2}}
\]
if $u_{\delta}(x,0)=\sum_{k\in \mathbb{Z}^2}\widehat{U}^{\zeta(a)}_{0}(k)e^{-i\omega x\cdot k}{i\omega\cdot k}$  where $U^{\zeta(a)}_{0}=P_{\zeta(a)^{\frac{1}{s_1}},\zeta(a)^{\frac{1}{s_2}}}U_0$ and   \eqref{2c4},  we have 
\[\|u_{\delta}\|_{C([0,T]; H^{s_1,s_2}_{qp})}\leq 2\|U^{\zeta(a)}_{0}\|_{H^{s_1,s_2}(\mathbb{T}^2)}\lesssim \|u_{0}\|_{H^{s_1,s_2}_{qp}},\]
which is \eqref{2a77}.
In order to prove that $\{u_{\delta}\}_{\delta\gg 1}$ is Cauchy in $  C([0,T]; H^{s_1,s_2}_{qp})$,  we
 define the same functions $z(x,t)$, $K_{\delta}f$, $Z(\omega x)$ and $ \widetilde{K}_{\delta}Z$ as \eqref{2b2}, \eqref{2b3}, \eqref{2b6} and \eqref{2b4}, respectively.  

Observing the  penultimate line in \eqref{2b777},  noticing \[\|\partial_{\omega}U_{\delta}\|_{L^{\infty}}+\|\partial_{\omega}U_{\gamma}\|_{L^{\infty}}\lesssim \|U_{0,\delta}\|_{H^{s_1,s_2}(\mathbb{T}^2)}+\|U_{0,\gamma}\|_{H^{s_1,s_2}(\mathbb{T}^2)}\lesssim\|u_0\|_{H^{s_1,s_2}_{qp}}\] by  the estimate \eqref{1c3} and Proposition \ref{Pro-LWP1},  we can directly get from \eqref{2b777} that 
\begin{align}\label{27b77}\frac{d}{dt}\|Z\|^2_{L^2(\mathbb{T}^2)}&=\int_{\mathbb{T}^2}(-U_{\gamma}\partial_{\omega}Z-Z\partial_{\omega}U_{\delta}-(\widetilde{K}_{\delta}-\widetilde{K}_{\gamma})\partial_{\omega}U_{\gamma}) Zd\theta\nonumber\\
&\leq (\|\partial_{\omega}U_{\delta}\|_{L^{\infty}}+\|\partial_{\omega}U_{\gamma}\|_{L^{\infty}} )\|Z\|^2+\|(\widetilde{K}_{\delta}-\widetilde{K}_{\gamma})\partial_{\omega}U_{\gamma}\|\|Z\|\nonumber\\
&\lesssim \|Z\|^2+(\frac{1}{\delta}+\frac{1}{\gamma})\|Z\|+(\frac{1}{\delta}-\frac{1}{\gamma}).
\end{align}

Since $1\ll \delta<\gamma$, we immediately get from \eqref{27b77} that there is a constant $C_1$ depending only on $\|u_0\|_{H^{s_1,s_2}}$ satisfying 
\begin{align}\label{e^{-iomega xcdot k}}\frac{d}{dt}\|Z\|^2_{L^2(\mathbb{T}^2)}&\leq C\|Z\|^2+\frac{C}{\delta},\quad t\in [0,T].
\end{align}
Then using Gronwall's argument and $Z(\omega x,0)=0$, the above estimate implies  that $\{u_{\delta}\}_{\delta\gg1}$ is Cauchy in $ C([0,T]; L^2_{qp})$. Moreover, there exists a constant $C_2$ depending on $\|u_0\|_{H^{s_1,s_2}} $ and $T$ only such that 
\begin{equation}\label{e^{-iomega xcdot k}}\|Z(t)\|\leq \frac{C_2(T)}{\delta^{\frac{1}{2}}}.\end{equation} 
This explicit decay rate will be used  later in the estimate of $\|\langle \partial_{\omega^{\perp}}\rangle^{s_1}Z\|_{L^2(\mathbb{T}^2)}(t)$.

From \eqref{2b4}, we also have  
\begin{align}\label{2bb7}\frac{d}{dt}\|\langle \partial_{\omega}\rangle^{s_1}Z\|^2_{L^2(\mathbb{T}^2)}&=-\int_{\mathbb{T}^2}\langle \partial_{\omega}\rangle^{s_1}(U_{\gamma}\partial_{\omega}Z)\langle \partial_{\omega}\rangle^{s_1}Zd\theta-\int_{\mathbb{T}^2}\langle \partial_{\omega}\rangle^{s_1}(Z\partial_{\omega}U_{\delta})\langle \partial_{\omega}\rangle^{s_1}Zd\theta\nonumber\\
&\quad -\int_{\mathbb{T}^2}(\widetilde{K}_{\delta}-\widetilde{K}_{\gamma})\langle \partial_{\omega}\rangle^{s_1}\partial_{\omega}U_{\gamma} \langle \partial_{\omega}\rangle^{s_1}Zd\theta,
\end{align}
and 
\begin{align}\label{2bb8}
\frac{d}{dt}\|\langle \partial_{\omega^{\perp}}\rangle^{s_1}Z\|^2_{L^2(\mathbb{T}^2)}&=-\int_{\mathbb{T}^2}\langle \partial_{\omega^{\perp}}\rangle^{s_1}(U_{\gamma}\partial_{\omega}Z)\langle \partial_{\omega^{\perp}}\rangle^{s_1}Zd\theta-\int_{\mathbb{T}^2}\langle \partial_{\omega^{\perp}}\rangle^{s_1}(Z\partial_{\omega}U_{\delta})\langle \partial_{\omega^{\perp}}\rangle^{s_1}Zd\theta\nonumber\\
&\quad-\int_{\mathbb{T}^2}(\widetilde{K}_{\delta}-\widetilde{K}_{\gamma})\langle \partial_{\omega^{\perp}}\rangle^{s_1}\partial_{\omega}U_{\gamma} \langle \partial_{\omega^{\perp}}\rangle^{s_1}Zd\theta.
\end{align}

To estimate the first term on the right-hand side of \eqref{2bb7}, we proceed as in the estimate for $II_{8}$. Using the penultimate
line of \eqref{2c5} and the penultimate estimate in \eqref{anis-c1}, we obtain 
\begin{align}\label{2c55}|-\int_{\mathbb{T}^2}\langle \partial_{\omega}\rangle^{s_1}(U_{\gamma}\partial_{\omega}Z)\langle \partial_{\omega}\rangle^{s_1}Zd\theta&\lesssim \|\partial_{\omega}Z\|_{L^{\infty}}\|\langle \partial_{\omega}\rangle^{s_1}Z\|+\|\langle \partial_{\omega}\rangle^{s_1}Z\|^2\nonumber\\
&\lesssim \|Z\|^{1-\theta}\|\langle \partial_{\omega}\rangle^{s_1}Z\|+\|\langle \partial_{\omega}\rangle^{s_1}Z\|^2,
\end{align} where $\epsilon$ satisfies \eqref{anis-tech1} and $\theta=\max\{\frac{s_1-\epsilon}{s_1},\frac{s_2-\epsilon}{s_2}\}$. 

To estimate the second term on the right-hand side of \eqref{2bb7}, we proceed as in the estimate for $II_{7}$ in Section \ref{est-anis}. In particular, using the last line of
\eqref{anis-b6} and the penultimate estimate in \eqref{anis-c1}, we obtain
\begin{align*}
|-\int_{\mathbb{T}^2}\langle \partial_{\omega}\rangle^{s_1}(Z\partial_{\omega}U_{\delta})\langle \partial_{\omega}\rangle^{s_1}Zd\theta|&\lesssim \|\langle \partial_{\omega}\rangle^{s_1}Z\|^2+\|\partial_{\omega}Z\|_{L^{\infty}}\|\langle \partial_{\omega}\rangle^{s_1}Z\|+\|Z\|\|\langle \partial_{\omega}\rangle^{s_1}Z\|\nonumber\\
&\lesssim \|\langle \partial_{\omega}\rangle^{s_1}Z\|^2+\|Z\|^{1-\theta}\|\langle \partial_{\omega}\rangle^{s_1}Z\|+\|Z\|\|\langle \partial_{\omega}\rangle^{s_1}Z\|.
 \end{align*}

For the third term on the right-hand side of \eqref{2bb7}, using \eqref{2b5} and Proposition \ref{Pro-LWP1}, we have 
\begin{align}\label{2c8}
|-\int_{\mathbb{T}^2}(\widetilde{K}_{\delta}-\widetilde{K}_{\gamma})\langle \partial_{\omega}\rangle^{s_1}\partial_{\omega}U_{\gamma} 
\langle \partial_{\omega}\rangle^{s_1}Zd\theta|&\lesssim (\frac{1}{\delta} +\frac{1}{\gamma})\|
\langle \partial_{\omega}\rangle^{s_1}\partial_{\omega}U_{\gamma}\|\|\partial_{\omega}^{s_1}Z\|_{L^2(\mathbb{T}^2)}\nonumber\\
&\lesssim (\frac{1}{\delta} +\frac{1}{\gamma})\|U^{\zeta(a)}_{0}\|_{H^{s_1+1,s_2+1}}\|D_{\theta}^{s}Z\|_{L^2(\mathbb{T}^2)}\nonumber\\
&\lesssim (\frac{1}{\delta} +\frac{1}{\gamma})\zeta(a)^{\max\{\frac{1}{s_1},\frac{1}{s_2}\}}\|U^{\zeta(a)}_{0}\|_{H^{s_1,s_2}}\|\partial_{\omega}^{s_1}Z\|_{L^2(\mathbb{T}^2)}\nonumber\\
&\lesssim  (\frac{1}{\delta} +\frac{1}{\gamma})\delta^{\max\{\frac{1}{3s_1},\frac{1}{3s_2}\}}\|\partial_{\omega}^{s_1}Z\|_{L^2(\mathbb{T}^2)},
 \end{align}
where in the last line we have chosen \[\zeta(a)=\delta^{\frac{1}{3}}.\]

Substituting the above estimates on the three terms in the right-hand side of \eqref{2bb7}, we arrive at 
\begin{equation}\label{2bb77}
\begin{split}
&\frac{d}{dt}\|\langle \partial_{\omega}\rangle^{s_1}Z\|^2_{L^2(\mathbb{T}^2)}\\
&\lesssim \|Z\|^{1-\theta}\|\langle \partial_{\omega}\rangle^{s_1}Z\|+\|\langle \partial_{\omega}\rangle^{s_1}Z\|^2+\|Z\|\|\langle \partial_{\omega}\rangle^{s_1}Z\|+  (\frac{1}{\delta} +\frac{1}{\gamma})\delta^{\max\{\frac{1}{3s_1},\frac{1}{3s_2}\}}\|D_{\theta}^{s}Z\|_{L^2(\mathbb{T}^2)}.
\end{split}
\end{equation}
Recalling   $1\ll\delta<\gamma$,   using the fact $D^s_{\theta}Z(\omega x,0)=z(x,0)=0$ and $\|Z\|_{L^2(\mathbb{T}^2)}(t)=o_{\delta\rightarrow +\infty}(1)$  since  $\{u_{\delta}\}_{\delta\gg1}$ is Cauchy in $ C([0,T]; L^2_{qp})$,   \eqref{2bb77} implies that $\{ \langle \partial_{\omega}\rangle^{s_1}u_{\delta}\}_{\delta\gg1}$ is Cauchy in $ C([0,T]; L^{2}_{qp})$.

To estimate the first term on the right-hand side of \eqref{2bb8}, we follow the argument used to estimate $III_{4}$ in Section \ref{est-anis}, from \eqref{anis-c88} through \eqref{2c6}. Using the second line of \eqref{2c7} and the penultimate line of \eqref{2c6}, we obtain  
\begin{align*}
&|-\int_{\mathbb{T}^2}\langle \partial_{\omega^{\perp}}\rangle^{s_1}(U_{\gamma}\partial_{\omega}Z)\langle \partial_{\omega^{\perp}}\rangle^{s_1}Zd\theta|\nonumber\\
&\lesssim \|\partial_{\omega}Z\|_{L^{\infty}}\|\langle \partial_{\omega^{\perp}}\rangle^{s_2}Z\|+\|\langle \partial_{\omega^{\perp}}\rangle^{s_2-1}\partial_{\omega}Z\|\|\langle \partial_{\omega^{\perp}}\rangle^{s_2}Z\|+\|\langle \partial_{\omega^{\perp}}\rangle^{s_2}Z\|^2,
\end{align*} if $s_2>1$ satisfying \eqref{anis-d0} and 
\begin{align*}|-\int_{\mathbb{T}^2}\langle \partial_{\omega^{\perp}}\rangle^{s_1}(U_{\gamma}\partial_{\omega}Z)\langle \partial_{\omega^{\perp}}\rangle^{s_1}Zd\theta|\lesssim \|\partial_{\omega}Z\|_{L^{\infty}}\|\langle \partial_{\omega^{\perp}}\rangle^{s_2}Z\|+\|\langle \partial_{\omega^{\perp}}\rangle^{s_2}Z\|^2,
\end{align*} if $s_2\in (\frac{1}{2},1]$. 
Therefore, using the penultimate estimates  in \eqref{anis-c1} and \eqref{anis-d0} into the above estimate,  we get 
\begin{align}\label{2c7}
&|-\int_{\mathbb{T}^2}\langle \partial_{\omega^{\perp}}\rangle^{s_2}(U_{\gamma}\partial_{\omega}Z)\langle \partial_{\omega^{\perp}}\rangle^{s_2}Zd\theta|\nonumber\\
&\lesssim \|Z\|^{1-\theta}\|\langle \partial_{\omega^{\perp}}\rangle^{s_2}Z\|+ \|Z\|^{1-\widetilde{\eta}}\|\langle \partial_{\omega^{\perp}}\rangle^{s_2}Z\|+\|\langle \partial_{\omega^{\perp}}\rangle^{s_2}Z\|^2,
\end{align} where $\theta,\widetilde{\eta}\in (0,1)$ have already been given in \eqref{anis-c1} and \eqref{anis-d0}. 

To estimate the second term on the right-hand side of \eqref{2bb8}, we follow the argument used to estimate $III_{3}$ in \ref{est-anis}, from \eqref{anis-b8} through \eqref{anis-c7}. Using the penultimate estimate in each of \eqref{anis-c1} and \eqref{anis-c11}, we obtain 
\begin{align*}
&|-\int_{\mathbb{T}^2}\langle \partial_{\omega^{\perp}}\rangle^{s_2}(Z\partial_{\omega}U_{\delta})\langle \partial_{\omega^{\perp}}\rangle^{s_2}Zd\theta|\nonumber\\
&\lesssim \|\langle \partial_{\omega}\rangle^{s_2}Z\|^2+\|\partial_{\omega}Z\|_{L^{\infty}}\|\langle \partial_{\omega}\rangle^{s_2}Z\|+\|U_{\delta}\|_{H^{2s_1,2s_2}}\|Z\|\|\langle \partial_{\omega}\rangle^{s_2}Z\|\nonumber\\
&\lesssim \|\langle \partial_{\omega^{\perp}}\rangle^{s_1}Z\|^2+\|Z\|^{1-\theta}\|\langle \partial_{\omega^{\perp}}\rangle^{s_1}Z\|+\zeta(a)\|Z\|\|\langle \partial_{\omega^{\perp}}\rangle^{s_2}Z\|\nonumber\\
&\lesssim \|\langle \partial_{\omega^{\perp}}\rangle^{s_2}Z\|^2+\|Z\|^{1-\theta}\|\langle \partial_{\omega^{\perp}}\rangle^{s_2}Z\|+\delta^{\frac{1}{3}}\|Z\|\|\langle \partial_{\omega^{\perp}}\rangle^{s_2}Z\|.
 \end{align*}

For the third term on the right-hand side of \eqref{2bb8},  using the  analogous analysis as in \eqref{2c8}, it follows 
\begin{align*}
|-\int_{\mathbb{T}^2}(\widetilde{K}_{\delta}-\widetilde{K}_{\gamma})\langle \partial_{\omega^{\perp}}\rangle^{s_2}\partial_{\omega}U_{\gamma} \langle \partial_{\omega^{\perp}}\rangle^{s_2}Zd\theta|
&\lesssim (\frac{1}{\delta} +\frac{1}{\gamma})\|\langle \partial_{\omega^{\perp}}\rangle^{s_2}\partial_{\omega}U_{\gamma}\|\|\partial_{\omega^{\perp}}^{s_2}Z\|\nonumber\\
&\lesssim  (\frac{1}{\delta} +\frac{1}{\gamma})\|U^{\zeta(a)}_{0}\|_{H^{s_1+1,s_2+1}(\mathbb{T}^2)}\|\partial_{\omega^{\perp}}^{s_2}Z\|\quad\quad (\frac{1}{2}<s_2\leq s_1)\nonumber\\
&\lesssim (\frac{1}{\delta} +\frac{1}{\gamma})\zeta(a)^{\max\{\frac{1}{s_1},\frac{1}{s_2}\}}\|U^{\zeta(a)}_{0}\|_{H^{s_1,s_2}}\|\partial_{\omega^{\perp}}^{s_2}Z\|\nonumber\\
&\lesssim  (\frac{1}{\delta} +\frac{1}{\gamma})\delta^{\max\{\frac{1}{3s_1},\frac{1}{3s_2}\}}\|\partial_{\omega^{\perp}}^{s_2}Z\|,
 \end{align*}
where in the last line we have used $\zeta(a)=\delta^{\frac{1}{3}}$ again. 

Substituting the above estimates into  the right-hand side of \eqref{2bb8}, it follows that
\begin{equation}\label{2bb88}
\begin{split}
\frac{d}{dt}\|\langle \partial_{\omega^{\perp}}\rangle^{s_2}Z\|^2_{L^2(\mathbb{T}^2)}
&\lesssim \|Z\|^{1-\theta}\|\langle \partial_{\omega^{\perp}}\rangle^{s_2}Z\|+ \|Z\|^{1-\widetilde{\eta}}\|\langle \partial_{\omega^{\perp}}\rangle^{s_2}Z\|+\|\langle \partial_{\omega^{\perp}}\rangle^{s_2}Z\|^2\\
&\quad+\delta^{\frac{1}{3}}\|Z\|\|\langle \partial_{\omega^{\perp}}\rangle^{s_2}Z\|
+ (\frac{1}{\delta} +\frac{1}{\gamma})\delta^{\max\{\frac{1}{3s_1},\frac{1}{3s_2}\}}\|\partial_{\omega^{\perp}}^{s_2}Z\|.
\end{split}
\end{equation}
Recalling   $1\ll\delta<\gamma$,  using the fact $Z(\omega x,0)=z(x,0)=0$ and \eqref{e^{-iomega xcdot k}},   the estimate \eqref{2bb88} implies that $\{\langle \partial_{\omega^{\perp}}\rangle^{s_2}U_{\delta}\}_{\delta\gg1}$ is Cauchy in $ C([0,T]; L^{2}(\mathbb{T}^2))$.

Therefore,  combining  \eqref{2bb88}, \eqref{2bb77} and \eqref{27b77},  the sequence $\{u_{\delta}\}_{\delta\gg1}$ is Cauchy in $ C([0,T]; H^{s_1,s_2}_{qp})$ and there exists $u\in C([0,T]; H^s_{qp})$ such that 
\begin{equation}\label{2c22} \lim_{\delta\rightarrow +\infty}\|(u-u_{\delta})(t)\|_{H^{s_1,s_2}_{qp}}=0,\quad t\in [0,T]. \end{equation}
After writing out the definition of distribution solution $u_{\delta}$ to \eqref{ILW-delta}, using  \eqref{2c8} and letting $\delta\rightarrow +\infty$, we can deduce that $u\in C([0,T]; H^{s_1,s_2}_{qp})$  is  the solution of  the BO equation \eqref{2a2}  with the initial data $u_0\in H^{s_1,s_2}_{qp}$.

\textbf{Case 3. (Shallow-water limit in $H^{s}_{qp}$)} Now, for any $T\in \mathbb{R}^{+}$, we use the scaling transform \begin{equation}\label{scaling2} \widetilde{u}_{\delta}(x,t)=\frac{3}{\delta}u_{\delta}(x,\frac{3t}{\delta}),\quad \quad \frac{3t}{\delta}
\in [0,T], \end{equation}
where $u_{\delta}$ solves the ILW equation \eqref{ILW} with the initial data $u_{\delta}(x,0)\in H^{s}_{qp} $ and $s>2$. 
After using the notation $X=x$ and $Y=\frac{\delta t}{3}$, we have $\widetilde{u}_{\delta}(x,t)=\frac{3}{\delta}u_{\delta}(X,Y)$.  And it can be checked that $\partial_t\widetilde{u}_{\delta}=(\frac{3}{\sigma})^2\partial_Y\widetilde{v}(X,Y)$, $\widetilde{u}_{\delta}\partial_x\widetilde{u}_{\delta}=(\frac{3}{\sigma})^2\widetilde{v}\partial_X\widetilde{v}(X,Y)$, $\partial_x\widetilde{u}_{\delta}=\frac{3}{\delta}\partial_X\widetilde{v}(X,Y)$, $\mathcal{T}_{\delta}\partial^2_x\widetilde{u}_{\delta}(x,t)=\frac{3}{\delta}\mathcal{T}_{\delta}\partial^2_x\widetilde{v}(X,Y)$.  Since $u_{\delta}(x,t)$ solves the ILW equation \eqref{ILW}, we obtain
\begin{equation}\label{3a1}\partial_t\widetilde{u}_{\delta}+\widetilde{u}_{\delta}\partial_x\widetilde{u}_{\delta}+\underbrace{\frac{3}{\delta^2}\partial_x\widetilde{u}_{\delta}+\frac{3}{\delta}\mathcal{T}_{\delta}\partial^2_x\widetilde{u}_{\delta}}_{G_{\delta}(\widetilde{u}_{\delta})}=0.\end{equation}

 We aim to prove that  there is a subsequence $\{\widetilde{u}_{\gamma(n)}\} \subset \{\widetilde{u}_{\delta}\}_{\delta\ll 1}$  which is Cauchy in $C([0,T];H^s_{qp})$. 

Observing there is a new operator $G_{\delta}(\cdot )$ in \eqref{3a1}, we will first claim that $\{G_{\delta}(f )\}_{\delta\ll 1}$ is Cauchy for any $f\in H^5_{qp}$.   Using the Mittag-Leffler expansion of $\coth(z)$,  i.e., 
$$ \coth(z)=\frac{1}{z}+\sum_{n=1}^{\infty} \frac{2 z}{z^2+n^2 \pi^2},\quad\quad z\in \mathcal{C}, \quad z\neq in\pi , \quad n\in \mathbb{Z},$$
the definition of $\mathcal{T}_{\delta}$, then we see that the Fourier transform of  $G_{\delta}(f)$ satisfies
\begin{align*}
&[\frac{3}{\delta^2}(i\omega\cdot k)+\frac{3i}{\delta}\coth(\delta \omega\cdot k)(i\omega\cdot k)^2]\widehat{f}(\omega\cdot k)\nonumber\\
&= [\frac{3}{\delta^2}(i\omega\cdot k)+\frac{-3i(\omega\cdot k)^2}{\delta}(\frac{1}{\delta \omega\cdot k}+\sum^{\infty}_{n=1}\frac{2\delta \omega\cdot k}{(\delta \omega\cdot k)^2+n^2\pi^2})]\widehat{f}(\omega\cdot k)\nonumber\\
&= -6i(\omega\cdot k)^3\sum^{\infty}_{n=1}\frac{1}{(\delta \omega\cdot k)+n^2\pi^2}\widehat{f}(\omega\cdot k)\nonumber\\
&= 6\sum^{\infty}_{n=1}\frac{1}{(\delta \omega\cdot k)+n^2\pi^2}\widehat{\partial^3_xf}(\omega\cdot k).
\end{align*}
Thus, by Plancherel's identity for quasi-periodic functions and the mean-value theorem, it follows
\begin{align}\label{3a2}
\|G_{\delta}f-G_{\gamma}f\|&= 6\left(\sum_{k\in \mathbb{Z}^2}(\sum^{\infty}_{n=1}(\frac{1}{(\delta \omega\cdot k)+n^2\pi^2}-\frac{1}{(\gamma \omega\cdot k)+n^2\pi^2}))^2|\widehat{\partial^3_xf}(\omega\cdot k)|^2\right)^{\frac{1}{2}}\nonumber\\
&= 6|\delta-\gamma|\left(\sum_{k\in \mathbb{Z}^2}(\sum^{\infty}_{n=1}\frac{2\theta (\omega\cdot k)^2}{[(\theta \omega\cdot k)^2+n^2\pi^2]}|\widehat{\partial^3_xf}(\omega\cdot k)|^2\right)^{\frac{1}{2}}\quad\quad \theta\in (\delta,\gamma)\subset (0,1)\nonumber\\
&\lesssim |\delta-\gamma|\left(\sum_{k\in \mathbb{Z}^2}|\widehat{\partial^5_xf}(\omega\cdot k)|^2\right)^{\frac{1}{2}}\nonumber\\
&\lesssim |\delta-\gamma|\|\partial^5_xf\|_{L^2_{qp}},\quad\quad \forall f\in H^5_{qp}.
\end{align}
 Now, letting 
 \begin{equation}\label{3a3}z_{\delta,\gamma}=\widetilde{u}_{\delta}-\widetilde{u}_{\gamma},\end{equation}
then $z_{\delta,\gamma}$ solves
\begin{equation}\label{3a4}\partial_tz_{\delta,\gamma}+\frac{1}{2}\partial_x((\widetilde{u}_{\delta}+\widetilde{u}_{\gamma}) z_{\delta,\gamma})+\frac{3}{\delta^2}\partial_xz_{\delta,\gamma}+\frac{3}{\delta}\mathcal{T}_{\delta}\partial^2_xz_{\delta,\gamma}+G_{\delta}(\widetilde{u}_{\gamma})-G_{\gamma}(\widetilde{u}_{\gamma})=0.\end{equation}

Multiplying both sides of \eqref{3a4} by $z_{\delta,\gamma}$, we have 
\begin{align}\label{3a5}\frac{1}{2}\frac{d}{dt}\|z_{\delta,\gamma}\|^2&=-\frac{1}{2}\int_{\mathbb{R}}\partial_x((\widetilde{u}_{\delta}+\widetilde{u}_{\gamma}) z_{\delta,\gamma})z_{\delta,\gamma}dx-\int_{\mathbb{R}}(G_{\delta}(\widetilde{u}_{\gamma})-G_{\gamma}(\widetilde{u}_{\gamma}))z_{\delta,\gamma}dx\nonumber\\
&=\frac{1}{4}\int_{\mathbb{R}}\partial_x(\widetilde{u}_{\delta}+\widetilde{u}_{\gamma})z^2_{\delta,\gamma}dx-\int_{\mathbb{R}}(G_{\delta}(\widetilde{u}_{\gamma})-G_{\gamma}(\widetilde{u}_{\gamma}))z_{\delta,\gamma}dx\nonumber\\
&\lesssim (|\partial_x\widetilde{u}_{\delta}|_{L^{\infty}}+|\partial_x\widetilde{u}_{\gamma}|_{L^{\infty}} )\|z_{\delta,\gamma}\|^2+\|G_{\delta}(\widetilde{u}_{\gamma})-G_{\gamma}(\widetilde{u}_{\gamma})\|\|z_{\delta,\gamma}\|\nonumber\\
&\lesssim  \|z_{\delta,\gamma}\|^2+|\delta-\gamma|\|\partial^5_x\widetilde{u}_{\gamma}\|\|z_{\delta,\gamma}\|\nonumber\\
&\lesssim  \|z_{\delta,\gamma}\|^2+|\delta-\gamma|\|P_au_0\|_{H^5_{qp}}\|z_{\delta,\gamma}\|\nonumber\\
&\lesssim  \|z_{\delta,\gamma}\|^2+|\delta-\gamma|a^3\|u_0\|_{H^2_{qp}}\|z_{\delta,\gamma}\|.
\end{align}

Similarly, multiplying both sides of \eqref{3a4} by $D^{2s}_{\theta}z_{\delta,\gamma}$, we have 
\begin{align}\label{3a6}
\frac{1}{2}\frac{d}{dt}\|D^{s}_{\theta}z_{\delta,\gamma}\|^2&=-\frac{1}{2}\int_{\mathbb{R}}\partial_x(D^{s}_{\theta}(\widetilde{u}_{\delta}+\widetilde{u}_{\gamma}) z_{\delta,\gamma})D^{s}_{\theta}z_{\delta,\gamma}dx-\int_{\mathbb{R}}D^{s}_{\theta}(G_{\delta}(\widetilde{u}_{\gamma})-G_{\gamma}(\widetilde{u}_{\gamma}))D^{s}_{\theta}z_{\delta,\gamma}dx\nonumber\\
&=-\frac{1}{2}\int_{\mathbb{R}}(D^{s}_{\theta}\partial_x(\widetilde{u}_{\delta}+\widetilde{u}_{\gamma}) z_{\delta,\gamma})D^{s}_{\theta}z_{\delta,\gamma}dx-\frac{1}{2}\int_{\mathbb{R}}(D^{s}_{\theta}(\widetilde{u}_{\delta}+\widetilde{u}_{\gamma}) \partial_xz_{\delta,\gamma})D^{s}_{\theta}z_{\delta,\gamma}dx\nonumber\\
&\quad-\int_{\mathbb{R}}D^{s}_{\theta}(G_{\delta}(\widetilde{u}_{\gamma})-G_{\gamma}(\widetilde{u}_{\gamma}))D^{s}_{\theta}z_{\delta,\gamma}dx.
\end{align}

For the first term in the right-hand side of \eqref{3a6}, comparing which with Term $I_{12}$  in Section \ref{est-iso},  applying similar techniques as those used in \eqref{y11}, we immediately have  
$$|\int_{\mathbb{R}}(D^{s}_{\theta}(\widetilde{u}_{\delta}+\widetilde{u}_{\gamma}) \partial_xz_{\delta,\gamma})D^{s}_{\theta}z_{\delta,\gamma}dx| \lesssim \|z_{\delta,\gamma}\|\|D_{\theta}^{s}z_{\delta,\gamma}\|+\|D^s_{\theta}z_{\delta,\gamma}\|^2.
$$
For the second term in the right-hand side of \eqref{3a6}, comparing  $\int_{\mathbb{R}}(D^{s}_{\theta}(\widetilde{u}_{\delta}+\widetilde{u}_{\gamma}) \partial_xz_{\delta,\gamma})D^{s}_{\theta}z_{\delta,\gamma}dx$  with   Term $I_{11}$,    using the similar techniques used in \eqref{y111},   we also have  
\begin{align*}|\int_{\mathbb{R}}(D^{s}_{\theta}\partial_x(\widetilde{u}_{\delta}+\widetilde{u}_{\gamma}) z_{\delta,\gamma})D^{s}_{\theta}z_{\delta,\gamma}dx| \lesssim   \|z_{\delta,\gamma}\|\|D_{\theta}^{s}z_{\delta,\gamma}\|+ a\|z_{\delta,\gamma}\|^{\frac{1}{s}}\|D_{\theta}^{s}z_{\delta,\gamma}\|+\|D^s_{\theta}z_{\delta,\gamma}\|^2.
\end{align*} 
 For the last term in the right-hand side of \eqref{3a6}, using \eqref{3a2} again, it follows 
 \begin{align*} | \int_{\mathbb{R}}D^{s}_{\theta}(G_{\delta}(\widetilde{u}_{\gamma})-G_{\gamma}(\widetilde{u}_{\gamma}))D^{s}_{\theta}z_{\delta,\gamma}dx|&\leq \|D^{s}_{\theta}(G_{\delta}(\widetilde{u}_{\gamma})-G_{\gamma}(\widetilde{u}_{\gamma}))\|\|D^{s}_{\theta}z_{\delta,\gamma}\|\\
 &\lesssim |\beta-\gamma|\|\widetilde{u}_{\gamma}\|_{H^{s+5}}\|D^{s}_{\theta}z_{\delta,\gamma}\|\\
 &\lesssim  |\beta-\gamma|\|P_au_0\|_{H^{s+5}}\|D^{s}_{\theta}z_{\delta,\gamma}\|\\
 &\lesssim  |\beta-\gamma|a^{5}\|u_0\|_{H^{s}}\|D^{s}_{\theta}z_{\delta,\gamma}\|.
\end{align*}
 Therefore, we can continue to estimate \eqref{3a6} as 
 \begin{align}\label{3a7}\frac{1}{2}\frac{d}{dt}\|D^{s}_{\theta}z_{\delta,\gamma}\|^2&\lesssim \|z_{\delta,\gamma}\|\|D_{\theta}^{s}z_{\delta,\gamma}\|+\|D^s_{\theta}z_{\delta,\gamma}\|^2+a\|z_{\delta,\gamma}\|^{\frac{1}{s}}\|D_{\theta}^{s}z_{\delta,\gamma}\|\nonumber\\
 &\quad\quad +|\beta-\gamma|a^{5}\|u_0\|_{H^{s}}\|D^{s}_{\theta}z_{\delta,\gamma}\|.
\end{align}
 Combining  \eqref{3a5} and \eqref{3a7},  using the initial condition $z_{\delta,\gamma}(x,0)=0 $ and the assumption 
\begin{equation}\label{3a10}  1\ll a\leq \frac{1}{|\delta-\gamma|^{\frac{1}{10}}}, \end{equation}
\[0<\delta=\frac{1}{2^{10(n+1)}}<\gamma=\frac{1}{2^{10n}}<1,\quad n\in \mathbb{Z}^{+},\]
we get that \begin{equation}\label{4a0}\|\widetilde{u}_{\gamma}-\widetilde{u}_{\delta}\|_{H^s_{qp}}\lesssim |\beta-\gamma|a^{5}\lesssim \frac{1}{2^n},\end{equation}
therefore,  the sequence $\{\widetilde{u}_{\delta}\}_{\delta\ll 1}$ is Cauchy in $C([0,T];H^s_{qp})$ and there exists $u\in C([0,T]; H^s_{qp})$ such that 
\begin{equation}\label{4a1} \lim_{\delta\rightarrow 0}\|(u-\widetilde{u}_{\delta})(t)\|_{H^{s}_{qp}}=0,\quad t\in [0,T]. \end{equation}
After writing out the definition of distribution solution $\widetilde{u}_{\delta}$ to \eqref{3a1} and letting $\delta\rightarrow 0$,  we get that $u\in C([0,T]; H^{s}_{qp})$  is  the solution of  the KdV equation \eqref{2a1}  with the initial data $u_0\in H^{s}_{qp}$ where $s>2$.

This completes the proof of Theorem~\ref{th3}. 
\end{proof}

 \vspace{.5cm}

\begin{appendices}
\renewcommand{\thesection}{Appendix\ \Alph{section}}  
\setcounter{equation}{0}
\renewcommand{\theequation}{A.\arabic{equation}}

\section{Seven Quasi-periodic Spaces}\label{App.A}

 To the best of our knowledge,  there are altogether seven types of  quasi-periodic solution  spaces appearing on the research of dispersive equations  (see \cite{JAMS2016Damanik,SIAM2012Tsugawa,SIAM2015Oh,Arxiv2024Aitzhan,Arxiv2025Papenburg,PAMS2025Papenburg}) in the form
\begin{equation}\label{intro-7} H^s_{qp},  \quad \mathcal{D}\mathcal{G}^{\kappa}_{\omega}, \quad \mathcal{A}_{\omega} ,  \quad  G^{\sigma,-\frac{1}{2}} , \quad   Y^{\tilde{\sigma}}_{\omega}, \quad X^{s_1,s_2}_{\omega} , \quad   H^{s_1,s_2}_{\omega}. \quad \footnote{If  $f(x)=\sum_{k \in \mathbb{Z}^2} \hat{f}(k) e^{-i\omega x\cdot k}{i \omega \cdot k x}$ is a quasi-periodic function, $\|f\|_{H_{q p}^s}:=\|\langle k\rangle^{s}\hat{f}(k)\|_{\ell^2_{k}}$, $\|f\|_{\mathcal{D}\mathcal{G}^{\kappa}_{\omega}}:=\|e^{-i\omega x\cdot k}{\kappa |k|}\hat{f}(k)\|_{\ell^2_{k}}$, $\|f\|_{\mathcal{A}_\omega}:=\|\hat{f}\|_{\ell^1}$, $\|f\|_{G^{\sigma,-\frac{1}{2}}}:=\||\omega \cdot k|^{-\frac{1}{2}} \langle k_1\rangle^{\sigma_1}\langle k_2\rangle^{\sigma_2} \hat{f}(k)\|_{\ell^2}$, $\|f\|_{Y_\omega^{\widetilde{\sigma}}}:=\|\langle\nabla\rangle^{\widetilde{\sigma}}\langle\partial_x\rangle f\|_{L^2(\mathbb{T}^2)}+\|\langle\nabla\rangle^{\widetilde{\sigma}} \partial_x^{-1} f\|_{L^2(\mathbb{T}^2)}$, $\|f\|_{X^{s_1,s_2}_{\omega}}:=\|\langle\partial_x\rangle^{s_1} u\|_{L^2(\mathbb{T}^2)}+\|\langle\partial_y\rangle^{s_2} f\|_{L^2(\mathbb{T}^2)}+\|\langle\partial_y\rangle^{s_2} \partial_x^{-1} f\|_{L^2(\mathbb{T}^2)}$  and $\|f\|_{H^{s_1,s_2}_{qp}}:=\|\langle\partial_x\rangle^{s_1} f\|_{L^2(\mathbb{T}^2)}+\|\langle\partial_y\rangle^{s_2} f\|_{L^2(\mathbb{T}^2)}$. }\end{equation}
It is clear that  $H^s_{qp}\hookrightarrow \mathcal{A}_{\omega}$ with $s>1$,  but there is still no reference giving a total comparison of the rest spatially quasi-periodic solution  spaces.  We will give a total comparison of the seven  spaces based on the quasi-periodic space $H^s_{qp}$  below.  

For the  irrational number $\frac{\omega_1}{\omega_2}$, we first perform its  continued fraction expansion $\frac{\omega_1}{\omega_2}=[a_0;a_1,a_2,\cdot\cdot\cdot]$, and then select the convergent sequence $\{\frac{p_n}{q_n}\}^{\infty}_{n=1}$ in the form 
 $$ \frac{1}{2 q_n^2}<|\frac{\omega_1}{\omega_2}-\frac{p_n}{q_n}|<\frac{1}{q_n^2},\quad\quad  p_n=a_n p_{n-1}+p_{n-2},\quad q_n=a_n q_{n-1}+q_{n-2} $$
 with $(p_{-2}, p_{-1},q_{-2},q_{-1})=(0,1,1,0)$.   In order to characterize above seven types quasi-periodic spaces in \eqref{intro-7},  we will set $\omega=(\omega_1,\omega_2)=(1,\sqrt{2})$.  Then
 \begin{equation}\label{1a5}q_n\in \mathbb{R}^{+},\quad\quad q_n\backsim p_n,\quad\quad |\omega\cdot (q_n,-p_n)| \backsim \frac{1}{q_n},\quad\quad  |\omega^{\perp}\cdot (q_n,-p_n)| \backsim q_n.\end{equation}
 
 Under the above assumptions we can construct the following real-valued quasi-periodic functions which will be useful in our analysis,
 \begin{equation*}
 \begin{split}
 f_1(x)&=\sum_{n=1}^{\infty}e^{-i\omega x\cdot k}{-|k_n|^2}[e^{ik_n\cdot \omega x}+e^{-ik_n\cdot \omega x}],\hskip72pt k_n=(q_n,-p_n),\\
 f_2(x)&=\sum_{n=1}^{\infty} \frac{1}{q_n^{s+\frac{1}{2}+\epsilon}\sqrt{\log (q_n+3)}}[e^{i k_n\cdot \omega x}+e^{-i k_n\cdot \omega x}], \hskip40pt k_n=(q_n,-p_n), \quad  \epsilon>0. \\
f_3(x)&=\sum_{n=1}^{\infty} \frac{1}{n^{\sigma_1+\sigma_2+\frac{1}{4}} \sqrt{\log (n+3)}}[e^{ik_n\cdot \omega  x}+e^{-ik_n\cdot \omega x}], \hskip36pt k_n=(n^2,0),\\
f_4(x)&=\sum_{n=1}^{\infty} \frac{1}{q_n^{\tilde{\sigma}+\frac{3}{2}+\epsilon} \sqrt{\log (q_n+3)}}[e^{ik_n\cdot \omega  x}+e^{-ik_n\cdot \omega x}], \hskip40pt k_n=(q_n,-p_n),\quad \epsilon>0,\\
f_5(x)&=\sum_{n=1}^{\infty} \frac{1}{n^{s+\frac{1}{2}+\epsilon}} [e^{ik_n\cdot \omega x}+e^{-ik_n\cdot \omega x}], \hskip40pt   k_n=(n,n),\quad \epsilon>0. \\
f_6(x)&=\sum_{n=1}^{\infty} \frac{1}{n^{s_2+\frac{1}{2}+\epsilon}} [e^{ik_n\cdot \omega x}+e^{-ik_n\cdot \omega x}],\hskip40pt    k_n=(n,0),\quad \epsilon>0\\
f_7(x)&=\sum_{n=1}^{\infty} \frac{1}{q_n^{s_2+\frac{1}{2}+\epsilon}} [e^{ik_n\cdot \omega x}+e^{-ik_n\cdot \omega x}],\hskip40pt   k_n=(q_n,-p_n),\quad \epsilon>0.
 \end{split}
 \end{equation*}

Using the definition of the quasi-periodic function spaces of $ H^s_{qp}$, $\mathcal{D}\mathcal{G}^{\kappa}_{\omega}$,  $\mathcal{A}_{\omega}$,  $ G^{\sigma,-\frac{1}{2}}$, $H^{s_1,s_2}_{\omega}$, $X^{s_1,s_2}_{\omega}$, and $Y^{\tilde{\sigma}}_{\omega}$, we  have
 \[f_1\in H^s_{qp}\cap \mathcal{D}\mathcal{G}^{\kappa}_{\omega} \cap \mathcal{A}_{\omega}\cap G^{\sigma,-\frac{1}{2}}\cap Y^{\tilde{\sigma}}_{\omega} \cap X^{s_1,s_2}_{\omega}\cap H^{s_1,s_2}_{\omega},\quad \forall s, \kappa, s_1,s_2,\sigma,\tilde{\sigma}>0. \]
 However, 
 \begin{equation*}
 \begin{split}
 f_2&\in H^s_{qp}\setminus G^{\sigma,-\frac{1}{2}},\hskip25pt \text{ if }\; \sigma_1+\sigma_2>s+\epsilon,\quad \epsilon>0,\quad \sigma=(\sigma_1,\sigma_2).\\
f_3&\in G^{\sigma,-\frac{1}{2}}\setminus H^s_{qp}, \hskip28pt \text{if }\;s\geq \frac{\sigma_1+\sigma_2}{2},\quad \sigma_2\geq \sigma_1>0.\\
 f_4&\in Y^{\tilde{\sigma}}_{\omega}\setminus H^s_{qp},\hskip42pt \text{if }\; \tilde{\sigma}<s-1-\epsilon,\quad\quad \epsilon>0.\\
 f_5&\in H^s_{qp}\setminus Y^{\tilde{\sigma}}_{\omega},\hskip42pt \text{if }\; \tilde{\sigma}\geq s-\frac{1}{2}+\epsilon,\quad\quad \epsilon>0. \footnote{  For a small $\tilde{\sigma}$ in the sense  $\frac{7}{8}<\tilde{\sigma}<s-1$ and $s>\frac{15}{8}$,   Papenburg \cite{Arxiv2025Papenburg} has showed the  strict embedding $H^s_{qp}\hookrightarrow Y^{\tilde{\sigma}}_{\omega}$. The counterexample $f_5(x)$ here implies that the embedding fails for a large $\tilde{\sigma}$ in the sense $\tilde{\sigma}\geq s-\frac{1}{2}+\epsilon$. }\\
f_5&\in  H^s_{qp}\setminus X^{s_1,s_2}_{\omega} \hskip32pt \text{ if }\; \max\{s_1,s_2\}\geq s+\frac{1}{2}+\epsilon, \quad \epsilon>0.\\
f_6&\in  X^{s_1,s_2}_{\omega}\setminus H^s_{qp}, \hskip30pt \text{if }\; s_2\geq s_1,\quad s\geq s_2+\frac{1}{2}+\epsilon,\quad \epsilon>0.
\end{split}
\end{equation*}
\begin{align}
 f_7&\in H^{s_1,s_2}_{\omega} \setminus H^s_{qp} ,\hskip33pt \text{if }\; s\geq s_2+\frac{1}{2}+\epsilon,\quad \epsilon>0, \quad s_1\geq 0.\hskip30pt\label{1a4}\\
f_5&\in H^s_{qp} \setminus H^{s_1,s_2}_{\omega} \hskip38pt  \text{if }\; \max\{s_1,s_2\}\geq s+\frac{1}{2}+\epsilon.\label{1a6} 
\end{align}
\begin{align}
& H^{s_1,s_2}_{\omega}\subset H^s_{qp}, \hskip15pt s\leq \min\{s_1,s_2\}.\nonumber\\
& H^s_{qp}\subset H^{s_1,s_2}_{\omega}, \hskip15pt\max\{s_1,s_2\}\leq s.\nonumber\\
& X^{s_1,s_2}_{\omega}\subset H^{s_1,s_2}_{\omega}.\label{1a9}
\end{align}

Combining the above counter examples on  the relationships of  $H^s_{qp}$ among  $\mathcal{D}\mathcal{G}^{\kappa}_{\omega}$, $G^{\sigma,-\frac{1}{2}}$, $Y^{\tilde{\sigma}}_{\omega}$, $X^{s_1,s_2}_{\omega}$, and $H^{s_1,s_2}_{\omega}$. Particularly, \eqref{1a4}, \eqref{1a6}, and \eqref{1a9},  we conclude that the  isotropic  space $H^{s}_{qp}$ and the anisotropic space $H^{s_1,s_2}_{\omega}$ are still reasonable quasi-periodic solution spaces for dispersive equations under quasi-periodic setting.

\section{Proof of Lemma \ref{anis-tech}} \label{App.B}

Now, we appendix the  proof of  the technical Lemma \ref{anis-tech}. 

\begin{proof} Since $ s_1-\varepsilon>\frac{1}{2}$ and $ s_2-\varepsilon>\frac{1}{2}$, it is clear that $\varepsilon<\varepsilon_A:=\min (s_1-\frac{1}{2}, s_2-\frac{1}{2})$.  From  $ \frac{1}{s_1-\varepsilon}+\frac{1}{s_2-\varepsilon}<2$ and $\varepsilon<\min\{s_1,s_2\}$, we obtain a quadratic inequality  on  $\varepsilon$:
$$ P(\varepsilon)=2 \varepsilon^2-2(s_1+s_2-1) \varepsilon+(2 s_1 s_2-s_1-s_2)>0. $$ The condition $ \frac{1}{s_1}+\frac{1}{s_2}<2$ makes $P(0)>0$.  It can be  computed that $P(\varepsilon)=0$  has two real roots
$$\varepsilon_{ \pm}=\frac{s_1+s_2-1 \pm \sqrt{\left(s_1-s_2\right)^2+1}}{2}.$$
Owing to $\sqrt{(s_1-s_2)^2+1}>|s_1-s_2|$ and $s_1, s_2>\frac{1}{2}$,  we have  $s_1+s_2-1-|s_1-s_2|=2 \min (s_1, s_2)-1>0$ which makes that the two real roots $\varepsilon_{ \pm}>0$.  Similarly, in order to make $s_1-\varepsilon>\frac{3(s_2-\varepsilon)}{2(s_2-\varepsilon)-1}$,  using the condition $\varepsilon<s_2-\frac{1}{2}$, we obtain another quadratic inequality on $\varepsilon$:
$$ Q(\varepsilon)=2 \varepsilon^2-2(s_1+s_2-2) \varepsilon+[s_1(2 s_2-1)-3 s_2]>0.$$
It can be directly compute that $Q(0)>0$ and it has two real roots 
$$\varepsilon_{ \pm}^{(Q)}=\frac{s_1+s_2-2 \pm \sqrt{(s_1-s_2-1)^2+3}}{2}. 
$$ Using the condition $s_1>\frac{3 s_2}{2 s_2-1}$, we can check that  the two real roots $\varepsilon_{ \pm}^{(Q)}>0$.  Since the roots of $P(\varepsilon)$ and $Q(\varepsilon)$ are positive and we need to  consider small $\varepsilon>0$,  after setting $0<\varepsilon<\min\{\varepsilon_{-}, \varepsilon_{-}^{(Q)}\}$  we can get Lemma \ref{anis-tech}. 
\end{proof}
\end{appendices}

\subsection*{Acknowledgments}
\vspace{0.5cm}
This work began in 2025 and the first version of this paper was completed during Deqin Zhou's year-long visit to the Institute for Pure and Applied Mathematics (IMPA) in Brazil throughout 2026. Deqin Zhou gratefully acknowledges IMPA for its warm hospitality. Felipe Linares was partially supported by CNPq grant 310329/2023-0 and FAPERJ grant E-26/200.465/2023.
Deqin Zhou was partially supported by the National Natural Science Foundation of China (Grant No. 12571255) and 
 the Chongqing Natural Science Foundation (Grant No. CSTB2026NSCQ-GPX1242).

\subsection*{No AI Use Disclosure} 
\vspace{0.5cm}
No AI tools of any kind were used in preparing this paper. All mathematical arguments were developed through face-to-face discussions at the blackboard and subsequently written up and typed by the authors.

\end{document}